\documentclass[a4paper]{article}
\usepackage{lmodern}

\usepackage{microtype}
\usepackage{amsmath,amssymb, amsthm, accents}
\usepackage{xstring}
\usepackage{xcolor}
\usepackage{latexsym}
\usepackage[latin1]{inputenc}
\usepackage{enumitem}
\usepackage[mathscr]{euscript}

\usepackage{graphicx}
\usepackage{color}
\usepackage{mathtools}

\usepackage{url}
\usepackage[colorlinks=true, linkcolor={blue!50!black}, pdfhighlight=/O, ocgcolorlinks=true]{hyperref}
\hypersetup{bookmarksdepth=3}

\usepackage[colorinlistoftodos]{todonotes}

\usepackage{tikz}
\usepackage{tikz-qtree}
\usepackage{tikz-cd}
\usetikzlibrary{decorations.pathmorphing}

\usepackage[normalem]{ulem}
\usepackage[affil-it]{authblk}

\usepackage[a4paper, total={5.5in,8.5in}]{geometry}

\numberwithin{equation}{section}
\theoremstyle{plain}
\newtheorem{theorem}[equation]{Theorem}
\newtheorem{lemma}[equation]{Lemma}
\newtheorem{proposition}[equation]{Proposition}
\newtheorem{corollary}[equation]{Corollary}
\newtheorem{introtheorem}{Theorem}

\theoremstyle{definition}

\newtheorem{definition}[equation]{Definition}

\newtheorem{example}[equation]{Example}
\newtheorem{remark}[equation]{Remark}

\newtheorem{observation}[equation]{Observation}

\setlist[enumerate]{label=(\arabic*), leftmargin=*}
\setenumerate{label=(\arabic*), leftmargin=*}
\setlist[itemize]{label=$\vcenter{\hbox{\footnotesize$\bullet$}}$, leftmargin=*}
\setitemize{label=$\vcenter{\hbox{\footnotesize$\bullet$}}$, leftmargin=*}

\newcommand{\mm}[1]{\mathrm{#1}}
\newcommand{\mf}[1]{\mathfrak{#1}}

\newcommand{\oocat}[1]{
\StrLen{#1}[\mystrlen]
\ifnum\mystrlen=1 \mathscr{#1}
\else \mathbf{#1}
\fi}

\newcommand{\colim}{\operatornamewithlimits{\mathrm{colim}}}

\newcommand{\Hom}[0]{\mm{Hom}}
\newcommand{\Map}[0]{\mm{Map}}

\newcommand{\rt}[0]{\longrightarrow}

\newcommand{\longsquiggly}{\xymatrix{{}\ar@{~>}[r]&{}}}

\def\dar{\ar@{*{\hspace{-1pt}}*{\hspace{1pt}\text{-}}>}}
\def\ddar{\ar@{*[left]{\hspace{-1pt}}*[left]+<-4.5pt, 0pt>{\hspace{1pt}\text{-}}>}}

\DeclareMathOperator{\Tw}{Tw}

\DeclareMathOperator{\id}{id}

\newcommand{\MC}[0]{\mm{MC}}

\newcommand{\CC}[0]{\mathscr{C}}

\newcommand{\Lie}[0]{\mathsf{Lie}}

\newcommand{\Liec}{\mathsf{Lie}^{c}}

\newcommand{\tensor}{\otimes}

\usepackage{commath}
\usepackage{ upgreek }
\usepackage{stmaryrd}
\usepackage{bbm}
\DeclareMathAlphabet{\mathsfit}{T1}{\sfdefault}{\mddefault}{\sldefault}
\usepackage{bm}
\usepackage{adjustbox}   % preamble

\definecolor{chgcolor}{RGB}{0,90,200}
\newcommand{\chglabel}[1]{\ifmmode\text{\tiny\textsf{\textcolor{chgcolor}{[#1]}}}\else\textsuperscript{\textsf{\textcolor{chgcolor}{[#1]}}}\fi}

\definecolor{chgcolorH}{RGB}{0,135,60}
\newcommand{\chghlabel}[1]{\ifmmode\text{\tiny\textsf{\textcolor{chgcolorH}{[#1]}}}\else\textsuperscript{\textsf{\textcolor{chgcolorH}{[#1]}}}\fi}

\renewcommand{\L}{{\CMcal{L}}}
\newcommand{\R}{{\CMcal{R}}}
\newcommand{\sSet}{{\mathsf{sSet}}}
\newcommand{\Set}{{\mathsf{Set}}}
\newcommand{\sset}{\sSet}

\newcommand{\gVect}{{\mathsf{gVect}}}
\newcommand{\dgVect}{{\mathsf{dgVect}}}

\newcommand{\Q}{\mathbb{Q}}
\newcommand{\hL}{\widehat{\mathbb{L}}}
\newcommand{\invlim}{\varprojlim}
\newcommand{\ad}{\operatorname{ad}}
\newcommand{\tMC}{\widetilde{\MC}}

\newcommand{\F}{\CMcal{F}}

  \newcommand{\grr}{\textbf{gr}}

  \newcommand{\Op}{\mathsf{Op}}
  \newcommand{\coOp}{\mathsf{coOp}}
\newcommand{\ope}[1]{\mathsfit{#1}}

\renewcommand{\SS}{\mathbb{S}}
\newcommand{\excl}{{\text{\textexclamdown}}}
\newcommand{\cat}[1]{\mathsf{#1}}
\newcommand{\one}{\mathbbm{1}}
\renewcommand{\inf}{\infty}
\newcommand{\catsimplex}{\bm{\Delta}}
\newcommand{\kk}{\Bbbk}
\newcommand{\C}{\mathcal{C}}
\renewcommand{\P}{\mathcal{P}}
\newcommand{\LL}{\mathbb{L}}
\newcommand{\V}{\mathcal{V}}
\newcommand{\infto}{\rightsquigarrow}
\newcommand{\OO}{\mathcal{O}}

\title{Free rational homotopy theory via curved Lie algebras and counital $C_\infty$-coalgebras}
\author[]{Ricardo Campos\thanks{\href{mailto:ricardo.campos@math.univ-toulouse.fr}{ricardo.campos@math.univ-toulouse.fr}}\;}   
\author[]{Mario Fuentes \thanks{\href{mailto:mfuentes2@us.es}{mfuentes2@us.es}}}
\affil[]{$^\ast$Univ Toulouse, INSA Toulouse, CNRS, IMT, Toulouse, France.}
\affil[]{$^\dagger$Universidad de Sevilla}

\begin{document}

\maketitle
\begin{abstract}
We construct a functorial complete curved Lie model $\L^c(X)$ for every simplicial set $X$, without choosing a basepoint. Its realization is naturally weakly equivalent to the Bousfield--Kan rational completion of $X$, and quotienting by the curvature recovers the complete Lie model of Buijs, F\'elix, Murillo and Tanr\'e. The construction uses the natural counital $C_\infty$-coalgebra structure on normalized chains and takes Cartesian products to direct sums up to weak equivalence. For arbitrary simplicial sets $X$ and $Y$, the convolution of $C_*(X)$ with $\L^c(Y)$ gives a curved $L_\infty$-model for the free mapping space $\Map(X,\Q_\infty Y)$.
We illustrate the mapping space construction with the classical problem of extending a map $S^2\vee S^2\to S^2_\Q$ over $S^2\times S^2$, for which the Whitehead product obstruction appears as curvature. We also construct Lie models for endomorphism and coendomorphism operads in spaces.
\end{abstract}

\tableofcontents

\clearpage

\section{Introduction}
\subsubsection*{Historical context}
Quillen's and Sullivan's approaches to rational homotopy theory associate algebraic models to spaces. In 1969, Quillen showed that differential graded Lie algebras over $\Q$ model the rational homotopy theory of pointed simply connected spaces \cite{QuillenAnnals}. For such a space $(X,x)$, the homology of its Lie model recovers the rational homotopy groups of the based loop space $\Omega_x X$. The later approach by Sullivan \cite{Sullivan1977}  models the rational homotopy type of a simply connected space of finite rational type by the differential graded commutative algebra $A_{\mathrm{PL}}(X)$ of rational polynomial forms. The algebra $A_{\mathrm{PL}}(X)$ is defined for every simplicial set $X$, and choosing a vertex $x$ equips it with an augmentation $A_{\mathrm{PL}}(X)\to\Q$ by evaluation at $x$.

On the Lie side, Buijs--F\'elix--Murillo--Tanr\'e refined Quillen's approach by constructing a complete differential graded Lie algebra $\L(X)$ for \emph{every} space (i.e. simplicial set) $X$ \cite{BFMT20}. This gives a functor that is part of an adjunction between pointed spaces and complete differential graded Lie algebras. Its right adjoint, the simplicial realisation $\R$, is such that the vertices of $\R(L)$ are precisely the Maurer--Cartan elements of $L$. Thus the unit $X\to\R(\L(X))$ associates a Maurer--Cartan element of $\L(X)$ to each vertex of $X$. Since $0$ is always a Maurer--Cartan element, $\R(L)$ also has a distinguished vertex preserved by every morphism. For $L=\L(X)$, this vertex accounts for an extra connected component. F\'elix--Fuentes--Murillo showed that $\R(\L(X)) \simeq * \sqcup \Q_\infty X$ is weakly equivalent to the disjoint union of the Bousfield--Kan $\Q$-completion of $X$ and an extra point represented by $0$ \cite{FFM24x}.

The extra point reflects the \emph{pointed} nature of the uncurved theory. In the shifted grading used throughout this paper, a Maurer--Cartan element of a \emph{curved} Lie algebra $L$ with curvature $\theta\in L_{-1}$ is an element $\alpha\in L_0$ satisfying $$\theta+d\alpha+\tfrac12[\alpha,\alpha]=0.$$ 
Allowing nonzero curvature removes the distinguished $0$ solution that exists in the uncurved setting. For this reason it has been part of folklore knowledge that curved Lie algebras should give the appropriate framework to remove pointedness assumptions:

Maunder used curvature to model unpointed spaces by pseudo-compact curved Lie algebras with curved morphisms~\cite{maunder2015unbased}. Building on the integration theory for complete $L_\infty$-algebras developed by Robert-Nicoud and Vallette~\cite{RobVal20}, Roca i Lucio constructed models of unpointed spaces using curved absolute $L_\infty$-algebras. For pointed connected simplicial sets of finite type, he identified the unit of his construction with Bousfield--Kan $\Q$-completion~\cite[Corollary~3.12]{Roc24}. Calaque--Campos--Nuiten express unpointedness by relating the notion of (mixed-)curved $L_\infty$-algebras and Lie algebroids \cite{CCN21}.

However, as  the ``differential'' of a curved Lie algebra need not square to zero, there is no notion of homology and thus no immediate criterion for weak equivalence. Several homotopy theories for curved algebras have been proposed~\cite{Roc24,maunder2015unbased,CCN21,MilCol25}. In this manuscript we use one that is well-suited to study spaces: a morphism of curved Lie algebras is a weak equivalence precisely when it induces a weak equivalence of Maurer--Cartan spaces. Furthermore, our focus on effective calculability leads us to consider strict curved Lie algebras, rather than curved $L_\infty$-algebras.

\subsubsection*{Main result} 

Our starting point is the complete Lie model $\L(X)$ of Buijs--F\'elix--Murillo--Tanr\'e. To every simplicial set $X$ we associate a complete curved Lie algebra $\L^c(X)$ with no higher brackets. The construction of $\L^c(X)$ is operadic in essence, as it arises by applying the curved complete cobar construction to the normalized chains $C_*(X)$ with their natural counital $C_\infty$-coalgebra structure. The counit is induced by the unique map $X\to\ast$, so the construction requires no choice of basepoint.

The quotient of $\L^c(X)$ by the closed Lie ideal generated by its curvature is naturally isomorphic to $\L(X)$. We prove that the realization of $\L^c(X)$ is naturally weakly equivalent to the Bousfield--Kan $\Q$-completion of $X$, without any finiteness or nilpotence assumptions.

\begin{introtheorem}[Unpointed Lie models, see Theorems~\ref{the:model_category} and~\ref{the:Bousfield-Kan}]\label{intro:models}
	The category $\Lie^c$ of complete curved Lie algebras over $\Q$ admits a cofibrantly generated model structure in which the realization functor $\R^c$ detects fibrations and weak equivalences. The adjunction
	\[
	\L^c \colon \sSet \rightleftarrows \Lie^c : \R^c
	\]
	is a Quillen adjunction for the Kan--Quillen model structure on $\sSet$. For every simplicial set $X$, there is a natural weak equivalence
	\[
	\R^c \L^c(X) \simeq \Q_\infty X,
	\]
	where $\Q_\infty X$ denotes the Bousfield--Kan $\Q$-completion.
\end{introtheorem}

\subsubsection*{What is the point of unpointedness?}

The reader might wonder what is gained by this curved theory, arguing that if one can model arbitrary pointed spaces one can also model a (non-empty) space $X$ by either modelling the arbitrarily pointed space $(X,x_0)$ or the pointed space $(X\sqcup *, *)$. Indeed, for a single nonempty space, choosing a vertex may seem a small price to pay but the more tangible applications we propose come when we consider additional structure on the spaces we care to model. As a baby example, notice that the monoidal product on the endomorphisms of a space becomes already less obvious written as 

$$\Map(X,X) = \Map_\mathrm{pointed}((X\sqcup *, *), (X,x_0)).$$

In fact, one of our original motivations was to develop Lie models for operads in spaces where the uncurved theory is not even suitable to model the underlying symmetric sequences as the symmetric group actions on the spaces of operations need not preserve a choice of basepoints, see Observation \ref{obs:ass operad}. Furthermore, operadic substitution maps have Cartesian products as their domains. Endomorphism operads already bring both products and free mapping spaces into the picture, since the space of $r$-ary operations on $X$ is $\Map(X^{\times r},X)$.

\begin{introtheorem}[Products, see Corollary~\ref{cor:product_weak}]\label{intro:products}
	For any simplicial sets $X$ and $Y$, the two projections induce a weak equivalence of complete curved Lie algebras
	\[
	\psi_{X,Y} \colon \L^c(X\times Y) \stackrel\sim\longrightarrow \L^c(X)\oplus\L^c(Y).
	\]
\end{introtheorem}

Roca i Lucio constructed convolution models for free mapping spaces in the setting of curved absolute $L_\infty$-algebras~\cite[Theorem~3.28]{Roc24}. In our construction the higher brackets arise when we form the convolution of the chains $C_*(X)$ with the curved Lie model $\L^c(Y)$.

\begin{introtheorem}[Free mapping spaces, see Corollary~\ref{cor:Hom_curved} and Theorems~\ref{the:mapping_space} and~\ref{the:Bousfield-Kan}]\label{intro:mapping-spaces}
	For any simplicial sets $X$ and $Y$, the convolution graded vector space $\Hom(C_*(X),\L^c(Y))$ carries a natural complete curved $L_\infty$-algebra structure whose simplicial realization is naturally weakly equivalent to $\Map(X,\Q_\infty Y)$.
\end{introtheorem}

Fix a map $f\colon X\to\Q_\infty Y$. Twisting the convolution algebra of Theorem~\ref{intro:mapping-spaces} by a Maurer--Cartan element representing the component of $f$ gives a chain complex whose homology computes $\pi_n(\Map(X,\Q_\infty Y),f)$ for $n\geq 1$, with the Baker--Campbell--Hausdorff product on $H_1$ (Corollary~\ref{cor:homotopy_groups}).

\subsubsection*{Applications}

As an illustration, we work out a familiar extension problem: Given a map $S^2\vee S^2\to S^2_\Q$ from the wedge of two spheres into the rational sphere, whose restrictions to the spheres have degrees $\lambda$ and $\mu$, when does it extend over $S^2\times S^2$? Classically, the obstruction is the Whitehead product of the two restrictions. Our model for the space of extensions is a $2$-dimensional abelian curved Lie algebra with zero differential. Its generators lie in degrees $-2$ and $-1$, and its curvature is $\lambda\mu z$, where $z$ is the generator in degree $-1$ (Theorem~\ref{thm:extension-calculation}). Thus the extension space is empty if both degrees are nonzero and contractible otherwise.\\

The case $\lambda=\mu=1$ brings us back to operads. If the rational sphere admitted a multiplication with a homotopy unit, composing it with the rationalization map on each factor would give an extension in this case. We show that this \emph{rules out the existence a model of its endomorphism operad by uncurved Lie algebras} even if we allow (flat) $\infty$-morphisms: the distinguished basepoint in arities $0$ and $2$ would give a point and a multiplication for which that point is a homotopy unit (Proposition~\ref{exapp:end-no-uncurved-model}). 
However, what happens if we allow for \emph{curved} $\infty$-morphisms? We show that using these enhanced morphisms we can model the endomorphism operad of the $S^2_\mathbb Q$, and more generally that of $X=\MC_\bullet(L)$ whenever $L$ is an uncurved Lie algebra of finite total dimension concentrated in degrees at least two (Theorem~\ref{the:end_model}).\\

Finally, for coendomorphism operads we return to the question of composing self-maps. A map $X\to X^{\times r}$ is an $r$-tuple of self-maps of $X$, so knowing how to compose self-maps tells us how to perform every operadic substitution. For a $\Q$-complete Kan complex $X$, we model the monoid $\Map(X,X)$ together with its composition and hence the coendomorphism operad of $X$ (Theorem~\ref{the:coend_model}). We leave the case of general operads in spaces for future work.

\subsubsection*{Acknowledgements}
We would like to thank Victor Carmona, Benoit Fresse, Joan Mill\`es, Jos\'e M. Moreno-Fern\'andez, Aniceto Murillo, Joost Nuiten, Victor Roca i Lucio and Bruno Vallette.
The second author is supported by the Juan de la Cierva grant JDC2024-053124-I, partially supported by the grant PID2023-149804NB-I00 (TeHoS), and was previously supported by the ANR LabEx CIMI (grant ANR-11-LABX-0040) through a postdoctoral position at the Institut de Math\'ematiques de Toulouse.

\subsubsection*{AI Disclosure}

Most of this project was conducted well before AI tools were developed enough to be useful. Claude Opus 5.5 was used to review the almost-final manuscript and spotted multiple minor mathematical issues.

\subsection*{Notation and conventions}

We work over a field $\kk$ of characteristic zero. In Theorem \ref{the:Bousfield-Kan}, its applications, and Section \ref{sec:examples}, we take $\kk=\Q$.

We use homological grading, with $V_n=V^{-n}$ and $(sV)_n=V_{n-1}$. Differentials and predifferentials (who need not square to zero) have degree $-1$. We use the shifted convention for Lie and $L_\infty$-algebras, in which the brackets are graded symmetric of degree $-1$. All signs follow the Koszul convention. Unless otherwise stated, filtrations are decreasing and start at $F^1V=V$.

We distinguish operads from categories typographically: for instance, $\ope{Lie}$ denotes the shifted Lie operad and $\Lie$ the category of complete differential graded Lie algebras. We write $\hom$ for sets of morphisms, $\Hom(V,W)$ for the graded vector space of linear maps between graded vector spaces, and $\Map(X,Y)$ for simplicial mapping spaces.
In  diagrams of adjunctions, the upper (or left) arrow denotes the left adjoint functor.

For an $\SS_n$-representation $V$, we write $V^{\SS_n}$ and $V_{\SS_n}$ for its invariants and coinvariants, respectively, and $V\tensor_{\SS_n}W=(V\tensor W)_{\SS_n}$ for the coinvariants of the diagonal action. Our normalization map is $\mathcal N\colon V_{\SS_n}\to V^{\SS_n}$, $[v]\mapsto\sum_{\sigma\in\SS_n}\sigma v$. Its inverse sends $w\in V^{\SS_n}$ to $\frac{1}{n!}[w]$.

\section{Algebraic setting}

In this section we fix the algebraic framework of the paper. In \S\ref{sec:Revelant} we recall the operads and cooperads that appear throughout the text, namely $\ope{Com}$, $\ope{Lie}$, $\ope{coCom}$, $\ope{L}_\infty$, $\ope{C}_\infty$ and $\ope{coC}_\infty=B\ope{Lie}$. We then recall algebras and coalgebras over them. Since our models are built from the chains of arbitrary simplicial sets, we do not assume coalgebras to be conilpotent (Definition \ref{def:coalg}), and we introduce counital $\ope{coC}_\infty$-coalgebras (Definition \ref{def:counit_coC_infty}), which form the category $\cat{coC}^u_\infty$. Finally, in \S\ref{sec:ope_tools} we collect the operadic tools that we use later: Hadamard products, convolution operads, twisting morphisms (\ref{eq:Twisting}) and the bar, cobar and complete cobar constructions.

\subsection{Relevant operads and cooperads}\label{sec:Revelant}

Throughout this text we are mainly interested in a specific algebraic object, namely complete curved Lie algebras. However, we also need several other algebraic objects, and, more generally, the theory of operads and algebras over operads. We use \cite{LodayVallette2012} as a general reference about operads and refer to this text for more details.

We consider (symmetric) {augmented} operads and {coaugmented} conilpotent cooperads over the category $\dgVect$, whose categories we denote by $\Op$ and $\coOp$ respectively. 
We use the following ones: we denote by $\ope{Com}$ the operad governing (associative) commutative algebras. Specifically, it is one-dimensional in arity $\geq 1$ and concentrated in degree 0
$$\ope{Com}(n)=\langle \upmu_n\rangle, \text{ for }n\geq 1.$$
 Moreover, the action of the symmetric group $\SS_n$ on $\ope{Com}(n)$ is trivial.

Since it is finite dimensional in each arity, we can take its linear dual to obtain a cooperad $\ope{coCom}=\ope{Com}^\vee$, which, in arity $n$, is spanned by $\upmu_n^\vee$, the dual of $\upmu_n$. 

This cooperad is the Koszul dual cooperad $\ope{Lie}^{\text{\textexclamdown}}=\ope{coCom}$ of the operad $\ope{Lie}$
that encodes \emph{shifted} Lie algebras. This notation contrasts with the more standard convention in the literature, where the operad is denoted by some variation of $\operatorname{Lie}\{1\}$. 
%In the literature, this operad is often marked with a symbol indicating its shifted nature; however, in this text we work with the shifted version by default (unless stated otherwise) and regard it as the standard one.
 In particular we have that
$$\ope{Lie}(2)=\langle \ell_2 \rangle $$
where $\ell_2$ is of degree $-1$, the symmetric group $\SS_2$ acts trivially on it, and it represents the (shifted) Lie bracket $[-,-]$. As a consequence, $\ope{Lie}(n)$ is concentrated in degree $1-n$.
For each $n\geq 2$, a basis of the $(n-1)!$-dimensional vector space $\ope{Lie}(n)$ is given by the Dynkin basis: for each permutation $\sigma\in\SS_n$ with $\sigma(1)=1$, we have a basis element $\upbeta_\sigma$, which corresponds to the iterated Lie bracket
$$\upbeta_\sigma=[\dots,   [[x_1,x_{\sigma(2)}], x_{\sigma(3)}], \dots, x_{\sigma(n)}].$$
In particular, for $n=2$, $\upbeta_{\id}=\ell_2$.

Dually we consider
$$\ope{coLie}=\ope{Lie}^\vee=\ope{Com}^{\text{\textexclamdown}}$$
the cooperad governing shifted Lie coalgebras.

There is an adjunction between the categories $\Op$ and $\coOp$ given by the bar-cobar adjunction, namely
\begin{equation}\label{eq:adj_coOp}
 \begin{tikzcd}
\coOp \arrow[shift left=0.5ex]{r}{\Omega } & \Op.
  \arrow[ shift left=0.5ex]{l}{B}
\end{tikzcd}
\end{equation}
In particular, applying them to the (co)operads above we obtain the following: $\Omega \ope{coCom}=\ope{L}_\infty$ is the operad governing the shifted $L_\infty$-algebras. It is freely generated by symmetric operations of the form $\ell_n$ of arity $n$ and degree $-1$ for $n\geq 2$.

On the other hand, we have $\ope{C}_\infty=\Omega \ope{coLie}=\Omega\ope{Com}^\excl$ the operad governing the $C_\infty$-algebras or algebras commutative up to homotopy. This is freely generated by operations of arity $n$ and degree $n-2$. In particular, at arity 2 it is one-dimensional and we denote its generator by $t_2$
$$\ope{C}_\infty(2)=\langle t_2 \rangle $$
with $t_2$ of degree 0 and with trivial action of $\SS_2$.

There are also dual versions of these (aritywise finite dimensional) operads. Concretely $\ope{coL}_\infty=B\ope{Com}$ and $\ope{coC}_\infty=B\ope{Lie}$. 

There are several maps relating these operads and cooperads. For example, $\ope{L}_\infty$ and $\ope{C}_\infty$ are cofibrant resolutions of the operads $\ope{Lie}$ and $\ope{Com}$ respectively, and, in particular, there are morphisms in $\Op$ of the form
$$p\colon\ope{L}_\infty \xrightarrow{\simeq} \ope{Lie},\;\;\; \ell_2\mapsto \ell_2 \;\;\; \text{ and } \;\;\; p\colon\ope{C}_\infty\xrightarrow{\simeq} \ope{Com},\;\;\; t_2\mapsto \upmu_2$$
given by projecting onto the generators in arity 2, which are aritywise surjective and quasi-isomorphisms (i.e. acyclic fibrations).
 Dually, we have morphisms in $\coOp$ of the form
$$p^\vee\colon \ope{coLie}\to \ope{coL}_\infty\;\;\; \text{ and } \;\;\; p^\vee\colon\ope{coCom}\to \ope{coC}_\infty.$$

\subsection{Algebras and coalgebras}

By definition an algebra over an operad $\mathcal{P}$ is a morphism in $\Op$ of the form
$$\mathcal{P}\to \ope{End}_V$$
where $\ope{End}_V$ is the \emph{endomorphism operad} associated to $V\in \dgVect$ with
$$\ope{End}_V(n)=\Hom(V^{\tensor n},V).$$

Equivalently, a $\mathcal{P}$-algebra structure on $V$ is given by a map
$$\gamma\colon\mathcal{P}(V) \coloneq \bigoplus_{n\geq 1} \mathcal{P}(n)\tensor_{\SS_n} V^{\tensor n}\to V$$
satisfying some relations. 
Given an element $\alpha\in \mathcal{P}(n)$, by abuse of notation, we frequently use the same symbol to denote the map
$$\alpha=\gamma(\alpha\tensor -)\colon V^{\tensor n}\to V.$$

In general, both operads and algebras can have differentials. In that case we have the following relation
$$d_A\gamma(\alpha;x_1,\dots,x_n)=\gamma(d_\P \alpha;x_1,\dots,x_n)+\sum_{i=1}^n(-1)^{\varsigma} \gamma(\alpha; x_1,\dots, d_A x_i,\dots, x_n),$$
where $\varsigma=\abs{\alpha}+\sum_{j=1}^{i-1} \abs{x_j}$ is the Koszul sign due to the transposition, $\alpha\in \P(n)$ an element in a dg operad $(\P,d_{\P})$ and $x_1,\dots,x_n$ elements in a differential algebra $(A,d_A)$ over $\P$.

The notion of a coalgebra over a cooperad is a bit more intricate: given a cooperad $\mathcal{C}\in \coOp$, we can reverse the arrows above to define a coalgebra structure on $V$ as a map
$$\Delta\colon V\to \mathcal{C}(V)\coloneq\bigoplus_{n\geq 1} (\mathcal{C}(n)\otimes V^{\tensor n})^{\SS_n}$$
satisfying some relations, where we are taking invariants of the symmetric group action rather than coinvariants.

Such a structure is necessarily conilpotent: the comultiplication of any
element is a finite sum. Dropping conilpotency needs care. The functor
$\widehat{\C}(V)=\prod_{n\geq1}(\C(n)\otimes V^{\otimes n})^{\SS_n}$ is not a
comonad, because $\otimes$ does not commute with infinite products, so the
coassociativity of a map $V\to\widehat\C(V)$ cannot even be formulated in
general. 
In order to avoid this problem, we will work with \emph{coalgebras over operads}.

\begin{definition}\label{def:coalg}
Given $\P$ a dg operad, a coalgebra over $\P$ is the data of a differential graded vector space $C$ along with equivariant maps $\P(n)\tensor C\to C^{\tensor n}$, compatible with the compositions and the unit; equivalently, a morphism of operads $\P\to \ope{coEnd}_C$ to the \emph{coendomorphism operad} $\ope{coEnd}_C(n)=\Hom(C,C^{\tensor n})$.
If $\C$ is a reduced, aritywise finite-dimensional cooperad, a (not
necessarily conilpotent) $\C$-coalgebra $V$ is a coalgebra over the operad
$\C^\vee$. This is the same as a family of maps
$$\Delta_n\colon V\to(\C(n)\otimes V^{\otimes n})^{\SS_n},\qquad n\geq1.$$

Each axiom involves only finitely many of the $\Delta_n$. The coalgebra is
\emph{conilpotent} if, for every $v\in V$, $\Delta_n(v)=0$ for $n$ big enough.  We refer to \cite[\S6]{CPRW24} for a summary of the various definitions of (co)algebras over (co)operads.
\end{definition}

Given a graded vector space $V$, the \emph{free $\mathcal{P}$-algebra} on $V$ is given by $\mathcal{P}(V)$ with the structure given by the monadic structure of the operad. Dually, the \emph{cofree conilpotent $\mathcal{C}$-coalgebra} is given by $\mathcal{C}(V)$.

In the following subsections we make explicit the different algebras and coalgebras that are governed by the (co)operads defined above. The purpose is just to give some definitions and fix notation, and we postpone most of the properties and results about them to the following sections.

\begin{remark}
In most cases our algebraic objects carry more structure than the one
encoded by the operad. Before Section \ref{sec:convolution} we add this structure as extra
data rather than changing the operad. For instance, a complete Lie algebra
is a $\ope{Lie}$-algebra together with a complete filtration, rather than
an algebra over $\ope{Lie}$ in complete filtered vector spaces. Likewise,
a curvature is a distinguished element rather than a nullary operation.
This lets us use the standard results of algebraic operad theory. In
Section \ref{sec:convolution} the counit and the curvature are instead encoded by operads with
nullary operations ($\ope{uC}_\infty$ and $\ope{L}^c_\infty$), because the
convolution algebras require it.
\end{remark}

\subsection{Cocommutative coalgebras}

First, we consider the cooperad $\ope{coCom}$. A conilpotent coalgebra over it is, by definition, a (differential graded) vector space $C$ along with a cocommutative coassociative operation 
$$\Delta_2\colon C\to \ope{coCom}(2)\tensor C\tensor C\cong C\tensor C,$$
called comultiplication and normally simply denoted by $\Delta$, such that the differential is a coderivation with respect to the comultiplication and such that for each $x\in C$, $\Delta^k(x)=0$ for $k$ big enough.

Given a graded vector space $V$ we denote by $\wedge^+ V$ 
 the cofree (conilpotent) cocommutative coalgebra cogenerated by $V$. More concretely, this is the direct sum of terms of the form
$$\wedge^n V=(V\tensor \cdots\tensor V)_{\SS_n}$$
for $n\geq 1$, where $(-)_{\SS_n}$ denotes the quotient by the action of the symmetric group. The comultiplication $\Delta$ is given by the unshuffle coproduct. See \cite[\S2.3]{KraSch22} for more details of this construction. Note that in our degree convention, it is graded-symmetric.

As explained above, one way of removing the condition of being conilpotent is considering coalgebras over the operad $\ope{Com}$. This construction gives the following definition.
\begin{definition} A \emph{(coassociative) cocommutative coalgebra} structure on a differential graded vector space $(C,d)$ is a coalgebra structure over the operad $\ope{Com}$. This is given by a degree 0 operation $\Delta\colon C\to C\otimes C$ which is coassociative and cocommutative and such that $d$ is a coderivation with respect to the comultiplication.

We denote by $\cat{coCom}$ the category of such coalgebras, where the morphisms are linear maps of degree 0 respecting the comultiplication.
\end{definition}

Note that there is no mention of conilpotency in the definition above. This is important as otherwise we would not be able to consider counital coalgebras.
\begin{example} We write $\one\in \cat{coCom}$ to denote the one-dimensional coalgebra $\one=\kk$ with comultiplication $\Delta(1)=1\tensor 1$.
\end{example}

\begin{definition} A coalgebra $C\in \cat{coCom}$ is \emph{counital} if it
is equipped with a linear map of degree 0 of the form $\varepsilon\colon C\to \kk$ such that $(\varepsilon\tensor\id)\circ\Delta=(\id\tensor \varepsilon)\circ \Delta=\id$. 

We write $\cat{coCom}^u$ for the category of counital coalgebras, where the morphisms respect the counits.
\end{definition}

\begin{definition}
A coalgebra $C\in \mathsf{coCom}^u$ is \emph{coaugmented} if there is a coalgebra morphism $\one \to C$ (corresponding to an element normally denoted by $1\in C$). In particular, $\varepsilon(1)=1$. A morphism of coalgebras is said to be \emph{coaugmented} if it sends $1$ to $1$. 
\end{definition}

Given such a coaugmented coalgebra $C$, we
 denote by $\bar{C}=\ker(\varepsilon)$, which is a (neither counital nor coaugmented) coalgebra with the reduced comultiplication $\bar\Delta$ with
$$\bar\Delta(c)=\Delta(c)-1\tensor c-c\tensor 1.$$

In fact, this establishes an equivalence of categories between cocommutative coalgebras and counital coaugmented cocommutative coalgebras, whose inverse is given by $D\mapsto D \oplus \one$.

A coaugmented coalgebra $C$ is said to be \emph{conilpotent} if $\bar{C}$ is conilpotent (in the sense of non-counital coalgebras). That is, 
 for each $c\in \bar{C}$ there exists $k>0$ such that $\bar\Delta^k(c)=0$. 

%The cofree objects in $\cat{coCom}^u$ are rather difficult to describe. However, if we restrict to the coaugmented conilpotent coalgebras then we have that $\wedge V$ is a cofree object, where we have added an element $1\in \wedge^0V$ to the construction $\wedge^+V$ above. \mario{Here I also don't understand your comment}

Restricting the equivalence of categories to the conilpotent objects, we  have that $\wedge V$ is a cofree object, where we have added an element $1\in \wedge^0V$ to the construction $\wedge^+V$ above.

As a consequence of its universal property,
a coderivation $q$ on $\wedge V$ (not necessarily sending 1 to 0) is determined by the projection maps
	$$q_m^1\colon \wedge^m V \stackrel{q}{\to} \wedge V\stackrel{\text{proj}}{\to} \wedge^1 V=V$$
for $m\geq 0$, which we call the \emph{Taylor coefficients} of $q$. 
In general, for any map $f\colon\wedge U\to \wedge V$, we write 
$$f^n_m\colon\wedge^m U\hookrightarrow \wedge U\xrightarrow{f} \wedge V\twoheadrightarrow \wedge^n V.$$

To recover the coderivation from the Taylor coefficients we extend the formula \cite[(B.4)]{RogWol24} to include the component $q^1_0$.

$$q(x_1\wedge \cdots \wedge x_m)= \sum_{k=0}^m \sum_{\sigma\in\text{Sh}(k,m-k) } \varsigma(\sigma) \;
q^1_k( x_{\sigma(1)} \wedge  \cdots \wedge x_{\sigma(k)}) \wedge  x_{\sigma(k+1)} \wedge \cdots \wedge x_{\sigma(m)}.$$

In particular, if we write $q(1)=q^1_0(1)=\theta\in V_{-1}$ and we denote by $\bar{q}$ the coderivation whose coefficients agree with $q^1_m$ except $\bar{q}^1_0=0$, then the `curved' coderivation can be obtained as the `uncurved' coderivation plus the multiplication with the term $\theta$:
$$q=\bar{q}+\theta\wedge-\colon \wedge V\to \wedge V.$$

 The initial terms are given by
 $$q(1)=\theta\in V_{-1},\;\;\; q(v)=q^1_1(v)+\theta \wedge v,$$
 for $v\in V$.

\subsection{Lie and $L_\infty$-algebras}

We want to describe the algebras over the operads $\ope{Lie}$ and $\ope{L}_\infty$. Using that $\ope{L}_\infty=\Omega \ope{coCom}$ and \cite[Theorem 10.1.13]{LodayVallette2012} we see that the datum of an $\ope{L}_\infty$-algebra on a dg vector space $(V,d)\in \dgVect$ is equivalent to a differential on the cofree conilpotent coalgebra
$$\ope{coCom}(V)=\wedge^+V.$$

Equivalently, it is the datum of a codifferential $q$ on $\wedge V$ with $q(1)=0$. As we have seen above, it is completely determined by the projection maps
$$q^1_n\colon \wedge^n V\xrightarrow{q} \wedge V\xrightarrow{\text{proj}} \wedge^1V=V$$
for $n\geq 1$.

To recover the action of the operad $\ope{L}_\infty$ on $V$, we write
$$\ell_n=q_{n}^1\colon V^{\tensor n}\to V,\quad n\geq 2$$
where the symmetric operations $\ell_ n$ of degree $-1$ correspond to the generators of the operad (which we denote by the same symbol). By convention, in the case $n=1$ we identify $\ell_1$ with the given differential $d$ in the chain complex $(V,d)$. These operations $\ell_n$ satisfy some relations coming from the equation $q^2=0$. Namely, for each $n\geq 1$, 

\begin{equation}\label{eq:L_inf}
\sum_{i=1}^n \sum_{\sigma\in\text{Sh}(i,n-i)} \varsigma(\sigma) \; \ell_{n-i+1}(\ell_i(x_{\sigma(1)},\dots,x_{\sigma(i)}),x_{\sigma(i+1)},\dots, x_{\sigma(n)} )=0
\end{equation}
for any $x_1,\dots, x_n\in V$, where $\text{Sh}(i,n-i)$ denotes the set of \emph{unshuffles} and $\varsigma$ denotes the Koszul sign corresponding to the permutation.
 The object $(V,\{ \ell_n\}_{n\geq 1})$ is called a \emph{(shifted) $L_\infty$-algebra}.

The morphism of operads $p\colon\ope{L}_\infty\to \ope{Lie}$ allows us to see $\ope{Lie}$-algebras as special cases of $L_\infty$-algebras. Recall that $p$ acts as the identity on the generator $\ell_2$ and sends the other generators of $\ope{L}_\infty$ to zero.  Therefore, an algebra over $\ope{Lie}$ can be thought of as an $L_\inf$-algebra whose higher brackets (arity 3 or above) are zero.

Differential graded Lie algebras are going to be central objects of this text, and they (and some variations of them) will be studied in detail in Section \ref{sec:Lie}.

\subsection{ $C_\infty$-algebras and coalgebras}

A $C_\infty$-algebra is an algebra over the operad $\ope{C}_\infty=\Omega \ope{coLie}=\Omega\ope{Com}^{\excl}$. The operad $\ope{C}_\infty$ is freely generated by elements of the form $s^{-1}\alpha$ with $\alpha\in\ope{coLie}(n)$ for $n\geq 2$. Therefore, to describe the structure of a $\ope{C}_\infty$-algebra $A$, it is enough to provide maps of the form
$$\langle s^{-1}\alpha\rangle \tensor A^{\tensor n} \to \ope{C}_\infty(n)\tensor_{\SS_n} A^{\tensor n}\xrightarrow{\gamma} A$$
for each $\alpha\in \ope{coLie}(n)$ and $n\geq 2$.

There is only one generator at arity 2, $t_2=s^{-1}\ell_2^\vee\in s^{-1}\ope{coLie}(2)$, and we call the map
$$
A\tensor A \cong \langle s^{-1}\ell_2^\vee\rangle \tensor A \tensor A\xrightarrow{\gamma}A$$
the \emph{binary multiplication}, which is of degree 0. For any other generator of higher arity $s^{-1}\alpha\in s^{-1}\ope{coLie}(n), n\geq 3$, we call $$\gamma( s^{-1}\alpha\tensor \cdots)\colon A^{\tensor n}\to A$$
a \emph{higher multiplication}, which is of degree $n-2$.

{There is also the following alternative description of $C_\infty$-algebras. The morphism of operads $\ope{Ass}\to \ope{Com}$, from the operad governing associative algebras, lifts to a surjective morphism $\ope{A}_\infty\to \ope{C}_\infty$ and therefore a $C_\infty$-algebra is an $A_\infty$-algebra whose structure maps factor through $\ope C_\infty$. Concretely, a $C_\infty$-algebra is equivalently given as a series of $A_\infty$-operations $A^{\tensor n}\to A$ of arity $n$ which vanish on shuffles \cite[Proposition 13.1.6]{LodayVallette2012}.}

Since $\ope{C}_\infty$ is aritywise finite dimensional, we can consider its dual cooperad, $\ope{coC}_\infty=\ope{C}_\infty^\vee=B\ope{Lie}$. The category of (not necessarily conilpotent) coalgebras over $\ope{coC}_\infty$ will be denoted by $\cat{coC}_\infty$. Explicitly the data of a $\ope{coC}_\infty$-coalgebra $C$ is given by a series of maps of the form
$$\Delta_n\colon C\to (B\ope{Lie}(n)\tensor C^{\tensor n})^{\SS_n},\;\;\; \text{ for } n\geq 1.$$

Moreover, since $B\ope{Lie}$ is cofree cogenerated by the operad $\ope{Lie}$ it is enough to give the value of the coalgebra on the cogenerators:
$$C\xrightarrow{\Delta_n} (B\ope{Lie}(n)\tensor C^{\tensor n})^{\SS_n}\xrightarrow{\pi\tensor \id} \ope{Lie}(n)\tensor C^{\tensor n}$$
where $\pi\colon B\ope{Lie}\to \ope{Lie}$ is the projection (and desuspension) onto the cogenerators.

We can compile all these maps in one single map: following an argument dual to \cite[Proposition 10.1.11]{LodayVallette2012}, the data of a $\ope{C}_\infty$-coalgebra is equivalent to a differential (of degree $-1$) on the completion of the free $\ope{Lie}$-algebra generated by $C$ %\cite[Proposition 10.1.11]{LodayVallette2012}
$$\widehat{\ope{Lie}}(C) =\prod_{n\geq 1} \ope{Lie}(n)\tensor_{\SS_n}C^{\tensor n}.$$

Since $\ope{coC}_\infty(2)=\ope{C}_\infty(2)^\vee=\langle t_2^\vee\rangle$ is one-dimensional, the arity 2 component of the structure is a map of the form
$$\Delta_2\colon C\to (\ope{coC}_\infty(2)\tensor C\tensor C)^{\SS_2}\cong (C\tensor C)^{\SS_2}$$
which we identify with a map $C\to C\tensor C$ which is cocommutative, but coassociative only up to homotopy.

\begin{definition}\label{def:counit_coC_infty}

We say that a degree 0 linear map $\varepsilon\colon C\to \kk$ is a \emph{counit} (sometimes called a strict counit) if $(\varepsilon\tensor \id)\circ \Delta_2=(\id\tensor \varepsilon)\circ \Delta_2=\id$ and if, for $n\geq 3$, 
$$C\xrightarrow{\Delta_n} (B\ope{Lie}(n)\tensor C^{\tensor n})^{\SS_n} \xrightarrow{\pi\tensor\cdots\varepsilon\cdots \tensor\id} \ope{Lie}(n)\tensor C^{\tensor (n-1)}$$
is the zero map, for $\varepsilon$ occupying any position in the tensor product.

We say that a $C_\infty$-coalgebra $C\in \cat{coC}_\infty$ is \emph{counital} if it is equipped with a counit. We denote by $\cat{coC}_\inf^u$ the category of counital $C_\inf$-coalgebras with morphisms strictly commuting with the comultiplications and the counits.
\end{definition}

Note that a counit is automatically compatible with the differential,
that is, $\varepsilon\circ d=0$. Indeed, $(\varepsilon\tensor \varepsilon)\circ\Delta_2=\varepsilon$, and applying
$\varepsilon\tensor \varepsilon$ to $\Delta_2\circ d=(d\tensor \id+\id\tensor d)\circ \Delta_2$ we
obtain $\varepsilon\circ d=2\,\varepsilon\circ d$.

\begin{example} The zero coalgebra $(0,\varepsilon=0)$ is an object in $\cat{coC}^u_\infty$. However, for any nontrivial coalgebra $C\neq 0$, the zero map $\varepsilon=0\colon C\to \kk$ cannot be a counit. In particular, if $C\neq 0$, there is no morphism $C\to 0$ in $\cat{coC}^u_\infty$. The zero coalgebra is the initial object in $\cat{coC}^u_\infty$.

The final object is given as follows: the operad morphism $p\colon\ope{C}_\infty\to \ope{Com}$ induces a $\ope{coC}_\infty$-coalgebra structure on the $\ope{coCom}$-coalgebra $\one$. By abuse of notation we denote that coalgebra with the same symbol. The counit is just the identity $\varepsilon\colon\one\to \kk$.
{ It is the final object: a morphism $C\to \one$ has to commute with the counits, so it has to be $\varepsilon\colon C\to \one$, and $\varepsilon$ is a morphism of $\ope{coC}_\infty$-coalgebras since, by Proposition \ref{pro:uC_algebras}, the maps $\varepsilon^{\tensor n}\circ\Delta_n$ are determined by the counit.}
\end{example}

\begin{proposition}\label{pro:coC_cocomplete}
The category $\cat{coC}^u_\infty$ is cocomplete.
\end{proposition}
It is well known that categories of (co)algebras over (co)operads are complete and cocomplete. 
In our setting we are suppressing the conilpotency assumption and adding the counit structure, so the (co)completeness results in the literature do not directly apply.
%However in this case the objects have an extra structure, the counit, so these theorems do not directly apply.

\begin{proof}
We explicitly construct the small coproducts and the coequalizers, from which we deduce the existence of all small colimits.

If $\{C^i \}_i$ is a family of objects in $\cat{coC}^u_\infty$ then we define its direct sum as the differential graded vector space
$$C=\bigoplus_i C^{i}$$
with `abelian' comultiplication:
$$C=\bigoplus_i C^i\xrightarrow{\sum_i \Delta^i_n} 
\bigoplus_i \left(\ope{coC}_\infty(n)\tensor (C^i)^{\tensor n}\right)^{\SS_n}
\hookrightarrow{} 
\bigg(\ope{coC}_\infty(n)\tensor (\bigoplus_i C^i)^{\tensor n}\bigg)^{\SS_n}$$

The counit is simply the sum of the counits. It is straightforward to check that it is a well-defined object in $\cat{coC}^u_\infty$ and that it is the categorical coproduct.

If $f,g\colon A\to B$ are two counital maps of coalgebras, then we construct their coequalizer as the quotient
$B/h(A)$ with $h=f-g$. 
The structure descends to $B/h(A)$. Indeed, $h(A)$ is a subcomplex, and
for $a\in A$
$$
\Delta_n(h(a))
=\big(\id\otimes f^{\otimes n}-\id\otimes g^{\otimes n}\big)\Delta_n(a)=\sum_{i=1}^n\big(\id\otimes g^{\otimes(i-1)}\otimes h\otimes f^{\otimes(n-i)}\big)\Delta_n(a)$$
which lies in
$\ope{coC}_\infty(n)\otimes\sum_iB^{\otimes(i-1)}\otimes h(A)\otimes B^{\otimes(n-i)}$.
So $h(A)$ is a coideal.
Moreover, $h(A)$ is contained in the kernel of $\varepsilon$, and therefore we can factor the map $\varepsilon\colon B\to\one$ to obtain a counit on $B/h(A)$. Finally, it is easy to check that this object is the colimit of the diagram.
\end{proof}

\begin{remark}\label{rem:Homology_C}
The homology of the cooperad $\ope{coC}_\infty$ is isomorphic to $H_*(\ope{coC}_\infty)=\ope{coCom}$. In particular, this implies that if $C\in \cat{coC}_\infty$ is a coalgebra, then its homology is naturally a $\ope{coCom}$-coalgebra (see \cite[\S6.3.5]{LodayVallette2012}, and recall that $\kk$ is of characteristic 0).

Moreover, if $C$ is counital, since the counit is compatible with the differential, it descends to the homology level. Therefore, $H_*(C)\in \cat{coCom}^u$ is a counital (coassociative) coalgebra.

\end{remark}

\subsection{Operadic tools}\label{sec:ope_tools}

We briefly recall some notions from operad theory that we use throughout this text.
Given two operads $\P$ and $\P'$ we can form their Hadamard product $\P\tensor_H\P'$ which aritywise is given by
$$(\P\tensor_H\P')(n)=\P(n)\tensor\P'(n),$$
the symmetric group acts diagonally and the operad structure is given by tensoring those of $\P$ and $\P'$ and permuting the middle two factors (see \cite[\S 5.1.12 and \S 5.3.2]{LodayVallette2012} for a detailed description).

 Given $\mathcal{P}\in \cat{Op}$ and $\mathcal{C}\in\cat{coOp}$ we can construct the \emph{convolution operad}. At arity $n\geq 1$ it is given by
$$\Hom(\C,\P)(n)=\Hom(\C(n),\P(n)),$$
and it inherits an operad structure, where the symmetric group action is given by conjugation
$$(f^\sigma)(\alpha)=(f(\alpha^{\sigma^{-1}}))^\sigma$$
for any $\sigma\in\SS_n$ and $\alpha\in\C(n)$ and the composition is given by combining the cooperad structure of $\C$ and the operad structure of $\P$ (see \cite[\S2.4]{RobWie17}).

A \emph{twisting morphism} $\eta\colon\C\to\P$ is a family of equivariant linear maps $\eta(n)\colon\C(n)\to \P(n)$, $n\geq 1$, of degree $-1$, vanishing in arity 1 and satisfying a Maurer--Cartan equation. There are several sets that are in bijection with the set of twisting morphisms $\text{Tw}(\C,\P)$:
\begin{equation}\label{eq:Twisting}
\text{Tw}(\C,\P)\cong \hom_{\coOp}(\C,B\P)\cong\hom_{\Op}(\Omega\C,\P)\cong \hom_{\Op}(\ope{L}_\infty, \Hom(\C,\P))
\end{equation}
where the sets in the middle are given by the bar-cobar adjunction (\ref{eq:adj_coOp}). The last bijection is due to \cite[Theorem 4.1]{RobWie17} and we use the following notation: given a twisting morphism $\eta$, we denote by $\Phi^\eta\colon\ope{L}_\infty\to \Hom(\C,\P)$ the associated operad morphism, which is given by
$$\Phi^\eta(\ell_n)=\eta\colon\C(n)\to \P(n)$$
for each generator $\ell_n\in \ope{L}_\infty(n)$.

We generally denote by $\pi\colon B\P\to \P$ and $\iota\colon \C\to \Omega\C$ the twisting morphisms corresponding to the counit and the unit of the adjunction $(\ref{eq:adj_coOp})$ respectively. For example, for the operads defined above, we have
$$\pi\colon \ope{coC}_\infty=B\ope{Lie}\to \ope{Lie},\;\;\; \text{ and } \;\;\; \iota\colon \ope{coCom} \to \Omega \ope{coCom}=\ope{L}_\infty.$$
In particular there is a commutative diagram
$$
\begin{tikzcd}
\ope{coCom} \arrow{r}{\iota}
\arrow{d}{p^\vee}
&
\ope{L}_\infty
\arrow{d}{p}
\\
\ope{coC}_\infty
\arrow{r}{\pi}
&
\ope{Lie}
\end{tikzcd}
$$
where $\upmu_n^\vee\in\ope{coCom}(n)$ is sent to $\iota(\upmu_n^\vee)=\ell_n$
for all $n\geq2$ (and $\iota$ vanishes on $\ope{coCom}(1)$). At arity $2$,
$t_2^\vee=s\ell_2\in\ope{coC}_\infty(2)=B\ope{Lie}(2)$ is sent to
$\pi(t_2^\vee)=\ell_2\in\ope{Lie}(2)$, the generator corresponding to the
Lie bracket.

A twisting morphism $\eta\colon\C\to \P$ induces a bar-cobar adjunction between conilpotent coalgebras over $\C$ and algebras over $\P$ of the form
$$
 \begin{tikzcd}
\{\text{conilpotent coalgebras over } \C  \} \arrow[shift left=0.5ex]{r}{\Omega_\eta} & \{\text{algebras over } \P \}.
  \arrow[ shift left=0.5ex]{l}{B_\eta}
\end{tikzcd}
$$

Given $(A,d_A)$ a differential algebra over $\P$, its bar construction is given by taking the cofree coalgebra $\C(A)$ generated by $A$ and adding the term $d_\text{Bar}$ to the original differential. Namely 
$$B_\eta(A)=(\C(A),d_A+d_\text{Bar}),$$
where $\C(A)=\bigoplus_{n}(\C(n)\otimes A^{\otimes n})^{\SS_n}$ is the cofree
conilpotent coalgebra, $d_A$ is the coderivation induced by
the differential of $A$, and $d_\text{Bar}$ is the coderivation of degree $-1$
extending the following map
$$\C(A)\twoheadrightarrow
\bigoplus_{n\geq 1} \C(n)\tensor_{\SS_n} A^{\tensor n}
\xrightarrow{\eta\tensor \id}
 \bigoplus_{n\geq 1}\P(n)\tensor_{\SS_n} A^{\tensor n}
 \xrightarrow{\gamma_A} A,$$
where $\gamma_A$ is the map reflecting the algebraic structure of $A$.
This coderivation squares to zero, thus it defines a differential on $\C(A)$.

Conversely, the cobar construction is given as follows: for $(C,d_C)$ a conilpotent coalgebra over $\C$, we consider the quasi-free algebra $\P(C)$ generated by $C$ with a differential $d_C-d_\Omega$.  Namely
$$ \Omega_\eta(C)=(\P(C),d_C-d_\Omega).$$
Note the sign of the new term.
The component $d_\Omega$ is the derivation extending the linear map of degree $-1$ given by
$$C
\xrightarrow{\Delta} \bigoplus_{n\geq 1} (\C(n)\tensor C^{\tensor n})^{\SS_n}
\xrightarrow{\mathcal{N}^{-1}}
\bigoplus_{n\geq 1} \C(n)\tensor_{\SS_n} C^{\tensor n}
 \xrightarrow{\eta \tensor \id}   \bigoplus_{n\geq 1}\P(n)\tensor_{\SS_n} C^{\tensor n}= \P(C).$$

\begin{remark}
Recall that $\mathcal{N}^{-1}$ denotes the inverse of the normalization map, which introduces a factor $1/n!$ in arity $n$. The introduction of that factor is a consequence of the codomain of $\Delta$ being the invariants of $\C(n)\tensor C^{\tensor n}$ rather than the coinvariants (that is, $\C(C)$). To preserve the symmetry with the bar construction (and therefore obtain an adjunction) we need to correct this via the map $\mathcal{N}^{-1}$.
\end{remark}

If $C$ is an arbitrary coalgebra rather than a conilpotent one, we can adapt the cobar construction, at the cost of losing some properties, such as adjointness. We adapt the formula above to define the \emph{complete cobar construction}
$$\hat\Omega_\eta(C)=(\hat\P(C),d_C-d_\Omega )$$
where, as before, $d_C$ is the derivation extending the differentials of $C$ and of the operad $\P$, and the component $d_\Omega$ is given by extending as a derivation the map of degree $-1$ given by
$$C\xrightarrow{\Delta} \prod_{n\geq 1} (\C(n)\tensor C^{\tensor n})^{\SS_n}
\xrightarrow{\mathcal{N}^{-1} }
\prod_{n\geq 1} \C(n)\tensor_{\SS_n} C^{\tensor n} 
\xrightarrow{\eta \tensor \id}
 \prod_{n\geq 1} \P(n)\tensor_{\SS_n} C^{\tensor n}= \hat\P(C).$$
Since $\eta$ vanishes on $\C(1)$, the derivation $d_\Omega$ raises word
length, so it is well defined on the completion $\hat\P(C)$.

\section{The category of complete curved Lie algebras}\label{sec:Lie}

In this section we introduce the category $\Lie^c$ of complete curved Lie algebras, which is the main category of the text, and its full subcategory $\Lie$ of uncurved ones. After the basic definitions, and after showing that $\Lie^c$ is complete and cocomplete (Proposition \ref{pro:complete}), we study Maurer--Cartan elements, twisting and the gauge action in \S\ref{sec:MC}. A curved Lie algebra has no underlying chain complex, so we cannot use quasi-isomorphisms. Instead, we define weak equivalences through the Maurer--Cartan moduli set and the homology of the twisted algebras (Definition \ref{def:weak}). We prove a curved version of the Goldman--Millson theorem, which says that filtered quasi-isomorphisms are weak equivalences (Theorem \ref{the:Goldman-Millson}), and we give a criterion to detect filtered quasi-isomorphisms between quasi-free objects in terms of their linear parts (Corollary \ref{cor:filtered quasi-isomorphism}).

Recall that an $L_\infty$-algebra $(L,\{ \ell_n\}_{n\geq 1})$ is equivalent to a degree $-1$ coderivation $q\colon\wedge L \to \wedge L$ with $q^2=0$ and $q(1)=0$, via the identifications
$$\ell_n=q^1_n\colon L^{\tensor n}\to L,$$
and identifying $\ell_1$ with the differential of the algebra $d_L$.

We will relax this definition by letting $q(1)$ be different from $0$, and identifying $\ell_0=q_0^1\colon\kk\to L$. This a priori small change has dramatic consequences: 
for example, the map $q_1^1\colon L\to L$ is not going to square to zero, and in particular we do not have a differential but what we call a \emph{predifferential}. The equation $q^2=0$ produces formulas very similar to the ones of the uncurved case (\ref{eq:L_inf}), but with a change in the indices. Namely, for $n\geq 0$
\begin{equation}\label{eq:Lc_inf}
\sum_{i=0}^n \sum_{\sigma\in\text{Sh}(i,n-i)} \varsigma(\sigma) \; \ell_{n-i+1}(\ell_i(x_{\sigma(1)},\dots,x_{\sigma(i)}),x_{\sigma(i+1)},\dots, x_{\sigma(n)} )=0
\end{equation}
for $x_1,\dots,x_n\in L$.

\begin{definition}
A (shifted) \emph{curved $L_\inf$-algebra} is the datum of a graded vector space $L$ together with a coderivation $q\colon\wedge L\to \wedge L$ of degree $-1$ which squares to zero.
\end{definition}
In particular, taking $q(1)=0$ we recover the usual uncurved $L_\infty$-algebras. We refer to \cite{KraSch22} for more details about this construction.

If we impose that $\ell_n=0$ for $n\geq 3$, we obtain the notion of a curved Lie algebra.
We unravel this construction to give a more explicit description.

\begin{definition}
A \emph{(shifted) curved Lie algebra} is a graded vector space $L$ with a degree $-1$ graded symmetric bilinear map $[-,-]\colon L\tensor L\to L$, a degree $-1$ linear map $d\colon L\to L$ and a distinguished element $\theta\in L_{-1}$ called the \emph{curvature}, with the following compatibility conditions:
\begin{itemize}
\item $d\theta=0$,
\item $d^2x=-[\theta,x]$,
\item $d[x,y]=-[dx,y]-(-1)^{\abs{x}}[x,dy]$,
\item $(-1)^{\abs{x} \abs{z}} [[x,y],z] + (-1)^{\abs{y}\abs{z}}[[z,x],y]
+ (-1)^{\abs{x}\abs{y}}[[y,z],x]=0$
\end{itemize}
for any (homogeneous) elements $x,y,z\in L$. The graded symmetry of the bracket translates to $[x,y]=(-1)^{\abs{x}\abs{y}}[y,x]$.
\end{definition}

We have made the identifications $\ell_2=[-,-]$, $\ell_1=d$ and $\ell_0(1)=\theta$ in order to use the usual notation in Lie algebra theory. If $\theta=0$ we say that it is a  \emph{(shifted) differential graded Lie algebra}.

\begin{remark}
The degree convention used here (that agrees with the one of \cite{RobVal20} and \cite{Roc24}) is different from the one used in \cite{FHT2001} or \cite{BFMT20}, since we are working with shifted Lie algebras rather than with Lie algebras. In particular, our brackets are symmetric rather than skew-symmetric. The criterion used throughout this text is that we respect the `topological degree', that is, whenever an algebraic object `models' a simplicial set, the degree of an element of the algebra has to agree with the dimension of the corresponding simplex. 

Therefore, from now on we drop the adjective \emph{shifted}, and use the adjective \emph{unshifted} if we work in the classical setting.

%UNSHIFTED LIE ALGEBRAS

%Given a curved differential graded Lie algebra $(L,[-,-],d,\theta)$, we obtain an unshifted algebra by considering $$(s^{-1}L, \ll-,-\rr, \dbar, \bar\theta )$$
%where
%$$\bar\theta=-s^{-1}\theta, \;\;\; \dbar s^{-1}x=-s^{-1} dx,\;\;\; \text{ and } \;\;\;  \ll s^{-1}x,s^{-1}y \rr= -(-1)^{\abs{x}}s^{-1}[x,y]$$
%are the structural operation of the unshifted curved differential graded Lie algebra. Their degrees are $\abs{\bar\theta}=-2, \;\;\; \abs{\dbar}=-1$ and $\abs{\ll-,-\rr}=0$. It is straightforward to check that the usual conditions of the unshifted setting are satisfied, this is
%\begin{itemize}
%\item $\dbar\bar\theta=0$,
%\item $\dbar^2 \alpha=[\bar\theta,\alpha]$,
%\item $\dbar\ll \alpha, \beta\rr =\ll \dbar \alpha,\beta \rr +(-1)^{\abs{\alpha}} \ll \alpha,\dbar\beta \rr$,
%\item $(-1)^{\abs{\alpha} \abs{\gamma}} \ll \ll \alpha, \beta \rr , \gamma \rr +
% (-1)^{\abs{\beta}\abs{\gamma}}\ll \ll \gamma,\alpha \rr,\beta\rr
%+ (-1)^{\abs{\alpha}\abs{\beta}}\ll \ll\beta,\gamma\rr,\alpha\rr=0$
%\end{itemize}
%for any homogeneous elements $\alpha,\beta$ and $\gamma$.

%\red{Probably this part can be removed.}

\end{remark}

Similarly,
in this paper we mostly work with curved Lie algebras, so we use the adjective \emph{uncurved} (sometimes also called \emph{flat} in the literature; we reserve this word for $\infty$-morphisms) to emphasize the situations where $\theta=0$. By abuse of notation, we sometimes omit part of the structure when there is no possibility of confusion. For example, we make identifications of the form
$$L=(L,d,\theta)=(L,[-,-],d,\theta).$$

\begin{definition}
A \emph{(strict) morphism between curved Lie algebras} $(L,\theta,d,[-,-])$ and $(L',\theta',d',[-,-]')$ is a linear map $\varphi\colon L\to L'$ of degree 0, which is compatible with the structure, i.e.
\begin{itemize}
\item $\varphi(\theta)=\theta'$,
\item $\varphi(d x)=d' \varphi(x)$,
\item $\varphi[x,y]=[\varphi(x),\varphi(y)]'$.
\end{itemize}
Strict morphisms of curved $L_\infty$-algebras are defined similarly, by imposing strict compatibility with all the brackets.
\end{definition}

When necessary, we use the adjective \emph{strict} to distinguish them from the notions of enhanced morphisms or $\infty$-morphisms.

One of the key elements of this theory is that our objects need to have a filtration and to be complete with respect to it.

\begin{definition} A \emph{filtration} of a curved Lie algebra is a decreasing sequence of (graded) vector subspaces
$$L=F^1L\supset F^2L\supset \cdots $$
such that $d F^iL\subset F^iL$ and $[F^iL, F^jL]\subset F^{i+j}L$ for any $i, j$. Analogously, we define a filtration of a curved ${L}_\infty$-algebra where the compatibility with the brackets means that $\ell_k(F^{i_1}L,\dots,F^{i_k}L)\subset F^{i_1+\dots+i_k}L$. Such a filtration defines a topology on $L$, for which $\{x+F^nL\}_{n\geq 1}$ is a basis of open neighborhoods of $x$ (see \cite[Remark 3.8]{BFMT20}).
\end{definition}

%\begin{remark}
%When the filtration is allowed to start at $F^0L=L$, then we must ask an extra condition $\theta\in F^1L$. In this case, since $F^1L=L$ this trivially holds, and there is nothing to check with respect to the curvature. As a result, all issues concerning completeness in the uncurved setting can be seamlessly extended to the curved setting without introducing any new obstructions. \ricardo{Rewrite this a bit in order to keep people happy. Perhaps cite some people (or not).}
%\mario{I don't really know who do we have to cite here. Nobody really works with filtrations starting from 0, at least for the main papers that we cite. So I am happy if we just remove the whole remark.}
%\end{remark}

\begin{definition}\label{def:associated}
Given such a filtered object, its \emph{associated graded object} is the direct sum
$$\grr_L= \bigoplus_{n\geq 1} F^nL/F^{n+1}L.$$
\end{definition}

As a vector space, it is bigraded: we have the original homological degree and a new one coming from the filtration. Even when the predifferential $d$ on $L$ does not square to zero, the induced differential $\bar d$ on $\grr_L$ does, since, for $x\in F^nL$
$$d^2x=-[\theta,x]\in F^{n+1}L.$$

Notice that for a curved Lie algebra, it makes no sense to talk about its homology. On the other hand, as a consequence of the equation above, $(\grr_L,\bar d)$ is a chain complex and therefore it has a well defined notion of homology.

\begin{definition}
A filtered curved  Lie algebra is \emph{complete} if the natural map
$$L\xrightarrow{\cong} \invlim_n L/F^nL$$
is an isomorphism.

\end{definition}

\begin{definition}
We denote by $\Liec$ the category whose objects are complete curved  Lie algebras and whose morphisms are those morphisms of curved Lie algebras which respect the filtrations, i.e., $\varphi(F^nL)\subset F^nL'$ for all $n\geq 1$.

We denote by $\Lie$ the full subcategory of $\Liec$ formed by those objects with curvature equal to zero.

Similarly, we define $\cat{L}^c_\infty$ (resp. $\cat{L}_\infty$) as the category of complete curved (resp. uncurved) $L_\infty$-algebras.
\end{definition}

\begin{proposition}\label{prop:rho}
The inclusion $\upiota\colon\Lie\to\Liec$ has a left adjoint
$$\uprho\colon\Liec\to\Lie,\qquad L\mapsto L/\overline{(\theta)},$$
the quotient by the closure of the Lie ideal generated by the curvature,
with the quotient filtration.
\end{proposition}
\begin{proof}
For the topology defined by the filtration, the closure of a subset $S\subset L$ is $\bigcap_{n\geq 1}(S+F^nL)$.
The ideal $(\theta)$ is stable under $d$, since $d\theta=0$ and
$d[\theta,x]=[\theta,dx]$; hence so is its closure. The quotient by a closed
ideal is complete, and it has zero curvature. A morphism $L\to M$ with
$M\in\Lie$ sends $\theta$ to $0$, so by continuity it factors uniquely
through $\uprho(L)$.
\end{proof}

In \cite[Proposition 3.5]{BFMT20} it is proved that the category $\Lie$ is complete and cocomplete. Here we prove the same for $\Liec$.

\begin{proposition}\label{pro:complete}
The category $\Liec$ is complete and cocomplete.

\end{proposition}

\begin{proof}
We adapt the proof of \cite[Proposition 3.5]{BFMT20} to the curved setting by checking that the curvature is correctly defined for equalizers, coequalizers, small products and small coproducts. 
%\mario{Here is a reference for this Basic Category Theory Tom Leinster  Proposition 5.1.26}
 We know that, in the uncurved setting, these objects exist and have a filtration which makes them complete. We just take the same construction fixing the curvature as follows.

 Given two morphisms $f,g\colon L\to L'$, the curvature $\theta\in L$ is sent by $f$ and $g$ to the same element, so it lies in $\ker(f-g)$ and it is the curvature of the equalizer. In the case of the coequalizer, let $I\subset L'$ be the closure of the Lie ideal generated by $\{f(x)-g(x)\mid x\in L\}$. It is stable under $d'$, since $d'(f(x)-g(x))=f(dx)-g(dx)$. Then $L'/I$, with the quotient filtration and with the class of $\theta'$ as curvature, is complete and it is the coequalizer in $\Liec$.

In the case of a product $ \prod_{i} L(i)$, the curvature is given by the family of curvatures $(\theta_i)_i$. Note that, given $x\in L(j)$, we have that
$$d^2(x)=d_j^2(x)=-[\theta_j,x]=-[(\theta_i)_i,x]$$
since the Lie bracket is trivial on elements coming from different $L(i)$'s.

 The coproduct requires a small modification and more work. Let $\sqcup$ be the coproduct in the category of graded Lie algebras. For a family $\{L(i)\}_{i\in I}$, possibly empty, consider
$$\Big(\langle\theta\rangle\sqcup\textstyle\bigsqcup_{i\in I}L(i)\Big)\Big/\big(\theta_i-\theta,\ i\in I\big),$$
with the predifferential $\delta$ that extends the $d_i$ and such that $\delta\theta=0$. It is well defined, since $\delta(\theta_i-\theta)=0$.

We take $\theta$ as the curvature. 
To check that $\delta^2=-\ad_\theta$, it suffices to check this identity on the generators, since both sides are derivations. For $x\in L(i)$ we have
\[
\delta^2(x)=d_i^2(x)=-[\theta_i,x]=-[\theta,x].
\]
 Therefore, $\delta^2=-[\theta,-]$ and we have a well-defined curved  Lie algebra.

Finally, we complete with respect to a filtration analogous to the one of the proof of \cite[Proposition 3.5]{BFMT20} to obtain an object in $\Liec$, which is the coproduct in that category and that we denote by
$$\textstyle{\widehat{\bigsqcup}}_i^c L(i).$$

\end{proof}

\begin{remark} In the category $\Lie$ the initial and terminal object is 0. This is also the terminal object in $\Lie^c$. However, it is not the initial object in $\Liec$. The initial object is the one-dimensional curved Lie algebra generated by an element $\theta$ of degree $-1$, which is the curvature, and with trivial differential:
$$\langle \theta \rangle.$$
Any morphism $\langle\theta\rangle \to L$ has to send $\theta$ to the curvature of $L$, so there is only one possible option, exhibiting this object as initial.
\end{remark}

\subsection{Maurer--Cartan elements}\label{sec:MC}

In this subsection we discuss the crucial concept of Maurer--Cartan elements in curved Lie algebras.

\begin{definition} Given $L\in \Liec$
 we say that $z\in L_{0}$ is a \emph{Maurer--Cartan element} and write $z\in \MC(L)$ if
$$\theta+dz+\frac{1}{2}[z,z]=0.$$
\end{definition}
The following properties, well known in the uncurved case, are immediate:
\begin{itemize}
\item
  $0\in \MC(L)$ if and only if the curvature is 0.
  \item If $f\colon L\to L'$ is a morphism in $\Liec$ and $z\in \MC(L)$, then $f(z)\in \MC(L')$, i.e., $$\MC(-)\colon\Liec \to \Set $$ is a functor.

  \item Given $\alpha\in L_{0}$, the derivation $d_\alpha=d+\ad_\alpha$ is such that
  $$d_\alpha^2(x)=-[ \theta+d\alpha+\frac{1}{2}[\alpha,\alpha], x]$$
  for each $x\in L$. In other words,
  $$L^\alpha=(L, \theta_\alpha=\theta+d\alpha+\frac{1}{2}[\alpha,\alpha],   d_\alpha=d+\ad_\alpha)$$
  is an object in $\Liec$. We say that $L^\alpha$ is the result of \emph{twisting} $L$ by the element $\alpha$.

Moreover, when $\alpha\in\MC(L)$, we denote by $\widetilde{L^\alpha}$ the \emph{differential truncation} of $L^\alpha$, that is, the graded vector space $M$ with
  $$M_n=\left\{ \begin{array}{cc} L^\alpha_n, & \text{ if } n>1\\
  \ker(d_\alpha)\cap L_1^\alpha,& \text{ if } n=1\\
  0, & \text{ if } n<1
  \end{array}\right.
  $$
  and with the induced bracket and predifferential.
  Notice that, for any morphism $f\colon L \to L'$ and $\alpha \in \MC(L)$, the map $f\colon L^\alpha \to L'^{f(\alpha)}$ is still a morphism in $\Liec$.

  \item 
   In particular,  $\alpha\in \MC(L)$ if and only if $\theta_\alpha=0$ and, in that case, $d_\alpha$ squares to zero and $(L,d_\alpha)$ is an object in $\Lie$.

\end{itemize}

In the set of Maurer--Cartan elements there is an equivalence relation induced by the \emph{gauge action} of the elements of degree 1. 
See \cite[\S4.3]{BFMT20} for a reference in the uncurved case and \cite[Section 5.1]{KraSch22} for a detailed exposition in the curved case.
\begin{definition}
Given $L\in\Liec$, $x\in L_1$ and $\alpha\in\MC(L)$, we define
$$
x\cdot\alpha=\sum_{n\geq0}\frac{\ad_x^n(\alpha)}{n!}+\sum_{n\geq0}\frac{\ad_x^n(dx)}{(n+1)!}
=e^{\ad_x}(\alpha)+\frac{e^{\ad_x}-1}{\ad_x}(dx).
$$
\end{definition}

Moreover, by \cite[Proposition 5.8]{KraSch22}, $x\cdot \alpha$ is again a Maurer--Cartan element for any $x\in L_1$. We regard $L_1$ as a group $(L_1,\ast)$, the \emph{gauge group}, with the Baker--Campbell--Hausdorff product $\ast$; it acts on the set $\MC(L)$ via this formula, called the \emph{gauge action}.

We write
$$\tMC(L)=\frac{\MC(L)}{(L_1,\ast)}$$
to denote the quotient of this action.

By \cite[Corollary 5.10]{KraSch22} if two Maurer--Cartan elements $\alpha, \beta$ are equivalent, i.e., there exists $x\in L_1$ with $x\cdot \alpha=\beta$, then the twisted objects $L^\alpha$ and $L^\beta$ are isomorphic via the isomorphism
$$e^{\ad_x}\colon L^\alpha\xrightarrow{\cong} L^\beta.$$

Moreover, if $f\colon L\to L'$ is a morphism in $\Lie^c$, the induced map $\MC(f)$ descends to the quotient:
$$\tMC(f)\colon\tMC(L)\to \tMC(L').$$

\subsection{Weak equivalences in $\Lie^c$}

In order to study the homotopical behavior of the category $\Lie^c$ we need to define an appropriate notion of weak equivalence. In \cite[Definition 6.3]{KraSch22} the authors introduced the notion of a `curved $L_\infty$-quasi-isomorphism' as the enhanced $\infty$-morphisms (called curved in loc.\ cit.) which have a homotopy inverse.
We could therefore, in principle, define a (strict) morphism $f\colon L\to L'$ to be a weak equivalence if the $\infty$-morphism generated by $f$ is a curved $L_\infty$-quasi-isomorphism.

However, we are interested in constructing a homotopy category compatible with the usual one in simplicial sets. For this reason, we mimic the concept of a weak equivalence in $\sset$ and translate it to our context (see \cite[\S8]{BFMT20} for a detailed version of the uncurved case). Our weak equivalences are therefore those morphisms inducing a bijection between gauge equivalence classes of Maurer--Cartan elements and a quasi-isomorphism in positive degrees of the twisted Lie algebras.

\begin{definition}\label{def:weak}
Let $f\colon L\to L'$ be a morphism in $\Liec$. It is a \emph{weak equivalence} if
$$\tMC(f)\colon\tMC(L)\to \tMC(L')$$
is a bijection of sets and for each representative $\alpha\in \MC(L)$, the morphism
$$f\colon L^\alpha\to L'^{f(\alpha)}$$
is a quasi-isomorphism in positive degrees, i.e.
$$f\colon H_i(L^\alpha)\xrightarrow{\cong} H_i(L'^{f(\alpha) })$$
for all $i\geq 1$.
\end{definition}

Note that if both $L$ and $L'$ have no Maurer--Cartan elements, then any morphism between them is automatically a weak equivalence. In particular, the unique map from the initial object $\langle \theta\rangle\to L$ is a weak equivalence if $\MC(L)=\emptyset$. Consequently, all the objects with no Maurer--Cartan elements are isomorphic in the homotopy category.

In Section \ref{sec:model category}, we will transfer the standard model category structure on simplicial sets to the category $\Lie^c$, via a pair of adjoint functors.
 We will prove that the weak equivalences induced by these functors agree precisely with the weak equivalences defined above. For now, we simply take this as a definition.

\subsection{Goldman--Millson Theorem}

There exists an alternative, more algebraic, notion of weak equivalences between objects in $\Lie^c$. The notion of a morphism $f\colon L\to L'$ in $\Lie^c$ being a quasi-isomorphism makes no sense, since we cannot compute homology because of the curvature. Nevertheless, we have seen that the associated graded objects (see Definition \ref{def:associated}) are chain complexes, and therefore we can check whether a map between them is a quasi-isomorphism.

\begin{definition}
A morphism $f\colon L\to L'$ in $\Lie^c$ is a \emph{filtered quasi-isomorphism} if the induced map
$$\grr_L\to \grr_{L'}$$
is a quasi-isomorphism. This means that the induced maps
$$F^{n}L/F^{n+1}L\to F^nL'/F^{n+1}L'$$
are quasi-isomorphisms for any $n\geq 1$, where $\{F^nL\}_{n\geq 1}$ and $\{F^nL'\}_{n\geq 1}$ are the respective filtrations.
\end{definition}

It is a well-known result in the theory of complete Lie algebras (and other related fields) that a morphism inducing a quasi-isomorphism on the associated graded chain complex is a weak equivalence.
Various versions of this theorem exist under slightly different contexts or conditions. For foundational works on this topic,
see \cite[Theorem 5.3]{SchSta12}, \cite[Theorem 2.4]{GolMil88} and \cite{Del86}. A modern formulation is presented in  \cite[Theorem C.2]{DolRog12},
while \cite[Theorem 6.5]{RobVal20} and \cite[Theorem 2.12 (3)]{Roc24} discuss versions of the theorem in the context of $L_\infty$ and absolute curved $L_\infty$-algebras, respectively.

\begin{theorem}\label{the:Goldman-Millson}
Let $f\colon L\to L'$ be a morphism in $\Lie^c$. If $f$ is a filtered quasi-isomorphism, then it is a weak equivalence.
\end{theorem}

To prove this result, we need a preliminary lemma.

\begin{lemma}\label{lem:Goldman-Millson}
	Under the conditions of the theorem above, if we furthermore assume that the curvature $\theta_n \in F^n L$ and that the Maurer--Cartan set of $L'$ has an element in $F^nL'$, which we write as $\MC(F^n L')\ne \emptyset$, then there exists an element $x_n \in F^n L_{0}$ such that the curvature of the twisted curved Lie algebra lives in filtration degree $n+1$, $\theta_{n+1} \in F^{n+1}L^{x_n}$ and $\MC(F^{n+1} L'^{f(x_n)})\ne \emptyset$.
\end{lemma}

\begin{proof}
	First of all, notice that to even make sense of $\MC(F^n L')$ one is using that the curvature $\theta_n'$ lives in $F^nL'$ which follows from the assumption $\theta_n \in F^nL$.
	
	In this proof, for simplicity, we abuse notation and denote an element of $L$ and its image in a subquotient by the same symbol, writing both $x\in L$ and $x\in L/F^n$; similarly for equations.
	
	Let $y_n \in \MC(F^n L')$. In particular $\theta_n' + dy_n = 0 \in F^{n}L' / F^{n+1}L'$, and therefore $[\theta'_n] = 0 \in H_{-1}(F^nL'/F^{n+1}L')$.

	Since $F^nL/F^{n+1}L\to F^nL'/F^{n+1}L'$ is a quasi-isomorphism, we also have $[\theta_n]=0 \in H_{-1}(F^nL/F^{n+1}L)$. Let us choose $x_n \in F^nL_{0}$ such that $\theta_n + dx_n = 0 \in F^nL/F^{n+1}L$.

	Furthermore, $y_n-f(x_n)$ is a cycle of $F^nL'/F^{n+1}L'$. Since $f$ is a quasi-isomorphism on $F^nL/F^{n+1}L$, after adding to $x_n$ a cycle of $F^nL/F^{n+1}L$, we can assume that the homology class of $y_n-f(x_n)$ vanishes, that is, there exists $\lambda_n \in F^nL'_1$ such that
	$$y_n-f(x_n) = d\lambda_n \in F^nL'/F^{n+1}L'.$$

	We now check that the two claims of the lemma are verified. The twisted curvature $\theta_{n+1}\in L^{x_n}$ is given by the left-hand side of the Maurer--Cartan equation evaluated at $x_n$, and therefore 
	
	$$\theta_{n+1} = \underbrace{\theta_n + dx_n}_{ F^{n+1}L} + \underbrace{\frac{1}{2}[x_n,x_n]}_{F^{2n}L} \in F^{n+1}L^{x_n}.$$

On the other hand, since $\MC(L^\alpha) =-\alpha + \MC(L)$, we have that
$y_n-f(x_n)$ is a Maurer--Cartan element of $L'^{f(x_n)}$ lying in $F^nL'$.
We claim that the gauge action of $-\lambda_n$ on $y_n-f(x_n)$ is a
Maurer--Cartan element of $L'^{f(x_n)}$ lying in $F^{n+1}L'$. Indeed, all the
brackets involving $\lambda_n$ live in $F^{2n}L'\subset F^{n+1}L'$, so
$$(-\lambda_n)\cdot (y_n-f(x_n)) = (y_n-f(x_n)) - d\lambda_n =0 \in F^{n}L'/F^{n+1}L'.$$

\end{proof}
\begin{proof}[Proof of Theorem \ref{the:Goldman-Millson}]

If $\MC(L)=\MC(L')=\emptyset$, then $f$ is automatically a weak equivalence. Notice that the existence of a morphism ensures that if $\MC(L)\ne \emptyset$, then also $\MC(L')\ne \emptyset$.

On the other hand, if there exists $\alpha\in \MC(L)$, then we can use the twisting procedure to construct $f\colon L^\alpha\to L'^{f(\alpha)}$ which is a morphism in $\Lie$ and a filtered quasi-isomorphism (note that twisting by an element does not alter the differential on $F^nL/F^{n+1}L$). Using the (uncurved) Goldman--Millson theorem we conclude that $L^\alpha\to L'^{f(\alpha)}$ is a weak equivalence in $\Lie$, and since $\alpha +\MC(L^\alpha) = \MC(L)$, this implies that $L\to L'$ is a weak equivalence in $\Lie^c$.

To conclude, we just need to show that if $\MC(L')\ne \emptyset$ then also $\MC(L)\ne \emptyset$. Using Lemma \ref{lem:Goldman-Millson} inductively for $n\geq 1$, we repeatedly twist $L$ to obtain a curved Lie algebra ${({(L^{x_1})}^{x_2})}^{\dots}$ with zero curvature. In fact, this iterated procedure corresponds to twisting $L$ by the convergent series  $x_1 + x_2 + \dots$. In particular $0$ is a Maurer--Cartan element of $L^{x_1+\dots}$ or, in other words, $x_1 + x_2 + \dots \in \MC(L)$.

\end{proof}

\subsection{Quasi-free objects in $\Lie$ and $\Lie^c$}
Given a graded vector space $V$, we can consider the graded (shifted) Lie algebra generated by $V$
 with no other relations than those imposed by the symmetry and the Jacobi identity: we denote this Lie algebra by $\mathbb{L}(V)$, and it gives rise to a functor from the category of graded vector spaces to the one of graded Lie algebras. This functor agrees with the operad $\ope{Lie}$ considered as a monad (see \cite[\S5]{LodayVallette2012}), that is,
$$\mathbb{L}(V)=\ope{Lie}(V)=\bigoplus_{n\geq 1} \ope{Lie}(n)\tensor_{\SS_n} V^{\tensor n}$$

Moreover, the functor $\mathbb{L}(-)$ is left adjoint to the forgetful functor, so in particular, a morphism of the form $\mathbb{L}(V) \to L$ is uniquely determined by the linear map $V\to L$.

This object has a natural filtration given by the length of the words. We write
$$\mathbb{L}^n(V)=\ope{Lie}(n)\tensor_{\SS_n} V^{\tensor n}$$
for the linear combinations of words written using $n$ elements of $V$. Thus, there is a filtration (clearly compatible with the Lie bracket)
$$\mathbb{L}(V)=\mathbb{L}^{\geq 1}(V)\supset \mathbb{L}^{\geq 2}(V)\supset\cdots$$

Notice that $\mathbb{L}(V)$ is not complete with respect to the length filtration. Let us consider its completion, the \emph{free complete graded Lie algebra on $V$,}
$$\hL(V)=\widehat{\ope{Lie}}(V) = \invlim_{n} \frac{\mathbb{L}(V)}{\mathbb{L}^{\geq n}(V)}=\prod_{n\geq 1} \mathbb{L}^n(V).$$
 In order to get an object in $\Lie^c$ we have to define a predifferential and a curvature. Note that a continuous derivation $d$ of $\hL(V)$ is uniquely determined by its restriction to the generators $d\colon V\to\hL(V)$.

In general we write $d_n=\text{pr}_{\LL^n(V)}\circ d\colon V\to \LL^n(V)$, and we call $d_1\colon V\to \LL^1(V)=V$ the \emph{linear part} of the predifferential.

\begin{definition}
We say that an object in $\Liec$ is \emph{quasi-free}, generated by $V\in\gVect$, if it is of the form 
$$(\hL(V),d, \theta),$$
for some predifferential $d$ and some curvature $\theta\in \hL(V)_{-1}$. If $\theta=0$, we say that it is quasi-free in $\Lie$.
%Moreover, if $V$ is not just a graded vector space, but a chain complex $(V,\partial)$, then we ask that the linear part of the differential agrees with the the differential of $V$, i.e., $d_1=\partial$.
\end{definition}

We can observe that the associated graded object of a quasi-free object $(\hL(V),d, \theta)$ is of the form
\begin{equation}\label{eq:grr}
\grr_{\;\hL(V)}= \bigoplus_{n\geq 1} \mathbb{L}^n(V)=\mathbb{L}(V)
\end{equation}
with induced differential $d_1$, see \cite[(3.7)]{BFMT20}. The homology of these graded objects can be computed using the following lemma.

 % Lemma linear differential
 \begin{lemma}\label{lem:tech1}
 Given a quasi-free differential graded Lie algebra $(\mathbb{L}(V), d)$, where the differential is purely linear, i.e., $d=d_1\colon V\to V$, we have
 $$H_*(\mathbb{L}(V),d)\cong \mathbb{L}(H_*(V,d)).$$
 \end{lemma}
 
 \begin{proof}
 	This follows from \cite[Proposition 6.2.3]{LodayVallette2012}, interpreting $\mathbb L$ as the monad associated to the operad $\ope{Lie}$.
 \end{proof}
% \begin{proof}
% 	\ricardoline{This is essentially the statement of LV Proposition 6.2.5 (in www)}
% 	
% 	
%{This is a particular instance of a result that holds for any operad in graded vector spaces}. In general, if $\mathcal{P}$ is an operad on differential graded vector spaces, the quasi-free $\mathcal{P}$-algebra on $V$ is of the form
% $$
% \mathcal{P} (V)=\bigoplus_{n\geq 1} \mathcal{P}(n)\otimes_{\SS_n} V^{\otimes n}.
% $$
% 
%We compute the homology of this chain complex, with a purely linear differential $d:V\to V$, which is
%$$H_*(\mathcal{P}(V))=H_* 	\big(  \bigoplus_{n\geq 1} \mathcal{P}(n)\otimes_{\SS_n} V^{\otimes n}\big).$$
%The homology commutes with direct sums; since we are working in a field of characteristic zero, Maschke's theorem implies that homology commutes with the coinvariants; finally, since we are working over a field  K\"unneth theorem asserts that the homology commutes with the tensor products:
%$$H_*(\mathcal{P}(V))\cong 
%\bigoplus_{n\geq 1}  H_*(\mathcal{P}(n))\otimes_{\SS_n} H_*(V)^{\otimes n},$$
% this is, the free $H_*(\mathcal{P})$-algebra generated on $H_*(V)$. In our case, the operad $\mathcal P= \ope{Lie}$ is the operad encoding Lie algebras and therefore $H_*(\mathcal{P})=\mathcal{P}$. It follows that
% $$H_*(\mathcal{P})(V)\cong \mathcal{P}(H_*(V)).$$
% \end{proof}

As a consequence, we get the following characterization of filtered quasi-isomorphisms between quasi-free objects. Compare with \cite[Proposition 3.12 and Proposition 3.20]{BFMT20} in the uncurved case.

\begin{corollary}\label{cor:filtered quasi-isomorphism} A morphism $\varphi\colon (\hL(V),d,\theta)\to (\hL(V'),d',\theta')$ in $\Lie^c$ between quasi-free objects is a filtered quasi-isomorphism if and only if
$$\varphi_1\colon(V,d_1)\to (V',d'_1)$$
is a quasi-isomorphism of chain complexes, where $\varphi_1=\text{pr}_{V'}\circ\varphi|_V$ denotes the linear part of $\varphi$.
\end{corollary}

\begin{proof}
	On the associated graded, the morphism induced by $\varphi$ coincides with $\mathbb L( \varphi_1)$. By Lemma \ref{lem:tech1}, this is a quasi-isomorphism if and only if $\varphi_1$ is a quasi-isomorphism. 
\end{proof}

\section{The $C_\infty$-structure on simplices}\label{sec:C}

In this section we begin the study of simplicial sets. In \S\ref{sec:Adjunctions} we recall how a cosimplicial object in a cocomplete category gives rise to a pair of adjoint functors with $\sSet$ (\ref{eq:Kan}); all the model and realization functors of the paper are of this form. In \S\ref{sec:C-structure} we transfer the commutative algebra structure of the polynomial forms $A_\text{PL}(\Delta^n)$ to the normalized cochains $N^*(\Delta^n)$ along the Dupont contraction. Dualizing, and using that this construction is compatible with the cosimplicial structure, we obtain a natural counital $\ope{coC}_\infty$-coalgebra $C_*(X)$ on the normalized chains of every simplicial set $X$ (Remark \ref{rem:C_colimit} and Example \ref{exa:C*}). Finally, in \S\ref{sec:complete_cobar} we introduce the complete cobar construction $\hat\Omega$ and its curved version $\hat\Omega^c\colon\cat{coC}^u_\infty\to\Lie^c$, in which the counit gives rise to the curvature, and we show that both functors preserve colimits (Lemma \ref{lem:Omega_colimits}).

\subsection{Adjunctions in $\sSet$}\label{sec:Adjunctions}

Given a simplicial set $X=X_\bullet$, we denote by $\kk\langle X_\bullet\rangle$ the simplicial vector space generated by the elements of $X$. Using the Dold--Kan correspondence we can transform this object into a differential graded vector space without losing homological information. More concretely, placing $\kk\langle X_n\rangle$ in degree $n$, we obtain a graded vector space, which becomes an object in $\dgVect $ with the differential given by the alternating sum of the faces:
$$d\colon \kk\langle X_n\rangle \to \kk\langle X_{n-1}\rangle, \;\;\; d x=\sum_{i=0}^n (-1)^i d_ix.$$

By definition, the homology $H_*(X)$ of $X$ is the homology of this chain complex. This homological information can be recovered from a smaller differential graded vector space. We denote by  $N_*(X)\in\dgVect$ the \emph{normalized chain complex of $X$}, which is given by
$$
N_n(X)=\bigcap_{1\leq i\leq n} \ker(d_i\colon \kk\langle X_n\rangle \to \kk\langle X_{n-1}\rangle)
$$
and with differential the first face map $d=d_0$. Alternatively, this chain complex is isomorphic 
to the \emph{non-degenerate} chain complex of $X$ \cite[Theorem III.2.1]{GoeJar99}. This is the quotient $\kk\langle X \rangle_\ast/D_*(X)$ with the induced differential, where $D_*(X)$ is generated by the \emph{degenerate simplices}, i.e., the ones that are in the image of a degeneracy map. We prefer to think of $N_*(X)$ in this second way, as it is more symmetric.

The homology of the normalized chain complex  is isomorphic to the one of $X$, with the inclusion into $\kk\langle X\rangle$ (or the projection from it, in the second description) being a quasi-isomorphism.

We consider also the reduced version of this chain complex. We write
$$\widetilde{N}_*(X)=N_*(X)\oplus \langle x_\emptyset\rangle$$
to denote the chain complex $N_*(X)$ where we have added an element of degree $-1$. The differential is unchanged from $N_*(X)$ in positive degrees, and on a vertex $x\in X_0$ it becomes $dx=x_\emptyset$. The homology of this new chain complex agrees with the reduced homology of $X$, that is
$$\widetilde{H}_*(X)=H(\widetilde{N}_*(X)).$$

If the simplicial set $(X,x_0)$ is pointed, there is another chain complex, given by the quotient of $N_*(X)$ by the subspace spanned by $x_0$, that is,
$$\bar{N}_*(X,x_0)=\frac{N_*(X)}{\langle x_0\rangle},$$
which clearly has a well-defined differential. The composition
$$\widetilde{N}_*(X)\to N_*(X)\to \bar{N}_*(X,x_0)$$
sending both $x_\emptyset$ and $x_0$ to 0, is a quasi-isomorphism, so $H(\bar{N}_*(X,x_0))$ also agrees with the reduced homology of $X$. However, it is important to notice that this last object is only defined after the choice of a basepoint, while $H(\widetilde{N}_*(X))$ is always defined.

\begin{example}
Consider the $n$-simplex $\Delta^n$, i.e., the simplicial set $\Delta^n_\bullet=\hom_{\catsimplex}([\bullet],[n])\in \sset$. Then $N_*(\Delta^n)$ is a chain complex spanned by elements of the form $a_{i_0,\dots,i_k}$ of degree $k$, for $0\leq k\leq n$ and $0\leq i_0<i_1<\dots<i_k\leq n$.
Equivalently, we can consider it as the vector space spanned by the non-empty subsets of $[n]=\{0,1,\dots,n\}$ where a subset $I\subset [n]$ has degree $\#I-1$.

 The differential is given by the alternating sum
$$da_{i_0,\dots,i_k}=\sum_{j=0}^k (-1)^j a_{i_0,\dots, \widehat{i_j},\dots, i_k} \;\;\; (k\geq 1),\qquad da_{i_0}=0.$$

We write
$$\triangle^n\coloneqq N_*(\Delta^n).$$

 Notice that its homology is concentrated in degree $0$ and $H_0(\triangle^n)=\kk$. 
%{We denote by $s^{-1}\triangle^n$  the chain complex given by its desuspension, living in degrees $\geq -1$}
% and we write 
%$$a_{i_0,\dots,i_k}=s^{-1}x_{i_0,\dots,i_k}$$
%for the generators.
Moreover, note that the simplicial maps of the form $\Delta^n \to \Delta^m$ induce a cosimplicial structure on $\triangle^\bullet$, so that $\triangle^\bullet$ is a cosimplicial chain complex.
\end{example}

There is a general result of Kan (see \cite[\S2.1]{RobVal20} for a recent reference) that says that giving a cosimplicial object $K$ in a category $\CMcal{C}$ (which is assumed to be locally small and cocomplete) is equivalent to giving an adjunction between the categories $\sset$ and $\CMcal{C}$ of the form
\begin{equation}\label{eq:Kan}
\begin{tikzcd}
{\sset} \arrow[shift left=0.5ex]{r}{\mathfrak{L}_K } & \CMcal{C}.
  \arrow[ shift left=0.5ex]{l}{\mathfrak{R}_K}
\end{tikzcd}
\end{equation}

 More explicitly, given a cosimplicial object $K$ in $\CMcal{C}$, we can define a representable functor
$$\mathfrak{R}_K(-)=\hom_{\CMcal{C}}(K^\bullet,-)\colon \CMcal{C}\to \sset, $$
which we call the \emph{realization functor}. On the other hand, we define its left adjoint functor $\mathfrak{L}_K$, called the \emph{model functor},  as the left Kan extension of the diagram
$$
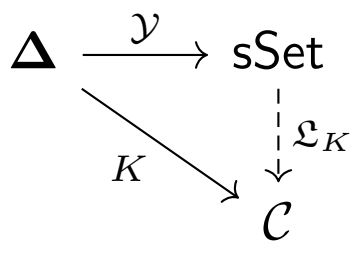
\begin{tikzcd}
\catsimplex \arrow{r}{ \mathcal{Y}}
\arrow{dr}[swap]{K}
&
\sset \arrow[dashed]{d}{\mathfrak{L}_K}
\\
& \CMcal{C}
\end{tikzcd}
$$
where $\mathcal{Y}([n])=\Delta^n$ is the Yoneda embedding. It can be described as a colimit
$$\mathfrak{L}_K(X)=\colim_{\sigma\in X} K^{\abs{\sigma}}$$
over the category of simplices of $X$, where $\abs{\sigma}$ denotes the dimension of the simplex $\sigma$. Moreover, since $\mathcal{Y}$ is fully faithful, the diagram above commutes (which is not the case for a general left Kan extension), that is, $\mathfrak L_K(\Delta^n)=K^n$.

\begin{remark}\label{rem:Kan_extension}
If we have a functor $F\colon\CMcal{C}\to \CMcal{D}$ that preserves small colimits (for example, if it is a left adjoint), then $F(K^\bullet)$ is a cosimplicial object in $\CMcal{D}$. By the universal property of the left Kan extension, the two model functors are directly related:
$$\mathfrak{L}_{F(K)}(-)=F(\mathfrak{L}_{K}(-))\colon\sSet\to \CMcal{D}.$$

For the realization functor the relation is less obvious and, in general, we just have a morphism of simplicial sets of the form
$$\mathfrak{R}_K(A)=\hom_{\CMcal{C}}(K^\bullet,A)\xrightarrow{F(-)} \hom_{\CMcal{D}}(F(K^\bullet),F(A))=\mathfrak{R}_{F(K)}(F(A))$$
for any object $A\in \CMcal{C}$.
\end{remark}

\begin{example} If we consider the cosimplicial object $K^\bullet=\Delta^\bullet$ in $\sSet$, we obtain that both $\mathfrak{R}$ and $\mathfrak{L}$ are the identity functors on $\sSet$.

If we take $K^\bullet=\triangle^\bullet$ as a cosimplicial object in $\dgVect$, then $\mathfrak{L}_{\triangle^\bullet}=N_*(-)$, the normalized chain complex and $\mathfrak{R}$ is the functor obtained from the Dold--Kan correspondence (applied to the truncation in non-negative degrees).
\end{example}

\subsection{ $C_\infty$-structure on $\triangle^\bullet$}\label{sec:C-structure}

Given a standard simplex $\Delta^n$, $n\geq 0$, there is a very well-known $C_\infty$-algebra structure on the cochain complex of its non-degenerate simplices $N^*(\Delta^n)=N_*(\Delta^n)^{\vee}$, which we regard as a chain complex concentrated in non-positive degrees. Dually, and since $N_*(\Delta^n)$ is a finite dimensional chain complex, it is equivalent to a coalgebra structure on $N_*(\Delta^n)$ over the cooperad $\ope{coC}_\infty$; we denote this coalgebra by $C_*(\Delta^n)$. Here we survey this construction, but it can be found in much more detail in several references. For instance, in \cite{CheGet08} the authors construct a $C_\infty$-structure associated to any simplicial set; see \cite{Lun18} for a detailed explanation of the Dupont contraction and \cite[\S9]{BFMT20} and \cite[\S2]{RobVal20} where this construction is used to construct a Lie model functor.

For each $n\geq 0$, there is
a homotopy retract of cochain complexes of the form
$$
\begin{tikzcd}
N^*(\Delta^n)
\arrow[shift left=1]{r}{i}
& 
A_\text{PL}(\Delta^n)
\arrow[shift left=1]{l}{p} 
\arrow[loop right, distance=2em  , "h"] 
\end{tikzcd}
$$
where $p\circ i=\id$, $\id-i\circ p=d h+h d$, and the side conditions
$h^2=h\circ i=p\circ h=0$ hold.
 Moreover, these maps are compatible with the cosimplicial structure of $\Delta^\bullet$. The algebra of polynomial differential forms (with coefficients in $\kk$) on the standard simplex $A_\text{PL}(\Delta^n)$ is a unital differential graded commutative and associative algebra, i.e., an object in the category $\mathsf{Com}^u$ of unital commutative algebras, when considered in non-positive degrees.
 This (simplicial) homotopy retract is commonly known as the \emph{Dupont contraction}.
 
  We do not require the explicit expression of the maps appearing in this homotopy retract, but only a few properties of them. Namely, the unit in $A_\text{PL}(\Delta^n)$ is given by $1\equiv t_0+\dots+t_n$, which is the image under $i$ of the element $a_0^\vee+\dots+a_n^\vee\in N^*(\Delta^n)$. Here, for $0\leq i\leq n$,  $a_i^\vee$ is the map sending $a_i$ to 1 and the remaining elements of the basis to zero, where $a_i\in \triangle^n=N_*(\Delta^n)$ corresponds to the $i$th vertex of the $n$-simplex.

 Given such a homotopy retract, we can apply the well-known \emph{Homotopy Transfer Theorem}, which is a fundamental technique in operad theory. See \cite[\S10.3]{LodayVallette2012} for a detailed explanation of this result. Whenever we have a homotopy retract in $\dgVect$ of the form
$$
\begin{tikzcd}
(V,d_V)
\arrow[shift left=1]{r}{i}
& 
(W,d_W)
\arrow[shift left=1]{l}{p} 
\arrow[loop right, distance=2em  , "h"] 
\end{tikzcd}
$$
this induces a morphism of cooperads of the form
$$B\ope{End}_W\to B\ope{End}_V$$
between the bar constructions of the endomorphism operads.
If $W$ is an algebra over the operad $\Omega\C$, i.e., if there is a morphism $\Omega\C\to \ope{End}_W$, then by adjunction we have a diagram
$$
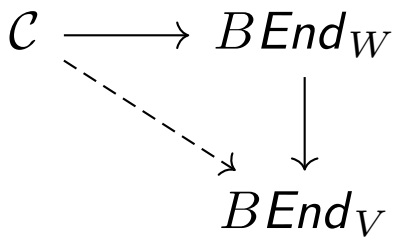
\begin{tikzcd}
\C
\arrow{r}
\arrow[dashed]{dr}
&
B\ope{End}_W
\arrow{d}
\\
&
B\ope{End}_V
\end{tikzcd}
$$
which, in turn, induces a morphism $\Omega\C\to \ope{End}_V$.

Fix $n\geq 0$.
In our case, $W=A_\text{PL}(\Delta^n)$ is an algebra over the operad $\ope{Com}$.
Pulling back along the morphism of operads $\ope{C}_\infty\to \ope{Com}$ of \S\ref{sec:Revelant}, we can regard $A_\text{PL}(\Delta^n)$ as a $C_\infty$-algebra (with trivial higher operations). The Homotopy Transfer Theorem, with $\C=\ope{coLie}$, gives $V=N^*(\Delta^n)$ a structure of algebra over $\ope{C}_\infty$.

\begin{definition} We denote by $C^*(\Delta^n)$ the cochain complex $N^*(\Delta^n)$ with the $C_\infty$-structure inherited from the Homotopy Transfer Theorem.
\end{definition}

\begin{remark}\label{rem:Ainf}
Alternatively, we can transfer an $A_\infty$-structure to $N^*(\Delta^n)$ and then prove that the operations produced in this way vanish on shuffles. That is the strategy followed in \cite{CheGet08}. Both approaches are equivalent, since there is a morphism $\Omega f^\vee\colon \Omega \ope{co}\widetilde{\ope{Ass}}=\ope{A}_\infty\to \Omega \ope{coLie}=\ope{C}_\infty$, which allows us to see a $C_\infty$-algebra as an $A_\infty$-algebra. Here $\widetilde{\ope{Ass}}$ denotes the desuspension of the usual associative operad, with the generator (as a non-symmetric operad) $\cat{m}_2\in \widetilde{\ope{Ass}}(2)$ placed at degree $-1$. The operad morphism $f\colon \ope{Lie}\to \widetilde{\ope{Ass}}$ is given by $\ell_2\mapsto \cat{m}_2+\cat{m}_2^{(1 2)}$ (note there is no sign $-1$, due to the desuspension of the usual operads).

We denote by $\cat{m}_n$ the (non-symmetric) generator of the operad $\ope{A}_\infty$ in arity $n$. Under the map $\Omega f^\vee$ the generator $\cat{m}_n$ is sent to the generator $s^{-1} \upbeta^\vee_{(\id)}\in s^{-1} \ope{coLie}(n)\subset \ope{C}_\infty(n)$, where we are using the Dynkin basis of $\ope{Lie}(n)$ (see \S \ref{sec:Revelant}).
\end{remark}

Moreover, these $C_\infty$-algebras are unital.

\begin{proposition} For each $n\geq 0$, $C^*(\Delta^n)$ is an object in the category $\cat{C}^u_\infty$ of unital $C_\infty$-algebras, with unit $u=a_0^\vee+\cdots+a_n^\vee$.

\end{proposition}
\begin{proof}

We need to check that $u$ is a $C_\infty$-unit, that is, its differential is zero, it is a unit for the binary multiplication and any higher multiplication involving $u$ vanishes.

The element $u$ is $p(1)$, the image of the unit of $A_\text{PL}(\Delta^n)$. In this algebra, we have that $d(1)=0$ and $h(1)=0$ by degree reasons (there is nothing at degree 1). As a consequence $du=0$ and, since $i\circ p$ is homotopic to the identity,
$$i(u)=i(p(1))=1-d(h(1))-h(d(1))=1.$$

From the formulas given by the Homotopy Transfer Theorem, we know that the binary multiplication is constructed as $p(i(\alpha)\cdot i(\beta))$ for any $\alpha,\beta \in N^*(\Delta^n)$. In particular, if $\alpha=u$ we obtain
$$p(i(u)\cdot i(\beta))=p(1\cdot i(\beta))=p(i(\beta))=\beta.$$
Analogously when $\beta=u$. 

The higher operations are constructed by summing over binary trees and applying the homotopy $h$ on the internal edges. 
Suppose that we have a tree of arity $\geq 3$ such that at least one leaf is labeled by $i(u)=1$. Then we have one of the following two situations. First, suppose that
the leaf $i(u)$ is directly connected (at the top level of the tree) to another leaf, say $i(\alpha)$. Then, the result of the multiplication is
$$h(i(u)\cdot i(\alpha))=h(1\cdot i(\alpha))=h(i(\alpha))=0$$
which is zero by the side conditions.

The second possibility is that the leaf of $i(u)$ is connected to an internal vertex: such internal vertex will have another edge labeled by $h(x\cdot y)$ for some $x,y\in A_\text{PL}(\Delta^n)$ (these are the elements coming from a previous binary multiplication). Then the result of the multiplication at the vertex is of the form
$$h( i(u)\cdot h(x\cdot y))=h(1\cdot h(x\cdot y))=h^2(x\cdot y)$$
if the vertex is an internal one, or
$$p( i(u)\cdot h(x\cdot y))=p(1\cdot h(x\cdot y))=p(h(x\cdot y))$$
if the vertex is the root. In any case, the side conditions establish that these expressions are zero.

\begin{figure}[h]
\centering
\begin{minipage}[b]{0.46\textwidth}
\centering
\begin{adjustbox}{scale=0.7}
\begin{tikzcd}[row sep=2.4em, column sep=1em, cramped]
i(u) \arrow[dr, dash] & & i(x) \arrow[dl, dash] & \\
& i(u)\cdot i(x) \arrow[d, dash] & & \\
& h\bigl(i(u)\cdot i(x)\bigr)=0 \arrow[dr, dash] & & \cdots \arrow[dl, dash] \\
& & \bullet &
\end{tikzcd}
\end{adjustbox}

\smallskip
%{First case}
\end{minipage}
\hfill
\begin{minipage}[b]{0.46\textwidth}
\centering
\begin{adjustbox}{scale=0.7}
\begin{tikzcd}[row sep=2.4em, column sep=1em, cramped]
i(u) \arrow[dddr, dash] & & & x \arrow[dr, dash] & & y \arrow[dl, dash] \\
& & & & x\cdot y \arrow[d, dash] & \\
& & & & h(x\cdot y) \arrow[dlll, dash] & \\
& i(u)\cdot h(x\cdot y) \arrow[d, dash] & & & & \\
& h\bigl(i(u)\cdot h(x\cdot y)\bigr)=0 & & & &
\end{tikzcd}
\end{adjustbox}

\smallskip
%{Second case}
\end{minipage}
\caption{The two possibilities with a leaf with label $i(u)$ and a tree of arity greater than 2.}
\label{fig:trees}
\end{figure}
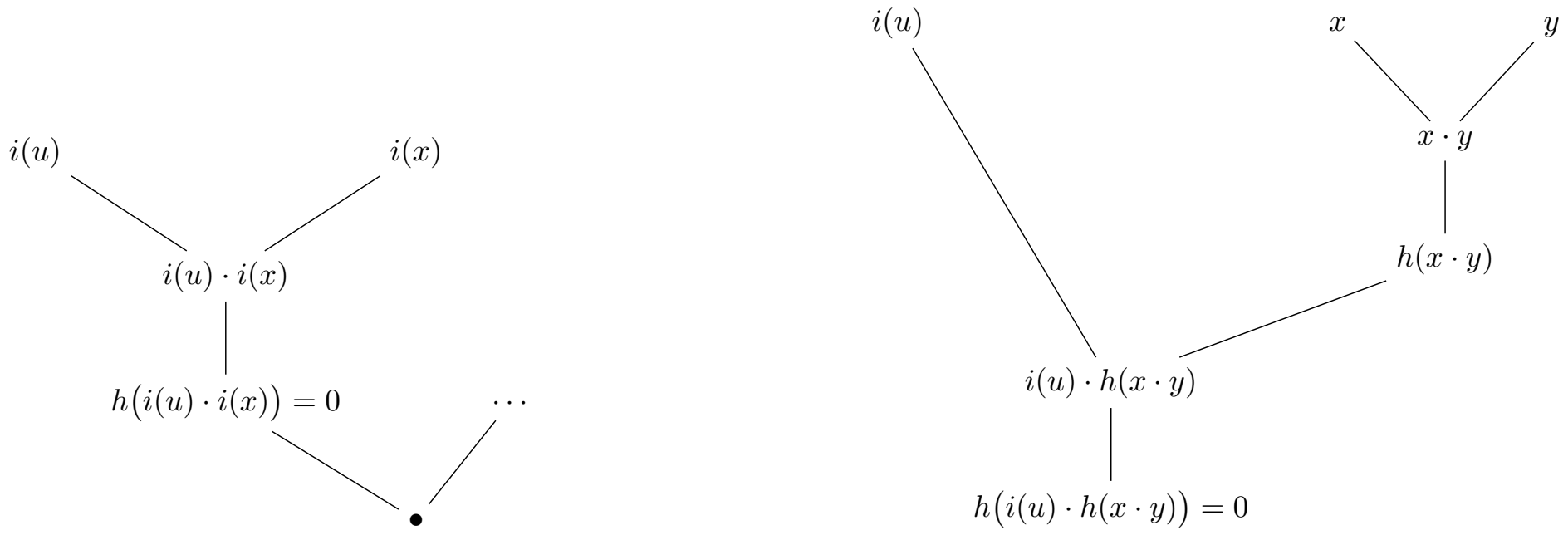

\end{proof}

Finally, the compatibility of the Dupont contraction with the cosimplicial structure of $\Delta^\bullet$ makes $C^*(\Delta^\bullet)$ a simplicial object in the category $\cat{C}_\infty^u$ (the compatibility with the unit is clear).

\begin{example}\label{exa:C_algebra}
We describe the low-dimensional cases of this construction. We refer the reader to \cite{CheGet08} for a detailed computation of these $C_\infty$-algebras. Following that reference we express the algebras as $A_\infty$-algebras whose multiplications vanish on the shuffles (see Remark \ref{rem:Ainf}).

For $n=0$, we have
$$C^*(\Delta^0)=\langle x\rangle,\;\;\; \abs{x}=0, \;\;\; dx=0, \;\;\; \cat{m}_2(x,x)=x;\;\;\; 0=\cat{m}_3(x,x,x)=\cat{m}_4(x,x,x,x)=\dots$$

For $n=1$, we have
$$C^*(\Delta^1)=\langle x_0,x_1,x_{01}\rangle,\quad \abs{x_0}=\abs{x_1}=0,\quad
\abs{x_{01}}=-1,$$
$$x_0+x_1 \text{ is the unit},\quad dx_1=-dx_0=- x_{01},$$
$$\cat{m}_2(x_1,x_1)=x_1,\;\;\; \cat{m}_{n+1}(x_1,x_{01},\dots,x_{01})=-\frac{B_n}{n!}\,x_{01},$$
where $B_n$ are the Bernoulli numbers, with $B_1=-\frac12$.
The remaining multiplications can be deduced from the facts that $x_0+x_1$ is the unit, that the operations $\cat{m}_n$ vanish on shuffles and that any multiplication involving more than one $x_1$ is zero, except $\cat{m}_2(x_1,x_1)=x_1$. 

\end{example}

Since each chain complex $\triangle^n$ is finite dimensional, the dual chain complex $N^*(\Delta^n)^\vee$ agrees with $N_*(\Delta^n)$, which therefore inherits a coalgebra structure over the cooperad $\ope{coC}_\infty$. Moreover, the unit of $N^*(\Delta^n)$ becomes a counit $\varepsilon\colon N_*(\Delta^n)\to \one$ and the differential of $N_*(\Delta^n)$ is compatible with the structure. This counit is given by $\varepsilon\colon a_i\mapsto 1$ for $i=0,\dots, n$. So we obtain an object in $\mathsf{coC}_\infty^u$, which we denote by $C_*(\Delta^n)$.

Moreover, by the compatibility with the cosimplicial structure we obtain a cosimplicial object in $\cat{coC}_\infty^u$ namely $C_*(\Delta^\bullet)$. 
Since $\cat{coC}_\infty^u$ is cocomplete, see Proposition \ref{pro:coC_cocomplete}, following the discussion in the previous subsection, this cosimplicial object $K^\bullet=C_*(\Delta^\bullet)$ produces a pair of adjoint functors. We introduce the notation $C_*(-)=\mathfrak{L}_K$. Explicitly, the functors are given by the formulas
$$C_*(X)=\mathfrak{L}_K(X)=\colim_{\sigma\in X} C_*(\Delta^{\abs{\sigma}}),
\;\;\; \text{ and } \;\;\;
\mathfrak{R}_K(C)=\hom_{\cat{coC}_\infty^u}( C_*(\Delta^\bullet),C)
$$
for $X\in\sset$ and $C\in \cat{coC}_\inf^u$.

\begin{remark}\label{rem:C_colimit}
In the proof of Proposition \ref{pro:coC_cocomplete}, the colimits in $\cat{coC}_\inf^u$ are explicitly constructed: they are computed in $\cat{dgVect}$ and endowed with the induced structure. In particular, we deduce that the underlying chain complex of $C_*(X)$ is equal to $N_*(X)$, the normalized chain complex, for any simplicial set $X$.

By a similar reasoning we can conclude that the counit $\varepsilon\colon C_*(X)\to \kk$ is given by $\varepsilon(x)=1$, for each $x\in X_0\subset N_0(X)$ and 0 for the higher simplices.
\end{remark}

\begin{example}\label{exa:C*}
Using the observation above and the examples previously computed we obtain the following examples of the functor $C_*(-)$.

\begin{itemize}
\item For $X=\emptyset$,
$$C_*(\emptyset)=0, \;\;\; \varepsilon=0.$$
This is because $\emptyset\in\sset$ is the initial object, so $C_*(\emptyset)=0$ is the initial object in $\cat{coC}_\inf^u$.

\item 
For $X=\ast$ a point, dualizing $C^*(\ast)$, we have that 
$$C_*(\ast)=\one,\;\;\; \varepsilon=\id\colon\one\to \kk,$$
which is the final object in the category $\cat{coC}_\inf^u$.

\item For $X=S^n=\Delta^n/\partial \Delta^n$, $n\geq 1$, its associated $C_\infty$-coalgebra structure is 
$$
C_*(X)=\langle x,y\rangle, \;\;\; \abs{x}=0,\;\;\; \abs{y}=n,\;\;\;
$$
$$
 dx=dy=0,\;\;\; \Delta_2 (x)=x\tensor x, \;\;\; \Delta_2 (y)=x\tensor y+y\tensor x,\;\;\; \varepsilon:x\mapsto 1, \;\;\; y\mapsto 0$$
where all the higher comultiplications are zero. 
These formulas are a consequence of the fact that $\varepsilon$ is a counit along with degree arguments.
In particular it is a strictly cocommutative coalgebra, that is, an object in the subcategory $\cat{coCom}^u\subset \cat{coC}^u_\inf$.

\end{itemize}
\end{example}

 Following Remark \ref{rem:Homology_C}, the $C_\infty$-coalgebra structure on $C_*(X)$ induces a counital cocommutative coalgebra $H_*(C_*(X))\in \cat{coCom}^u$. On the other hand, the homology $H_*(X) \coloneqq H_*(N_*(X))$ has a natural coproduct structure given by
$$H_*(X)\to H_*(X\times X) \xleftarrow{\cong} H_*(X)\tensor H_*(X)$$
where the first map is induced by the diagonal and the second is the K\"unneth isomorphism (see \cite[Proposition 4.2.10]{Fresse2017a} for more details). Moreover, $H_*(X)$ has  a counit induced by the map $X\to \ast$. 

We therefore have, in principle, two cocommutative coalgebras associated to $X$. However, both coalgebras (naturally) agree. This is a consequence of 
\cite[Theorem 10.9]{FHT2001} (see also \cite[page 10]{CheGet08}) which establishes that the binary operation $\cat{m}_2$ and the cup product agree on the cohomology of $X$. 
Dualizing this argument about the cup product\footnote
{
A priori, we only recover $N_*(X)$ by dualizing $N^*(X)$ if $X$ is of finite type. In general, $X$ is the filtered colimit of its finite
simplicial subsets. The functor $C_*(-)$ preserves colimits, and homology
commutes with filtered colimits, so the isomorphism passes to $X$.
}, 
we obtain a natural isomorphism in $\cat{coCom}^u$ of the form
\begin{equation}\label{eq:Homology_C}
H_*(C_*(X))\cong H_*(X)
\end{equation}
for any $X\in \sSet$.

%\ricardoline{In fact, isn't it enough to argue that for  arbitrary $X$, every normalized cycle is supported in a simplicial subset with finitely many nondegenerate simplices?}

\subsection{Complete cobar construction for $C_\infty$-coalgebras}\label{sec:complete_cobar}

We fix the canonical twisting morphism $\pi\colon\ope{coC}_\infty=B\ope{Lie}\to \ope{Lie}$ throughout this section. As we have seen in \S\ref{sec:ope_tools}, for (not necessarily conilpotent) coalgebras, we have the \emph{complete cobar construction} functor which in this specific case takes the following form
$$\hat\Omega=\hat\Omega_{\pi}\colon \cat{coC}_\infty\to \cat{Lie}, \;\;\; (C,d_C)\mapsto (\hL(C), \delta=d_C-d_\Omega),$$
where 
$d_C$ is induced by the original differential, the differential associated to the operad $\P=\ope{Lie}$ is zero, and $d_\Omega$ is obtained by extending as a derivation the map
\begin{align*}
&C\xrightarrow{\Delta} \prod_{n\geq 1} ( \ope{coC}_\infty(n) \tensor C^{\tensor n})^{\SS_n}
\xrightarrow{\mathcal{N}^{-1}}
\prod_{n\geq 1} \ope{coC}_\infty(n)\tensor_{\SS_n} C^{\tensor n}\\
&\xrightarrow{\pi\tensor \id}
\prod_{n\geq 2} \ope{Lie}(n) \tensor_{\SS_n} C^{\tensor n}\subset \widehat{\ope{Lie}}(C)=\hL(C).
\end{align*}

Note that $\pi$ vanishes in arity 1. Although we do not ask the coalgebras to be filtered or complete, $\hat\Omega C$ carries a natural decreasing filtration, namely the word-length filtration, and it is complete with respect to that filtration.

If $C$ is moreover counital, that is, $C\in \cat{coC}_\infty^u$, we incorporate this information in the complete cobar construction by adding a new term to the predifferential which makes $\hat \Omega(C)$ into a curved Lie algebra.

\begin{definition}
We define the \emph{curved complete cobar construction} as the functor $\hat\Omega^c\colon\cat{coC}_\infty^u\to \Lie^c$ defined by
$$\hat\Omega^c(C)= (\hL(C\oplus \langle \theta\rangle), \delta=d_C-d_\Omega-d_\theta,\theta).$$
More precisely, it is a quasi-free object in $\Lie^c$ generated by $C$ and an extra generator of degree $-1$, which will be the curvature (and, in particular, it is a cycle by definition). The predifferential is given as in the uncurved case, but with an additional term of the form
$$d_\theta=\theta \varepsilon\colon C\to \hL(C\oplus \langle \theta\rangle),\;\;\; x\mapsto \theta\varepsilon(x)$$
extended as a derivation, and $\delta\theta=0$.
\end{definition}

{Related complete cobar constructions appear in \cite[Proposition 1.32]{Roc24}, with values in complete curved absolute $L_\infty$-algebras, and in \cite[\S4]{MilCol25}, with values in complete curved operads.}
 
\begin{proposition} The predifferential in the curved complete cobar construction squares to $-\ad_\theta$, so it is a well-defined object in $\Lie^c$.
Moreover, if we quotient by the ideal generated by the curvature we recover the (uncurved) complete cobar construction, that is, $\uprho(\hat\Omega^c(C))=\hat\Omega(C)$.
\end{proposition}

\begin{proof}
The second statement of the proposition is obvious.
	{For the first part of the proposition, all we need to check is $\delta^2=-[\theta,-]$. We compute}
%We want to compute
$$\delta^2=(d_C-d_\Omega-d_\theta)(d_C-d_\Omega-d_\theta)=(d_C-d_\Omega)^2-
d_C d_\theta+d_\Omega d_\theta+d_\theta^2-d_\theta d_C+d_\theta d_\Omega$$

Write $\tilde C=C\oplus \langle \theta\rangle$. We know from the uncurved complete cobar construction that $(d_C-d_\Omega)^2=0$. By direct inspection we see that, on generators, $d_Cd_\theta=d_\Omega d_\theta=d_\theta^2=0$. By the compatibility of the counit with the differential we have that on the coalgebra $C$, $\varepsilon\circ d_C=0$, thus we conclude that $d_\theta d_C=0$. Finally, we analyze the last map $d_\theta d_\Omega$.

 By the compatibility of the counit with the comultiplication, we have that for each $n\geq 3$ and each $1\leq i\leq n$, the composition
 \begin{equation}\label{eq:AUX1}
C 
\xrightarrow{\Delta_n}
B\ope{Lie}(n)\tensor C^{\tensor n}
\xrightarrow{\pi\tensor \id}
\ope{Lie}(n)\tensor C^{\tensor n}
\xrightarrow{\id\tensor (\id\tensor\dots\tensor \varepsilon\tensor\dots \tensor \id)}
\ope{Lie}(n)\tensor C^{\tensor (n-1)}
\end{equation}
is zero, where we are applying $\varepsilon$ at the $i$th factor. Therefore, in $d_\theta d_\Omega$, the terms of arity greater than 2 play no role. If $n=2$, then we have the following diagram

$$
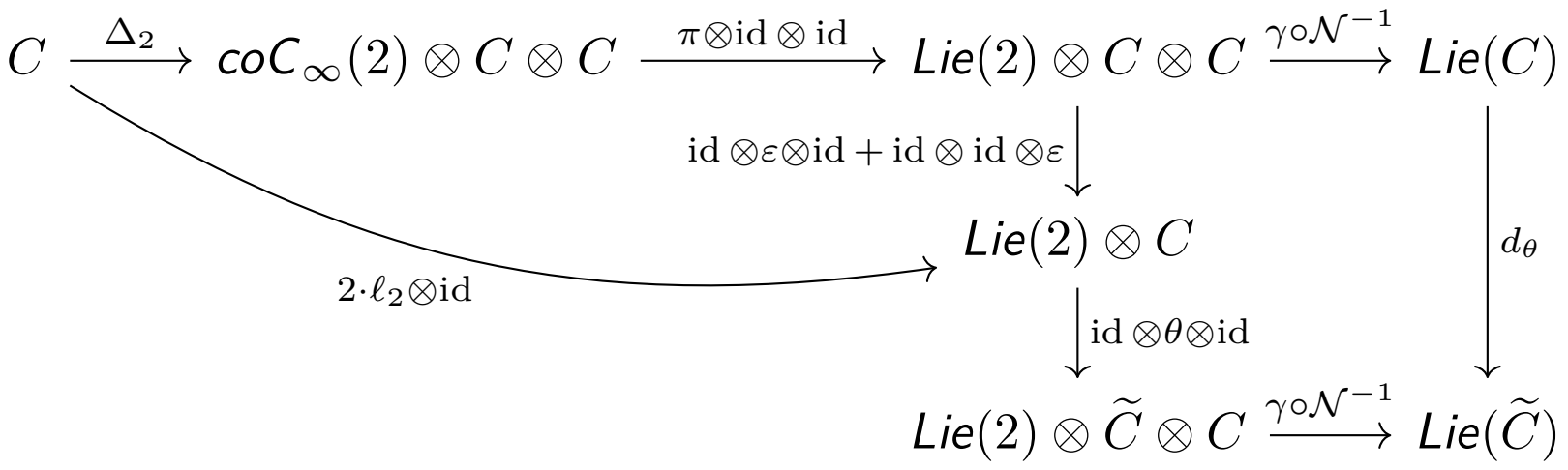
\begin{tikzcd}
C 
\arrow{r}{\Delta_2}
\arrow[bend right=20]{drrr}[swap]{2\cdot \ell_2\tensor\id}
&
\ope{coC}_\infty(2)\tensor C\tensor C
\arrow{rr}{\pi\tensor \id\tensor \id}
&&
\ope{Lie}(2)\tensor C \tensor C
\arrow{r}{\gamma\circ \mathcal{N}^{-1} }
\arrow{d}[swap]{\id\tensor \varepsilon\tensor \id+\id\tensor \id\tensor \varepsilon}
&
\ope{Lie}(C)
\arrow{dd}{d_\theta}
\\
&
&
&
\ope{Lie}(2)\tensor C
\arrow{d}{\id\tensor \theta\tensor\id}
\\
&&&
\ope{Lie}(2)\tensor \widetilde C \tensor C
\arrow{r}{\gamma\circ \mathcal{N}^{-1} }
& \ope{Lie}(\widetilde C)
\end{tikzcd}
$$

The first row is equal to the differential $d_\Omega$ restricted to arity 2 (note that we have applied the inverse normalization map at the very end, but, of course, that does not change the result).
We now check the commutativity of the diagram: for each $x\in C$, since $\varepsilon$ is a strict counit with respect to the arity 2 comultiplication, applying $\varepsilon$ after $\Delta_2$ in any of the two inputs gives the identity (multiplied by the canonical generator $t_2^\vee\in \ope{coC}_\infty(2)$). Since $\pi(t_2^\vee)=\ell_2$ and we have two terms in the sum, we obtain that the first part of the diagram commutes. The commutativity of the second part is equivalent to the extension of $d_\theta$ as a derivation.

If we start with $x\in C$, we see that
$$d_\theta(d_\Omega(x))=\gamma\circ\mathcal{N}^{-1}\circ(\id\tensor \theta\tensor \id)(2 \ell_2\tensor x)=\gamma\circ\mathcal{N}^{-1}(-2\ell_2\tensor \theta\tensor x)=-[\theta,x]$$
where the sign comes from the transposition of $\theta$ and $\ell_2$ (both of odd degree) and the scalar 2 is compensated by the factorial $1/2!$ of the inverse normalization map.

Since $\delta^2$ is a derivation, we conclude that $\delta^2(\alpha)=-[\theta,\alpha]$ for any element $\alpha\in\hL(\tilde{C})$, and therefore, $\hat\Omega^c(C)$ is an object in $\Lie^c$.
\end{proof}

These complete cobar constructions preserve colimits. However, unlike the non-complete ones, they are not given as left adjoints, so we prove it directly.

\begin{lemma}\label{lem:Omega_colimits}
The functors $\hat\Omega\colon\cat{coC}_\infty\to\Lie$ and
$\hat\Omega^c\colon\cat{coC}^u_\infty\to\Liec$ preserve small colimits.
\end{lemma}
\begin{proof}
We treat $\hat\Omega^c$; the other case is analogous. By
Proposition \ref{pro:coC_cocomplete} it suffices to consider coproducts
and coequalizers.

The functor $\hL$ from graded vector spaces to complete graded Lie
algebras is a left adjoint \cite[Proposition 3.10]{BFMT20}. Hence
$\hat\Omega^c(\bigoplus_iC^i)=\hL(\bigoplus_iC^i\oplus\langle\theta\rangle)$
is the coproduct in $\Liec$ of the $\hat\Omega^c(C^i)$, all curvatures
being identified (Proposition \ref{pro:complete}), and the differentials
agree on generators. For the empty family,
$\hat\Omega^c(0)=\langle\theta\rangle$ is the initial object.

Let $f,g\colon A\to B$ and $h=f-g$. Then
$\hat\Omega^c(B/h(A))=\hL(B\oplus\langle\theta\rangle)/I$, where $I$ is the
closed ideal generated by $h(A)$. On a bracket of generators,
$\hat\Omega^c(f)-\hat\Omega^c(g)$ is a sum of brackets each containing an
element of $h(A)$, and it vanishes on $\theta$. Hence $I$ is also the
closed ideal generated by the image of
$\hat\Omega^c(f)-\hat\Omega^c(g)$, and $\hat\Omega^c(B/h(A))$ is the
coequalizer of Proposition \ref{pro:complete}.
\end{proof}

We take advantage of these complete cobar constructions to construct the cosimplicial objects $\hat\Omega(C_*(\Delta^\bullet))$ and $\hat\Omega^c(C_*(\Delta^\bullet))$ in $\Lie$ and $\Lie^c$ respectively, which in turn induce pairs of adjoint functors
as in (\ref{eq:Kan}). These adjunctions are the main object of study of the next section.

\section{Models in $\Lie$ and in $\Lie^c$}

In this section we construct the curved Lie model functor $\L^c\colon\sSet\to\Lie^c$ and its right adjoint, the realization functor $\R^c$, and we study their homotopical properties. We first recall the cosimplicial complete Lie algebra $\L^\bullet$ of \cite{BFMT20}, and we obtain from it the cosimplicial complete curved Lie algebra $\L^{c,\bullet}$ by adding the curvature (Proposition \ref{pro:Lc_from_L}). The resulting model $\L^c(X)$ of a simplicial set $X$ is described in Theorem \ref{the:curved model}. We then compare the adjunction $\L^c\dashv\R^c$ with the uncurved and pointed ones (Theorems \ref{the:diagram} and \ref{the:weak equivalence}), and we compute the vertices, the components and the homotopy groups of the realization (Propositions \ref{pro:twisting} and \ref{pro:pi0}, and (\ref{eq:pi})). For $\kk=\Q$, $\R^c\L^c(X)$ is the Bousfield--Kan $\Q$-completion of $X$, without the extra point that appears in the uncurved setting (Theorem \ref{the:Bousfield-Kan}). Finally, in \S\ref{sec:model category} we transfer the Kan--Quillen model structure to $\Lie^c$ (Theorem \ref{the:model_category}), and we explain how to model homotopy fibers (Lemma \ref{lem:curved-kernel}).

 Note, however, when comparing with \cite{BFMT20}, that we work with different degree conventions, and that we keep using the expression Lie algebra to refer to what is commonly called a \emph{shifted} Lie algebra.

\subsection{Cosimplicial objects}

Applying the complete cobar construction functor $\hat\Omega$ to the cosimplicial object $C_*(\Delta^\bullet)$ in $\cat{coC}_\infty$, we  obtain a cosimplicial object in $\Lie$ that we denote by
$$\L^\bullet=\hat\Omega(C_*(\Delta^\bullet))\colon \catsimplex\to \Lie.$$

Let us now provide low dimensional examples of these objects.

\begin{example}\label{exa:Ln}
For $n=0$, we have
$$\L^0=(\hL(a_0),\partial)$$
where $\abs{a_0}=0$ and $\partial a_0=-\frac{1}{2}[a_0,a_0]$.

This computation follows directly from the fact that $C_*(\Delta^0)=\one$ and from the formula of the cobar differential.

For $n=1$, we obtain the so-called \emph{Lawrence--Sullivan interval}. Namely,
$$\L^1=(\hL(a_0,a_1,a_{01}),\partial),$$
where $\abs{a_0}=\abs{a_1}=0$, $\abs{a_{01}}=1$ and $\partial a_0=-\frac{1}{2}[a_0,a_0]$, $\partial a_1=-\frac{1}{2}[a_1,a_1]$ and
%$$\partial a_{01}=\ad_{a_{01}}(a_1)+\sum_{\ell=0}^{\infty} \frac{B_\ell}{\ell!} \ad_{a_{01}}^\ell (a_1-a_0).$$
$$\partial a_{01}=-\ad_{a_{01}}(a_1)+\sum_{\ell=0}^\infty \frac{ (-1)^\ell B_\ell}{\ell!} \ad_{a_{01}}^\ell (a_1-a_0)$$
where $B_\ell$ denotes the Bernoulli numbers. For a proof that $\L^1$ has precisely this form, see \cite{LawSul14}, which is the original source, \cite[Proposition 19]{CheGet08}, where the $C_\infty$-structure of the interval is obtained as an application of the Homotopy Transfer Theorem, and \cite[\S5]{BFMT20}, a detailed compendium on this topic with several alternative proofs. 
\end{example}

Similarly, taking into account the counit of $C_*(\Delta^\bullet)$, we obtain a cosimplicial object in $\Lie^c$ that we denote by
$$\L^{c,\bullet}=\hat\Omega^c(C_*(\Delta^\bullet))\colon\catsimplex\to \Lie^c.$$

Recall that taking the quotient by the closed ideal generated by the curvature recovers the uncurved object:
$$\uprho(\L^{c,\bullet})=\L^\bullet.$$

Conversely, we can recover $\L^{c,\bullet}$ from $\L^\bullet$ by the following proposition.

\begin{proposition}\label{pro:Lc_from_L}
For each $n\geq 0$,
the algebra $\L^{c,n}$ can be obtained from $\L^n=(\hL(\triangle^n),\partial)$ as a (non-differential) coproduct
$$\L^{c,n}=\hL(\triangle^n \oplus \langle \theta\rangle)= \hL(\triangle^n)\;\hat\sqcup \;\hL(\theta).$$
The predifferential $\delta$ agrees with $\partial$ on generators of positive degree and
$$\delta a_i=\partial a_i-\theta,\;\;\; \delta \theta=0$$
for $i=0,\dots, n$.
\end{proposition}
\begin{proof}
The functor $\hL$ from $\gVect$ to the category of complete graded Lie algebras is a left adjoint and therefore preserves coproducts \cite[Proposition 3.10 and Corollary 3.11]{BFMT20}. This gives the expression of $\L^{c,n}$. The formula for the predifferential follows directly from the definitions of $\hat\Omega^c$ and $\hat\Omega$ whose differentials only differ on the term $d_\theta$.
\end{proof}

As a consequence of the previous proposition along with \cite[Theorem 6.1]{BFMT20}, which establishes the properties of the differential $\partial$ in $\L^n$, we obtain the following corollary:

\begin{corollary}\label{the:Cha2}
For each $n\geq 0$, the predifferential $\delta$ in $\L^{c,n}=\hL(\triangle^n\oplus\langle \theta\rangle)$ is such that:
\begin{itemize}
\item The generators $a_0,\dots, a_n$ are Maurer--Cartan elements.
\item The linear part of the differential agrees with the one of $\tilde\triangle^n=\tilde N_*(\Delta^n)$, that is,
$$
 \delta_1 a_{i_0,\dots,i_k}=\sum_{j=0}^k(-1)^j a_{i_0,\dots, \widehat{i_j}, \dots,i_k},$$
 for any $k\geq 0$, under the identification $a_\emptyset=-\theta$.
\end{itemize}
\end{corollary}

\begin{remark}\label{rem:inductive}
In \cite{BFMT20} the models for the simplices are constructed in an inductive way, giving explicit constructions for $\L^n$ for $n\leq 3$. After that they prove the existence of a family of algebras satisfying the conditions of the corollary above. Moreover, they establish the existence of a family of \emph{inductive} models with the property that the differential can be picked in such a way that,
for $2\leq k\leq n$ and $0\leq i_0<\dots <i_k\leq n$,
\begin{equation}\label{eq:extra condition}
\partial a_{i_0,\dots,i_k}
=-[a_{i_0},a_{i_0,\dots,i_k}]+\omega,
\end{equation}
where $\omega$ does not contain any generator $a_0,\dots,a_n$.

The family of algebras coming from the Homotopy Transfer Theorem does not have this property. For instance, from the Dupont contraction we can directly compute $\cat{m}_2(a_0^\vee,a_{012}^\vee)=\frac13 a_{012}^\vee$ in the algebra $C^*(\Delta^2)$. In particular, by the cobar construction this implies that in $\L^2$ we have
$$\partial a_{012}=-\frac{1}{3}[a_0,a_{012}]+\dots$$
which indicates that the model is not inductive.

Nevertheless, by the uniqueness statement of \cite[Theorem 6.1]{BFMT20},
the cosimplicial object $\L^\bullet$ is isomorphic to the one of
\cite{BFMT20}. Hence $\L\dashv\R$ agrees, up to natural isomorphism, with
the adjunction of \cite{BFMT20}, and the results we quote from there
apply.  The two families nevertheless have different presentations, and
explicit computations may differ.
\end{remark}

\subsection{Pairs of adjoint functors}

As we saw in \S\ref{sec:Adjunctions}, the cosimplicial object $K=\L^\bullet$ induces a pair of adjoint functors, which we denote by $\mathfrak{L}_K=\L$ and $\mathfrak{R}_K=\R$, of the form
\begin{equation}\label{eq:LR}
\begin{tikzcd}
{\sset} \arrow[shift left=0.5ex]{r}{\L } & \Lie,
  \arrow[ shift left=0.5ex]{l}{\R}
\end{tikzcd}
\end{equation}
called \emph{model} and \emph{realization} functors. Explicitly,
$$\R(L)=\hom_{\Lie}(\L^\bullet, L),\;\;\; \L(X)=\colim_{\sigma\in X} \L^{\;\abs{\sigma}}$$
for $L\in \Lie$ and $X\in \sset$. Moreover, using Remark \ref{rem:Kan_extension} and Lemma \ref{lem:Omega_colimits}, we can identify the model of $X$ with the complete cobar construction of its $\ope{C}_\infty$-coalgebra model
$$\L(X)=\hat\Omega(C_*(X)).$$

The same procedure for $K=\L^{c,\bullet}$ produces a pair of adjoint functors $\mathfrak{L}_K=\L^c$ and $\mathfrak{R}_K=\R^c$ of the form
\begin{equation}\label{eq:LRc}
\begin{tikzcd}
{\sset} \arrow[shift left=0.5ex]{r}{\L^c } & \Lie^c.
  \arrow[ shift left=0.5ex]{l}{\R^c}
\end{tikzcd}
\end{equation}
Explicitly they are given by
$$\R^c(L)=\hom_{\Lie^c}(\L^{c,\bullet}, L),\;\;\; \L^c(X)=\colim_{\sigma\in X} \L^{c,\;\abs{\sigma}}$$
and, again by Remark \ref{rem:Kan_extension} and Lemma \ref{lem:Omega_colimits}, we have that
$$\L^c(X)=\hat\Omega^c(C_*(X)).$$

%Moreover, Remark \ref{rem:C_colimit} we know that, as a differential graded vector space $C^*(X)$ agrees with $N^*(X)$, so in general 

We now list a series of results that follow directly from these constructions. We generalize some of the results that appear in \cite[\S7]{BFMT20}.

\begin{proposition}\label{prop: yonneda and delta}
For each $n\geq0$, $\L(\Delta^n)=\L^n$ and $\L^c(\Delta^n)=\L^{c,n}$.
\end{proposition}
\begin{proof}
This is a consequence of the Yoneda lemma, and it holds for any cosimplicial object $K$.
\end{proof}

Recall from Remark \ref{rem:C_colimit} that, as a differential graded vector space, $C_*(X)$ agrees with $N_*(X)$. Therefore $\L^c(X)$ is generated by $N_*(X)$ and the curvature, as a quasi-free object in $\cat{Lie}^c$. Moreover, we have the following theorem characterizing the curved models $\L^c(X)$.  It is the curved version of \cite[Proposition 7.8]{BFMT20}.

 \begin{theorem}\label{the:curved model}
 Given a simplicial set $X$, its curved model is of the form
 $$
 \L^c(X)=(\hL({N}_*(X) \oplus\langle x_\emptyset\rangle  ), \delta, \theta=-x_\emptyset),
$$
 i.e.  it is a {quasi-free object in $\Liec$} generated by its non-degenerate simplices along with an extra generator $x_\emptyset$, which is (up to sign) the curvature. Furthermore, the predifferential $\delta$ satisfies:

 \begin{itemize}
\item The 0-simplices of $X$ are  Maurer--Cartan elements.
\item The linear part of the differential $\delta_1$ agrees with the differential on $\widetilde{N}_*(X)$.

\item If $\iota\colon Y\to X$ is the inclusion of a simplicial subset, then $\L^c(\iota)=\hL(N_*(\iota)\oplus \id_{\langle x_\emptyset\rangle})$. That is, on generators, $\L^c(\iota)$ acts as the inclusion of the non-degenerate simplices and as the identity on $x_\emptyset$.
\end{itemize}

 \end{theorem}

\begin{proof}
By Remark \ref{rem:Kan_extension} and Lemma \ref{lem:Omega_colimits},
$\L^c(X)=\hat\Omega^c(C_*(X))$. By Remark \ref{rem:C_colimit}, the
underlying complex of $C_*(X)$ is $N_*(X)$, with $\varepsilon(x)=1$ on
vertices and $\varepsilon=0$ on higher simplices. Hence
$\L^c(X)=(\hL(N_*(X)\oplus\langle\theta\rangle),d-d_\Omega-d_\theta,\theta)$,
and we put $x_\emptyset=-\theta$. We check the three properties.
\begin{itemize}
\item A vertex $x\in X_0$ is the image of $a_0$ under
  $\L^c(x\colon\Delta^0\to X)$, so it is a Maurer--Cartan element by
  Corollary \ref{the:Cha2}.
\item The derivation $d_\Omega$ has no linear part, since $\pi$ vanishes in
  arity $1$. Hence $\delta_1x=dx-\varepsilon(x)\theta=dx+\varepsilon(x)x_\emptyset$,
  which is the differential of $\widetilde N_*(X)$.
\item For a simplicial subset $\iota\colon Y\subset X$, the map $C_*(\iota)$ is
  the inclusion $N_*(Y)\subset N_*(X)$, and
  $\hat\Omega^c(C_*(\iota))=\hL(N_*(\iota)\oplus\id_{\langle\theta\rangle})$.
\end{itemize}
\end{proof}

 \begin{example} The model of the empty set is given by
$$\L^c(\emptyset)= (\hL(x_\emptyset)=\langle x_\emptyset\rangle, \delta=0, \theta=-x_\emptyset).$$
The model of a point is given by
$$\L^c(\ast)=(\hL(x_0,x_\emptyset), \delta x_0=x_\emptyset-\frac{1}{2}[x_0,x_0], \theta=-x_\emptyset).$$
\end{example}

\subsection{Compatibility of the functors}

In this subsection, we explore how the pairs of functors $\L \dashv \R$ and $\L^c\dashv \R^c$ are related. First, we recall from \cite[Proposition 7.14]{BFMT20} that there is a bijection between the Maurer--Cartan elements of an object $L\in\Lie$ and the vertices of its realization

\begin{equation}\label{eq:pi0}
\R(L)_0\cong \MC(L),\;\;\; \text{ and }\;\;\; \pi_0\R(L)\cong \tMC(L).
\end{equation}

In particular, since 0 is always a Maurer--Cartan element for any $L\in \Lie$, we  have a distinguished point in the realization of $L$. 
This indicates that $\Lie$ is suited to describe pointed spaces rather than (unpointed) spaces. More precisely, we have the following proposition.

\begin{proposition}\label{pro:The pair of adjoint functors}
The pair of adjoint functors, model and realization, factors through the category of pointed simplicial sets $\sSet^*$. More precisely, there is a diagram
$$
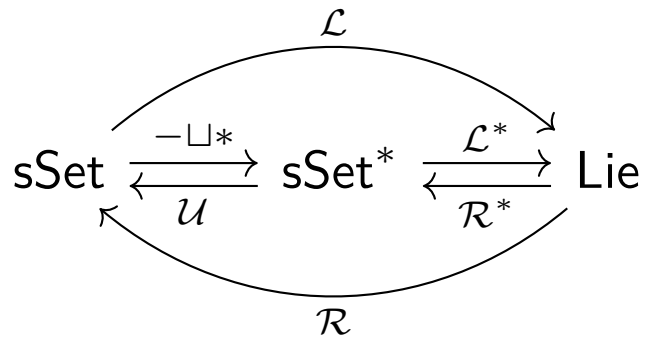
\begin{tikzcd}
 \sset
  \arrow[shift left=0.5ex]{r}{-\sqcup \ast}  
\arrow[bend left=40]{rr}{\L}
 &
  \sset^* 
   \arrow[shift left=0.5ex]{r}{\L^\ast} \arrow[shift left=0.5ex]{l}{\CMcal{U}}
  & 
  \Lie
   \arrow[shift left=0.5ex]{l}{\R^*}
  \arrow[bend left=40]{ll}{\R}
\end{tikzcd}$$
where all the pairs of functors are adjoint and both upper and lower triangles are commutative.
\end{proposition}
Here $\CMcal{U}$ is the forgetful functor, $-\sqcup\ast$  adds an extra point to a space and makes it the basepoint, $\R^*(L)$ is $\R(L)$ pointed at the vertex 0 (see (\ref{eq:pi0})) and, finally,
$$\L^*(X,x_0)=\frac{\L(X)}{(x_0)},$$
where $(x_0)$ is the closed ideal generated by the Maurer--Cartan element corresponding to the basepoint $x_0$ when $\L(X)$ is expressed as $\hL(N_*(X))$. In particular, as complete graded Lie algebras, $\L^*(X,x_0)=\hL(\bar{N}_*(X,x_0))$.

\begin{proof}
	Checking that all of them are actually functors is straightforward: for $\L^*$, note that the bijection (\ref{eq:pi0}) is natural, so a map $f\colon X\to Y$ sending $x_0\mapsto y_0$ gives rise to a map $\L(f)\colon\L(X)\to \L(Y)$ sending $x_0 \mapsto y_0$, where these are the Maurer--Cartan elements corresponding to the basepoints.

It is easy to check that $-\sqcup \ast$ is left adjoint to $\CMcal{U}$. If $(X,x_0)$ is a pointed simplicial set and $L\in \Lie$, then, since $\L$ and $\R$ are adjoint, there is a natural bijection
$$\hom_{\sSet}(X,\R(L))\cong \hom_{\Lie}(\L(X),L).$$
A map $f\colon X\to \R(L)$ is pointed if $f(x_0)=0$, which is equivalent to saying that the corresponding morphism $\varphi\colon\L(X)\to L$ sends $x_0\mapsto 0$. Then, we have

\begin{align*}
&\hom_{\sset^*}(X,\R^*(L)) 
= \{ f\in \hom_{\sset}(X,\R(L))\mid f(x_0)=0 \} \\
&\cong \{\varphi\in \hom_{\Lie}(\L(X),L)\mid \varphi(x_0)=0\}
= \hom_{\Lie}\big(\L(X)/(x_0),\, L\big) 
= \hom_{\Lie}(\L^*(X),L).
\end{align*}
This bijection is natural in both variables. 

Finally, we check the commutativity of the diagram. By uniqueness of adjoint functors, we only have to check one of them and, clearly,
$$\CMcal{U}(\R^*(L))=\CMcal{U}(\R(L),0)=\R(L).$$
\end{proof}

We extend this diagram in the following theorem.

\begin{theorem}\label{the:diagram}
In the diagram
$$
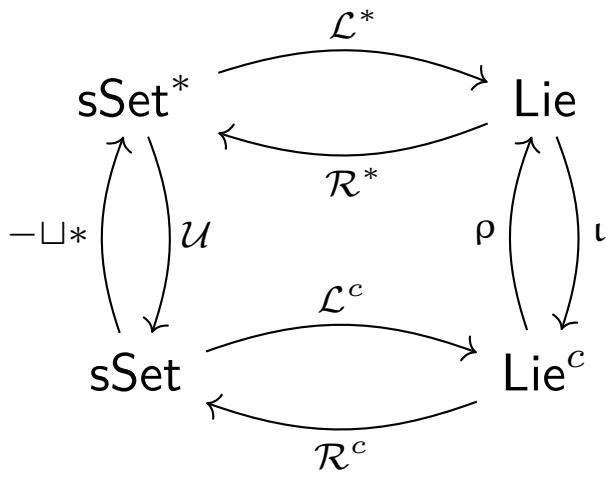
\begin{tikzcd}
\sset^* 
\arrow[bend left=20]{rr}{\L^*}
\arrow[bend left=20]{dd}{\CMcal{U}}
&&
\Lie  
\arrow[bend left=20]{ll}{\R^*}
\arrow[bend left=20]{dd}{\upiota}
\\ \\
\sset
\arrow[bend left=20]{uu}{-\sqcup \ast}
\arrow[bend left=20]{rr}{\L^c}
&&
\Lie^c
\arrow[bend left=20]{ll}{\R^c}
\arrow[bend left=20]{uu}{\uprho}
\end{tikzcd}
$$
each pair of arrows is an adjunction (the arrows in left and upper positions are the left adjoints), and the squares formed by the right adjoints and by the left adjoints commute, i.e.,
$$
\begin{tikzcd}
\sset^* 
\arrow{d}{\CMcal{U}}
&
\Lie  
\arrow{l}{\R^*}
\arrow{d}{\upiota}
\\ 
\sset
&
\Lie^c
\arrow{l}{\R^c}
\end{tikzcd} 
\;\;\;
\text{ and }
\;\;\;
\begin{tikzcd}
\sset^* 
\arrow{r}{\L^*}
&
\Lie  
\\ 
\sset
\arrow{u}{-\sqcup \ast}
\arrow{r}{\L^c}
&
\Lie^c
\arrow{u}{\uprho}
\end{tikzcd}
$$
are commutative.

\end{theorem}
 
 \begin{proof}
We have already seen that the four pairs of functors are adjoint. By the uniqueness of adjoints, it suffices to check the commutativity of one of the two squares.

Since $\uprho(\L^{c,\bullet})=\L^\bullet$, we conclude (see Remark \ref{rem:Kan_extension}) that $\uprho\circ\L^c=\L$, which, in turn, is equal to $\L^*\circ(-\sqcup \ast)$ by Proposition \ref{pro:The pair of adjoint functors}.

 \end{proof}
 
 We now study the commutativity of other parts of the diagram above.
 
 Given a pointed simplicial set $(X,x_0)$, taking the quotient by the closed ideal generated by $x_0$ and $x_\emptyset$ induces the following natural morphism in $\Lie^c$:
$$\eta_{X,x_0}\colon\L^c(X)\to \frac{\L^c(X)}{(x_\emptyset)}=\L(X)\to \frac{\L^c(X)}{(x_\emptyset,x_0)}=\frac{\L(X)}{(x_0)}=\L^*(X,x_0)$$

\begin{theorem}\label{the:weak equivalence}
The morphism $\eta_{X,x_0}$ is a filtered quasi-isomorphism with respect to the usual word-length filtrations. In particular, by Theorem \ref{the:Goldman-Millson}, 
 $\eta_{X,x_0}$ is a weak equivalence in $\Lie^c$. In other words, in the diagram of Theorem \ref{the:diagram}, the following square commutes up to weak equivalence:
$$\begin{tikzcd}
\sset^* 
\arrow{d}{\CMcal{U}}
\arrow{r}{\L^\ast}
&
\Lie  
\arrow{d}{\upiota}
\\ 
\sset 
\arrow[Rightarrow, shorten >=5pt,shorten <=5pt]{ur}{\eta}
\arrow{r}{\L^c}
&
\Lie^c
\end{tikzcd} 
$$

\end{theorem}
\begin{proof}
By Theorem \ref{the:curved model} we know that
$$\L^c(X)=(\hL(\tilde{N}_*(X)),d),\;\;\; \text{ and } \L^*(X)=(\hL(\bar N_*(X,x_0)),d),$$
 where $\tilde{N}_*(X)=N_*(X)\oplus \langle x_\emptyset\rangle$ and $\bar{N}_*(X,x_0)=N_*(X)/(x_0)$, and the linear parts of the predifferentials agree with the ones on $\tilde{N}_*(X)$ and $\bar{N}_*(X,x_0)$ respectively. The linear part of the map $\eta_{X,x_0}$, 
 $$(\eta_{X,x_0})_1\colon \tilde{N}_*(X)\to \bar{N}_*(X,x_0)$$
sends $x_0$ and $x_\emptyset$ to 0 and acts as the identity on the remaining generators. We have that the induced map
$$ H_*(\tilde N_*(X))\cong \tilde H_*(X)\xrightarrow{\cong} \bar{H}_*(X,x_0)\cong H_*(\bar N_*(X,x_0))$$
is an isomorphism on the homology level, and Corollary \ref{cor:filtered quasi-isomorphism} gives the result.

\end{proof}
\begin{remark}
In general, $\eta_{X,x_0}$ is not an isomorphism. For instance, for $X=\ast$ a point, $\L^*(\ast)=0$ and $\L^c(\ast)=\L^{c,0}=\hL(x_\emptyset,x_0)$.
\end{remark}
\begin{remark}
There is still another diagonal in the diagram of Theorem \ref{the:diagram} whose commutativity we can investigate: the one starting at $\Lie^c$. Unfortunately, we do not even have homotopy commutativity in this case. Take, for instance, $L$ with zero curvature in $\Lie^c$. Then $\uprho(L)=L$ and $\R^c(L)=\R(L)$; one of the paths gives $\R(L)$ and the other one gives $\R(L)\sqcup \ast$.
\end{remark}

\subsection{Homotopical and homological behavior}

The pair of functors $\L$ and $\R$ has important homotopical and homological properties (see \cite[\S7]{BFMT20} for a detailed compendium). The goal of this subsection is to extend these properties to the curved setting. A key tool is the following proposition, which ensures that twisting an object in $\Lie^c$ does not change its realization.

\begin{proposition}\label{pro:twisting}
Given $L\in \Liec$ and $\alpha\in L_{0}$, the realizations of $L$ and $L^{\alpha}$ are isomorphic. More concretely, there exists a natural isomorphism of simplicial sets
$$\R^c(L)\cong \R^c(L^\alpha).$$
\end{proposition}
 \begin{proof}

 Denote by $L=(L,d,\theta)$ the original algebra, then
 $L^\alpha=(L, d_\alpha=d+\ad_\alpha,\theta_\alpha=\theta+d\alpha+\frac{1}{2}[\alpha,\alpha])$
 is the twisted one.

 A simplex $\varphi\in \R^c(L)_n$ is a morphism in $\Lie^c$:
 $$\varphi\colon\L^{c,n}\to L.$$
 Denote the image of the generators $a_I\in\tilde\triangle^n$ by $\varphi(a_I)=\beta_I$
for $I\subset [n]$. Since $\varphi$ is a morphism, the image of $-a_\emptyset$ has to be the curvature of $L$, $\beta_\emptyset =-\theta$, and $\beta_i$ is a Maurer--Cartan element for $i=0,\dots, n$.

%Recall from Remark \ref{rem:inductive} (or \cite[\S6.2]{BFMT20} for a complete reference about this topic), that there exists a inductive model of the simplices, meaning a cosimplicial object $\bar\L^\bullet=\{(\hL(\triangle^\bullet),\delta)\}$ satisfying (\ref{eq:extra condition}), this is, such that, for each $k\geq 2$,
%$$\delta a_{i_0,\dots,i_k}=-[a_{i_0},a_I]+\omega$$
%with $\omega$ a word involving no vertex in its expression.

%Performing the 

Then we define 
$$\varphi_\alpha\colon\L^{c,n}\to L^\alpha$$
by
$$\varphi_\alpha(a_\emptyset)=-\theta_\alpha, \;\;\; \varphi_\alpha(a_i)=\beta_i-\alpha,\;\;\; \text{ and } \;\;\; \varphi_\alpha(a_I)=\beta_I,$$
for $i=0,\dots,n$ and $I\subset [n]$ with $\#I\geq 2$. We need to prove that $\varphi_\alpha$ is a morphism. It sends the curvature to the curvature, and by definition it is extended on Lie brackets as a Lie morphism, so we only need to check that it commutes with the differential.

For $a_\emptyset$ it is clear. For $a_i$ with $i=0,\dots, n$, it is equivalent to check that each $\beta_i-\alpha$ is a Maurer--Cartan element in $L^\alpha$, which can be directly checked.

For $a_I$ with $\# I\geq 2$, note that on $\triangle^n$ we can think of $\varphi_\alpha$ as $\varphi-\alpha\varepsilon$ using the counit of $\triangle^n$. We study how $\varphi(\delta(a_I))$ and $\varphi_\alpha(\delta(a_I))$ differ. Since $\delta=d_C-d_\Omega-d_\theta$, applied to $a_I$, the third term does not appear and, for the first one, only terms of positive degree appear (or, if $\# I=2$, the difference of two vertices), so $\varphi$ and $\varphi_\alpha$ agree on them. We only have to consider the term $d_\Omega$. In this case we can write $\varphi_\alpha\circ d_\Omega$ as the composition
$$C\xrightarrow{(\pi\tensor \id)\circ\Delta}\prod_{k\geq 1} \ope{Lie}(k)\tensor C^{\tensor k}\xrightarrow{\id\tensor (\varphi-\alpha\varepsilon)^{\tensor k}}\prod_{k\geq 1}\ope{Lie}(k)\tensor L^{\tensor k}\xrightarrow{\gamma_L\circ\mathcal{N}^{-1}} L,$$
where $C=C_*(\Delta^n)$. If we decompose $(\varphi-\alpha\varepsilon)^{\tensor k}$, the term $\varphi^{\tensor k}$ gives $\varphi\circ d_\Omega$. Every other term contains at least one factor $\alpha\varepsilon$, and thus vanishes by the counit axioms, except for $k=2$, where the terms with exactly one factor $\alpha\varepsilon$ give back the initial value. Therefore, the maps above applied to $a_I$ give
$$\varphi(d_\Omega(a_I))-[\alpha,\varphi(a_I)]$$

We conclude that the difference $\varphi_\alpha(\delta a_I)-\varphi(\delta a_I)$ is 
$$[\alpha,\varphi(a_I)]=\ad_{\alpha}(\varphi(a_I))$$
which is precisely the difference between $d_\alpha$ and $d$. Therefore, $\varphi_\alpha$ commutes with the predifferentials, since $\varphi$ does.
 
We have proved that $\varphi_\alpha\colon\L^{c,n}\to L^\alpha$ is a morphism in $\Liec$. Therefore, we have constructed a map
 $$(-)_\alpha\colon \R^c(L)_n=\hom_{\Liec}(\L^{c,n},L)\to \R^c(L^\alpha)_n=\hom_{\Liec}(\L^{c,n}, L^\alpha).$$
 
 It is immediate to check that $(-)_{-\alpha}$ is its inverse, so this defines a bijection between the sets of simplices of $\R^c(L)$ and $\R^c(L^\alpha)$. The compatibility with the faces and degeneracies is straightforward.
 
 Moreover, this isomorphism is natural: if $f\colon L\to L'$ is a morphism in $\Lie^c$ then, using the notation above, $(f\circ \varphi)_{f(\alpha)}=f\circ \varphi_\alpha$, which implies that 
 $$\begin{tikzcd}
 \R^c(L)\arrow{r}{\cong} \arrow{d}{f\circ-} & \R^c(L^\alpha) \arrow{d}{f\circ -}\\
 \R^c(L') \arrow{r}{\cong} & \R^c((L')^{f(\alpha)})
 \end{tikzcd}$$
 is commutative.
 \end{proof}

We now study how we can recover the homotopy groups of a realization $\R^c(L)$ by studying the algebra $L\in \Lie^c$. We saw in (\ref{eq:pi0}) how to obtain the set of vertices and the set of connected components. This result can be extended to the curved case.

\begin{proposition}\label{pro:pi0}
 Given $L\in \Liec$ there are natural bijections of sets
$$\R^c(L)_0\cong \MC(L),\;\;\; \text{ and } \;\;\; \pi_0\R^c(L)\cong \tMC(L).$$
\end{proposition}
\begin{proof}
Recall that $\L^{c,0}=(\hL(a_0,a_\emptyset),\delta,\theta=-a_\emptyset)$, where $a_0$ is a Maurer--Cartan element. A morphism $\L^{c,0}\to L$ is automatically determined by the image of $a_0$ since $-a_\emptyset$ has to be sent to the curvature of $L$, and $a_0$ has to be sent to a Maurer--Cartan element in $L$. We conclude that
$$\R^c(L)_0=\hom_{\Liec}(\L^{c,0},L)\xrightarrow{\cong} \MC(L),\;\;\; f\mapsto f(a_0)$$
is a bijection.

If $\MC(L)\neq \emptyset$, take $\alpha\in \MC(L)$; we have isomorphisms of simplicial sets
$$\R^c(L)\cong \R^c(L^\alpha)= \R^c(\iota(L^\alpha))=\R(L^\alpha)$$
where we have used Proposition \ref{pro:twisting}, Theorem \ref{the:diagram} and that $L^\alpha$ has zero curvature. In the uncurved case we know (\ref{eq:pi0}) that
$$\pi_0\R(L^\alpha)\cong \widetilde{\MC}(L^\alpha)$$
and finally, since the set $\widetilde{\MC}$ is preserved by twisting, we get the result. If $\MC(L)=\emptyset$ then it is trivially true. The naturality of these bijections follows from the naturality of the twisting process.

\end{proof}

We briefly recall how the homotopy groups can be recovered via the realization functor, extending the formulas from the uncurved case. For any $L\in \Lie$, its realization $\R(L)$ is a Kan complex \cite[Proposition 7.13]{BFMT20}. 
As a consequence, $\R^c(L)$ is also a Kan complex for any $L\in \Lie^c$ (if $\R^c(L)=\emptyset$, this is clear; otherwise, take any Maurer--Cartan element $\alpha$ and $\R^c(L)\cong \R^c(L^\alpha)=\R(L^\alpha)$ by the previous proposition).

%We have seen that $\pi_0\R(L)$ is bijective with the classes of Maurer--Cartan elements (\ref{eq:pi0}).

Given $x\in X_0$, we denote by $X^x$ the
simplicial subset of $X$ formed by the simplices $y\in X_n$, $n\geq 0$, all of whose vertices are $x$ (this is the first Eilenberg subcomplex of $X$ based at $x$, in the notation of \cite[Definition 8.3]{May67}). If $X$ is a Kan complex, then \cite[Theorem 8.4]{May67} shows that $X^x$ is a reduced simplicial set homotopy equivalent to the path connected component of $X$ containing $x$. 

Given $L\in \Lie^c$ and $\alpha\in\MC(L)$, denote by $\R^c(L)^\alpha$ the reduced simplicial set associated to the vertex $\alpha$, via the bijection of Proposition \ref{pro:pi0}. Since $L^\alpha$ is uncurved, Proposition \ref{pro:twisting} and \cite[Theorem 7.16]{BFMT20} give an isomorphism of simplicial sets
$$\R^c(L)^\alpha\cong \R(\widetilde{L^\alpha})$$
where $\widetilde{L^\alpha}$ is the differential truncation of the twisted object $L^\alpha$ (see \S\ref{sec:MC}). Furthermore, the homotopy groups of each connected component are determined by the group isomorphisms \cite[Theorem 7.18]{BFMT20}
\begin{equation}\label{eq:pi}
\pi_n(\R^c(L),\alpha)\cong H_{n}(L^\alpha)
\end{equation}
for $n\geq 1$, where, for $n=1$, $H_1(L^\alpha)$ is endowed with the group structure induced by the Baker--Campbell--Hausdorff product.

It is a result  (proven independently by \cite[Corollary 5.3 and Remark 5.6]{Rob19} and \cite[Theorem 0.1]{BFMT17}) that, given $L\in \Lie$,  the bijection (\ref{eq:pi0}) extends to a homotopy equivalence between the whole realization and the Deligne--Getzler--Hinich $\infty$-groupoid functor
$$\MC_\bullet(L)\simeq \R(L).$$

For $L\in\Liec$, let $\MC_\bullet(L)=\MC\big(L\widehat\otimes A_\text{PL}(\Delta^\bullet)\big)$,
where $L\widehat\otimes A_\text{PL}(\Delta^n)$ is the complete curved Lie algebra
with curvature $\theta\otimes1$. For $\alpha\in\MC(L)$, the map
$z\mapsto z-\alpha\otimes1$ is an isomorphism
$\MC_\bullet(L)\cong\MC_\bullet(L^\alpha)$. Combined with
Proposition \ref{pro:twisting} and the uncurved result, it gives a
homotopy equivalence $\MC_\bullet(L)\simeq\R^c(L)$. If $\MC(L)=\emptyset$, both
sides are empty. This equivalence depends on the choice of $\alpha$; see also Corollary \ref{cor:realizations}, whose proof uses the same argument.

We finally study the units of the adjunctions (\ref{eq:LR}) and (\ref{eq:LRc}). In the rest of this subsection we fix $\kk=\Q$. It is proven in \cite[Theorem 0.1]{FFM24x} that, in the uncurved case, the unit of the adjunction is, up to homotopy, the Bousfield--Kan $\Q$-completion, just as Quillen's approach yields the rationalization of a simply connected space:
$$\R(\L(X))\simeq \Q_\infty X\sqcup \ast.$$
Note that a spurious disjoint point appears in this result. This is a consequence of $0\in L$ always being a Maurer--Cartan element. In the curved case, we have an analogous result, without this spurious extra point.

 \begin{theorem}\label{the:Bousfield-Kan}  
 The composition $\R^c \L^c$ is naturally homotopy equivalent to the Bousfield--Kan $\Q$-completion, that is, for every simplicial set $X$,
 $$\R^c(\L^c(X))\simeq \Q_\infty X$$
 \end{theorem}

 Here we use the convention that the Bousfield--Kan completion of a non-connected simplicial set is the disjoint union of the Bousfield--Kan completions of its connected components.
 
 \begin{proof}
  If $X=\emptyset$, then $\R^c(\L^c(\emptyset))=\emptyset$ since $\L^c(\emptyset)=\hL(\theta)$ has no Maurer--Cartan element, and the result trivially holds.
 
 Take $X_+=X\sqcup \ast$, pointed at the vertex $x_0\in \ast$. By Proposition 
 By Proposition \ref{pro:The pair of adjoint functors}, $\L^*(X_+,w)=\L(X)$. Hence Theorem \ref{the:weak equivalence} gives a weak equivalence in $\Lie^c$
$$\eta_{X_+,x_0}\colon \L^c(X_+)\xrightarrow{\simeq} \L^*(X_+,x_0)=\L(X),$$
which is natural in $X$ and sends the Maurer--Cartan element $x_0$ to $0$.
 
 Applying the functor $\R^c$, which sends weak equivalences to weak equivalences by Proposition \ref{pro:pi0} and (\ref{eq:pi}), we obtain a weak equivalence in $\sset$
$$\R^c(\L^c(X_+))\xrightarrow{\simeq} \R^c(\L(X))= \R(\L(X))\simeq \Q_\infty X\sqcup\ast,$$
where we have used Theorem \ref{the:diagram} and \cite[Theorem 0.1]{FFM24x}, in the form quoted above.

 Here the extra point is the component of the Maurer--Cartan element $0$, which is the image of $x_0$. Therefore, the union of the components of $\R^c(\L^c(X_+))$ which do not contain $x_0$ is weakly equivalent to $\Q_\infty X$. This union is weakly equivalent to $\R^c(\L^c(X))$, through the map induced by the inclusion $X\subset X_+$. All the maps involved are natural in $X$, and no basepoint has to be chosen, so we obtain a natural weak equivalence $\R^c(\L^c(X))\simeq \Q_\infty X$.

 \end{proof}

 \subsection{A model category structure on $\Lie^c$}\label{sec:model category}

In this subsection we transfer the Kan--Quillen model structure on simplicial sets to the category $\Lie^c$ via the pair of adjoint functors (\ref{eq:LRc}). In order to achieve this goal we need to check that the technical conditions of \cite[Theorem 11.3.2]{Hir03} are satisfied and to identify the morphisms that $\R^c$ sends to fibrations and to weak equivalences.

The category of simplicial sets admits a model category structure, the so-called
\emph{standard} or \emph{Kan--Quillen} model structure, where
fibrations are Kan fibrations and the weak equivalences are those morphisms
whose geometric realizations are weak homotopy equivalences of topological
spaces. This model category is cofibrantly generated by the following sets
of cofibrations and trivial cofibrations
$$\mathcal{I}=\{ \partial \Delta^n\hookrightarrow \Delta^n\}_{n\geq 0} \;\;\;
\text{ and } \;\;\; \mathcal{J}=\{ \Lambda^n_ i \hookrightarrow \Delta^n\}_{n\geq 1, 0\leq i\leq n}
$$
where $\partial \Delta^n$ and $\Lambda^n_i$ denote the boundary and the $i$th
horn of $\Delta^n$ respectively.

Since $\Lie^c$ is complete and cocomplete (Proposition \ref{pro:complete}), by
Kan's transfer theorem \cite[Theorem 11.3.2]{Hir03} there is a cofibrantly
generated model category structure on $\Lie^c$, with generating cofibrations
$\L^c(\mathcal I)$ and generating trivial cofibrations $\L^c(\mathcal J)$, in
which a morphism $f$ is a weak equivalence (resp. a fibration) if and only
if $\R^c(f)$ is a weak equivalence (resp. a fibration), as soon as the
following two conditions hold:
\begin{enumerate}
\item both sets $\L^c(\mathcal{I})$ and $\L^c(\mathcal{J})$ permit the small object argument,
\item $\R^c$ takes relative $\L^c(\mathcal{J})$-cell complexes to weak equivalences.
\end{enumerate}
In this case, $\L^c\dashv\R^c$ is a Quillen pair.

Before proving the results of this section, we need a technical lemma that basically says that we can decompose the model of a simplex as a coproduct of the model of a horn together with another algebra. This is a basepoint-independent version of \cite[Proposition 6.4 (ii)]{BFMT20}.

\begin{lemma}\label{lem:decomposition}
For $n\geq 1$, 
consider the quasi-free object $\hL(\theta,u,v)$ in $\Lie^c$ with curvature $\theta$, $\abs{\theta}=-1$, $\abs{u}=n$, $\abs{v}=n-1$ and predifferential $d\theta=0$, $du=v$, $dv=-[\theta,u]$.

This is a well-defined object in $\Lie^c$ and moreover, there is an isomorphism of the form
$$\phi\colon \L^c(\Lambda^n_i) 
\;
\widehat\sqcup^c \;
\hL(\theta,u,v) \; \cong \; \L^c(\Delta^n)$$
for each $0\leq i\leq n$,
given by the inclusion on the first term and
$$\theta\mapsto -a_\emptyset, \;\;\; u\mapsto a_{0,\dots,n}, \;\;\; v\mapsto \delta a_{0,\dots,n}$$
on the second one.
\end{lemma}
\begin{proof}
A straightforward verification shows that $\hL(\theta,u,v)$ is well defined. 
We rewrite the (curved complete) coproduct
$$\L^c(\Lambda^n_i) 
\;
\widehat\sqcup^c \;
\hL(\theta,u,v)$$
as 
$(\hL(a_I, u,v),d)$, where $I$ runs over all the subsets of $\{0,\dots,n\}$ except $\{0,\dots, \widehat{i},\dots, n\}$ and $\{0,\dots,n\}$ and where we identify $\theta$ and $-a_\emptyset$. The differential here is just the coproduct of the two differentials.

 With this notation,  the morphism $\phi$ is given by $\phi(a_I)=a_I$, $\phi(u)=a_{0,\dots,n}$ and $\phi(v)=\delta a_{0,\dots,n}$.
Since we know the linear part of the predifferential $\delta$, the linear part $\phi_1$ of $\phi$ satisfies
$$\phi_1(v)=\delta_1 a_{0,\dots,n}=\sum_{j=0}^n (-1)^j a_{0,\dots,\widehat{j},\dots,n}$$
and a direct inspection shows that
$$\phi_1\colon \langle a_I, u,v\rangle \to \widetilde\triangle^n$$
is an isomorphism of chain complexes and therefore $\phi$ itself is an isomorphism in $\Lie^c$ (see \cite[Proposition 3.12]{BFMT20} which is easily adaptable to the curved setting).
\end{proof}

Now we give an explicit description of those maps which are sent by $\R^c$ to weak equivalences or to fibrations.

\begin{proposition}\label{pro:fibrations}
Given a morphism $f\colon L\to M$ in $\Lie^c$:
\begin{itemize}
\item $f$ is a weak equivalence (see Definition \ref{def:weak}) if and only if $\R^c(f)$ is a weak equivalence in $\sset$.

\item  $\R^c(f)$ is a fibration if and only if at least one of the following two conditions holds:
\begin{enumerate}
\item $\MC(L)=\emptyset$
\item $f$ is surjective in positive degrees.
\end{enumerate}
\end{itemize}
\end{proposition}
\begin{proof}
The first point is an immediate consequence of Proposition \ref{pro:pi0} along with (\ref{eq:pi}): there is a commutative square of the form
$$\begin{tikzcd}
\tMC(L) 
\arrow{rr}{\tMC(f)} \arrow{d}{\cong}  
&&
\tMC(M)
\arrow{d}{\cong}
\\
\pi_0\R^c(L)
\arrow{rr}{\pi_0\R^c(f)}
&&
\pi_0\R^c(M)
\end{tikzcd}$$
so $\tMC(f)$ is a bijection if and only if $\pi_0\R^c(f)$ is. Similarly, at each connected component $\R^c(f)$ induces an isomorphism of homotopy groups if and only if $f\colon L^\alpha\to M^{f(\alpha)}$ induces isomorphisms in homology in positive degrees, by (\ref{eq:pi}). This proves the first statement.

For the second one, suppose first that $\MC(L)=\emptyset$, then $\R^c(f)\colon\emptyset\to \R^c(M)$ is obviously a Kan fibration. Now suppose that $f$ is surjective in positive degrees and consider a commutative diagram of the form
$$
\begin{tikzcd}
\L^c(\Lambda^n_i)
\arrow{d}\arrow{r}
&
L
\arrow{d}{f}
\\
\L^c(\Delta^n)
\arrow{r}
&
M,
\end{tikzcd}
$$
where $n\geq 1$ and $0\leq i\leq n$. Then Lemma \ref{lem:decomposition}
$$
\L^c(\Delta^n)\cong
\L^c(\Lambda^n_i) 
\;
\widehat\sqcup^c \;
\hL(\theta,u,v)
$$
 implies that  a map from $\L^c(\Delta^n)$ is completely determined by the image of $\L^c(\Lambda^n_i)$ along with the image of $u$. Since $\abs{u}\geq 1$ we can find an element $x\in L$ such that $f(x)$ agrees with the image of $u$ via the bottom map. Then define
 $$\L^c(\Delta^n)\cong \L^c(\Lambda^n_i) 
\;
\widehat\sqcup^c \;
\hL(\theta,u,v) \to L$$
as the top map on the first term and $u\mapsto x$, $v\mapsto dx$, and $\theta\mapsto\theta_L$ (as it must). This map fits in the square above. By adjointness, this means that $\R^c(f)$ has the right lifting property with respect to the inclusion of horns, so it is a Kan fibration.

Conversely, suppose that $\R^c(f)$ is a Kan fibration and let
$\alpha\in\MC(L)$. Let $y\in M_n$ with $n\geq1$. Let
$\varphi\colon\L^c(\Lambda^n_0)\to L$ be the composite of
$\L^c(\Lambda^n_0\to\Delta^0)$ with the morphism $\L^{c,0}\to L$,
$a_0\mapsto\alpha$. Explicitly, $\varphi$ sends $a_\emptyset\mapsto-\theta$,
$a_i\mapsto\alpha$, and $a_I\mapsto0$ for $\#I\geq2$. Using
Lemma \ref{lem:decomposition}, define
$$\L^c(\Lambda^n_0)\;\widehat\sqcup^c\;\hL(\theta,u,v)\longrightarrow M$$
by $f\circ\varphi$ on the first factor and $u\mapsto y$, $v\mapsto dy$ (and
$\theta\mapsto\theta_M$). This is a morphism, since $d(dy)=-[\theta_M,y]$,
and the square commutes. Since $\R^c(f)$ is a Kan fibration, there is a
lift. It sends $u$ to some $x\in L$, and by commutativity $f(x)=y$.

\end{proof}

\begin{proposition}\label{pro:The conditions of}
The conditions (1) and (2) above hold for the pair $\L^c  \dashv
\R^c$. In particular, the standard model category structure on $\sSet$ induces a model category structure on $\Lie^c$.
\end{proposition}

\begin{proof}%(Of proposition \ref{pro:The conditions of}).
The category $\Lie^c$ is complete and cocomplete by Proposition \ref{pro:complete}. Therefore we have to check $(1)$ and $(2)$.

In the first case, by \cite[Definition 10.5.15]{Hir03}, it is enough to prove that the domains of $\L^c(\mathcal{I})$ and $\L^c(\mathcal{J})$, i.e., $\L^c(\partial \Delta^n)$ and $\L^c(\Lambda^n_i)$, are $\aleph_1$-small, in the sense of \cite[Definition 10.4.1]{Hir03}, relative to the relative $\L^c(\mathcal{I})$-cell complexes and $\L^c(\mathcal{J})$-cell complexes respectively. We focus on $\L^c(\partial \Delta^n)$, the other case being analogous.

Forgetting the predifferentials, Theorem \ref{the:curved model} and Lemma \ref{lem:decomposition} show that the maps of $\L^c(\mathcal{I})$ and $\L^c(\mathcal{J})$ are of the form $A\to A\;\widehat\sqcup\;\hL(W)$, where $W$ is spanned by the new generators. Hence so is any pushout $L\to L\;\widehat\sqcup\;\hL(W)$ along one of them. This map has a retraction which sends $W$ to $0$ and preserves the filtrations, so it is injective and $F^kL=L\cap F^k(L\;\widehat\sqcup\;\hL(W))$ for all $k$. By transfinite induction (at a limit ordinal, the retractions extend to the completion), the same holds for any relative cell complex, and for all the maps $L(\beta)\to L(\beta')$, $\beta<\beta'$, of a $\lambda$-sequence of relative cell complexes.

Let $\lambda\geq\aleph_1$ be a regular cardinal and consider such a $\lambda$-sequence, with colimit $L$ in $\Lie^c$. Then $L$ is the completion of the union $U=\bigcup_{\beta<\lambda}L(\beta)$, filtered by $F^kU=\bigcup_\beta F^kL(\beta)$. But $U$ is already complete: a Cauchy sequence in $U$ has countably many terms, which all lie in some $L(\beta)$, since $\lambda$ has uncountable cofinality, and it converges in $L(\beta)$, which is complete and has the induced filtration. Hence $L=U$.

By Theorem \ref{the:curved model}, $\L^c(\partial \Delta^n)$ is of the form
$$(\hL( \partial\triangle^n\oplus\langle a_\emptyset\rangle), d, \theta=-a_\emptyset),$$
so a morphism $f\colon\L^c(\partial \Delta^n)\to L$ is determined by the images of the finitely many generators. They all lie in some $L(\beta)$, which is a curved Lie subalgebra of $L$ with the induced filtration, so $f$ factors through $L(\beta)$. Since the maps $L(\beta)\to L$ are injective, this factorization is unique in the colimit. Therefore
$$\colim_{\beta<\lambda}\hom_{\Lie^c}(\L^c(\partial \Delta^n),L(\beta))\to\hom_{\Lie^c}(\L^c(\partial \Delta^n),L)$$
is a bijection, and $\L^c(\partial \Delta^n)$ is $\aleph_1$-small relative to the relative $\L^c(\mathcal{I})$-cell complexes.

To prove $(2)$, we need to check that the image of a relative $\L^c(\mathcal{J})$-cell complex under $\R^c$ is a weak equivalence. Fix $n\geq 1$ and $0\leq i\leq n$. The arrows in $\L^c(\mathcal{J})$ can be rewritten using Lemma \ref{lem:decomposition} as inclusions of the form
$$\L^c(\Lambda^n_i)\hookrightarrow \L^c(\Lambda^n_i) \;\widehat\sqcup^c \; \hL(\theta,u,v)\cong \L^c(\Delta^n)=\L^{c,n}.$$

This implies that the pushouts involving $\L^c(\Lambda^n_i)\to \L^c(\Delta^n)$ are of the form
$$
\begin{tikzcd}
\L^c(\Lambda^n_i) \arrow{r} 
\arrow{d}
&
{\L^c(\Lambda^n_i) \;\widehat\sqcup^c \; \hL(\theta,u,v)}
\arrow{d}
\\
L 
\arrow{r}
&
{L \;\widehat\sqcup^c\; \hL(\theta,u,v)}
\end{tikzcd}
$$
for a given $L\in \Lie^c$. Reiterating this pushout construction, we see that any relative $\L^c(\mathcal{J})$-cell complex is an inclusion of the form
$$\varphi\colon L\hookrightarrow L \; \widehat\sqcup^c\; \hL( \langle \theta\rangle\oplus U\oplus V)=L'$$
where $U$ and $sV$ are isomorphic vector spaces with $d\colon U\to V$ an isomorphism. Consider on $L'$ the filtration of the coproduct, in which $U$ and $V$ have filtration degree 1 (so that $[\theta,u]$ has filtration degree 2). Then $\grr_{L'}=\grr_L\sqcup\mathbb{L}(U\oplus V)$, with $\bar d u=v$ and $\bar dv=0$, and $\grr_\varphi$ is the inclusion of $\grr_L$. Since $U\oplus V$ is acyclic, this inclusion is a quasi-isomorphism (the ideal generated by $U\oplus V$ is a free Lie algebra on an acyclic complex, see Lemma \ref{lem:tech1}), so $\varphi$ is a filtered quasi-isomorphism. Apply Theorem \ref{the:Goldman-Millson} to deduce that $\varphi$ is a weak equivalence in $\Lie^c$. Finally, by Proposition \ref{pro:fibrations} this implies that $\R^c(\varphi)$ is a weak equivalence in $\sset$.

\end{proof}

This last proposition proves that there is a model category structure on $\Lie^c$ which is specified by Proposition \ref{pro:fibrations}.

\begin{theorem}\label{the:model_category}
 There is a cofibrantly generated model category structure on $\Lie^c$. A morphism $f\colon L\to M$ is
\begin{itemize}
\item a weak equivalence if 
$$\tMC(f)\colon\tMC(L)\to \tMC(M)$$
is a bijection of sets and for each representative $\alpha\in \MC(L)$, the morphism
$$f\colon L^\alpha\to M^{f(\alpha)}$$
 is a quasi-isomorphism in positive degrees.
 
 \item a fibration if $\MC(L)=\emptyset$ or if $f$ is surjective in positive degrees.
 
 \item a cofibration if it has the left lifting property with respect to trivial fibrations. 
\end{itemize}

The model category structure is cofibrantly generated by the sets of cofibrations and trivial cofibrations
$$\{ \L^c(\partial\Delta^n)\hookrightarrow \L^c(\Delta^n)\}_{0\leq n},\;\;\; \text{ and } 
\{ \L^c(\Lambda^n_i)\hookrightarrow \L^c(\Delta^n)\}_{1\leq n, 0\leq i\leq n}.
$$

Moreover, the adjoint functors $\L^c\dashv \R^c$ form a Quillen pair.

\end{theorem} 

We finish this section with a lemma on how to model homotopy fibers using curved Lie models.
For the uncurved case, under some additional hypotheses, see \cite[Lemma 1.18]{MelSaf18}.

\begin{lemma}\label{lem:curved-kernel}
	Let $\varphi\colon L\rt M$ be a morphism in $\Liec$ which is surjective in degrees $\geq0$. Given $\beta \in\MC(M)$, choose $\alpha\in L_0$ such that $\varphi(\alpha)=\beta$. With the inherited bracket and filtration, the curved Lie algebra
	\[
	\F_\alpha=
	\left(\ker \varphi,\,
	\left.(d+[\alpha,-])\right|_{\ker \varphi},\,
	\theta_\alpha=\theta+d\alpha+\tfrac12[\alpha,\alpha]\right)
	\]
	satisfies
	\[
	\R^c(\F_\alpha)\simeq
	\operatorname{hofib}_{\beta}
	\left(\R^c(L)\xrightarrow{\R^c(\varphi)}\R^c(M)\right).
	\]
\end{lemma}

Notice that since $\alpha$ is not assumed to be a Maurer--Cartan element, the model for the homotopy fiber can acquire curvature, even when the source and target models are uncurved.

\begin{proof}
	Twisting gives a morphism
	\[
	\varphi\colon L^\alpha\rt M^\beta.
	\]
	Since $\beta$ is Maurer--Cartan, the target is uncurved. In particular,
	\[
	\varphi\left(
	\theta+d\alpha+\tfrac12[\alpha,\alpha]\right)
	=\theta_{M}+d\beta+\tfrac12[\beta,\beta]=0.
	\]
	Thus the claimed curvature lies in $\ker \varphi$. The twisted predifferential preserves $\ker \varphi$ because $\varphi$ is a morphism between the twisted algebras. The kernel, with its inherited complete filtration, therefore gives the pullback square
	\[
	\begin{tikzcd}
	\F_\alpha
	 \arrow[r] \arrow[d] & L^\alpha \arrow[d,"\varphi"]\\
		0 \arrow[r] & M^\beta.
	\end{tikzcd}
	\]
	The functor $\R^c$ preserves this pullback, being a right adjoint, and $\R^c(0)=*$. Since $\varphi$ is surjective in positive degrees, Proposition \ref{pro:fibrations} shows that its realization is a Kan fibration. The realized square therefore computes the homotopy fiber over $0\in\MC(M^\beta)$. 
	Finally, the isomorphisms $\R^c(L)\cong\R^c(L^\alpha)$ and $\R^c(M)\cong\R^c(M^\beta)$ of Proposition \ref{pro:twisting} commute with $\R^c(\varphi)$, since $\varphi(\alpha)=\beta$, and they send the vertex $\beta$ to $0$. This proves the assertion.
\end{proof}

 \section{The model of the product}

In this section we compare the curved model of a product $X\times Y$ of two simplicial sets with the product $\L^c(X)\oplus\L^c(Y)$ in $\Lie^c$. The projections of $X\times Y$ induce a natural morphism $\psi\colon\L^c(X\times Y)\to\L^c(X)\oplus\L^c(Y)$. In the uncurved setting, the analogous result is only available for connected spaces \cite[Theorem 12.11]{BFMT20}. To prove that $\psi$ is a filtered quasi-isomorphism, we endow $\L^c(X\times Y)$ with a different complete filtration, which defines $\L^c(X,Y)$, and we use a spectral sequence argument. We first prove a pointed version (Theorem \ref{the:product pointed}), and then we deduce that, if $X$ and $Y$ are non-empty, $\psi\colon\L^c(X,Y)\to\L^c(X)\oplus\L^c(Y)$ is a filtered quasi-isomorphism (Corollary \ref{cor:product}), and hence a weak equivalence by Theorem \ref{the:Goldman-Millson}.
 
  \subsection{Models of pairs of spaces}

 Recall that the product in the category $\Lie^c$ is given by the direct sum of the Lie algebras $L$ and $L'$, that is, $L\oplus L'$ with $[x,x']=0$ for $x\in L$ and $x'\in L'$, with predifferential $d\oplus d'$ and curvature $(\theta,\theta')$.
 
 Since $\R^c$ is a right adjoint, it preserves limits, and we get
 $$
 \R^c(L\oplus L')\cong \R^c(L)\times \R^c(L').
 $$

In the other direction, in the uncurved case, we have the following result \cite[Theorem 12.11]{BFMT20}: for connected pointed simplicial sets $(X,x_0)$ and $(Y,y_0)$, there is a natural quasi-isomorphism
 $$
 \L(X\times Y)/(x_0,y_0)\xrightarrow{\simeq} \L(X)/(x_0)\oplus \L(Y)/(y_0)$$
 where we take the quotients by the ideals generated by the generators of degree 0 corresponding to the basepoints $(x_0,y_0)$, $x_0$ and $y_0$.
 
 In the curved case we can improve this result to obtain a filtered quasi-isomorphism.
Given simplicial sets $X$ and $Y$, the projections $X\times Y \to X$ and $X\times Y\to Y$ induce a morphism of differential graded vector spaces
$$\psi_1\colon \widetilde{N}_*(X\times Y)=N_*(X\times Y)\oplus \langle z_\emptyset \rangle \to \widetilde{N}_*(X)\oplus \widetilde{N}_*(Y)= N_*(X)\oplus \langle x_\emptyset \rangle \oplus N_*(Y)\oplus \langle y_\emptyset\rangle,$$
where $z_\emptyset\mapsto x_\emptyset+y_\emptyset$, 
and a morphism in $\Lie^c$
$$\psi\colon\L^c(X\times Y)=\hL(\widetilde N_*(X\times Y))\to \hL(\widetilde N_*(X))\oplus \hL(\widetilde N_*(Y))=\L^c(X)\oplus \L^c(Y).$$

Consider the subcomplex $K=\ker(\psi_1)\subset N_*(X\times Y)$ and
choose a linear complement $W$, $\widetilde{N}_*(X\times Y)=K\oplus W$.
Then $\L^c(X\times Y)=\hL(K\oplus W)$.

We consider on this algebra a filtration which differs from the usual word-length filtration: $W$ lies in filtration degree 1, $K$ lies in filtration degree 2, and the filtration degree of a bracket is the sum of the filtration degrees of its letters.

\begin{proposition} This is a well-defined filtration on $(\hL(\widetilde{N}_*(X\times Y)),d)$, which makes it complete.
\end{proposition}
 \begin{proof} Clearly the filtration is decreasing and compatible with the bracket. Given $z\in K$, since $\psi_1$ is a chain map, $d_1(z)\in K$, which lives in filtration degree 2. And $d_k(z)$ clearly lives in filtration degree 2 or larger for $k\geq 2$, therefore $d F^n\L^c(X\times Y)\subset F^n\L^c(X\times Y)$ for each $n$.

The completeness with respect to the new filtration follows from the completeness with respect to the word-length filtration, since both filtrations define the same topology: a word of length $n$ has filtration degree between $n$ and $2n$, so $F^{2n}\subset \hL^{\geq n}(\widetilde N_*(X\times Y))\subset F^n$.
 \end{proof}
 \begin{definition}
We define $\L^c(X,Y)$ as the object in $\Lie^c$ that is equal to $\L^c(X\times Y)$, except that the filtration is the one in which $K$ lies in filtration degree 2. It gives rise to a functor of the form
$$\L^c(-,-)\colon\sset\times \sset\to \Lie^c.$$
 \end{definition}
Furthermore, the identity
$$\L^c(X\times Y)\to \L^c(X,Y)$$
is a map in $\Lie^c$, since a word of length $n$ has filtration degree at least $n$ in $\L^c(X,Y)$. Note that the identity in the other direction does not respect the filtrations: $K$ lies in filtration degree 2 of $\L^c(X,Y)$, but not in $\hL^{\geq 2}(\widetilde N_*(X\times Y))$. The identity is a weak equivalence, since Maurer--Cartan sets, gauge actions and the homology of twisted objects do not depend on the filtration (both filtrations define the same topology, see the proof of the proposition above).

\begin{remark}
It is an immediate categorical exercise to check the functoriality  of $\L^c(-,-)$. Nevertheless, if we have a map $f\colon X\times Y\to X'\times Y'$, not constructed as the product of two maps, the induced map $\L^c(f)$ does not respect, in general, the new filtration defined above. As a consequence, there is in general no induced map $\L^c(X,Y)\to \L^c(X',Y')$ (while the composite of $\L^c(f)$ with the identity $\L^c(X'\times Y')\to \L^c(X',Y')$ is always a map $\L^c(X\times Y)\to \L^c(X',Y')$).

 For example, consider $X=X'=Y=Y'=\ast\sqcup \ast$. Then $X\times Y=\{ z_{00},z_{01},z_{10},z_{11}\}$ and similarly for $X'\times Y'$. Consider the map $f$ that sends $z_{00},z_{01}$ and $z_{10}$ to $z'_{00}$ and sends $z_{11}$ to $z'_{11}$. And also consider 
 $$\gamma=z_{00}-z_{01}-z_{10}+z_{11}\in \widetilde{N}_0(X\times Y)$$
 which clearly belongs to the kernel $K$. Applying $\L^c(f)$ we obtain
 $$\L^c(f)(\gamma)= -z'_{00}+z'_{11}$$
 whose image via $\psi_1$ is not zero, so its image does not belong to the second filtration stage.

\end{remark}

 \begin{remark}
 The choice of a specific complement $W$ of $K$ in $\widetilde{N}_*(X\times Y)$ does not affect the filtration of $\L^c(X, Y)$. All of them give rise to the same filtration. 
 \end{remark}
 
 \subsection{Relation between $\L^c(X,Y)$ and $\L^c(X)\oplus \L^c(Y)$}

 Our goal is to prove that $\psi\colon\L^c(X, Y)\to \L^c(X)\oplus \L^c(Y)$ is a filtered quasi-isomorphism. This is not true in general: consider the trivial case $X=Y=\emptyset$. Then
 $$\psi\colon\L^c(\emptyset)=\mathbb{L}(z_\emptyset)=\langle z_\emptyset\rangle
 \to
 \L^c(\emptyset)\oplus\L^c(\emptyset)=
  \mathbb{L}(x_\emptyset)\oplus\mathbb{L}(y_\emptyset)=\langle x_\emptyset, y_\emptyset\rangle.$$
 Since there is no differential, their homologies are themselves. Independently of the filtration, there cannot be a graded isomorphism between vector spaces of different dimensions. Therefore, we need to impose that the spaces are not empty.
 
 Before proving the curved case, we prove the following `pointed version'.
 
 \begin{theorem}\label{the:product pointed}
  Let $(X,x_0)$ and $(Y,y_0)$ be pointed simplicial sets. Then 
 $$\psi\colon\L^*(X, Y)\to \L^*(X)\oplus \L^*(Y)$$
 is a filtered quasi-isomorphism. Here we regard $\L^*$ as a quotient of $\L^c$ (see the definition of $\eta_{X,x_0}$ before Theorem \ref{the:weak equivalence}), and $\L^*(X,Y)$ carries the filtration induced by the one of $\L^c(X,Y)$.
 \end{theorem}

 \begin{remark} Note that this theorem cannot be deduced from \cite[Theorem 12.11]{BFMT20} since we are not asking our spaces to be connected.
 \end{remark}

 \begin{proof}

 We fix some notation. We write $Z=X\times Y$ and $\L^*(Z)=\L^*(X,Y)$. A $k$-simplex of $Z$ is written as $(x,y)$ with $x\in X_k$ and $y\in Y_k$. The basepoint of $Z$ is $(x_0,y_0)$. We write $\bar{N}_*(X)=N_*(X)/\langle x_0 \rangle$ and similarly for $Y$ and $Z$. Then
 $$\L^*(X)=\hL(\bar N_*(X)),\;\;\; \L^*(Y)=\hL(\bar N_*(Y)),\;\;\; \L^*(Z)=\hL(\bar N_*(Z)). $$
 
 Our goal is to prove that $\psi$ induces a quasi-isomorphism of the form
 $$\textbf{gr}_Z= \bigoplus_{n\geq 1} \frac{F^n\L^*(Z)}{F^{n+1}\L^*(Z)}
 \to
 \textbf{gr}_X\oplus \textbf{gr}_Y= \bigoplus_{n\geq 1}
 \frac{F^n\L^*(X)}{F^{n+1}\L^*(X)} \oplus \frac{F^n\L^*(Y)}{F^{n+1}\L^*(Y)}
 $$
 between the graded objects associated to the filtrations. As graded vector spaces (once we forget about the filtration degree), by (\ref{eq:grr}), we identify these objects with
 $$\grr_X=\mathbb{L}(\bar N_*(X)),\;\;\; 
 \grr_Y=\mathbb{L}(\bar N_*(Y)),\;\;\;
 \grr_Z=\mathbb{L}(\bar N_*(Z)),$$
i.e. the (non-complete) free Lie algebra on the non-degenerate simplices. Now we analyze the differentials on these objects. 
 
  On $\L^*(X)=\hL(\bar N_*(X) )$ the usual filtration is given by $F^n\L^*(X)=\hL^{\geq n}(\bar N_*(X))$.
The differential induced on the associated graded object is $d_1$, the linear part of $d$ (extended as a derivation). Therefore, as differential graded vector spaces, we have an isomorphism
$$(\grr_X,\bar d)=(\mathbb{L}(\bar N_*(X)),d_1),$$
and similarly for $Y$.

We can directly compute the homology of $\grr_X\oplus \grr_Y$, since both differentials are purely linear.
Using Lemma \ref{lem:tech1}, we have an isomorphism
$$H_*(\grr_X\oplus \grr_Y, \bar d\oplus \bar d)
=
H_*(\mathbb{L}( \bar N_*(X))\oplus \mathbb{L}(\bar N_*(Y)), d_1\oplus d_1)
\cong \mathbb{L}(\bar H_*(X)) \oplus \mathbb{L}(\bar H_*(Y)).
$$
 Here we use the notation $\bar H_*(X)=H_*(X,x_0)$.
 
 The situation on $\L^*(Z)$ is a bit more complicated. The filtration on $\L^*(Z)$ comes from the one of $\L^c(X,Y)$, which, in turn, is determined by the subspace $K$, the kernel of the projection $\psi_1$.
 
 Let $K_X$ be the kernel of the projection $\bar N_*(Z)\to \bar N_*(X)$. Since this map is surjective, a complement of $K_X$ is isomorphic to $\bar N_*(X)$. Define $W_X\subset \bar N_*(Z)$ as the vector space spanned by elements of the form $(x,s_\ast y_0)$, where $x$ is a non-degenerate $k$-simplex of $X$ and $s_\ast y_0$ is the totally degenerate $k$-simplex on the vertex $y_0\in Y_0$, for each $k\geq 0$. If $x=x_0$ we identify this element with 0. 
 By abuse of notation we write $(x,y_0)$ to denote $(x,s_*y_0)$; clearly, this is a non-degenerate simplex in $Z=X\times Y$.
 Moreover, $W_X$ is closed under the action of the differential of $\bar N_*(Z)$ and, as a chain complex, is isomorphic to $\bar N_*(X)$.
 
Analogously for $Y$, we obtain $K_Y$ and $W_Y$. We immediately check that
$$K=K_X\cap K_Y, \text{ and } \bar{N}_*(Z)= K\oplus W_X\oplus W_Y.$$

The vector space $K$ is spanned by elements of the form
$$K_k=\langle (x,y)-(x, y_0) -( x_0, y)+( x_0,  y_0)\mid x\in X_k, y\in Y_k\rangle.$$
Note that these elements could be zero or degenerate, so it is not a basis, but it is a generating system.

Recall that the filtration on $\L^*(Z)$ does not depend on a specific choice of the linear complement of $K$, so we fix the one above. Then we have
$$\grr_Z=\mathbb L(\bar N_*(X\times Y))=\mathbb L(K\oplus W_X\oplus W_Y)=\mathbb L(K) \; \sqcup \; \mathbb L(W_X\oplus W_Y)$$
 as graded Lie algebras.

 The induced differential on the associated graded object has two components $\bar{d}=\bar d_1+\bar d_2$. The linear part agrees with the linear part of the differential of $\L^*(X\times Y)$ and the second one is induced by
 $$K\xrightarrow{d_2} \mathbb{L}^2(K\oplus W_X\oplus W_Y)\twoheadrightarrow
 \mathbb{L}^2(W_X\oplus W_Y),$$
 where $d_2$ is the quadratic part of the differential on $\L^*(X\times Y)$ and the second map is given by sending $K$ to zero.
 
 In order to compare the homology of $\grr_Z$ and $\grr_X\oplus\grr_Y$, we construct new filtrations on these spaces. First, we decompose $\grr_Z$ as
$$
\grr_Z=\bigoplus_{n,m\geq0}G^{n,m},
$$
where $G^{n,m}\subset\mathbb L(K)\sqcup\mathbb L(W_X\oplus W_Y)$ is spanned by the
brackets with exactly $n$ letters in $K$ and $m$ letters in $W_X\oplus W_Y$.

Recall that $K$, $W_X$ and $W_Y$ are subcomplexes of $\bar{N}_*(Z)$; thus the two terms of the differential act on the terms $G^{n,m}$ as
 $$\bar{d}_1\colon G^{n,m}\to G^{n,m},\;\;\; \text{ and } \;\;\; \bar{d}_2\colon G^{n,m}\to G^{n-1,m+2}.$$
We define the following (increasing!) filtration on $\grr_Z$:
$$
\cdots\subset\F_{-2}\grr_Z=G^{*,\geq2}\subset\F_{-1}\grr_Z=G^{*,\geq1}
\subset\F_0\grr_Z=G^{*,\geq0}=\grr_Z,
$$
and similarly
$\F_{-p}(\grr_X\oplus\grr_Y)=\mathbb L^{\geq p}(\bar N_*(X))\oplus\mathbb L^{\geq p}(\bar N_*(Y))$. They are compatible with the differential.

Since the differential on  $\grr_X\oplus \grr_Y$ is  linear, it is clearly compatible with this filtration. Moreover, the map $\psi\colon\grr_Z\to \grr_X\oplus \grr_Y$ sends $K$ to zero, so it is compatible with the filtrations.

Both differentials preserve the weight $2n+m$, where $n$ and $m$ are the
numbers of letters in $K$ and in $W_X\oplus W_Y$ respectively. On the
target, there is no space $K$ thus the weight is the word length. So both
complexes split as direct sums of their weight components. In each
weight the filtration is finite, hence the spectral sequences below
converge, and it suffices to compare them weight by weight.
The morphism $\psi$ of filtered chain complexes induces a morphism between the respective spectral sequences, which we denote by $E_{\ast,\ast}^r$ and $ E'^r_{\ast,\ast}$ respectively for $\grr_Z$ and for $\grr_X\oplus \grr_Y$. We analyze these spectral sequences. We start with the second one, $E'$. On the 0th page we have
$$
E'^0_{p,q}=
\frac{ (\F_p \grr_X\oplus \F_p \grr_Y)_{p+q} }
{ (\F_{p-1} \grr_X \oplus \F_{p-1} \grr_Y)_{p+q}}
=
(
\mathbb L^{-p}(\bar N_*(X))\oplus
\mathbb L^{-p}(\bar N_*(Y))
)_{p+q}
$$
with the differential being linear. As we have already seen, its homology is isomorphic to
$$\mathbb L( \bar H_*(X))\oplus \mathbb L(\bar H_*(Y)).
$$

Since the differential of $\grr_X\oplus\grr_Y$ preserves the word length, the differentials $d^{(r)}$, $r\geq1$, vanish, and the spectral sequence collapses at the first page. Therefore,
$$E'^r_{\ast,\ast}=E'^1_{\ast,\ast}=\mathbb L( \bar H_*(X))\oplus \mathbb L(\bar H_*(Y)).$$

%Keeping the grading of the spectral sequence, we have
%$$E'^r_{p,q}=E'^1_{p,q}\cong ( \mathbb{L}^{-p}(\bar H_*(X)) \oplus \mathbb{L}^{-p}(\bar H_*(Y)))_{p+q},$$
%for all $r\geq 1$.

 We analyze now the first spectral sequence, which is more complicated.
On the 0th page we have
$$
E^0_{p,q}= \frac{ (\F_p \grr_Z)_{p+q}}{ (\F_{p-1} \grr_Z)_{p+q} } = G^{\ast,-p}_{p+q},
$$
with the differential $d^{(0)}$ agreeing with $\bar{d}_1$. In particular, its homology is, by Lemma \ref{lem:tech1}, isomorphic to $\mathbb{L}( \bar H_*( X\times Y))$. 
Writing $W=W_X\oplus W_Y$, we identify $E^1_{p,q}$ with the subspace of $\mathbb L(H_*(K)\oplus H_*(W))$ spanned by Lie words of homological degree $p+q$ containing exactly $-p$ letters from $H_*(W)$.

Since $\bar d_1$ preserves the filtration degree and $\bar d_2$ lowers it by
$2$, the differential $d^{(1)}$ vanishes and $E^1=E^2$.

 On the second page
 the differential $d^{(2)}$ acts as $\bar d_2$ on the homology classes. This means that if 
 $\gamma \in K$ is a cycle with respect to $\bar d_1$, then
 $$d^{(2)}\colon H_*(K)\to \mathbb L^2(H_*(W_X\oplus W_Y)),\;\;\; [\gamma]\mapsto [\bar{d}_2 (\gamma)]$$
and acts as zero on $H_*(W_X\oplus W_Y)$. It is extended as a Lie derivation on $\mathbb{L}(H_*(K))\sqcup\mathbb{L}(H_*(W_X\oplus W_Y))$.

Recall that we have isomorphisms of chain complexes
$$\bar{N}_*(X\times Y)=K\oplus W_X\oplus W_Y, \;\;\; W_X\cong \bar{N}_*(X),\;\;\; W_Y\cong \bar{N}_*(Y).$$
Using them and the K\"unneth theorem, we obtain 
\begin{equation}\label{eq:XY}
(\bar H_*(X)\otimes \bar H_*(Y)) \oplus \bar{H}_*(X) \oplus \bar{H}_*(Y)\cong H_*(K)\oplus H_*(W_X)\oplus H_*(W_Y).
\end{equation}
 Moreover, this isomorphism respects the three summands. Explicitly, writing $\times$ for the (Eilenberg--Zilber) cross product of chains, it is given by
 $$
 \begin{array}{ll}
 \bar H_*(X)\otimes \bar H_*(Y) \to H_*(K), \;\;\;& x\otimes y\mapsto (x-\varepsilon(x)x_0)\times(y-\varepsilon(y)y_0)\\
  \bar H_*(X)\to H_*(W_X),\;\;\;& x\mapsto (x, y_0) \\
 \bar H_*(Y) \to H_*(W_Y),\;\;\; & y\mapsto ( x_0, y) \\
 \end{array}
 $$
 where $x$ and $y$ also denote representatives in $N_*(X)$ and $N_*(Y)$, and $\varepsilon$ is the augmentation, $\varepsilon(a)=1$ for every vertex $a$.

 We use (\ref{eq:XY}) to rewrite the second page of the spectral sequence as 
 $$E^2_{\ast,\ast}\cong \mathbb{L}(
 (\bar H_*(X)\otimes \bar H_*(Y)) \oplus \bar{H}_*(X) \oplus \bar{H}_*(Y)
 ).
 $$
 
By Lemma \ref{lem:tech2}, $d^{(2)}=\partial$, where $\partial$ is the derivation
vanishing on $\bar H_*(X)\oplus\bar H_*(Y)$ with
 $\partial(\alpha\otimes\beta)=\pm[\alpha,\beta]$. By \cite[\S VII.1]{Tan83},
$$E^3\cong H_*\Big(\mathbb L\big(\bar H_*(X)\oplus\bar H_*(Y)\oplus(\bar H_*(X)\otimes\bar H_*(Y))\big),\partial\Big)
\cong\mathbb L(\bar H_*(X))\oplus\mathbb L(\bar H_*(Y)),$$
and this isomorphism is induced by $\psi$. Hence $\psi$ induces an
isomorphism on the third pages, and therefore on the $E^\infty$-pages. By
convergence, $\psi\colon\grr_Z\to\grr_X\oplus\grr_Y$ is a quasi-isomorphism.
 \end{proof}

\begin{lemma}\label{lem:tech2}
With the notation of the proof of Theorem \ref{the:product pointed},
identify
$E^2\cong\mathbb L\big(\bar H_*(X)\oplus\bar H_*(Y)\oplus(\bar H_*(X)\otimes\bar H_*(Y))\big)$
via (\ref{eq:XY}). Then $d^{(2)}$ is the derivation that vanishes on
$\bar H_*(X)\oplus\bar H_*(Y)$ and satisfies
$$d^{(2)}(\alpha\otimes\beta)=\pm[\alpha,\beta]$$
for all homogeneous $\alpha\in\bar H_*(X)$ and $\beta\in\bar H_*(Y)$, the sign
depending only on the degrees.
\end{lemma}
\begin{proof}
The morphism
$\psi\colon\L^*(X,Y)\to\L^*(X)\oplus\L^*(Y)$ sends generators to generators,
so it preserves word length. For $z\in K$ we have $\psi(z)=0$, hence
$\psi(d_2z)=0$. Now $\psi$ kills the brackets containing a letter of $K$
and the mixed brackets $[W_X,W_Y]$, and it is injective on
$\mathbb L^2(W_X)\oplus\mathbb L^2(W_Y)$. Therefore
$\bar d_2(z)\in[W_X,W_Y]\cong s^{-1}(W_X\otimes W_Y)$, and $d^{(2)}$ maps $H_*(K)$ to
$[\bar H_*(X),\bar H_*(Y)]$.

 Let $\alpha\in\bar H_*(X)$ and $\beta\in\bar H_*(Y)$
be reduced classes. We denote by $\gamma\in H_*(K)$ the class corresponding to
$\alpha\tensor\beta$ under (\ref{eq:XY}). In $H_*(X\times Y)$, it is the image of
$\alpha\tensor\beta$ under the K\"unneth isomorphism
$H_*(X)\tensor H_*(Y)\cong H_*(X\times Y)$, and it lies in $H_*(K)$ because
$\mathrm{pr}_{X}(\gamma)=\varepsilon(\beta)\alpha=0$, and similarly for
$\mathrm{pr}_{Y}$. The quadratic part of the cobar differential is
$d_2=-\mathcal N^{-1}(\pi\tensor\id)\Delta_2$, and $\Delta_2$ induces the coproduct
of $H_*(X\times Y)$ (see (\ref{eq:Homology_C})). Under the K\"unneth
isomorphism, this coproduct is the tensor product of the coproducts of
$H_*(X)$ and $H_*(Y)$, so $\Delta(\gamma)$ is, up to sign, the image of
$\Delta\alpha\tensor\Delta\beta$.

We project $\Delta(\gamma)$ onto the mixed part, via the
projection of $H_*(X\times Y)$ onto $H_*(W_X)\oplus H_*(W_Y)$. For $\gamma$, the terms involving classes of vertices cancel. For instance, in degree $0$, put
$a=[x]-[x_0]$ and $b=[y]-[y_0]$. The four vertices of
$(x,y)-(x,y_0)-(x_0,y)+(x_0,y_0)$ project to $a+b$, $a$, $b$ and $0$.
Hence the projected coproduct is
$$(a+b)\otimes(a+b)-a\otimes a-b\otimes b=a\otimes b+b\otimes a.$$
In all cases one obtains $\alpha\otimes\beta\pm\beta\otimes\alpha$, whence
$d^{(2)}(\alpha\otimes\beta)=\pm[\alpha,\beta]$. Finally, $d^{(2)}$ vanishes on
$H_*(W_X\oplus W_Y)$, since $\bar d$ is linear on $W_X\oplus W_Y$.
\end{proof}

 % Apply to curved setting
 \begin{corollary}\label{cor:product}
 
 If both $X$ and $Y$ are non-empty, then $\psi\colon\L^c(X, Y)\to \L^c(X)\oplus \L^c(Y)$ is a filtered quasi-isomorphism.
 
 \end{corollary}
 
 \begin{proof}
 Fix vertices $x_0\in X_0$ and $y_0\in Y_0$, and write $Z=X\times Y$ and $z_0=(x_0,y_0)$.
 Using the natural transformation $\eta$ of Theorem \ref{the:weak equivalence}, we construct the following diagram in $\Lie^c$:
$$
 \begin{tikzcd}
 \L^c(X,Y) \arrow{r}{\psi} \arrow{d}{\eta_{Z,z_0} }
 &
 \L^c(X)\oplus \L^c(Y)
 \arrow{d}{\eta_{X,x_0}\oplus \eta_{Y,y_0} }
 \\
 \L^*(X,Y) \arrow{r}{\psi}
 &
 \L^*(X)\oplus \L^*(Y)
 \end{tikzcd}
 $$
 which is clearly commutative. We have seen that the bottom arrow is a filtered quasi-isomorphism, and Theorem \ref{the:weak equivalence} shows that the right map also is. But we cannot apply this theorem to the left arrow, since the filtrations in $\L^c(X,Y)$ and in $\L^*(X,Y)$ are not the standard ones.
 
 Using the notation of the proof of Theorem \ref{the:product pointed}, we can rewrite these algebras as
 $$\L^c(Z)=\hL( K\oplus W_X\oplus W_Y\oplus \langle z_0, z_\emptyset \rangle )$$
 and $$\L^*(Z)=\hL( K\oplus W_X\oplus W_Y).$$
 The left arrow $\eta_{Z,z_0}$ kills $E=\langle z_0,z_\emptyset\rangle$ and is the
identity on $K\oplus W_X\oplus W_Y$. The linear part of the differential sends
$z_0$ to $z_\emptyset$, so $E$ is acyclic. However, we cannot apply Corollary
\ref{cor:filtered quasi-isomorphism} directly, since on the associated graded
objects the differential is not linear: it also contains the part of
$d_2$ that sends $K$ to $[W_X,W_Y]$, which preserves the filtration degree.
Instead, filter $\grr_{\L^c(X,Y)}$ by the number of letters in $E$. Since
the differential never decreases this number, this is a filtration by
subcomplexes, and it is finite in each filtration degree. Its associated
graded is $\grr_{\L^*(X,Y)}\sqcup\mathbb{L}(E)$, with the linear differential
on $E$. Since $E$ is acyclic, the inclusion of $\grr_{\L^*(X,Y)}$ in it is a
quasi-isomorphism (as in Lemma \ref{lem:tech1}), and therefore $\eta_{Z,z_0}$
induces a quasi-isomorphism between the associated graded objects.
 Therefore, three out of the four arrows in the diagram are filtered quasi-isomorphisms, which implies that the fourth one is as well.
 \end{proof}

 \begin{corollary}\label{cor:product_weak}
 For any simplicial sets $X$ and $Y$, the following commutative triangle
 $$\begin{tikzcd}
 \L^c(X\times Y)\arrow{rr}{\id}
 \arrow{dr}[swap]{\psi}
 && \L^c(X,Y)
 \arrow{dl}{\psi}
 \\
 &\L^c(X)\oplus \L^c(Y)
 \end{tikzcd}$$
consists of weak equivalences.
 \end{corollary}
\begin{proof}
The arrow $\psi\colon \L^c(X,Y)\to \L^c(X)\oplus \L^c(Y)$ is a weak equivalence by
Corollary \ref{cor:product} and Theorem
\ref{the:Goldman-Millson} if both $X$ and $Y$ are non-empty, and by
direct inspection if one of them is empty (then neither side has Maurer--Cartan elements). The horizontal
arrow is a weak equivalence, as we saw after the definition of
$\L^c(X,Y)$, and, by the 2-out-of-3 property, so is the last one.
\end{proof}

\section{ Curved convolution algebras}\label{sec:convolution}

In this section we study convolution algebras $\Hom(C,L)$, where $C$ is a counital $\ope{coC}_\infty$-coalgebra and $L$ is a complete curved Lie or $\ope{L}_\infty$-algebra. In \S\ref{sec:Uncurvedconvolutionalgebras} we recall the convolution $\ope{L}_\infty$-algebras $\Hom^\eta(C,A)$ associated to a twisting morphism $\eta$, we extend them to non-conilpotent coalgebras (Propositions \ref{pro:convolution_nonconilpotent} and \ref{pro:convolution_complete}), and we prove an exponential law for convolution operads (Proposition \ref{pro:Hom_exponential}). In \S\ref{sec:tensor} we construct a tensor product of $\ope{coC}_\infty$-coalgebras from a diagonal of the cooperad $\ope{coC}_\infty$, which we obtain from a twisting morphism $\zeta\colon\ope{coC}_\infty\to\ope{L}_\infty$ lifting $\pi\colon\ope{coC}_\infty\to\ope{Lie}$ (Proposition \ref{pro:zeta_choice}). The counit of $C$ and the curvature of $L$ are only compatible for a well chosen $\zeta$. In the last subsection we construct such a twisting morphism (Theorem \ref{the:twisting_final}), which gives curved convolution algebras $\Hom^\zeta(C,L)$ (Theorem \ref{the:Hom_curved} and Corollary \ref{cor:Hom_curved}), a tensor product of counital coalgebras (Corollary \ref{cor:counital_tensor_product}) and a curved exponential law (Corollary \ref{cor:curved_exponential_law}).

\subsection{Uncurved convolution algebras}\label{sec:Uncurvedconvolutionalgebras}

Throughout this subsection we use \cite{RobWie17} as our main reference.

Given a cooperad $\C\in \cat{coOp}$ and an operad $\P\in\cat{Op}$ we have seen in \S\ref{sec:ope_tools} that $\Hom(\C,\P)$ has an operad structure. Moreover, given a conilpotent coalgebra $C$ over $\C$ and an algebra $A$ over $\P$, the differential graded vector space $\Hom(C,A)$ has a $\Hom(\C,\P)$-algebra structure.

\begin{remark}
If $\C$ is finite dimensional in each arity, we can consider the dual operad $\C^\vee$. In that case the convolution operad is naturally isomorphic to the Hadamard product of $\C^\vee$ and $\P$, that is,
$$\Hom(\C,\P)\cong \C^\vee\tensor_H \P.$$

\end{remark}

\begin{lemma}\label{lem:Had}
Let $\mathcal Q$ and $\P$ be operads (arity $0$ allowed), let $C$ be a
$\mathcal Q$-coalgebra in the sense of Definition \ref{def:coalg}, and let
$A$ be a $\P$-algebra. Then $\Hom(C,A)$ is a $\mathcal Q\tensor_H\P$-algebra.
For each $n\geq0$, the structure map
$$
\mathcal{Q}(n)\tensor \P(n)\tensor \Hom(C,A)^{\tensor n}\to \Hom(C,A)
$$
is given as follows: if $\alpha\in\mathcal{Q}(n)$, $\beta\in\mathcal{P}(n)$ and $\varphi_1,\dots,\varphi_n\in\Hom(C,A)$, then the element $\alpha\tensor\beta\tensor \varphi_1\tensor\dots\tensor\varphi_n$ is sent to the map
$$
C\xrightarrow{\alpha\tensor\id}\mathcal{Q}(n)\tensor C\xrightarrow{\Delta} C^{\tensor n}\xrightarrow{\beta\tensor\varphi_1\tensor\dots\tensor \varphi_n} \P(n)\tensor A^{\tensor n}\xrightarrow{\gamma_A} A,
$$
up to a Koszul sign.
For $n=0$ it is the map $c\mapsto\Delta(\alpha\tensor c)\,\gamma_A(\beta)$.
\end{lemma}
\begin{proof}
Straightforward.
\end{proof}

Recall that a twisting morphism $\eta$ between $\C$ and $\P$ is equivalent to an operad morphism $\Phi^\eta\colon \ope{L}_\infty\to \Hom(\C,\P)$, with
$$\Phi^\eta(\ell_n)=\eta\colon\C(n)\to \P(n).$$

Therefore, we can pull back the algebraic structure of $\Hom(C,A)$ to obtain an $\ope{L}_\infty$-algebra, which we denote by $\Hom^\eta(C,A)$. Explicitly, the higher brackets are given as follows: for $\varphi_1,\dots,\varphi_n$ elements in $\Hom(C,A)$,
$\ell_n(\varphi_1\tensor \dots\tensor \varphi_n)$ is the following map
\begin{equation}\label{eq:convolution}
 C
\xrightarrow{\Delta_n} (\C(n)\tensor C^{\tensor n})^{\SS_n}\hookrightarrow
\C(n)\tensor C^{\tensor n}
\xrightarrow{ \eta \tensor \varphi_{1}\tensor\cdots\tensor \varphi_{n} } 
\P(n)\tensor A^{\tensor n}
\twoheadrightarrow
 \P(n)\tensor_{\SS_n} A^{\tensor n}
\xrightarrow{\gamma} A
\end{equation}

Moreover, if $(C,d_C)$ and $(A,d_A)$ are differential objects, then $\Hom^\eta(C,A)$ is also a differential graded vector space with
$$
D\varphi= d_A\circ \varphi-(-1)^{\abs{\varphi}} \varphi\circ d_C.$$
This differential is compatible with the $L_\infty$-structure defined above.

We need to extend the results of \cite{RobWie17} in order to adapt them to our setting. In particular, we see in the following two propositions that we can use non-conilpotent coalgebras in the formulas above and extend filtrations to the convolution algebras.

\begin{proposition}\label{pro:convolution_nonconilpotent}
Let $C$ be a (not necessarily conilpotent) coalgebra over the cooperad $\C$, let $A$ be an algebra over $\P$, and let $\eta\colon\C\to \P$ be a twisting morphism. Then the formulas (\ref{eq:convolution}) make $\Hom^\eta(C,A)$ into an $L_\infty$-algebra.
\end{proposition}

\begin{proof}
If $\C$ is finite dimensional in each arity (as are all the cooperads used in this text), then $\Hom(\C,\P)\cong\C^\vee\tensor_H\P$ by the remark above, and Lemma \ref{lem:Had} makes $\Hom(C,A)$ an algebra over this operad; in general, the same formula, with $\Hom(\C(n),\P(n))$ in place of $\C(n)^\vee\tensor\P(n)$, makes $\Hom(C,A)$ an algebra over $\Hom(\C,\P)$. The
$L_\infty$-algebra $\Hom^\eta(C,A)$ is its pullback along $\Phi^\eta$, and
(\ref{eq:convolution}) is the resulting formula.
\end{proof}

\begin{proposition}\label{pro:convolution_complete}
In the situation of the previous proposition, suppose that $A$ is filtered by
$$A=F^1A\supset F^2A\supset F^3A\supset \dots$$
where the filtration is compatible with the differential and the action of the operad $\P$. Then $\{F^m \Hom(C,A)=\Hom( C, F^mA)\}_{m \geq 1}$ is a filtration of the convolution algebra $\Hom^\eta(C,A)$, which is compatible with the differential and the action of the operad $L_\infty$.

Moreover, if $A$ is complete with respect to that filtration, then $\Hom(C,A)$ also is.
\end{proposition}
\begin{proof} Given elements $\varphi_i\in F^{m_i} \Hom (C,A)$ for $i=1,\dots, n$, the map $\ell_n(\varphi_1\tensor\dots\tensor\varphi_n)$ is of the form
$$C\xrightarrow{\Delta_n} \C(n)\tensor C^{\tensor n}\xrightarrow{\eta\tensor \varphi_1\tensor\cdots \tensor \varphi_n}\P(n)\tensor
 F^{m_1}A\tensor\cdots \tensor F^{m_n}A\xrightarrow{\gamma} F^{m_1+\dots+m_n}A$$
so it belongs to $F^{m_1+\dots+m_n}\Hom(C,A)$, where we have used that $\gamma$ is compatible with the filtration.

If $A$ is complete with respect to the filtration then the computation
$$\invlim_m \frac{\Hom(C,A)}{\Hom(C,F^mA)}=\invlim_m \Hom(C,{A}/{F^mA})=\Hom(C,\invlim_m {A}/{F^mA})\cong \Hom(C,A)
$$
shows that $\Hom^\eta(C,A)$ also is.
\end{proof}

From now on, whenever $A$ is filtered, we endow the convolution algebra with the filtration of the proposition above. Similarly, from now on, coalgebras are understood as in Definition \ref{def:coalg}, so they are not necessarily conilpotent.

\subsubsection{The exponential law for convolution operads}
\label{sss:exp-operadic}

Recall that the Hadamard product of two cooperads $\C,\C'$ is the cooperad
$(\C\tensor_H\C')(n)=\C(n)\tensor\C'(n)$ with the diagonal $\SS_n$-action, whose
(infinitesimal) decomposition maps are obtained by tensoring those of $\C$ and $\C'$
and permuting the middle two factors.  It is again coaugmented and conilpotent, so
that twisting morphisms out of it are defined.

\begin{proposition}\label{pro:Hom_exponential}
	Let $\C,\C'$ be cooperads and let $\P$ be an operad. There is a natural isomorphism
	of operads
	$$
	\Hom\big(\C,\Hom(\C',\P)\big)\;\cong\; \Hom(\C\tensor_H\C',\P).
	$$
\end{proposition}

\begin{proof}
	At arity $n$ both sides are, respectively,
	$\Hom\big(\C(n),\Hom(\C'(n),\P(n))\big)$ and $\Hom\big(\C(n)\tensor\C'(n),\P(n)\big)$,
	and the tensor--hom adjunction gives the isomorphism (with no finiteness hypothesis needed). It is a straightforward verification that the isomorphism is $\mathbb S_n$-equivariant and compatible with the operad structures.	
\end{proof}

\begin{lemma}\label{lem:tensor_coalg}
	Let $C$ be a (not necessarily conilpotent) $\C$-coalgebra and $C'$ a $\C'$-coalgebra.
	Then $C\tensor C'$ is a $\C\tensor_H\C'$-coalgebra, with structure maps
	$$
	\Delta^{C\tensor C'}_n\colon\;
	C\tensor C'\xrightarrow{\ \Delta_n\tensor\Delta'_n\ }
	\big(\C(n)\tensor C^{\tensor n}\big)\tensor\big(\C'(n)\tensor C'^{\tensor n}\big)
	\xrightarrow{\ \cong\ }
	\big(\C(n)\tensor \C'(n)\big)\tensor (C\tensor C')^{\tensor n},
	$$
	the second map being a permutation.  If $C$ and $C'$ are conilpotent,
	so is $C\tensor C'$.
\end{lemma}

\begin{proof}
The map $\ope{coEnd}_C\tensor_H\ope{coEnd}_{C'}\to\ope{coEnd}_{C\tensor C'}$,
$f\tensor g\mapsto \tau \circ(f\tensor g)$, is a morphism of
operads. The
coalgebra $C\tensor C'$ is the pullback of $C$ and $C'$ along
$\C^\vee\tensor_H\C'^\vee\to\ope{coEnd}_C\tensor_H\ope{coEnd}_{C'}\to\ope{coEnd}_{C\tensor C'}$.
The same argument works in arity $0$, where
$(\alpha \tensor \alpha')\cdot(c\tensor c')=\Delta(\alpha\tensor c)\,\Delta(\alpha'\tensor c')$.
\end{proof}

Combining the two statements above with the fact that $\Hom(C',A)$ is a
$\Hom(\C',\P)$-algebra (see Lemma \ref{lem:Had}), we obtain:

\begin{proposition}\label{pro:exp_algebras}
	Let $C$ be a $\C$-coalgebra, $C'$ a $\C'$-coalgebra and $A$ a $\P$-algebra. Then the
	tensor--hom adjunction
	$$
	\Hom\big(C,\Hom(C',A)\big)\;\cong\;\Hom(C\tensor C',A)
	$$
	is an isomorphism of algebras over the operad of
	Proposition \ref{pro:Hom_exponential}, where $C\tensor C'$ carries the
	$\C\tensor_H\C'$-coalgebra structure of Lemma \ref{lem:tensor_coalg}.
\end{proposition}
\begin{proof}
Both actions are given by the formula of Lemma \ref{lem:Had}, and currying
identifies them through Proposition \ref{pro:Hom_exponential}.
\end{proof}

\subsection{Tensor product of $\ope{coC}_\infty$-coalgebras}
\label{sec:tensor}

Given $C,C'\in \cat{coC}_\infty$, the underlying differential graded vector space
$C\tensor C'$ carries a tautological coalgebra structure over the \emph{Hadamard}
product $\ope{coC}_\infty\tensor_H\ope{coC}_\infty$, simply by tensoring the two
comultiplications arity by arity.  Turning this into a genuine
$\ope{coC}_\infty$-coalgebra therefore amounts to producing a morphism of cooperads
$$
\ope{coC}_\infty\tensor_H \ope{coC}_\infty\longrightarrow \ope{coC}_\infty.
$$

Recall that the homology of $\ope{C}_\infty$ is isomorphic to $\ope{Com}$, with $p\colon\ope{C}_\infty \to \ope{Com}$ being a quasi-isomorphism, which, in arity 2, sends $t_2$ to $\upmu_2$. Dually, the homology of $\ope{coC}_\infty$ corresponds to the cooperad $\ope{coCom}$.

Recall that $\ope{Com}$ is the unit for the Hadamard product of operads, and dually
$\ope{coCom}$ is the unit for the Hadamard product of cooperads. The structure maps of
$\ope{Com}$ identify $\ope{Com}\tensor_H\ope{Com}\cong \ope{Com}$ through
$\upmu_n\tensor\upmu_n\mapsto \upmu_n$.

\begin{definition}
A morphism $\ope{coC}_\infty \tensor_H \ope{coC}_\infty\to \ope{coC}_\infty$ as above is called a \emph{diagonal} if the following \emph{normalization condition} holds: at arity 2, it is of the form
$$\ope{coC}_\infty(2)\tensor \ope{coC}_\infty(2)=\langle t_2^\vee\rangle \tensor \langle t_2^\vee\rangle \to \langle t_2^\vee\rangle=\ope{coC}_\infty(2),\;\;\; t_2^\vee\tensor t_2^\vee\mapsto t_2^\vee.$$ 
\end{definition}

Observe that the normalization condition is equivalent to saying that the map induces the identity in homology:
$$H_*(\ope{coC}_\infty\tensor_H \ope{coC}_\infty)\cong
\ope{coCom}\;\tensor_H \ope{coCom}\cong
 \ope{coCom} \xrightarrow{\id} \ope{coCom}\cong H_*(\ope{coC}_\infty),$$
 since the homology class of $t_2^\vee$ corresponds to $\upmu_2^\vee$.

 Such diagonals exist in abundance and none of them is canonical; in the following subsections we construct one which is especially convenient for our goals.

\begin{proposition}\label{pro:diagonal_exists}
	There exists a  diagonal on $\ope{coC}_\infty$.
\end{proposition}

\begin{proof}
	Since all the (co)operads involved are aritywise finite dimensional, it is equivalent
	to produce a morphism of operads $f\colon\ope{C}_\infty\to \ope{C}_\infty\tensor_H\ope{C}_\infty$
	lifting the canonical isomorphism $\ope{Com}\cong\ope{Com}\tensor_H\ope{Com}$.
	Consider
	$$
	p\tensor_H p\colon\ \ope{C}_\infty\tensor_H\ope{C}_\infty\longrightarrow
	\ope{Com}\tensor_H\ope{Com}\cong\ope{Com}.
	$$
	Aritywise it is surjective and it is a quasi-isomorphism.
	Hence $p\tensor_H p$ is an acyclic fibration in the model category of differential
	graded operads.  As $\ope{C}_\infty=\Omega\ope{Com}^\excl$ is cofibrant, the morphism
	$p\colon\ope{C}_\infty\to\ope{Com}$ lifts to $f$ with $(p\tensor_H p)\circ f=p$.  Dualizing
	$f$ gives a diagonal $g$ with $H_*(g)=\id$.
\end{proof}

This short argument shows, by general lifting properties, that diagonals exist. However, it is not enough for our purposes, since it gives no control over the associated convolution algebras. We need finer tools to construct diagonals on $\ope{coC}_\infty$.

\subsubsection{ Diagonals and twisting morphisms}
\label{sss:nu}

\paragraph{The general construction.}

Suppose that we are given twisting morphisms $\zeta\in\Tw(\C,\ope{L}_\infty)$ and
$\eta\in\Tw(\C',\P)$. Recall from (\ref{eq:Twisting}) (see also \cite[Theorem 4.1]{RobWie17}) that these twisting morphisms are equivalent to morphisms of operads
$$
\Phi^{\zeta}\colon\ope{L}_\infty\to\Hom(\C,\ope{L}_\infty),
\qquad
\Phi^{\eta}\colon\ope{L}_\infty\to\Hom(\C',\P),
$$
determined by $\Phi^\zeta(\ell_n)=\zeta(n)$ and $\Phi^\eta(\ell_n)=\eta(n)$.
Post-composition with $\Phi^{\eta}$ gives a morphism of operads $\Phi^\eta_*$, so we may form the morphism of operads
\begin{equation}\label{eq:Phi}
	\Phi\colon\ \ope{L}_\infty \xrightarrow{\ \Phi^{\zeta}\ }\Hom(\C,\ope{L}_\infty)
	\xrightarrow{\ \Phi^{\eta}_*\ }\Hom\big(\C,\Hom(\C',\P)\big)
	\;\cong\;\Hom(\C\tensor_H\C',\P),
\end{equation}
the last isomorphism being Proposition \ref{pro:Hom_exponential}. This is the same as a twisting morphism
$$
\nu\in\Tw(\C\tensor_H\C',\P),\qquad \Phi(\ell_n)=\nu(n),
$$
or equivalently, again by (\ref{eq:Twisting}), a morphism of cooperads $\hat\nu\colon\C\tensor_H\C'\to B\P$ characterized by
$\pi\circ\hat\nu=\nu$, where $\pi \colon B \P \to \P$ is the canonical twisting morphism.

\begin{remark}\label{rem:nu_formula}
	The morphisms above are related by the following formula. For $\alpha\in\C(n)$ and $\beta\in\C'(n)$ one has
	\begin{equation}\label{eq:nu_formula}
	\nu(\alpha\tensor\beta)=\Phi^{\eta}\big(\zeta(\alpha)\big)(\beta).
	\end{equation}
%	where $\Phi^\eta(n):\ope{L}_\infty(n)\to\Hom(\C'(n),\P(n))$ is the arity $n$ component
%	of $\Phi^\eta$.  
%	Fix a tree $T\in\ope{L}_\infty(n)$, with
%	vertices $v$ of arity $k_v$. Let $\Delta_T:\C'(n)\to\bigotimes_v\C'(k_v)$ be the $T$-shaped decomposition and
%	$\gamma_\P^T:\bigotimes_v\P(k_v)\to\P(n)$ the $T$-shaped composition.  Then
%	$$
%	\Phi^\eta(T)(\beta)=\gamma_\P^T\Big(\big(\textstyle\bigotimes_v \eta(k_v)\big)\big(\Delta_T(\beta)\big)\Big).
%	$$\ricardo{check at the end whether we need the two descriptions.}
\end{remark}

By construction the following diagram of operads commutes
$$
\begin{tikzcd}
	\ope{L}_\infty
	\arrow{r}{\Phi^\zeta}
	\arrow{dr}[swap]{\Phi^\pi}
	&
	\Hom(\C,\ope{L}_\infty)
	\arrow{r}{\Phi^\eta_*}
	&
	\Hom\big(\C,\Hom(\C',\P)\big)
	\arrow[phantom]{d}[sloped]{\cong}
	\\
	&
	\Hom(B\P,\P)
	\arrow{r}{\hat\nu^*}
	&
	\Hom(\C\tensor_H\C',\P)
\end{tikzcd}
$$
where $\hat\nu^*$ is restriction
along $\hat\nu$. Indeed, both composites send $\ell_n$ to $\nu(n)$.

Passing to algebras
and using Proposition \ref{pro:exp_algebras} we get, for $C$ a $\C$-coalgebra, $C'$ a
$\C'$-coalgebra and $A$ a $\P$-algebra, an isomorphism of $\ope{L}_\infty$-algebras
\begin{equation}\label{eq:exp_general}
	\Hom^{\zeta}\big(C,\Hom^{\eta}(C',A)\big)\;\cong\;\Hom^{\pi}(C\tensor C',A),
\end{equation}
where on the right-hand side $C\tensor C'$ is regarded as a $B\P$-coalgebra through
$\hat\nu$.  (Equivalently, the right-hand side is $\Hom^{\nu}(C\tensor C',A)$ for
$C\tensor C'$ regarded as a $\C\tensor_H\C'$-coalgebra; the two descriptions agree
because $\pi\circ\hat\nu=\nu$.)

\paragraph{Specialization.}
From now on we take
$$
\C=\C'=B\ope{Lie}=\ope{coC}_\infty,\qquad \P=\ope{Lie},\qquad \eta=\pi \colon B\ope{Lie} \to \ope{Lie}.
$$

Then any twisting morphism $\zeta\colon \ope{coC}_\infty\to \ope{L}_\infty$ produces a cooperad morphism of the form
$$\hat\nu\colon \ope{coC}_\infty \tensor_H \ope{coC}_\infty \to B\ope{Lie}=\ope{coC}_\infty$$
via the construction above.

If, moreover, the normalization condition holds, we obtain a diagonal on $\ope{coC}_\infty$, which depends on $\zeta$.
Note that, via Remark \ref{rem:nu_formula}, the normalization condition is equivalent to asking $\zeta(t_2^\vee)=\ell_2$. Observe also that this construction provides a diagonal on $\ope{coC}_\infty$, but an arbitrary diagonal does not come, in general, from a twisting morphism $\zeta\colon\ope{coC}_\infty\to \ope{L}_\infty$.

 Using lifting properties again, we obtain such a twisting morphism.
Consider the following diagram of operads on the left-hand side, and the corresponding diagram of twisting morphisms on the right-hand side:
\begin{equation}
\label{eq:operads}
\begin{tikzcd}
&
\mathsfit{L}_\infty 
\arrow[two heads]{d}{\simeq}
\arrow[two heads]{d}[swap]{p}
\\
\Omega \ope{coC}_\infty
\arrow{r}
\arrow[dashed]{ur}{}
&
\mathsfit{Lie}
\end{tikzcd}
\;\;\;
\scalebox{1.5}{$\leftrightsquigarrow$}
\;\;\;
\begin{tikzcd}
&
\mathsfit{L}_\infty 
\arrow[two heads]{d}{\simeq}
\arrow[two heads]{d}[swap]{p}
\\
 \ope{coC}_\infty
\arrow{r}{\pi}
\arrow[dashed]{ur}{\zeta}
&
\mathsfit{Lie}
\end{tikzcd}
\end{equation}

Since the projection $\mathsfit{L}_\infty\to \mathsfit{Lie}$ is a trivial fibration in the model category of operads and $\Omega B\ope{Lie}=\Omega \ope{coC}_\infty$ is cofibrant, we can lift the bottom morphism to a morphism $\Omega \ope{coC}_\infty \to \mathsfit{L}_\infty$, which in turn corresponds to a twisting morphism $\ope{coC}_\infty
%\rightsquigarrow
\to
 \mathsfit{L}_\infty$ that we denote by $\zeta$. Moreover, by the commutativity of this diagram, at arity 2 we have that $\zeta(t_2^\vee)=\ell_2$, therefore, the associated normalization condition holds, and we obtain a diagonal on $\ope{coC}_\infty$.
 
 If we now include the cooperad $\ope{coCom}$ in the left upper corner of the diagram, we have a commutative square (see \S \ref{sec:ope_tools}) of the form
\begin{equation}\label{eq:twisting_square}
\begin{tikzcd}
\ope{coCom} \arrow{r}{\iota}
\arrow{d}{p^\vee}
&
\ope{L}_\infty
\arrow{d}{p}
\\
\ope{coC}_\infty
\arrow{r}{\pi}
\arrow[dashed]{ur}{\zeta}
&
\ope{Lie}
\end{tikzcd}
\end{equation}
where we have no guarantee that the upper triangle is commutative.  The following proposition fixes this problem.

\begin{proposition} \label{pro:zeta_choice}
 The lift $\zeta$ can be chosen so that, in addition to $p\circ \zeta=\pi$, one has $\zeta\circ p^\vee=\iota$. In other words, such that the diagram (\ref{eq:twisting_square}) is commutative.
\end{proposition}

\begin{proof}
	Translating twisting morphisms into operad morphisms out of cobar constructions, we
	must find a lift in the square
	$$
	
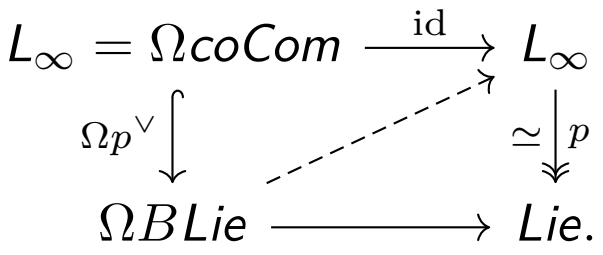
\begin{tikzcd}
		\ope{L}_\infty=\Omega\ope{coCom}
		\arrow{r}{\id}
		\arrow[hook]{d}[swap]{\Omega p^\vee}
		&
		\ope{L}_\infty
		\arrow[two heads]{d}{p}[swap]{\simeq}
		\\
		\Omega B\ope{Lie}
		\arrow{r}
		\arrow[dashed]{ur}{}
		&
		\ope{Lie} .
	\end{tikzcd}
	$$
	The square is easily seen to commute and the right-hand map $p$ is an acyclic fibration, fibrations being the aritywise
	surjections.  We claim that the left-hand map is a cofibration and therefore $\zeta$ is the solution of the lifting problem.
	
	The rest of the argument is rather standard and it essentially only uses that $p^\vee$ is injective. The image
	$p^\vee(\ope{coCom}(n))$ is spanned by $p^\vee(\upmu_n^\vee)$, which lies in weight\footnote{The free operad $\mathcal T(E)$ and the cofree conilpotent cooperad
$\mathcal T^c(E)$ are graded by \emph{weight}: the weight-$w$ part is spanned
by the trees with $w$ vertices decorated by $E$. We write $B\ope{Lie}_w$ for
the weight-$w$ part of $B\ope{Lie}=\mathcal T^c(s\overline{\ope{Lie}})$. The
bar differential contracts one internal edge, so it maps $B\ope{Lie}_w$ to
$B\ope{Lie}_{w-1}$.}
	$n-1$, so, since it is a weight-graded sub-$\SS$-module, by Maschke's theorem we may choose a \emph{weight-graded} $\SS$-equivariant splitting
	${B\ope{Lie}}=p^\vee(\overline{\ope{coCom}})\oplus W$ of graded
	$\SS$-modules.  This identifies $\Omega B\ope{Lie}$, as a graded operad, with the free
	extension $\Omega\ope{coCom}\vee\mathcal{T}(s^{-1}W)$.  The differential is triangular
	for the weight grading of $B\ope{Lie}$: the internal differential of $B\ope{Lie}$ and
	the quadratic part of the cobar differential both strictly decrease weight, so
	$d\big(s^{-1}W_{ w}\big)\subset\Omega\ope{coCom}\vee\mathcal{T}(s^{-1}W_{<w})$ for any weight $w$.
	
	Finally, any such quasi-free extension is a cofibration by the following standard obstruction argument. Given an acyclic fibration $q\colon\mathcal{A}\to\mathcal{B}$
	and a lifting problem, construct the lift on $s^{-1}W$ by induction on $w$.  For	$x\in s^{-1}W_w$ the element $dx$ lies in the part already treated, so its lift
	$a\in\mathcal{A}$ is determined. Let $b\in\mathcal{B}$ be the image of $x$ and pick any	$\tilde x$ with $q\tilde x=b$, chosen $\SS$-equivariantly (by averaging).  Then $d\tilde x-a\in\ker q$ is a cycle, and $\ker q$ is
	acyclic because $q$ is a surjective quasi-isomorphism, so $d\tilde x-a=dz$ with	$z\in\ker q$ and $\tilde x-z$ is the required lift. 
\end{proof}

Using the proposition above, we can assume from now on that we have a twisting morphism $\zeta\colon \ope{coC}_\infty\to \ope{L}_\infty$, such that the diagram (\ref{eq:twisting_square}) is commutative. This, in turn, gives rise to a diagonal $\hat\nu\colon \ope{coC}_\infty\tensor_H \ope{coC}_\infty\to \ope{coC}_\infty$, which is \emph{strongly unital} on both sides, as we now show.

\begin{proposition}\label{pro:strongly_unital}
 With the previous notation, the diagonal $\hat\nu\colon \ope{coC}_\infty\tensor_H \ope{coC}_\infty\to \ope{coC}_\infty$ is strongly unital on both sides, meaning that
$$
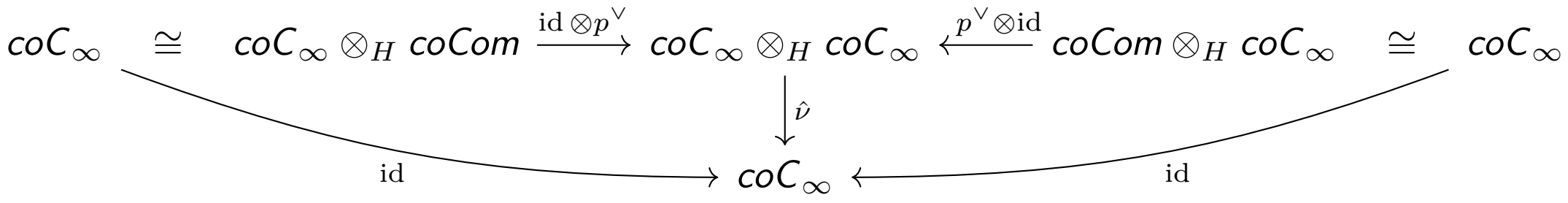
\begin{tikzcd}
\ope{coC}_\infty 
\arrow[r, phantom, "\cong"]
\arrow[bend right=10]{drr}[swap]{\id}
&
\ope{coC}_\infty \tensor_H \ope{coCom}
\arrow{r}{\id\tensor p^\vee}
&
\ope{coC}_\infty \tensor_H \ope{coC}_\infty
\arrow{d}{\hat\nu}
&
\ope{coCom} \tensor_H\ope{coC}_\infty
\arrow{l}[swap]{\;\;\; p^\vee \tensor \id}
\arrow[r, phantom, "\cong"]
&
\ope{coC}_\infty 
\arrow[bend left=10]{dll}{\id}
\\
&&
\ope{coC}_\infty
\end{tikzcd}
$$
is commutative.
  \end{proposition}
 
\begin{proof}
	Since we are comparing maps of cooperads into $B\ope{Lie}$, it suffices to compare their postcompositions with $\pi\colon B\ope{Lie}\to \ope{Lie}$, i.e., the corresponding twisting morphisms. In other words, we need to check that, for each $n\geq 2$ and each $\alpha\in \ope{coC}_\infty(n)$,
	$$ \nu(\alpha\tensor p^\vee(\upmu_n^\vee) )= \pi(\alpha) =\nu(p^\vee(\upmu_n^\vee)\tensor \alpha)$$
	where we have used that $\pi\circ\hat\nu=\nu$.
	
We start by checking the right identity. 
	The formula (\ref{eq:nu_formula}) allows us to make this computation:
	$$\nu( p^\vee(\upmu_n^\vee)\tensor \alpha)= \Phi^\pi \big( \zeta(p^\vee(\upmu_n^\vee)))(\alpha) $$
	By the commutativity of (\ref{eq:twisting_square}), we have that $\zeta(p^\vee(\upmu_n^\vee))=\iota(\upmu_n^\vee)=\ell_n$. Therefore $$\Phi^\pi\big( \zeta(p^\vee(\upmu_n^\vee)))=\pi \colon \ope{coC}_\infty(n)\to \ope{Lie}(n)$$
	and consequently $\nu( p^\vee(\upmu_n^\vee) \tensor \alpha)=\pi(\alpha)$.

The left identity 
	 needs a more advanced argument. Again by the formula (\ref{eq:nu_formula}) we have:
	$$\nu (\alpha\tensor p^\vee(\upmu_n^\vee))= \Phi^\pi \big( \zeta(\alpha) \big)(p^\vee(\upmu_n^\vee))$$
	
	This expression agrees with the result of evaluating $\alpha\in \ope{coC}_\infty(n)$ through the following composition of maps
	$$ \ope{coC}_\infty\xrightarrow{\zeta} \ope{L}_\infty \xrightarrow{\Phi^\pi} 
	\Hom(\ope{coC}_\infty,\ope{Lie})\xrightarrow{(p^\vee)^*} \Hom(\ope{coCom},\ope{Lie})\cong \ope{Lie}$$
	where the isomorphism is given by evaluating at $\upmu^\vee_n$ and the last two maps are operad morphisms.
	
	Recall that $\pi\circ p^\vee \colon \ope{coCom} \to \ope{Lie}$ sends  $\upmu_2^\vee \mapsto\ell_2$ and $\upmu_n^\vee\mapsto 0$ for $n\neq 2$. This implies that the composition of the two operad morphisms above sends $\ell_2$ to $\ell_2$ and $\ell_n$ to $0$ for $n\neq 2$; this means that it is equal to $p\colon\ope{L}_\infty\to \ope{Lie}$.
	
	As a consequence we obtain that
	$$\nu(\alpha\tensor p^\vee(\upmu^\vee_n))= p(\zeta(\alpha))= \pi(\alpha).$$
	
	\end{proof}
	
	This result has an immediate translation at the level of coalgebras.
	Recall that $\one\in\cat{coCom}$ is the unit in the monoidal category of coalgebras over $\ope{coCom}$. 
	Under the functor $(p^\vee)_*\colon \cat{coCom}\to \cat{coC}_\infty$, we obtain a coalgebra over $\ope{coC}_\infty$, which, by abuse of notation, we also denote by $\one=(p^\vee)_*(\one)\in\cat{coC}_\infty$.
	
	\begin{corollary} \label{cor:unit_coalgebra}
	 In the category $\cat{coC}_\infty$ of coalgebras over $\ope{coC}_\infty$,  the coalgebra $\one$ is the unit of the tensor product induced by the diagonal $\hat\nu$.	
	\end{corollary}
	\begin{proof}
	We need to check that $C\tensor \one=C=\one\tensor C$ for every coalgebra $C$ over the cooperad $\ope{coC}_\infty$. This is clearly the case as differential graded vector spaces, so we only need to check that both coalgebra structures agree.
	
	The coalgebra structure of $\one$ is simply given by
	$$\Delta_n\colon \one\to \ope{coC}_\infty(n)\tensor \one^{\tensor n},\;\;\; 1\mapsto p^\vee(\upmu_n^\vee) \tensor 1^{\tensor n}.$$
	
	When we intertwine both coalgebra structures we obtain expressions of the form
	$$\ope{coC}_\infty(n)\tensor \ope{coC}_\infty(n)\xrightarrow{\hat\nu} \ope{coC}_\infty(n),\;\;\; \alpha\tensor p^\vee(\upmu^\vee_n)\mapsto \alpha$$
	by the proposition above, where $\alpha$ is an arbitrary element (and similarly if we permute the order).
	
	\end{proof}
	\begin{remark}\label{rem:nu_choices}
	Some caveats about $\hat\nu$:
	\begin{itemize}
		\item It depends on $\zeta$, which was obtained by a lifting argument and is neither explicit nor canonical.  Different choices give different coalgebra
		structures on $C\tensor C'$.
		\item There is no reason for it to be cocommutative: the two factors play asymmetric roles in (\ref{eq:Phi}), so we do not expect $\hat\nu\circ\tau=\hat\nu$, and $C\tensor C'$ and $C'\tensor C$ should not be identified as
		$\ope{coC}_\infty$-coalgebras. 
		\item These	defects disappear on homology as $H_*(\hat\nu)$ is the canonical isomorphism $\ope{coCom}\tensor_H\ope{coCom}\cong\ope{coCom}$. 	In particular, given $C,C'\in\cat{coC}_\infty$ there is a natural isomorphism of cocommutative
		coalgebras $H_*(C\tensor C')\cong H_*(C)\tensor H_*(C')$, where the right-hand side carries the usual tensor product coalgebra structure. 
	\end{itemize}
\end{remark}
	
	\subsubsection{The exponential law for $\ope{coC}_\infty$-coalgebras}
	
	In this subsection we fix a twisting morphism $\zeta\in \text{Tw}(\ope{coC}_\infty,\ope{L}_\infty)$ making the diagram (\ref{eq:twisting_square}) commutative. By the construction of \S\ref{sss:nu}, this induces a diagonal $\hat\nu$ on $\ope{coC}_\infty$, which, in turn, induces a tensor product of $\ope{coC}_\infty$-coalgebras.
	
	The twisting morphism $\zeta$ allows us to construct convolution algebras of the form $\Hom^\zeta(C,L)$ for $C$ a $\ope{coC}_\infty$-coalgebra and $L$ an $\ope{L}_\infty$-algebra.
	
	\begin{example}\label{exa:C_1}
	If we pick $C=\one$ as $\ope{coC}_\infty$-coalgebra, then we get an isomorphism of $\ope{L}_\infty$-algebras
	$$\Hom^\zeta(\one,L)\cong L,$$
	given by the evaluation at 1. The compatibility of the $\ope{L}_\infty$-structures is a direct consequence of $\zeta\circ p^\vee=\iota$.
	\end{example}
	
	\begin{proposition} 
	Let $L$ be a Lie algebra, and let $p^*(L)$ be the $L_\infty$-algebra with the same binary bracket and trivial higher brackets. Then, for any $\ope{coC}_\infty$-coalgebra $C$, there is an isomorphism of $\ope{L}_\infty$-algebras of the form
	$$\Hom^\zeta( C, p^*(L))\cong  \Hom^\pi(C,L).$$
	\end{proposition}
	\begin{proof}
	This follows from \cite[Lemma 4.5]{RobWie17} along with $p\circ \zeta=\pi$.
	\end{proof}
	
	Suppose that $C, C'$ are coalgebras over $\ope{coC}_\infty$ and $L$ is an algebra over $\ope{Lie}$.
	Then the general isomorphism (\ref{eq:exp_general}) specializes in this situation to an isomorphism of $\ope{L}_\infty$-algebras of the form
	\begin{equation}\label{eq:exp_law_Lie}
	\Hom^\zeta(C,\Hom^\pi(C',L))\cong \Hom^\pi(C\tensor C',L).
	\end{equation}

	\subsection{The counital/curved setting}

	Throughout the text the coalgebras that we have used were counital and the Lie/$L_\infty$-algebras were curved. One natural question that arises is whether the convolution algebra construction can be extended to this setting. Unfortunately, the answer is negative for an arbitrary twisting morphism; it is positive if we choose the twisting morphism $\zeta\colon\ope{coC}_\infty\to \ope{L}_\infty$ to be compatible with the counit and the curvature, in a sense that will be made precise later. The goal of this subsection is to make this statement formal and to prove that such twisting morphisms exist.
	
	So far, we have dealt with operads without nullary part, but in this subsection we consider the unital versions of the operads $\ope{Com}$ and $\ope{C}_\infty$, which we denote by $\ope{uCom}$ and $\ope{uC}_\infty$, and which agree with the former in positive arities. In arity 0 we have $\ope{uCom}(0)=\langle\upmu_0 \rangle$ and $\ope{uC}_\infty(0)=\langle u \rangle$. The composition on $\ope{uCom}(n)$ is simply given by $\upmu_n \circ_i \upmu_{0}=\upmu_{n-1}$. In the case of $\ope{uC}_\infty$, $u$ acts as a strict unit, that is, it is a unit for the binary multiplication, and any higher multiplication with $u$ as an input vanishes:
	$$ t_2\circ_1 u=t_2\circ_2 u= \id,\;\;\; \;\;\; (s^{-1}\alpha) \circ_i u=0$$
	for any $n\geq 3$, $i=1,\dots, n$ and $\alpha \in \ope{coLie}(n)$. Recall that $t_2=s^{-1}\ell_2^\vee\in \ope{C}_\infty(2)=\Omega \ope{coLie}(2)$ is the generator at arity 2 and that it induces the binary multiplication in a $\ope{C}_\infty$-algebra.
We set $du=0$. It can be checked that the ideal generated by the relations above is stable under the differential, so $\ope{uC}_\infty$ is a differential graded operad.
	
	The morphism $p\colon \ope{C}_\infty\to \ope{Com}$ extends to an operad morphism $p\colon\ope{uC}_\infty\to \ope{uCom}$ by setting $p(u)=\upmu_0$, as can be easily checked.

 We fix the following distinguished elements in $\ope{C}_\infty$: for each $n\geq 2$ we denote by $t'_n\in \ope{C}_\infty(n)_0$ the \emph{left comb}, that is, the element of degree 0 of the form $t'_n= t_2\circ_1\dots\circ_1 t_2$.
We consider also the symmetric version of this element
$$t_n=\frac{1}{n!} \sum_{\sigma\in \SS_n} \sigma \cdot t'_n \in\ope{C}_\infty(n)^{\SS_n}_0.$$

The orbit of this action contains $n!/2$ elements in $\ope{C}_\infty(n)$ (note that each permutation gives a different element, except if we interchange the first and second inputs, which give the same element, since $t_2$ is symmetric). Note that $t'_2=t_2$, and we write $t_1=\id$ and $t_0=u$ (if we work with $\ope{uC}_\infty$) to extend these formulas.

Moreover, $p(t'_n)=\upmu_n$ and, as a consequence, $p(t_n)=\upmu_n$ for any $n$. In particular, $t_n$ is a generator of the homology of $\ope{C}_\infty(n)$. For each $n$, the map $\upmu_n\mapsto t_n$ is an $\SS_n$-equivariant section of $p$ as a map of chain complexes, but these maps do not form an operad morphism. We denote by $t$ this family of maps.

Since $u\in \ope{uC}_\infty(0)$ acts as a unit with respect to the binary multiplication $t_2\in \ope{uC}_\infty(2)$, we can define an `almost' cosimplicial structure on $\ope{uC}_\infty$ using these two elements. See 
\cite[\S 3.1]{MbaTch23} and  \cite[\S1.2.2]{LivPat08} as general references for this construction. 

We define \emph{codegeneracies} by inserting the unit $u$ in one of the inputs. Namely, there are maps $\upsigma^i\colon \ope{uC}_\infty(n)\to \ope{uC}_\infty(n-1)$ for $i=0,\dots, n-1$ defined by 
$$\upsigma^i(\alpha)=\alpha \circ_{i+1} u.$$

On the other hand, we can define \emph{cofaces} by inserting the binary multiplication $t_2$; this can be done at the root of the tree (giving the two extreme cofaces) or inserting it in one of the inputs. Namely, there are maps $\updelta^i\colon \ope{uC}_\infty(n)\to \ope{uC}_\infty(n+1)$ for $i=0,\dots, n+1$ defined by
$$\updelta^0(\alpha)= t_2 \circ_2 \alpha,\;\;\; 
\updelta^i(\alpha)= \alpha \circ_i t_2,\;\;\; \updelta^{n+1}(\alpha)=t_2\circ_1 \alpha,$$
for $i=1,\dots, n$ and $\alpha\in \ope{uC}_\infty(n)$.

These families of maps commute with the differential (since $d u=0$ and $d t_2=0$) and are compatible with the action of the symmetric group (again, because both $u$ and $t_2$ are invariant). Moreover, all the cosimplicial identities hold except the ones relating two cofaces. This is due to the fact that $t_2$ is not associative (compare with \cite[\S 3.1]{MbaTch23}, where the binary multiplication is required to be associative). In any case, the rest of the cosimplicial identities are enough for our purposes.

With respect to our distinguished elements $t_n$, it is clear that inserting the strict unit $u$ in any slot will remove one of the operations $t_2$, so $\upsigma^i(t'_n)=t'_{n-1}$ for any $i=0,\dots, n-1$.
 It is a direct exercise to check that for any $i=0,\dots,n-1$ we have that $\upsigma^i(t_n)=t_{n-1}$. 

\begin{lemma}\label{lem:unital contraction}
There is an equivariant degree $+1$ map $h\colon\ope{uC}_\infty\to \ope{uC}_\infty$ such that
$$
dh+hd=\id-tp,\;\;\; ph=0,\;\;\; ht=0,\;\;\; \upsigma^i h=h \upsigma^i.
$$
Moreover, $h$ vanishes in arities $\leq 2$.
\end{lemma}

\begin{proof}

The linear map $t\circ p$ commutes with the differential, the symmetric group action and the codegeneracies $\upsigma^i$ (but not with the cofaces: for instance, $tp\,\updelta^0(t_2)=t_3\neq t_2\circ_2t_2=\updelta^0(tp(t_2))$), and it projects $\ope{uC}_\infty(n)$ onto $\langle t_n\rangle$. Consequently, $\ope{uC}_\infty(n)$ decomposes as $\langle t_n\rangle \oplus V(n)$, where $V(n)=\ker(p)\subset \ope{uC}_\infty(n)$. 
Since $t_n$ is a generator of the homology, we deduce that $V(n)$ is acyclic. We define $h$ to be zero 
 on $\langle t_n\rangle$ and we inductively construct $h$ on $V(n)$ with the desired properties. At arity $n\leq 2$, $V(n)=0$, so there is nothing to prove.

For each $n \geq 2$, we collect all the codegeneracies into a map $\upsigma=(\upsigma^0,\dots, \upsigma^{n-1})\colon V(n)\to V(n-1)^n$.
Note that $\upsigma$ is equivariant, where the action of $\SS_n$ on $V(n-1)^n$ is induced by the permutation of the factors and the action on $V(n-1)$.
 We denote its kernel by $J(n)=\ker(\upsigma)=\bigcap_{i=0}^{n-1} \ker(\upsigma^i)$.
A direct computation using the cosimplicial identities shows that
the image of the map $\upsigma$ is contained in the following subspace:
$$M(n)=\{ (\alpha_0,\dots,\alpha_{n-1}), \alpha_i\in V(n-1) \mid \upsigma^{j}\alpha_i=\upsigma^{i}\alpha_{j+1}, \text{ for } i\leq j\}\subset V(n-1)^{n}. $$

Now we claim that $\upsigma\colon V(n)\to M(n)$ is surjective. The proof is formally analogous to the one of \cite[Corollary I.3.2 and Lemma I.3.4]{GoeJar99}. Let
$(\alpha_0,\dots,\alpha_{n-1})\in M(n)$. Put $x_{-1}=0$ and
$$
x_k=x_{k-1}-\updelta^{k+1}\big(\upsigma^kx_{k-1}-\alpha_k\big),\;\;\; k=0,\dots,n-1.
$$
By induction, $\upsigma^ix_k=\alpha_i$ for all $i\leq k$. For $i=k$ this follows
from $\upsigma^k\updelta^{k+1}=\id$. For $i<k$, set $y_k=\upsigma^kx_{k-1}-\alpha_k$. Then
$$
\upsigma^iy_k
=\upsigma^{k-1}\upsigma^ix_{k-1}-\upsigma^i\alpha_k
=\upsigma^{k-1}\alpha_i-\upsigma^i\alpha_k=0,
$$
and $\upsigma^i\updelta^{k+1}=\updelta^k\upsigma^i$, so $\upsigma^i\updelta^{k+1}y_k=0$.
Moreover $x_{n-1}\in V(n)$, because $p\,\updelta^j=\updelta^jp$. Note that we have not used cosimplicial identities involving two cofaces.

Since $J(n)=\ker(\upsigma)$ is an equivariant subspace of $V(n)$, by Maschke's theorem (recall that we work over a field of characteristic 0), we can define an equivariant complement ${K(n)}$. Then $V(n)=J(n)\oplus {K(n)}$ as symmetric graded vector spaces in each arity $n$. Hence, $\upsigma\colon {K(n)}\to M(n)$ is an isomorphism, and we can take its inverse $\varphi\colon M(n)\to {K(n)}$, which is an equivariant linear map of degree $0$. Being the inverse of $\upsigma$, it satisfies $\upsigma^i \circ \varphi (\alpha_0,\dots,\alpha_{n-1})=\alpha_i$.

Now we start the induction process: suppose that, for $m<n$, $h$ is already defined on $V(m)$, is equivariant, commutes with the codegeneracies and satisfies $d\circ h+h\circ d=\id$. On $V(n)$ we define the map of degree $+1$
$$f=\varphi\circ (h\times \dots \times h)\circ \upsigma \colon V(n)\to V(n),\;\;\; \alpha\mapsto \varphi(h(\upsigma^0( \alpha)), \dots, h(\upsigma^{n-1}(\alpha))).$$

It is well-defined since $h$ is already defined on $V(n-1)$ and because, for each $i\leq j$
$$\upsigma^j h(\upsigma^i (\alpha))=h(\upsigma^j\upsigma^i(\alpha))=h(\upsigma^i\upsigma^{j+1}(\alpha))=\upsigma^i h(\upsigma^{j+1}(\alpha)),$$
which implies that $\varphi$ acts on an element belonging to $M(n)$.

Furthermore, $f$ is equivariant since all the maps forming it are, and $\upsigma^i \circ f= h\circ \upsigma^i$ for all $i=0,\dots, n-1$ by the property indicated above along with the fact that $\upsigma^i$ commutes with $h$ at arity lower than $n$.

Now define $g=\id-d\circ f-f\circ d$ as its failure to be a homotopy. Clearly $g\circ d=d\circ g$. Moreover, for each $i=0,\dots, (n-1)$ we have
$$\upsigma^i \circ g=\upsigma^i - d \circ \upsigma^i \circ f  - \upsigma^i\circ f \circ d=\upsigma^i - d \circ h \circ \upsigma^i - h \circ  \upsigma^i \circ d=(\id-d\circ h-h\circ d)\circ\upsigma^i=0.$$

Now, take an arbitrary equivariant homotopy $k\colon V(n)\to V(n)$ between the zero map and the identity, that is, a map of degree $+1$ with $d\circ k +k\circ d=\id$. This can be obtained again using that $V(n)$ has trivial homology and using Maschke's theorem to get the equivariant part. Finally, define $h=f+g\circ k$ on $V(n)$.

Using the previous results we can check that the desired properties hold. It is a homotopy
$$
d \circ h + h\circ d= d \circ f +f\circ d+ d\circ g\circ k +g\circ k\circ d=\id - g+ g\circ (d \circ k+  k\circ d)=\id-g+g=\id.$$
If $i=0,\dots, n-1$, then
$$\upsigma^i \circ h= \upsigma^i \circ f= h\circ \upsigma^i.
$$
And it is equivariant since $f,g,k$ are.

\end{proof}

\begin{remark}
Dualizing the operad $\ope{C}_\infty$, we obtain the cooperad $\ope{coC}_\infty$; the duals of the cofaces and codegeneracies are maps
$$\upsigma_i=(\upsigma^i)^\vee \colon \ope{coC}_\infty(n)\to \ope{coC}_\infty(n+1),\;\;\;
\text{ and }
\updelta_i=(\updelta^i)^\vee \colon \ope{coC}_\infty(n)\to \ope{coC}_\infty(n-1)$$
for $ i=0,\dots, n$
satisfying the simplicial identities, except the ones involving two faces.
\end{remark}

For $C_\infty$-algebras and coalgebras the condition of (co)unitality can be expressed in terms of these (co)degeneracy maps.

\begin{proposition}\label{pro:uC_algebras}
For $A$ a differential graded vector space, the following three conditions are equivalent:
\begin{enumerate}
\item $A$ is an algebra over $\ope{uC}_\infty$.

\item $A$ is an algebra over $\ope{C}_\infty$ with a distinguished element $1\in A_0$, such that the following diagram commutes for all $n\geq 1$ and $i=0,\dots, n$:
$$
\begin{tikzcd}
\ope{C}_\infty(n+1)\tensor A^{\tensor n}
 \arrow{rr}{\id\tensor 1_i }
 \arrow{d}[swap]{\upsigma^i\tensor \id} 
&&
\ope{C}_\infty(n+1)\tensor A^{\tensor (n+1)}
\arrow{d}{\gamma_A}
\\
\ope{C}_\infty(n) \tensor A^{\tensor n}
\arrow{rr}{\gamma_A}
&&
A
\end{tikzcd}
$$

\item $A$ is an algebra over $\ope{C}_\infty$ with a distinguished element $1\in A_0$, such that it is a unit for the binary product, $t_2(1,-)=t_2(-,1)=\id$, and for $n\geq 2$ and $i=0,\dots,n$:
$$\ope{coLie}(n+1)\tensor A^{\tensor n}\xrightarrow{\iota \tensor 1_i} \Omega \ope{coLie}(n+1)\tensor A^{\tensor (n+1)}=\ope{C}_\infty(n+1)\tensor A^{\tensor (n+1)}\xrightarrow{\gamma_A} A$$
is the zero map.

\end{enumerate}

If any of these conditions holds, we say that $A$ is a \emph{unital} $C_\infty$-algebra. The dual statement for counital $\ope{coC}_\infty$-coalgebras also holds.

%Dually, for $C$ a differential graded vector space, the three following conditions are equivalent:
\end{proposition}

In the proposition above, the symbol $1_i$ indicates introducing the element $1$ between the $i$th and the $(i+1)$th factors.

\begin{proof}
The structure map $\gamma_A\colon \ope{uC}_\infty(n)\tensor A^{\tensor n}\to A$, evaluated at $u\in \ope{uC}_\infty(0)$, gives an element $1\in A_0$. Under that identification, the equivalence between \emph{(1)} and \emph{(2)} is an immediate consequence of the compatibility of the partial compositions of the operads with the algebraic structure.

Now we compare the diagram of \emph{(2)} with the row of maps of \emph{(3)}. For $n=1$, the commutativity of the diagram is equivalent to $1$ being a unit for the binary product. 

Fix $n\geq 2$ and a generator $s^{-1}\alpha\in s^{-1}\ope{coLie}(n+1)\subset \ope{C}_\infty(n+1)$.  Note that, by degree reasons $\upsigma^i(s^{-1}\alpha)=0$ for any $i$.
Inserting the element $s^{-1}\alpha$ along with $n$ arbitrary elements in $A$ in the diagram of \emph{(2)} gives two results. The upper path gives as a result the row of maps of \emph{(3)}, and the lower path gives zero. Therefore, we immediately see that \emph{(2)} implies \emph{(3)}.

For the opposite direction, just note that for checking that the diagram commutes it is enough to check it for the generators of the operad, since the maps of the diagram are compatible with operadic compositions. This, together with the argument above, shows that \emph{(3)} implies \emph{(2)} and finishes the proof.

\end{proof}

We define $\ope{L}_\infty^c$ as the free operad on symmetric generators $\uplambda_n$ of arity $n$ and degree $-1$, for every $n\geq 0$, with differential  

\begin{equation}\label{ap:eq:full-differential} 
d\uplambda_n=-\sum_{i=0}^n \sum_{\sigma\in \text{Sh}(i,n-i)} (\uplambda_{n-i+1}\circ_1 \uplambda_i)^\sigma.
\end{equation}

This is the differential graded operad encoding all the curved $L_\infty$ identities, with the unary and nullary brackets included among the generators. In particular,
$$
d\uplambda_0=-\uplambda_1(\uplambda_0),\;\;\; d\uplambda_1=-\uplambda_1(\uplambda_1(-))-\uplambda_2(\uplambda_0,-).$$

An algebra over $\ope{L}_\infty^c$ on a graded vector space with zero ambient differential is a curved $L_\infty$-algebra, when we identify the action of $\uplambda_0$ with the curvature and $\uplambda_1$ with the predifferential.  Up to filtrations and shifts, this is the same operad as \cite[Definition 2.48]{CCN21}. However, note that this operad is different in nature from the operad $\ope{L}_\infty$ defined at the beginning of the text: we have introduced new generators in arities 0 and 1, so the underlying vector spaces differ in each arity. In particular, unlike $\ope{L}_\infty= \Omega\ope{coCom}$, $\ope{L}^c_\infty$ is not, a priori, the cobar construction of a cooperad.

The usual cancellation of two successive tree expansions shows that
\eqref{ap:eq:full-differential} squares to zero. All sums on generators
are finite. Split this differential as
$d=d_{\mathrm{un}}+d_++d_c$: the first term is the part of the differential involving $\uplambda_1$, $d_+$ splits a positive vertex into two vertices of arity at
least two, and
\begin{equation}\label{ap:eq:curvature-part}
	d_c\uplambda_n=-\uplambda_{n+1}(\uplambda_0,-,\ldots,-)\quad(n\geq1),\qquad d_c\uplambda_0=0.
\end{equation}
In particular, $d_{\mathrm{un}}\uplambda_0=-\uplambda_1(\uplambda_0)$ and
$d_{\mathrm{un}}\uplambda_1=-\uplambda_1^2$. The graded suboperad generated by the $\uplambda_n$,
$n\geq2$, with differential $d_+$, is $\ope{L}_\infty$. In other words, for $n\geq 2$, we can see $\ope{L}_\infty(n)$ as those elements of $\ope{L}_\infty^c(n)$ formed by a linear combination of trees whose vertices have arity at least 2.

Let $(A,\partial)$ be an algebra over the operad $\ope{L}^c_\infty$. The generators $\uplambda_n\in \ope{L}^c_\infty(n)$ induce (symmetric) operations $\gamma_A(\uplambda_n;-,\dots,-)=\uplambda_n \colon A^{\tensor n}\to A$ for $n\geq 0$, which we denote by the same symbol (by abuse of notation). Then, with the appropriate identifications, $A$ is a curved $L_\infty$-algebra in the sense of \S \ref{sec:Lie}.

\begin{proposition}\label{pro:Lcinf_algebras}
An algebra $(A,\partial)$ over $\ope{L}^c_\infty$ is a curved $L_\infty$-algebra with curvature $\theta=\uplambda_0$, predifferential $\delta=\partial+\uplambda_1$ and brackets $\ell_n=\uplambda_n$.
\end{proposition}
\begin{proof}
Since $(A,\partial)$ is a differential graded algebra over $\ope{L}^c_\infty$, the structure map $\gamma_A$ is compatible with the differentials, that is, for each $n\geq 0$ the following diagram commutes
$$
\begin{tikzcd}
\ope{L}^c_\infty(n)\tensor A^{\tensor n} \arrow{r}{\gamma_A}
\arrow{d}[swap]{ d_{\ope{L}^c_\infty}\tensor \id + \id\tensor \partial_{A^{\tensor n}} }
&
A\arrow{d}{\partial}
\\
\ope{L}^c_\infty(n)\tensor A^{\tensor n} \arrow{r}{\gamma_A}
&
A
\end{tikzcd}
$$

Evaluating on a generator $\uplambda_n$ and arbitrary elements $x_1,\dots,x_n$ in $A$, the commutativity of the diagram reads as
\begin{align*}
	&(d_+\uplambda_n)(x_1,\dots,x_n) - \uplambda_1\uplambda_n(x_1,\dots,x_n)-\uplambda_{n+1}(\uplambda_0,x_1,\dots,x_n)\\
	&\quad-\uplambda_n(\uplambda_1x_1,x_2,\dots,x_n)+\dots-\uplambda_n(\partial x_1,x_2,\dots)+\dots= \partial \uplambda_n(x_1,\dots,x_n)
\end{align*}

Using the identifications of the statement and noting that $d_{\ope{L}_\infty}$ agrees with $d_+$ on the higher generators, we rewrite the equation above as
$$(d_{\ope{L}_\infty}\ell_n)(x_1,\dots,x_n)=\delta \ell_n(x_1,\dots,x_n)+\ell_{n+1}(\theta,x_1,\dots,x_n)+\ell_n(\delta x_1,x_2,\dots,x_n)+\dots$$
exhibiting $(A,\theta,\delta,\ell_2,\dots)$ as a curved $L_\infty$-algebra.

\end{proof}

Our main goal is to obtain a twisting morphism $\zeta\colon \ope{coC}_\infty\to \ope{L}_\infty$ making the square (\ref{eq:twisting_square}) commutative and compatible with the maps $\upsigma_i$, in a sense specified below.

Recall that $\ope{uC}_\infty$ has distinguished elements $t_n$ in arity $n$, which are $\SS_n$-invariant cycles generating the homology, with $t_0=u$ and $t_1=\id$.

\begin{theorem}\label{the:twisting_final}
There is a twisting morphism $\zeta\colon \ope{coC}_\infty\to \ope{L}_\infty$ with $p\zeta=\pi$ and $\zeta p^\vee=\iota$ whose associated operad morphism
$$\Phi^\zeta\colon \ope{L}_\infty \to \ope{C}_\infty\tensor_H \ope{L}_\infty$$
extends to a map of differential graded operads $\hat\Phi\colon \ope{L}_\infty^c \to \ope{uC}_\infty\tensor_H\ope{L}^c_\infty$ satisfying
$$
\hat\Phi(\uplambda_0)= u \tensor \uplambda_0, \;\;\; \text{ and } \hat\Phi(\uplambda_1)=\id \tensor \uplambda_1.
$$
The extension means that $\hat\Phi(\uplambda_n)=\Phi^\zeta(\ell_n)$ for $n\geq 2$, where $\ope{L}_\infty$ is seen as the graded suboperad of $\ope{L}^c_\infty$ generated by the $\uplambda_n=\ell_n$, $n\geq 2$ (it is not a differential graded suboperad, see (\ref{eq:tau})).
\end{theorem}

\begin{proof}
The idea of the proof is to start with $\Phi^{(1)}(\uplambda_n) = t_n \otimes \uplambda_n$, which does not commute with the differentials. Then, by induction on the number of vertices of the trees in the target $\ope{L}_\infty^c$, we modify $\Phi^{(n)}$ using the homotopy $h$ from Lemma \ref{lem:unital contraction} so that in the limit, we get $\widehat\Phi$ compatible with the differentials and satisfying the desired properties at all stages.

The formulas $t_n\circ_1 t_0=t_{n-1}$ and $t_n\circ_1 t_1=t_1\circ_1 t_n=t_n$ have as a consequence that $\Phi^{(1)}(d_c\uplambda_n) = t_n \otimes d_c \uplambda_n$ and $\Phi^{(1)}(d_\mathrm{un}\uplambda_n) = t_n \otimes d_\mathrm{un}\uplambda_n$ and, therefore, only the compatibility with $d_+$ fails. 

Let us consider the decreasing filtration on $\ope{L}^c_\infty$ such that $F^i \ope{L}^c_\infty$ is spanned by the trees with at least $i$ vertices.
Since all the generators of the operad have degree $-1$, we have that a tree of $i$ vertices has degree $-i$, so $F^i \ope{L}^c_\infty=(\ope{L}^c_\infty)_{\leq -i}$.

 We iteratively construct $\Phi^{(n)}$ such that $\Phi^{(n)}(d_+\uplambda_m)- (d_{\ope{uC}_\infty}+d_+)\Phi^{(n)}(\uplambda_m) \in \ope{uC}_\infty (m) \otimes F^{n+1}\ope{L}^c_\infty(m)$ for all $m$. Furthermore, the sequence stabilizes in each arity: a tree with $m$ inputs and all vertices of arity at least two has at most $m-1$ vertices, thus no infinite sums are needed. This procedure will therefore produce our desired $\widehat\Phi$.

To be precise, for each $n\geq1$, we construct inductively a morphism of graded operads
\[
\Phi^{(n)}\colon \ope{L}^c_\infty \longrightarrow\ope{uC}_\infty\otimes_H \ope{L}^c_\infty
\]
satisfying the following conditions:
\begin{enumerate}
	\item The images of the nullary and unary generators are fixed:
	\[
	\Phi^{(n)}(\uplambda_0)=u\otimes \uplambda_0,
	\qquad
	\Phi^{(n)}(\uplambda_1)=\id\otimes \uplambda_1.
	\]
	
	\item The normalization holds:
	\[
	(p\otimes\id_{ \ope{L}^c_\infty})\Phi^{(n)}=\id_{\ope{L}^c_\infty}.
	\]
	
	\item For every $m\geq2$, the image $\Phi^{(n)}(\uplambda_m)$ is
	a sum of terms whose trees in the $\ope{L}_\infty^c$-factor
	have only vertices of arity at least two.
	
	\item The map commutes on the nose with the unary and curvature
	parts of the differential:
	\begin{gather*}
		(\id_{\ope{uC}_\infty }\otimes d_{\mathrm{un}})\Phi^{(n)}
		=\Phi^{(n)}d_{\mathrm{un}},
		\\
		(\id_{\ope{uC}_\infty}\otimes d_c)\Phi^{(n)}
		=\Phi^{(n)}d_c.
	\end{gather*}
	
	\item For every $m\geq0$, the full differential defect satisfies
	\[
	\Phi^{(n)}(d \uplambda_m)
	-d \Phi^{(n)}(\uplambda_m)
	\in
	\ope{uC}_\infty(m)\otimes F^{n+1}\ope{L}^c_\infty(m).
	\]
\end{enumerate}

Moreover, consecutive approximations agree in the previously
constructed components: for $n\geq2$ and every $m\geq0$,
\[
\bigl(\Phi^{(n)}-\Phi^{(n-1)}\bigr)(\uplambda_m)
\in
\ope{uC}_\infty(m)\otimes F^n\ope{L}_\infty^c(m).
\]

The base case $n=1$ clearly holds. Suppose that it holds for $n\geq 1$. Let us write
$$E=\Phi^{(n)}\circ d - d\circ \Phi^{(n)}$$
 for the error map, that is, the linear map of degree $-1$ that measures the defect of compatibility with the differential.
 
 We first establish some properties of this error map.
 
 \begin{enumerate}
 
 \item[\emph{i})] Since both differentials square to zero, we immediately see that
  $$d\circ E+E\circ d=0.$$
  
  \item[\emph{ii})] By (4), the compatibility with $d_c$ and $d_{\mathrm{un}}$ already holds, thus
  $$E=\Phi^{(n)}\circ d_+ -(d_{\ope{uC}_\infty}+d_+)\circ\Phi^{(n)}.$$
  
  \item[\emph{iii})] In particular, because of $(1)$, $E(\uplambda_0)=E(\uplambda_1)=0$.
  
  \item[\emph{iv})] By the condition (5), the image of $E$ falls into $\ope{uC}_\infty\tensor F^{n+1}\ope{L}^c_\infty$.
  
  \item[\emph{v})] The property (3) along with \emph{ii}) implies that $E$ introduces no new vertices $\uplambda_0$ or $\uplambda_1$. In particular, $E(\uplambda_m)$ contains no element $\uplambda_0$ nor $\uplambda_1$ in its $\ope{L}^c_\infty$-component.

  \item[\emph{vi})] The map $E$ is a derivation along $\Phi^{(n)}$. This means that
  $$E(\alpha \circ_i \beta)= E(\alpha)\circ_i \Phi^{(n)}(\beta)+ (-1)^{\abs{\alpha}} \Phi^{(n)}(\alpha)\circ_i E(\beta).$$

 \end{enumerate}
 
Write $e_m\in \ope{uC}_\infty(m)\tensor F^{n+1}\ope{L}^c_\infty(m)$ for the component of $E(\uplambda_m)$ where the $\ope{L}^c_\infty$-factor has exactly $n+1$ vertices; in other words the part that lies in $\ope{uC}_\infty(m)_{n-1} \tensor \ope{L}^c_\infty(m)_{-n-1}$. In general, we say `the component with $n+1$ vertices' and use the notation $[-]_{n+1}$ to refer to such part of an expression.
For example, $e_m=[E(\uplambda_m)]_{n+1}$.
 The element $e_m$ is exactly the part that we want to eliminate in the next step.
 
 We now run an obstruction-theoretic argument similar to the one in the proof of Proposition \ref{pro:zeta_choice}, but this time with the chosen homotopy $h$ from Lemma \ref{lem:unital contraction}. Define

$$\Phi^{(n+1)}(\uplambda_m) = \Phi^{(n)}(\uplambda_m)+(h\otimes \id_{\ope{L}_\infty^c})e_m \quad(m\geq2),  $$

and extend it as a morphism of graded operads, while leaving the images of $\uplambda_0, \uplambda_1$ unchanged. 
 We check that conditions $(1)$ to $(5)$ are satisfied for $\Phi^{(n+1)}$.

Condition (1) holds by construction.

Condition~(2) follows from $ph=0$, since
$$
(p\otimes\id)(h\otimes\id)e_m=0.
$$

We now verify condition (3) for $\Phi^{(n+1)}(\uplambda_m)= \Phi^{(n)}(\uplambda_m)+(h\tensor \id)e_m$.

By the property \emph{v}), $E(\uplambda_m)$ contains no element $\uplambda_0$ or $\uplambda_1$, i.e., it is a sum of trees whose vertices have arity at least two on its $\ope{L}^c_\infty$-factor and so is $e_m$. When we apply $h\tensor \id$, we only modify the $\ope{uC}_\infty$-factor; therefore $(h\tensor \id)e_m$ is a sum of terms whose trees have only vertices of arity at least two. The same holds for $\Phi^{(n)}(\uplambda_m)$, by (3).

We now verify condition (4). Since $\Phi^{(n+1)}$ is a morphism of graded operads and both $d_{\mathrm{un}}$ and $d_c$ are derivations, it suffices to check their
compatibility on generators.

First, notice that $E(\uplambda_2)=0$, since $d_+\uplambda_2=0$ and $dt_2=0$. In particular, the images of $\uplambda_0, \uplambda_1$ and $\uplambda_2$ are unchanged. As the unary and curvature parts of the differentials of $\uplambda_0,\uplambda_1$ involve only these generators, their compatibility is preserved.

We next consider the unary part for $m\geq2$.
By condition (3), every tree in the $\ope{L}^c_\infty$-factor of $\Phi^{(n+1)}(\uplambda_m)$ has all vertices of arity at least two. The unary insertions along internal edges therefore cancel out (notice this would not be the case with unary vertices). The remaining insertions give
\[
(\id\otimes d_{\mathrm{un}})
\Phi^{(n+1)}(\uplambda_m)
=
-(\id\otimes \uplambda_1)\circ_1\Phi^{(n+1)}(\uplambda_m)
-\sum_{i=1}^m
\Phi^{(n+1)}(\uplambda_m)\circ_i(\id\otimes \uplambda_1).
\]
Since $\Phi^{(n+1)}(\uplambda_1)=\id\otimes \uplambda_1$ and
$\Phi^{(n+1)}$ preserves operadic compositions,
the right-hand side equals
$\Phi^{(n+1)}(d_{\mathrm{un}}\uplambda_m)$.
This proves unary compatibility.

We now verify compatibility with $d_c$ on the generators $\uplambda_m$ with $m\geq2$. We want to prove that
\[
(\id\otimes d_c)\Phi^{(n+1)}(\uplambda_m)-\Phi^{(n+1)}(d_c\uplambda_m)=0.
\]
Since $d_c\uplambda_m=-\uplambda_{m+1}\circ_1\uplambda_0$ and the image of $\uplambda_0$ is unchanged, substituting the definition of $\Phi^{(n+1)}$ gives
\begin{align*}
	&(\id\otimes d_c)\Phi^{(n+1)}(\uplambda_m)-\Phi^{(n+1)}(d_c\uplambda_m)\\
	&=(\id\otimes d_c)\Phi^{(n)}(\uplambda_m)-\Phi^{(n)}(d_c\uplambda_m)
	\quad-(h\otimes d_c)e_m
	\quad+\bigl((h\otimes\id)e_{m+1}\bigr)\circ_1( u\otimes \uplambda_0).
\end{align*}
The first two terms cancel by condition~(4) for $\Phi^{(n)}$. We therefore need to show that the remaining two terms cancel each other out.

The compatibility $h\upsigma^0=\upsigma^0 h$ from Lemma \ref{lem:unital contraction} says that $h(\alpha\circ_1  u)=(h\alpha)\circ_1 u$ for any $\alpha\in \ope{uC}_\infty(m+1)$ (note that by the property \emph{v}), $e_{m+1}$ is formed by trees with vertices of arity at least two, so we can consider that its $\ope{L}_\infty^c$-factor lives in $\ope{L}_\infty$). It follows that
\[
\bigl((h\otimes\id)e_{m+1}\bigr)\circ_1( u\otimes \uplambda_0)=(h\otimes\id)\bigl(e_{m+1}\circ_1( u\otimes \uplambda_0)\bigr).
\]
Combining these identities, we can rewrite the curvature defect as
\begin{align*}
	&(\id\otimes d_c)\Phi^{(n+1)}(\uplambda_m)-\Phi^{(n+1)}(d_c \uplambda_m)\\
	&\quad=(h\otimes\id)\Bigl(e_{m+1}\circ_1( u\otimes \uplambda_0)-(\id \otimes d_c)e_m\Bigr).
\end{align*}
It therefore suffices to prove that
\[
(\id \otimes d_c)e_m=e_{m+1}\circ_1( u\otimes \uplambda_0).
\]

To establish this, we apply the identity \emph{i}), $d\circ E+E\circ d=0$, to the element $\uplambda_m$.
On $\ope{L}^c_\infty(m)$ consider those trees with $n+2$ vertices, no element $\uplambda_1$ and exactly one element $\uplambda_0$; denote by $W$ the subspace spanned by these trees. This induces a projection 
$$\mathrm{pr}_W\colon \ope{uC}_\infty(m)\tensor \ope{L}^c_\infty(m)\to \ope{uC}_\infty(m)\tensor W.$$

 In particular, by \emph{i}),  $\mathrm{pr}_W(d(E(\uplambda_m))+E(d(\uplambda_m)))$ has to vanish.
 
 Since the differential increases the number of vertices, we only have to consider the terms with the lowest number of vertices: this means $\mathrm{pr}_W(d(E(\uplambda_m)))=\mathrm{pr}_W(d(e_m))$. By \emph{v}), $e_m$ contains no element $\uplambda_0$, so the only way it can get one is via the differential $d_c$. So from the previous expression only  $(\id\tensor d_c)e_m$ survives.
 
 For the second term $\mathrm{pr}_W(E(d(\uplambda_m)))$, again by \emph{v}) we see that $E$ introduces no $\uplambda_0$, so we can only get one via $d_c$, and the previous expression is equal to
 $$\mathrm{pr}_W(E(d_c(\uplambda_m)))=-\mathrm{pr}_W(E(\uplambda_{m+1}\circ_1\uplambda_0)).$$
 
 Using that  $E$ is a derivation along $\Phi^{(n)}$ by \emph{vi}), that $E(\uplambda_0)=0$ by \emph{iii}) and that $\Phi^{(n)}(\uplambda_0)=u\tensor \uplambda_0$ by $(1)$, we deduce that the expression above is equal to
 $$ -\mathrm{pr}_W( E(\uplambda_{m+1})\circ_1 (u\tensor \uplambda_0)).$$
 
 Since we only consider elements with $n+2$ vertices, we can replace $E(\uplambda_{m+1})$ by $e_{m+1}$ above. We conclude that
 $$ (\id\tensor d_c)e_m-e_{m+1}\circ_1 (u\tensor\uplambda_0)=0,$$
 which proves condition (4).

 Finally, we prove (5), that is, that the failure of $\Phi^{(n+1)}$ to commute with the differential lives in $\ope{uC}_\infty\tensor_H F^{n+2}\ope{L}^c_\infty$.

We expand the expression of the compatibility with the differentials and check that the new defect is in $\ope{uC}_\infty \otimes_H F^{n+2} \ope{L}^c_\infty$.

\begin{align*}
	&\Phi^{(n+1)}(d \uplambda_m)
	-d\Phi^{(n+1)}(\uplambda_m)
	\\
	&\quad=
	E(\uplambda_m)
	+\bigl(\Phi^{(n+1)}-\Phi^{(n)}\bigr)(d \uplambda_m)
\quad
	-\bigl(
	d_{\ope{uC}_\infty}\otimes\id
	+\id\otimes d_{\ope{L}^c_\infty}
	\bigr)
	(h\otimes\id )e_m
	\\
	&\quad=
	E( \uplambda_m)
	+\bigl(\Phi^{(n+1)}-\Phi^{(n)}\bigr)(d \uplambda_m)
	\qquad
	-(d_{\ope{uC}_\infty} h\otimes\id)e_m
	+(h\otimes d_{\ope{L}^c_\infty})e_m
	\\
	&\quad=
	E(\uplambda_m)
	+\bigl(\Phi^{(n+1)}-\Phi^{(n)}\bigr)(d \uplambda_m)
	\quad
	-\bigl(
	(\id-t p-h  d_{\ope{uC}_\infty})\otimes\id
	\bigr)e_m
	+(h\otimes d_{\ope{L}^c_\infty})e_m
		\\
	&\quad=
	E(\uplambda_m)
	+\bigl(\Phi^{(n+1)}-\Phi^{(n)}\bigr)(d \uplambda_m)
	-e_m 
	+(tp\tensor \id)e_m 
	+(hd_{\ope{uC}_\infty}\tensor \id)e_m
	+(h\otimes d_{\ope{L}^c_\infty})e_m.
\end{align*}

We now analyze the component with $n+1$ vertices of the expression above: we show that it vanishes, or equivalently, that the expression belongs to $\ope{uC}_\infty(m) \tensor F^{n+2}\ope{L}_\infty^c(m)$.

By definition, $[E(\uplambda_m)]_{n+1}=e_m$, so the difference has no component with $n+1$ vertices. It remains to show that the same happens for the rest of the terms.

\textit{The term $(h\otimes d_{\ope{L}^c_\infty})e_m$:}

Since $d_{\ope{L}^c_\infty}$ increases the number of vertices by exactly $1$, these terms have at least $n+2$ vertices.

\textit{The term $(tp \otimes \id)e_m$:}

Since $(p\otimes\mathrm{id})\Phi^{(n)}=\mathrm{id}$ by (2) and $p\otimes\mathrm{id}$ commutes with the differentials, we have $ (p\otimes\mathrm{id})E=0$, hence $(p\otimes\mathrm{id})e_m=0$.

\textit{The term 	$\bigl(\Phi^{(n+1)}-\Phi^{(n)}\bigr)(d \uplambda_m)$:}

For each generator, its images under $\Phi^{(n+1)}$ and $\Phi^{(n)}$ coincide in the components with at most $n$ vertices in the target. Since both maps preserve operadic compositions, their difference on a two-vertex expression consists of terms involving a correction with at least $n+1$ vertices composed with a generator image having at least one vertex. Such terms therefore have at least $n+2$ vertices. As $d\uplambda_m$ is a sum of two-vertex expressions, we conclude that
\[
\bigl(\Phi^{(n+1)}-\Phi^{(n)}\bigr)(d\uplambda_m)
\in \ope{uC}_\infty \otimes_H F^{n+2}\ope{L}^c_\infty.
\]

\textit{The term  $(hd_{\ope{uC}_\infty}\otimes \id)e_m$:}

Recall from \emph{vi}) that $E$ is a derivation along $\Phi^{(n)}$, and $d \uplambda_m$ is given by sums of two-vertex terms, thus
$E(d\uplambda_m)$ expands as a sum of compositions of terms with at least $n+1$ vertices and terms with at least one vertex. Hence
$$[E(d\uplambda_m)]_{n+1}=0.$$

Applying the identity \emph{i}), $d\circ E+E\circ d=0$ to $\uplambda_m$, we get that
$$0=[E(d \uplambda_m)]_{n+1}=[ d E(\uplambda_m)]_{n+1}=[ (d_{\ope{uC}_\infty}\tensor \id)E(\uplambda_m)]_{n+1}
=
[ (d_{\ope{uC}_\infty}\tensor \id)e_m]_{n+1},
$$
where the last equalities come from the fact that $d_{\ope{L}_\infty^c}$ increases the number of vertices and that $e_m$ is the term with the lowest number of vertices in $E(\uplambda_m)$. In particular, $(hd_{\ope{uC}_\infty}\otimes\id)e_m=0$, and the component with $n+1$ vertices of the expression above vanishes, which proves (5).

Every tree in $e_m$ has $n+1$ vertices of arity $\geq2$ and $m$ leaves, so
$e_m=0$ for $n\geq m-1$. Hence $\Phi^{(n)}(\uplambda_m)$ is constant for
$n\geq m-1$, and we put $\hat\Phi(\uplambda_m):=\Phi^{(m-1)}(\uplambda_m)$. For
$n\geq m$, the map $\hat\Phi$ agrees with $\Phi^{(n)}$ on
$\uplambda_0,\dots,\uplambda_{m+1}$, which are all the generators occurring in
$\uplambda_m$ and $d\uplambda_m$. Hence
$\hat\Phi(d\uplambda_m)-d\hat\Phi(\uplambda_m)\in\ope{uC}_\infty(m)\tensor F^{n+1}\ope{L}^c_\infty(m)$
for every $n\geq m$, so it vanishes.

The induction process constructs an operad morphism $\hat\Phi$. 
By conditions (3) and (4), restricting $\widehat\Phi$ to the generators $\uplambda_m$ with $m\geq2$ gives a differential graded operad morphism
\[
\Phi^\zeta\colon\ope{L}_\infty\longrightarrow\ope{C}_\infty\otimes_H\ope{L}_\infty,
\]
where the $\ope{L}_\infty$ factors carry the differential $d_+$. Indeed, its differential compatibility follows by subtracting the unary and curvature compatibilities from the full differential compatibility. Under the identification $\ope{C}_\infty=(B\ope{Lie})^\vee$, this morphism corresponds to a twisting morphism $\zeta\colon\ope{coC}_\infty=B\ope{Lie}\to\ope{L}_\infty$. The normalization condition (2) implies that $(p\otimes\id)\Phi^\zeta=\id$, which translates into $\zeta p^\vee=\iota$.

Finally, a tree with $r$ vertices in $B\ope{Lie}(m)$ has degree $r-m+1$, whereas $\ope{Lie}(m)$ is concentrated in degree $1-m$. Since $p\zeta$ has degree $-1$, it vanishes unless $r=1$. Thus $p\zeta$ is supported on the cogenerators, and its twisting equation says that $p\zeta=f\pi$ for an operad endomorphism $f$ of $\ope{Lie}$. Since $\widehat\Phi(\uplambda_2)=t_2\otimes \uplambda_2$, the binary component of $f$ is the identity. As $\ope{Lie}$ is generated by this binary operation, $f=\id$ and hence $p\zeta=\pi$.

\end{proof}

\begin{remark}
Counital coalgebras cannot be encoded through a cooperad
$\ope{uC}_\infty^\vee$. When $\P(0)\neq0$, the dual of the composition of $\P$
lands in an infinite product, because an element of $\P(n)$ can be written as a composite
along infinitely many trees with nullary vertices. For instance, in
$\ope{uC}_\infty$,
$$
t_2=(t_2\circ_2t_2)\circ_3u=((t_2\circ_2(t_2\circ_2t_2))\circ_3u)\circ_3u=\cdots,
$$
so the decomposition of $t_2^\vee$ would contain infinitely many terms. We
therefore use coalgebras over the \emph{operad} $\ope{uC}_\infty$
(Definition \ref{def:coalg}). By Proposition \ref{pro:uC_algebras}, they are
the $\ope{coC}_\infty$-coalgebras with a counit $\varepsilon$ such that
$(\id\tensor\varepsilon_{i+1})\Delta_{n+1}=(\upsigma_i\tensor\id)\Delta_n$, for $n\geq1$ and
$0\leq i\leq n$.
\end{remark}

We will use this special twisting morphism to extend the results of \S\ref{sec:Uncurvedconvolutionalgebras} to the curved setting.
In particular, for a counital coalgebra $C$ over $\ope{coC}_\infty$ and a curved $L_\infty$-algebra $L$, we will give the vector space $\Hom(C,L)$ the structure of a curved $L_\infty$-algebra, which we call the \emph{convolution algebra} and denote by $\Hom^\zeta(C,L)$.

\begin{theorem}\label{the:Hom_curved}
 Given $(C,d_C,\varepsilon) \in \cat{coC}_\infty^u$ and $(L,\theta,d_L)\in \cat{L}_\infty^c$, the graded vector space $\Hom(C,L)$, with the filtration $\{\Hom(C,F^nL)\}_{n\geq1}$, is an object in $\cat{L}_\infty^c$, which we denote by $\Hom^\zeta(C,L)$. Its structure is given as follows: the curvature is the map
$$\Theta=\theta\cdot \varepsilon \colon C\to L,$$
the predifferential of a map $\varphi\in\Hom(C,L)$ is given by
$$D\varphi=d_L\circ \varphi -(-1)^{\abs{\varphi}}\varphi\circ d_C\colon C\to L$$
and the higher bracket of maps $\varphi_1,\dots,\varphi_n$, for $n\geq 2$, is given by
$$ C
\xrightarrow{\Delta_n}
\ope{coC}_\infty(n)\tensor C^{\tensor n}
\xrightarrow{ \zeta \tensor \varphi_{1}\tensor\cdots\tensor \varphi_{n} } 
\ope{L}_\infty(n)\tensor L^{\tensor n}
\twoheadrightarrow
 \ope{L}_\infty(n) \tensor_{\SS_n} L^{\tensor n}
\xrightarrow{\gamma} L.
$$

\end{theorem}
\begin{proof}

We regard $L$ as an algebra over $\ope{L}^c_\infty$ with zero ambient differential, and operations $\uplambda_0=\theta, \uplambda_1=d_L$ and $\uplambda_n$ agreeing with the higher brackets, for $n\geq 2$. Similarly, since $C$ is counital, by Definition \ref{def:coalg} and Proposition \ref{pro:uC_algebras} it is a coalgebra over $\ope{uC}_\infty$, with $\Delta(u\tensor-)=\varepsilon$. By Lemma \ref{lem:Had}, the evaluation makes $\Hom(C,L)$ an algebra over $\ope{uC}_\infty\tensor_H\ope{L}^c_\infty$, whose ambient differential is given by
$$\varphi\mapsto-(-1)^{\abs{\varphi}}\varphi\circ d_C,$$
since the differential $d_L$ has been absorbed into the $\ope{L}^c_\infty$-structure of $L$. We pull this structure back along $\hat\Phi$, and we denote by $\{\Uplambda_n\}_{n\geq0}$ the resulting operations.

By Theorem \ref{the:twisting_final},
$$\Uplambda_0=\uplambda_0\cdot\varepsilon=\theta\cdot\varepsilon,\qquad
\Uplambda_1(\varphi)=\uplambda_1\circ\varphi=d_L\circ\varphi.$$
For $n\geq2$ we have $\hat\Phi(\uplambda_n)=\sum_\alpha \alpha\tensor\zeta(\alpha^\vee)$, with
$\alpha$ running over a basis of $\ope{C}_\infty(n)$. Under
$\ope{C}_\infty(n)^\vee=\ope{coC}_\infty(n)$, the maps $\Delta(\alpha\tensor-)$
assemble into $\Delta_n$, which gives the  formula for $\Uplambda_n$.

Finally, using Proposition \ref{pro:Lcinf_algebras}, we can identify the structure of algebra over the operad $\ope{L}^c_\infty$ of  $(\Hom(C,L),\{ \Uplambda_n\}_{n\geq 0})$ with a structure of a curved $L_\infty$-algebra. The curvature $\Theta$ agrees with $\Uplambda_0$ and the predifferential is the sum of $\Uplambda_1$ and the ambient differential, which gives the structure of the statement.

Moreover, the argument of Proposition \ref{pro:convolution_complete} directly extends to this case, and shows that the filtration of $L$ induces a filtration of $\Hom(C,L)$ which makes it a complete curved $L_\infty$-algebra.
\end{proof}

The identity $p\zeta=\pi$ also allows us to deal with the case of the target being a curved Lie algebra, rather than an $L_\infty$ one.

\begin{corollary}\label{cor:Hom_curved}
If $C\in\cat{coC}^u_\infty$ and $L\in \cat{Lie}^c$, then $\Hom^\pi(C,L)$ is an object in $\cat{L}^c_\infty$, with the same formulas as above, but using the twisting morphism $\pi\colon \ope{coC}_\infty\to \ope{Lie}$.
\end{corollary}
\begin{proof}
Regard $L$ as the curved $L_\infty$-algebra $p^*L$, with $\ell_n=0$ for
$n\geq3$. The brackets of $\Hom^\zeta(C,p^*L)$ come from
$(\id\tensor p)\Phi^\zeta=\Phi^{p\zeta}=\Phi^\pi$, and the curvature and the
differential are those of Theorem \ref{the:Hom_curved}.
\end{proof}

We study some examples of this construction. First we extend Example \ref{exa:C_1}.

\begin{example}
Let $C=\one\in\cat{coC}_\infty^u$, with counit $\varepsilon=\id\colon\one\to \kk$. Then, for each $L\in \cat{L}^c_\infty$, we have an isomorphism of curved $L_\infty$-algebras
$$
\Hom^\zeta(\one,L)\cong L
$$
given by evaluation at 1. Note that the curvature on the left-hand side is the map $\theta\cdot \varepsilon$.

\end{example}

\begin{example}
Suppose that $C$ is a counital coalgebra which is strictly cocommutative, that is, $C\in\cat{coCom}^u$; in other words, its higher comultiplications vanish. If $L$ is a curved Lie algebra, then the higher brackets in the convolution algebra vanish. Hence
$$\Hom^\pi(C,L)$$
is an object in $\cat{Lie}^c$, with curvature $\theta\cdot \varepsilon$ and the Lie bracket of the maps $\varphi_1,\varphi_2$ given by
$$\ell_2(\varphi_1\tensor\varphi_2)=[-,-]\circ(\varphi_1\tensor\varphi_2)\circ\Delta_2\colon C\to L.$$

\end{example}

\subsubsection{Tensor product and exponential law in the counital/curved setting}

The goal of this subsection is to show that there is a notion of tensor product of $C_\infty$-coalgebras which respects the counits.

First, consider the family of maps of degree 0
$$\uptau_i\colon \ope{L}_\infty(n)\to \ope{L}_\infty(n+1)$$
for $i=0,\dots, n$, which sends a tree in $\ope{L}_{\infty}(n)$ to a sum (with the corresponding sign) over all the vertices of the tree, grafting a new leaf, labeled $i+1$, at each vertex. In particular, on the generators $\ell_n$ we have that $\uptau_i(\ell_n)=\ell_{n+1}$ for any $i$ (since the operations are symmetric).

The interpretation of this map is the following one: given an element $\alpha\in \ope{L}_\infty(n)\subset \ope{L}^c_\infty(n)$, the curvature part $d_c\alpha$ of its differential is obtained, up to sign, by applying $\uptau_0$ and inserting $\uplambda_0$ in the first input:
\begin{equation}\label{eq:tau}
-d_c=(-\circ_1\uplambda_0)\uptau_0\colon\ope{L}_\infty(n)\to \ope{L}^c_\infty(n).
\end{equation}
Here we are identifying the elements $\ell_n=\uplambda_n$ whenever $n\geq 2$, so $\ope{L}_\infty\subset \ope{L}^c_\infty$ is considered as a graded suboperad on positive arities.

As a consequence of Theorem \ref{the:twisting_final}, we can study the compatibility of the operad morphism $\Phi^\zeta$ with the maps $\uptau_i$ and $\upsigma^i$.

\begin{lemma}\label{lem:uptau}
For each $n\geq 2$ and $i=0,\dots, n$, we have
$$(\upsigma^i \tensor \id)\Phi^\zeta(\ell_{n+1})=\pm(\id\tensor \uptau_i)\Phi^\zeta(\ell_{n})
\in \ope{C}_\infty(n)\tensor \ope{L}_\infty(n+1),
$$
where the sign is explained in the proof.
\end{lemma}

\begin{proof}
We use the notation from  the proof of Theorem \ref{the:twisting_final}. Recall that the property (4) holds for $\hat\Phi$, which implies that
$(\id\tensor d_c)\hat\Phi(\uplambda_n)=\hat\Phi(d_c\uplambda_n)$. We rewrite both sides of this equation. Denote by $j\colon \ope{L}_\infty(n+1)\to \ope{L}^c_\infty(n)$ the map $j(x)=x\circ_1\uplambda_0$. By (\ref{eq:tau}),
$$
-(\id\tensor d_c)\hat\Phi(\uplambda_n)=(\id\tensor j\uptau_0)\hat\Phi(\uplambda_n)=\pm
(\id \tensor j) ((\id\tensor \uptau_0)\hat\Phi(\uplambda_n)),$$
where the Koszul sign appears since $j$ inserts $\uplambda_0$, of odd degree, so it has to pass through the elements of $\ope{C}_\infty(n)$: the sign is $(-1)^{\abs{a}}$ on a summand $a\tensor b$, with $a\in\ope{C}_\infty(n)$.

On the other hand, since $-d_c\uplambda_n=\uplambda_{n+1}\circ_1\uplambda_0$ and $\hat\Phi$ commutes with operadic compositions, we have
$$
-\hat\Phi(d_c\uplambda_n)=\hat\Phi(\uplambda_{n+1}\circ_1\uplambda_0)=\hat\Phi(\uplambda_{n+1})\circ_1(u\tensor \uplambda_0)=(\id\tensor j)((\upsigma^0\tensor \id)\hat\Phi(\uplambda_{n+1})).$$

Finally we claim that we can remove the map $(\id\tensor j)$ from both sides of the equality: the reason is that, by the property (3) of the proof of Theorem \ref{the:twisting_final}, $\hat\Phi$ introduces no element $\uplambda_0$, and neither does $\uptau_0$, so $j$ is injective over those objects. Therefore
$$ (\upsigma^0\tensor \id)\hat\Phi(\uplambda_{n+1})= \pm (\id\tensor \uptau_0)\hat\Phi(\uplambda_n).$$

Since no element $\uplambda_1, \uplambda_0$ appears in the equation above we can replace the $\uplambda$'s by $\ell$'s and $\hat\Phi$ by $\Phi^\zeta$.

Finally, because of the symmetry of $\ell_{n+1}$ the same equation applies to an arbitrary index $i$.
\end{proof}

Recall the general construction developed in \S\ref{sec:tensor}. We apply that construction to the twisting morphism $\zeta\colon \ope{coC}_\infty\to \ope{L}_\infty$. The construction produces a morphism of cooperads
$$\hat\nu\colon \ope{coC}_\infty \tensor_H\ope{coC}_\infty\to \ope{coC}_\infty$$
or dually, an operad morphism
$\ope{C}_\infty\to \ope{C}_\infty\tensor_H\ope{C}_\infty$. We can extend it to a map including the nullary part by declaring
$$\tilde\nu\colon \ope{uC}_\infty\to \ope{uC}_\infty\tensor_H\ope{uC}_\infty,\;\;\; \tilde\nu (u)=u\tensor u$$
and the map above in positive arities. We will check that this map is compatible with the operadic structure.

\begin{proposition}\label{pro:unital_diagonal}
The map $\tilde\nu$ is a morphism of operads.
\end{proposition}
\begin{proof}
We only have to check the compatibility with respect to the nullary element $u\in \ope{uC}_\infty(0)$. Equivalently, we can prove that $\tilde\nu$ commutes with the codegeneracies $\upsigma^i$, that is, $(\upsigma^i\tensor\upsigma^i)\tilde\nu=\tilde\nu\upsigma^i$.

We first apply Lemma \ref{lem:uptau} twice. Applying it to the first factor we obtain, for $n\geq 2$ and $i=0,\dots,n$,
$$(\upsigma^i \tensor \upsigma^i \tensor \id)(\id\tensor \hat\Phi)\hat\Phi(\ell_{n+1})=
\pm(\id\tensor (\upsigma^i\tensor\id)\hat\Phi\uptau_i)\hat\Phi(\ell_n).$$
If we now postcompose with the operad morphism $p\colon \ope{L}_\infty\to \ope{Lie}$, the right-hand side vanishes. Indeed, for a tree $T\in\ope{L}_\infty(n)$, $\uptau_i(T)$ is a sum over the vertices of $T$, where the new leaf is attached to that vertex. Applying Lemma \ref{lem:uptau} to that vertex, of arity $k$, we get trees in the image of $\uptau_0$ on $\ope{L}_\infty(k)$, which all have a vertex of arity at least $3$, and $p$ vanishes on them. Therefore
$$(\upsigma^i\tensor \upsigma^i\tensor p)\circ(\id\tensor \hat\Phi)\circ\hat\Phi(\ell_{n+1})=0$$
for all $n\geq 2$.

We relate this with the map $\tilde\nu$. Since $p\zeta=\pi$, we have $(\id\tensor\id\tensor p)(\id\tensor \hat\Phi)\hat\Phi=(\id\tensor\Phi^\pi)\Phi^\zeta$, which by the construction of $\tilde\nu$ (see (\ref{eq:nu_formula})) is equal to $(\tilde\nu\tensor\id)\Phi^\pi$. Moreover $\Phi^\pi(\ell_{n+1})=\sum_\beta \beta\tensor\pi(\beta^\vee)$, where $\beta$ runs over a basis of $s^{-1}\ope{coLie}(n+1)$, and the elements $\pi(\beta^\vee)\in\ope{Lie}(n+1)$ are linearly independent. We conclude that $(\upsigma^i\tensor\upsigma^i)\tilde\nu$ is zero on the generators of the operad $\ope{C}_\infty$ of arity at least $3$, that is,
$$s^{-1}\ope{coLie}(n)\subset \ope{C}_\infty(n)\xrightarrow{\tilde\nu} \ope{C}_\infty(n)\tensor\ope{C}_\infty(n)\xrightarrow{\upsigma^i\tensor\upsigma^i} \ope{C}_\infty(n-1)\tensor\ope{C}_\infty(n-1)$$
is the zero map for $n\geq 3$. For $n=2$, we directly check that $\tilde{\nu}(t_2)=t_2\tensor t_2$
(this is a consequence of the normalization (2) in the proof of Theorem \ref{the:twisting_final}). So we have
$$\tilde\nu(\upsigma^i(t_2))=\tilde\nu(\id)=\id\tensor \id=\upsigma^i(t_2)\tensor \upsigma^i(t_2)=(\upsigma^i\tensor \upsigma^i)\tilde\nu(t_2),$$
for $i=0,1$.

Finally, consider a tree in $\ope{C}_\infty(n)$, and fix $i\in\{0,\dots ,n-1\}$.
We can write it as $\alpha\circ_k\beta$, where $\beta\in s^{-1}\ope{coLie}(m)$ is the generator to which the leaf $i+1$ is attached. In other words, $\upsigma^i(\alpha\circ_k\beta)=\alpha\circ_k \upsigma^j(\beta)$, where $j$ is the index resulting from a reindexing. There are two possible cases: if $m\geq 3$, then $\upsigma^j(\beta)=0$, and if $m=2$, then $\beta=t_2$.

 In the first case we have
 $$(\upsigma^i\tensor\upsigma^i)(\tilde\nu(\alpha\circ_k\beta))=(\upsigma^i\tensor\upsigma^i)(\tilde\nu(\alpha)\circ_k\tilde\nu(\beta))=
\tilde\nu(\alpha)\circ_k (\upsigma^j\tensor\upsigma^j)\tilde\nu(\beta)=0=\tilde\nu(\upsigma^i(\alpha \circ_k \beta)),$$
where we have used that $\tilde\nu$ is an operad morphism on positive arities, that $\upsigma^i$ only affects the subtree where the leaf $i+1$ lives, and the previous argument that $(\upsigma^j\tensor\upsigma^j)\tilde\nu$ kills the generators of arity at least 3.

In the second case, i.e., $\beta=t_2$, we directly see
 $$(\upsigma^i\tensor\upsigma^i)(\tilde\nu(\alpha\circ_k\beta))=(\upsigma^i\tensor\upsigma^i)(\tilde\nu(\alpha)\circ_k\tilde\nu(\beta))=
\tilde\nu(\alpha)\circ_k (\id \tensor \id)=\tilde\nu(\alpha)=\tilde\nu(\upsigma^i(\alpha\circ_k\beta)),$$
where we have used that $(\upsigma^j\tensor\upsigma^j)\tilde\nu(t_2)=\id\tensor \id$.
\end{proof}

Dually, the morphism of cooperads
$\hat\nu\colon \ope{coC}_\infty \tensor_H\ope{coC}_\infty\to \ope{coC}_\infty$
commutes with the degeneracy maps $\upsigma_i$. As a consequence we get the following corollary:
\begin{corollary}\label{cor:counital_tensor_product}
Let $(C,\varepsilon), (C',\varepsilon')\in \cat{coC}^u_\infty$ be two counital coalgebras. Then the tensor product $C\tensor C'$ inherits a structure of counital coalgebra over $\ope{coC}_\infty$, via the cooperad morphism $\hat\nu$ and with counit $\varepsilon\tensor\varepsilon'$. The unit of this product is the coalgebra $\one$.
\end{corollary}
\begin{proof}
By Lemma \ref{lem:tensor_coalg} in arity $0$, $C\tensor C'$ is a
$\ope{uC}_\infty\tensor_H\ope{uC}_\infty$-coalgebra with
$(u\tensor u)\cdot(c\tensor c')=\varepsilon(c)\varepsilon'(c')$. Pull it back
along $\tilde\nu$ (Proposition \ref{pro:unital_diagonal}). The counit is
$\Delta(\tilde\nu(u)\tensor-)=\varepsilon\tensor\varepsilon'$, and the unit is
$\one$ by Corollary \ref{cor:unit_coalgebra}.
\end{proof}

%\begin{chgblock}{S60}
%\begin{remark}\label{rem:associativity}
%The tensor product is neither associative nor symmetric on the nose
%(Remark \ref{rem:nu_choices}). We record two facts.
%\begin{enumerate}
%\item \emph{It is so up to homotopy.} In positive arities, the operad maps
 % $(\tilde\nu\tensor\id)\tilde\nu$ and $(\id\tensor\tilde\nu)\tilde\nu$ from
  %$\ope{C}_\infty$ to $\ope{C}_\infty^{\tensor_H3}$ are both lifts of $p$ along
%  the acyclic fibration $p^{\tensor_H3}$. Indeed, any operad map
%  $\ope{C}_\infty\to\ope{Com}$ with $t_2\mapsto\upmu_2$ equals $p$, since the
%  other generators have positive degree. Since $\ope{C}_\infty$ is cofibrant,
 % the two lifts are homotopic. The same applies to $\tilde\nu$ and to its
%  composite with the factor swap.
%\item \emph{It is associative as soon as one of the three factors lies in
 % $\cat{coCom}^u$.} The structure maps of a cocommutative factor take values
 % in $p^\vee(\upmu_n^\vee)\tensor(-)$. By strong unitality
 % (Proposition 6.19),
 % $\hat\nu(\alpha\tensor p^\vee(\upmu^\vee_n))=\alpha=\hat\nu(p^\vee(\upmu^\vee_n)\tensor\alpha)$,
 % so both bracketings give the same structure maps.
%\end{enumerate}
%\end{remark}
%\end{chgblock}
We finish this section by extending the exponential law of  (\ref{eq:exp_law_Lie}) to the curved/counital setting.

\begin{corollary}[Curved exponential law]\label{cor:curved_exponential_law}
Given $C,C'\in \cat{coC}_\infty^u$ and $L\in \cat{Lie}^c$, the tensor--hom adjunction is a natural isomorphism of complete curved $L_\infty$-algebras
	\[
	\Hom^\zeta\bigl(C,\Hom^\pi(C',L)\bigr)
	\cong\Hom^\pi(C\tensor C',L).
	\]
\end{corollary}

\begin{proof}

Both sides are isomorphic as graded vector spaces. The convolution $\mathfrak{g}=\Hom^\pi(C',L)$ is an object in $\cat{L}_\infty^c$ by Corollary \ref{cor:Hom_curved}, with curvature $\Theta'=\theta\cdot\varepsilon'$. Then by Theorem \ref{the:Hom_curved}, the convolution $\Hom^\zeta(C,\mathfrak{g})$ is again an object in $\cat{L}_\infty^c$, with curvature $\Theta=\Theta'\cdot \varepsilon$.

By the tensor--hom adjunction, $\Theta=\Theta'\cdot\varepsilon$ corresponds to
$\theta\cdot(\varepsilon\tensor\varepsilon')$. This is the curvature of the
right-hand side, because the counit of $C\tensor C'$ is $\varepsilon\tensor\varepsilon'$
(Corollary \ref{cor:counital_tensor_product}). The predifferentials agree by
currying. The brackets $\ell_n$, $n\geq2$, of a convolution algebra do not
involve $d_C$, $\varepsilon$, $d_L$ or $\theta$, so (\ref{eq:exp_law_Lie})
identifies them. The isomorphism is filtered, hence one of complete
algebras.

\end{proof}

\begin{remark}
The hypothesis $L\in\cat{Lie}^c$ is used in the proof above. For $L\in\cat{L}^c_\infty$ one
would need $(\tilde\nu\tensor\id)\Phi^\zeta=(\id\tensor\Phi^\zeta)\Phi^\zeta$, and
we only know this identity after composing with $\id\tensor\id\tensor p$.
\end{remark}

\begin{proposition}\label{pro:twisting_convolution}
Given $C\in\cat{coC}^u_\infty$, $L\in\cat{L}^c_\infty$ and $\alpha\in L_0$, the identity is an isomorphism of curved $L_\infty$-algebras
$$\Hom^\zeta(C,L^\alpha)=\Hom^\zeta(C,L)^{\alpha\varepsilon}.$$
In particular, $\varphi\mapsto\varphi+\alpha\varepsilon$ is a bijection
$\MC(\Hom^\zeta(C,L^\alpha))\cong\MC(\Hom^\zeta(C,L))$, natural in $C$.
\end{proposition}
\begin{proof}[Sketch]
Compare the operations arity by arity. In
$\ell_{n+k}\big((\alpha\varepsilon)^{\tensor k},\varphi_1,\dots,\varphi_n\big)$, inserting
$\varepsilon$ in $k$ slots of $\Delta_{n+k}$ gives
$((\upsigma_0)^k\tensor\id)\Delta_n$, by the dual of
Proposition \ref{pro:uC_algebras}(2).

For $n=0,1$ this only uses $\zeta p^\vee=\iota$, and gives the
  curvature $\theta_\alpha\cdot\varepsilon$ and the predifferential
  $d_\alpha\circ\varphi\mp\varphi\circ d_C$ of $\Hom^\zeta(C,L^\alpha)$.

 For $n\geq2$, iterating Lemma \ref{lem:uptau} shows that
  $\zeta\circ(\upsigma_0)^k$ corresponds to inserting $k$ new leaves into the
  trees of $\zeta$. Plugging $\alpha$ into them and summing with coefficients
  $1/k!$ replaces each vertex $\ell_m$ by
  $\ell^\alpha_m=\sum_j\frac1{j!}\ell_{m+j}(\alpha,\dots,\alpha,-)$.

The statement on Maurer--Cartan elements follows from
$\MC(\mathfrak g^\beta)=\MC(\mathfrak g)-\beta$ (see \cite[Proposition 4.5]{BFMT20} for the uncurved version; the curved case is completely analogous).
\end{proof}

\section{Realization of convolution algebras and mapping spaces}\label{sec:mapping}

The general goal of this section is to relate the algebraic constructions of the previous section with topology, via the pair of adjoint functors $\L^c$ and $\R^c$.

We first identify the Maurer--Cartan elements of $\Hom^\pi(C,L)$ with the morphisms $\hat\Omega^c(C)\to L$ (Proposition \ref{pro:MC_cobar}). This gives a description of $\R^c$ in terms of convolution algebras (Corollary \ref{cor:RMC}) and a realization functor $\dot\R^c$ for curved $\ope{L}_\infty$-algebras (\ref{eq:LRc_inf}), which we compare with the Maurer--Cartan simplicial set $\MC_\bullet$ and with other integration functors (Corollary \ref{cor:realizations}). The main result is Theorem \ref{the:mapping_space}: for every simplicial set $X$ and every $L\in\Lie^c$, the simplicial set $\dot\R^c(\Hom^\pi(C_*(X),L))$ is weakly equivalent to $\Map(X,\R^c(L))$, with no connectivity or finiteness assumption. Its proof uses a curved Eilenberg--Zilber $\infty$-morphism (Proposition \ref{pro:EZ}). Finally, we show that $\cat{coC}^u_\infty$ is enriched over complete curved $\ope{L}_\infty$-algebras with enhanced $\infty$-morphisms (\S\ref{sec:inf_morphisms} and Theorem \ref{the:enrichment}), so that it is a simplicial category. Its hom-objects model mapping spaces (Theorem \ref{the:enriched}) and their homotopy groups (Corollary \ref{cor:homotopy_groups}), and its composition is modeled by the composition of morphisms of curved Lie algebras (Theorem \ref{the:model_composition} and Propositions \ref{pro:postcomposition} and \ref{pro:precomposition}).

We start our analysis by studying the Maurer--Cartan elements of convolution algebras. It is well known (see \cite[Theorem 4.6]{RobWie17}) that in the conilpotent, uncurved setting, there is a bijection of the form
$$\MC(\Hom^\eta(C,A))\cong \hom_{\P-\cat{alg}}(\Omega_\eta(C),A),$$
for $C$ a conilpotent coalgebra over $\C$, $A$ an algebra over $\P$ and $\eta\colon \C\to \P$ a twisting morphism, where on the left-hand side we are computing the Maurer--Cartan elements of an $L_\infty$-algebra.

In the following proposition, we extend this result to our setting.

\begin{proposition}\label{pro:MC_cobar}
Given $L\in \Lie^c$ and $C\in \cat{coC}_\infty^u$, there is a bijection of the form
$$\MC(\Hom^\pi(C,L))\cong \hom_{\Lie^c}(\hat\Omega^c(C), L)$$
given by extending a map $\varphi\colon C\to L$ to $ \tilde\varphi\colon \hL(C\oplus \langle \theta\rangle)\to L$, and the bijection is natural in both variables.

\end{proposition}

\begin{proof}
By Corollary \ref{cor:Hom_curved}, $\mathfrak{g}=\Hom^\pi(C,L)$ is an object in $\cat{L}_\infty^c$ and $\varphi\colon C\to L$ of degree 0 is a Maurer--Cartan element if and only if
$$\Theta+d_L\circ \varphi-\varphi\circ d_C+\sum_{n\geq 2}\frac{1}{n!} \ell_n(\varphi,\dots,\varphi)=0.$$

On the other hand, recall from \S\ref{sec:complete_cobar} that $\hat\Omega^c(C)=\hL(C\oplus\langle \theta\rangle)$ with $\theta$ as curvature and a differential $\delta=d_C-d_\Omega-d_\theta$. Given a map $\varphi\colon C\to L$ there is only one possible extension to a map $\tilde\varphi\colon \hat\Omega^c(C)\to L$ which preserves the brackets and sends $\theta$ to the curvature of $L$. We will prove that $\tilde\varphi$ commutes with the differential if and only if $\varphi$ is a Maurer--Cartan element.

Note that for each $n\geq 2$ we have a commutative diagram

$$
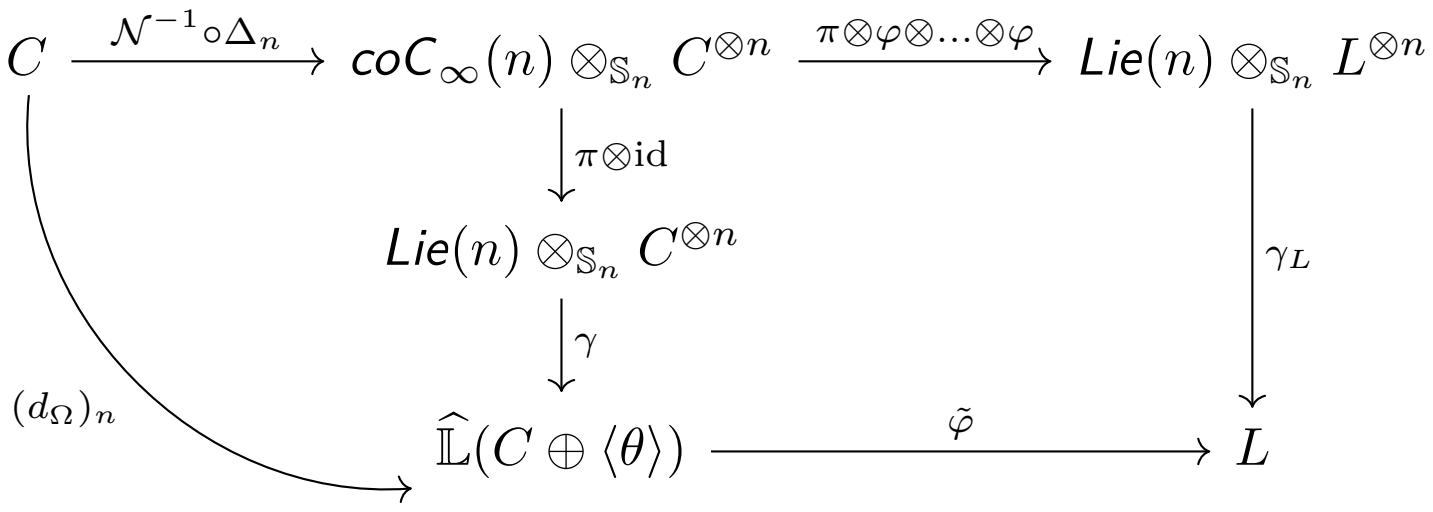
\begin{tikzcd}
C
\arrow{rr}{\mathcal{N}^{-1}\circ\Delta_n}
\arrow[bend right= 50]{ddrr}[swap]{(d_\Omega)_n}
&&
\ope{coC}_\infty(n)\tensor_{\SS_n} C^{\tensor n}
\arrow{d}{\pi\tensor \id}
\arrow{rr}{\pi\tensor \varphi\tensor\dots\tensor\varphi}
&&
\mathsfit{Lie}(n)\tensor_{\SS_n} L^{\tensor n} 
\arrow{dd}{\gamma_L}
\\
&&
\mathsfit{Lie}(n)\tensor_{\SS_n} C^{\tensor n}
\arrow{d}{\gamma}
\\
&&
\hL(C\oplus\langle \theta\rangle)
\arrow{rr}{\tilde\varphi}
&&
L
\end{tikzcd}
$$

The structure maps of $\hL(C\oplus \langle \theta\rangle)$ and $L$ are denoted by $\gamma$ and $\gamma_L$ respectively and $(d_\Omega)_n$ denotes the component of length $n$ of $d_\Omega$. The left part of the diagram commutes by the definition of $d_\Omega$, and the right square commutes since we have extended $\varphi$ as a Lie algebra morphism.

A direct inspection shows that the map $\frac{1}{n!}\ell_n(\varphi,\dots,\varphi)$ is equal to the composition of the upper row and the right vertical map in the diagram above. We conclude
$$\tilde\varphi\circ d_\Omega= \sum_{n\geq 2} \frac{1}{n!}\ell_n(\varphi,\dots,\varphi).$$

We also directly see that
 $$\tilde\varphi\circ d_\theta=\tilde\varphi(\theta)\cdot\varepsilon=\theta_L\cdot\varepsilon=\Theta.$$
 
Since $L$ is complete and $\tilde\varphi$ sends a word of length $m$ to an
$m$-fold bracket, $\tilde\varphi$ is well defined on $\widehat{\mathbb L}(C\oplus\langle\theta\rangle)$
and preserves the filtrations. Both $d_L\circ\tilde\varphi$ and
$\tilde\varphi\circ\delta$ are $\tilde\varphi$-derivations, hence so is their
difference, which therefore vanishes if and only if it vanishes on the
generators $C\oplus\langle\theta\rangle$. On $\theta$ both vanish, since
$\delta\theta=0$ and $d_L\theta_L=0$. On $c\in C$ the diagram gives
$\tilde\varphi(d_\Omega c)=\sum_{n\ge2}\frac1{n!}\ell_n(\varphi,\dots,\varphi)(c)$
and $\tilde\varphi(d_\theta c)=\varepsilon(c)\theta_L=\Theta(c)$, so
$d_L\tilde\varphi=\tilde\varphi\delta$ on $C$ is exactly the Maurer--Cartan
equation for $\varphi$.

\end{proof}

As a consequence, we can use the convolution algebras to realize a curved Lie algebra.
Taking $C=C_\ast(\Delta^n)$,  we get the following corollary.

\begin{corollary}\label{cor:RMC}
For each $L\in \Lie^c$, there is an isomorphism of simplicial sets
$$
\R^c(L)\cong \MC (\Hom^\pi(C_*(\Delta^\bullet), L))
$$
which is natural in $L$.
\end{corollary}

Consider the twisting morphism $\zeta\colon \ope{coC}_\infty\to \ope{L}_\infty$ of Theorem \ref{the:twisting_final}. For $L\in\cat{L}^c_\infty$, Theorem \ref{the:Hom_curved} applied to the cosimplicial object $C_*(\Delta^\bullet)$ in $\cat{coC}^u_\infty$ gives a simplicial object $\Hom^\zeta(C_*(\Delta^\bullet),L)$ in $\cat{L}^c_\infty$, whose faces and degeneracies, given by precomposition with the cofaces and codegeneracies of $C_*(\Delta^\bullet)$, are strict morphisms. We define the realizations
\begin{equation}\label{eq:LRc_inf}
\dot\R(L)=\MC(\Hom^\zeta(C_*(\Delta^\bullet),L))
\;\;\; \text{ and }\;\;\;
\dot\R^c(L')=\MC(\Hom^\zeta(C_*(\Delta^\bullet),L'))
\end{equation}
for $L\in\cat{L}_\infty$ and $L'\in\cat{L}^c_\infty$, where in the uncurved case we forget the counit of $C_*(\Delta^\bullet)$ and use the convolution algebras of \S\ref{sec:Uncurvedconvolutionalgebras}. They define functors $\dot\R\colon\cat{L}_\infty\to\sSet$ and $\dot\R^c\colon\cat{L}^c_\infty\to\sSet$. If $L$ is uncurved, the curvature $\theta\varepsilon$ of $\Hom^\zeta(C_*(\Delta^n),L)$ vanishes, so $\dot\R^c(L)=\dot\R(L)$.

We can compare these new functors with the previous ones $\R$ and $\R^c$. Let $p\colon\ope{L}_\infty\to \ope{Lie}$ be the morphism of operads and, for $L\in\Lie^c$, denote by $p^*L$ the curved $\ope{L}_\infty$-algebra with $\ell_n=0$ for $n\geq 3$. The proof of Corollary \ref{cor:Hom_curved} shows that $\Hom^\zeta(C_*(\Delta^\bullet),p^*L)=\Hom^\pi(C_*(\Delta^\bullet),L)$, so Corollary \ref{cor:RMC} gives an isomorphism of simplicial sets
$$\dot\R^c(p^*L)\cong\R^c(L).$$
Similarly, by Theorem \ref{the:diagram}, $\dot\R(p^*L)\cong\R(L)$ for $L\in\Lie$.

With respect to the left adjoints, consider
the complete cobar construction $\hat\Omega_\zeta\colon \cat{coC}_\infty\to \cat{L}_\infty$ with respect to $\zeta$. By the analogue of Proposition \ref{pro:MC_cobar}, $\hom_{\cat{L}_\infty}(\hat\Omega_\zeta(C),L)\cong\MC(\Hom^\zeta(C,L))$, so $\dot\R(L)\cong \hom_{\cat{L}_\infty}(\hat\Omega_\zeta(C_*(\Delta^\bullet)),L)$. Since $\cat{L}_\infty$ is cocomplete \cite[Proposition 1.3]{RobVal20}, the general construction of (\ref{eq:Kan}) gives a pair of adjoint functors
$$\begin{tikzcd}
{\sset} \arrow[shift left=0.5ex]{r}{\dot\L } & \cat{L}_\infty
  \arrow[ shift left=0.5ex]{l}{\dot\R}
\end{tikzcd}$$
and, using the commutative diagram (\ref{eq:twisting_square}), a straightforward verification shows that, for any $X\in \sSet$, there is an isomorphism in $\cat{Lie}$ of the form
$$p_{!}\dot\L(X)=p_{!}\hat\Omega_\zeta(C_*(X))\cong \hat\Omega_\pi(C_*(X))= \L(X),$$
where $p_{!}\colon \cat{L}_\infty \to \cat{Lie}$ is the left adjoint of $p^*$, see \cite[Proposition 1.3.8]{Fresse2017a}.

 A curved analogue $\dot\L^c\colon\sSet\to\cat{L}^c_\infty$ would require  the curved complete cobar construction $\hat\Omega^c_\zeta\colon \cat{coC}^u_\infty\to\cat{L}^c_\infty$. The latter cannot be defined as $\hat\Omega^c$ in \S\ref{sec:complete_cobar}, with $\zeta$ in place of $\pi$, by extending the predifferential as a derivation: in a curved $\ope{L}_\infty$-algebra, the predifferential is not a derivation of the higher brackets, see (\ref{eq:Lc_inf}). In any case we do not need such construction for our goals.

Before using these functors, we would like to compare them with other existing functors realizing $\ope{L}_\infty$-algebras.

\subsection{Realizing $L_\infty$-algebras}

The theory of realization or integration of $L_\infty$-algebras is well understood and has been developed by several authors. The first approach is the \emph{Deligne--Getzler--Hinich} $\infty$-groupoid, which appeared in \cite{Hin97} and was studied in depth in \cite{Get09}. Given a complete differential graded $L_\infty$-algebra $L\in \mathsf{L}_\infty$, its (complete) tensor product with a commutative differential graded algebra gives again an object in $\mathsf{L}_\infty$. In particular, this can be used to construct the simplicial set
$$\MC_\bullet(L)=\MC(L\widehat\tensor A_\text{PL}(\Delta^\bullet))$$
where $A_\text{PL}(\Delta^n)$ is the commutative differential graded algebra of polynomial differential forms on the $n$-simplex. If $L$ is a Lie algebra, i.e., all the higher brackets are zero, then we have a homotopy equivalence \cite[Corollary 5.3]{Rob19} (see also \cite[\S11]{BFMT20})
$$\MC_\bullet(L)\simeq \R(L).$$

Another approach to the integration of $L_\infty$-algebras is developed in \cite{RobVal20}.
We briefly recall how to obtain the functors constructed there. There is  a natural operad morphism $\Omega \ope{coL}_\infty=\Omega B\ope{Com}\to \ope{Com}$ which induces, through the homotopy transfer theorem, an $\Omega \ope{coL}_\infty$-structure on $C^*(\Delta^n)$. Dually, there is a $B\ope{L}_\infty$-coalgebra structure on $C_*(\Delta^n)$, which we denote by $C^{\infty}_*(\Delta^n)$. The commutative diagram in $\cat{coOp}$
$$
\begin{tikzcd}
& \;\;\;B\ope{L}_\infty=B\Omega\ope{coCom} \arrow[shift right=0]{d}{Bp}
\\
\ope{coCom} \arrow{ur} \arrow{r}  &B\ope{Lie}=\ope{coC}_\infty
\end{tikzcd}
$$
along with the homotopy transfer formulas, implies that we have an equality $(Bp)_*C_*^\infty(\Delta^n)=C_*(\Delta^n)$ of $\ope{coC}_\infty$-coalgebras.

Applying the complete cobar construction with respect to the canonical twisting morphism $\pi\colon B\ope{L}_\infty\to \ope{L}_\infty$, we obtain $\hat\Omega_{\pi}C^{\infty}_*(\Delta^\bullet)$ which is a cosimplicial object in $\cat{L}_\infty$. Taking $K^\bullet$ as this cosimplicial object, we obtain a pair of adjoint functors $\mathfrak{R}_K$ and $\mathfrak{L}_K$ between the category $\cat{L}_\infty$ and $\sSet$, which agree with the ones defined in \cite[\S2.3]{RobVal20}. We denote these functors by $\R^{\infty}$ and $\L^{\infty}$. Moreover, we have compatibility between these functors: if $L\in \Lie\subset \cat{L}_\infty$, then $\R(L)=\R^\infty(L)$, see \cite[Proposition 2.14]{RobVal20}.

In \cite{Roc24} we find an extension of this theory to deal with absolute curved $L_\infty$-algebras, which again agrees with the  ones above if one restricts to uncurved complete algebras.

Now we compare the pair of functors $\R^\infty$ and $\dot\R$. This relation turns out to be not so obvious.
 The main reason is that the extension of the diagram (\ref{eq:operads}) fails to be commutative in the upper triangle.
$$
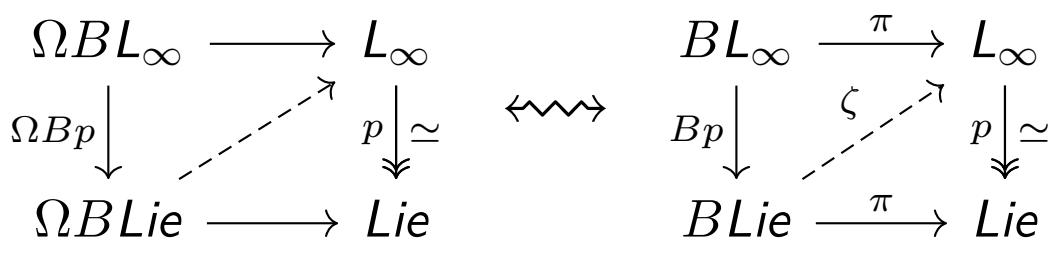
\begin{tikzcd}
\Omega B\ope{L}_\infty \arrow{d}[swap]{\Omega B p} \arrow{r}&
\mathsfit{L}_\infty 
\arrow[two heads]{d}{\simeq}
\arrow[two heads]{d}[swap]{p}
\\
\Omega B \mathsfit{Lie} 
\arrow{r}
\arrow[dashed]{ur}{}
&
\mathsfit{Lie}
\end{tikzcd}
\;\;\;
\scalebox{1.5}{$\leftrightsquigarrow$}
\;\;\;
\begin{tikzcd}
B\ope{L}_\infty \arrow{d}[swap]{Bp}\arrow{r}{\pi}
&
\mathsfit{L}_\infty 
\arrow[two heads]{d}{\simeq}
\arrow[two heads]{d}[swap]{p}
\\
 B \mathsfit{Lie} 
\arrow{r}{\pi}
\arrow[dashed]{ur}{\zeta}
&
\mathsfit{Lie}
\end{tikzcd}
$$
To see this,
consider for example $s\ell_3\in B\ope{L}_\infty$. Its image via $\pi$ is just $\ell_3$, but $Bp(s\ell_3)=0$. However, the diagram is commutative at arity 2 and the left diagram is also commutative on the homology level (where all the maps are identities in fact).

For $L\in \Lie$ we have $\dot\R(p^*L)\cong\R(L)$, which is isomorphic to $\R^\infty(p^*L)$ by \cite[Proposition 2.14]{RobVal20}, as recalled above. In general what we will prove is that the two realizations are weakly equivalent.

In the following lemma we adapt and generalize an argument that has been successfully used for constructing weak homotopy equivalences: see, for example,
\cite[\S5]{Get09}, \cite[Proposition 2.5]{Ban17} and \cite[\S3.3]{Rob19}.

\begin{lemma}\label{lem:comparing}
Let $\upeta\colon G\to G'$ be a natural transformation between functors
$G,G'\colon \mathsf L^c_\infty\to\mathsf{sSet}$ such that
\begin{enumerate}
\item[(i)] $\upeta_L$ induces a bijection on $0$-simplices for every $L$, $G(L)_0\cong G'(L)_0$.
\item[(ii)] $\upeta_K$ is a weak equivalence for every abelian $K$, i.e.\
  $\ell_k=0$ for all $k\neq1$ (in particular $K$ is uncurved).
\item[(iii)] $G$ and $G'$ preserve limits and send surjections to Kan fibrations.
\end{enumerate}
Then $\upeta_L$ is a weak equivalence for every $L$. The same holds over $\mathsf{Lie}^c$.
\end{lemma}

\begin{proof}
Write $L_{(n)}=L/F^{n}L$ for each $n\geq 1$. 
Consider the sequence of projections $$\pi_n\colon L_{(n+1)} \to L_{(n)}$$ induced by the filtration on $L$. We argue by induction on $n$. Write also ${K_{(n)}}=F^nL/F^{n+1}L=\ker\pi_n$. 
By \emph{(iii)}, every $G({L_{(n)}})$ is a Kan complex and
$G(\pi_n)$ is a Kan fibration; the same holds for $G'$.

{For $k\geq2$ we have $\ell_k(F^nL,L,\dots,L)\subset F^{n+k-1}L\subset F^{n+1}L$.
So in $L_{(n+1)}$, every $\ell_k$ with $k\geq2$ vanishes as soon as one input
lies in $K_{(n)}=F^nL/F^{n+1}L$. In particular $K_{(n)}$ is abelian and
uncurved, and
$$\varphi\colon K_{(n)}\oplus L_{(n+1)}\to L_{(n+1)},\qquad(\alpha,\beta)\mapsto\alpha+\beta,$$
is a strict morphism sending the curvature $(0,\theta)$ to $\theta$. Moreover,
$(\varphi,\operatorname{pr}_2)\colon K_{(n)}\oplus L_{(n+1)}\to L_{(n+1)}\times_{L_{(n)}}L_{(n+1)}$
is an isomorphism, with inverse $(\beta,\beta')\mapsto(\beta-\beta',\beta')$, and it
preserves the filtrations in both directions. The fibered product is taken
over the projections $\pi_n$.}

Since $G$ preserves products and pullbacks,
$G({K_{(n)}})\times G({L_{(n+1)}})\cong G({L_{(n+1)}})\times_{G({L_{(n)}})}G({L_{(n+1)}})$.
Let $x$ be a vertex of $G({L_{(n)}})$, let $x'$ be its image under $\upeta_{{L_{(n)}}}$, and suppose that there is a lift $\tilde x$ of $x$ in $G({L_{(n+1)}})$. Restricting the second factor to the degenerate simplex $s^m\tilde x$,
we see that 
$y\in G({K_{(n)}})_m$
 sent to   $G(\varphi)(y,s^m\tilde x)$ defines an isomorphism from $G({K_{(n)}})$ onto
the fiber $\mathcal F_x$ over $x$. By the naturality of $\upeta$, it restricts to the fibers.  By \emph{(i)} and naturality, $\mathcal F_x$ is empty
if and only if $\mathcal F'_{x'}$ is empty.

We now argue by induction.
We have $G(L_{(1)})=G(0)=*=G'(L_{(1)})$ by the commutativity with limits. For the inductive step,
apply the following standard fact: given a map $(f,g)$ between Kan fibrations
of Kan complexes, if $g$ is a weak equivalence and $f$ restricts to a weak
equivalence on every fiber (where $\emptyset\to\emptyset$ counts as one),
then $f$ is a weak equivalence. See for example the proof of
\cite[Lemma 3.10]{Rob19}.
In our case, the commutative diagram
$$
\begin{tikzcd}
G({L_{(n+1)}}) 
\arrow{rr}{\upeta_{{L_{(n+1)}}}}
\arrow{d}{G(\pi_n)}
&&
G'({L_{(n+1)}}) 
\arrow{d}{G'(\pi_n)}
\\
G({L_{(n)}}) 
\arrow{rr}{\upeta_{{L_{(n)}}}}
&&
G'({L_{(n)}})
\end{tikzcd}
$$
along with the property \emph{(ii)} gives that each $\upeta_{{L_{(n)}}}$ is a weak equivalence.

Finally, \cite[\S VI.1]{GoeJar99} establishes that a levelwise 
 weak equivalence between
towers of Kan fibrations between Kan complexes induces a weak equivalence on the limit. 
In our case, by completeness, such limit is $\upeta_L\colon G(L)\to G'(L)$.

\end{proof}

\begin{corollary}\label{cor:realizations}
 For $L\in\cat{L}_\infty$ there are natural weak equivalences $\MC_\bullet(L)\simeq\R^\infty(L)\simeq\dot\R(L).$
 In the curved case we also have, for $L\in\cat{L}^c_\infty$, a natural weak equivalence $\MC_\bullet(L)\simeq\dot\R^c(L)$.
\end{corollary}
\begin{proof}[Sketch]
For the first equivalence, note that
$\Hom^\pi(C^\infty_*(\Delta^n),L)$ is $L\widehat\tensor C^*(\Delta^n)$, with the
structure transferred from $L\widehat\tensor A_\text{PL}(\Delta^n)$ along the Dupont contraction, on the right factor. So $\MC_\bullet(L)\simeq\R^\infty(L)$ by
\cite[Theorem 3.3]{Rob19}.

For the second equivalence, we have
$\Hom^\zeta(C_*(\Delta^n),L)=\Hom^{\zeta\circ Bp}(C^\infty_*(\Delta^n),L)$. The
twisting morphisms $\pi$ and $\zeta\circ Bp\colon B\ope{L}_\infty\to\ope{L}_\infty$
are gauge equivalent. Indeed, the convolution algebras
$$\mathfrak{g}=\prod_{k}\Hom_{\SS_k}\big(B\ope{L}_\infty(k),\ope{L}_\infty(k)\big)
\;\;\;\text{and}\;\;\;
\mathfrak{g}'=\prod_{k}\Hom_{\SS_k}\big(B\ope{L}_\infty(k),\ope{Lie}(k)\big)$$
are complete dg Lie algebras for the filtration induced by the weight of $B\ope{L}_\infty$ \cite[Proposition 3.6]{DotsenkoShadrinVallette2018}, and their Maurer--Cartan elements are the twisting morphisms. Since $p\colon\ope{L}_\infty\to\ope{Lie}$ is a quasi-isomorphism, $p_*=p\circ-\colon\mathfrak{g}\to\mathfrak{g}'$ restricts to a quasi-isomorphism on each piece of the filtration, so $\MC_\bullet(p_*)$ is a weak equivalence \cite[Theorem 1.1]{dolgushevrogers}. In particular $p_*$ induces a bijection between gauge equivalence classes of Maurer--Cartan elements \cite[Theorem 7.2]{DotsenkoShadrinVallette2018}. Since $p_*(\pi)=\pi\circ Bp=p_*(\zeta\circ Bp)$ (Theorem \ref{the:twisting_final}), the twisting morphisms $\pi$ and $\zeta\circ Bp$ are gauge equivalent. The assignment
$\alpha\mapsto\Hom^\alpha(C,L)$ is a morphism of complete dg pre-Lie
algebras (\cite[App. A]{DHR15}), so it sends this gauge equivalence to a
natural $\infty$-isotopy $\Hom^\pi(C^\infty_*,L)\rightsquigarrow\Hom^\zeta(C_*,L)$
\cite[Definition 3.24 and Theorem 3.25]{DotsenkoShadrinVallette2018}. Hence $\R^\infty(L)\simeq\dot\R(L)$.
Alternatively, apply Lemma \ref{lem:comparing}, whose condition (iii) is
\cite{rogers2020complete} for $\MC_\bullet$ and, for $\dot\R$, the fact that it sends surjections to Kan fibrations.

In the curved case,  if $\MC(L)=\emptyset$, then $\dot\R^c(L)_0=\MC(\Hom^\zeta(\one,L))=\MC(L)=\emptyset$,
and both sides are empty. Otherwise, pick $\alpha\in\MC(L)$. Then
$z\mapsto z-\alpha\tensor1$ gives $\MC_\bullet(L)\cong\MC_\bullet(L^\alpha)$, and
Proposition \ref{pro:twisting_convolution} gives $\dot\R^c(L)\cong\dot\R^c(L^\alpha)$.
Since $L^\alpha$ is uncurved, $\dot\R^c(L^\alpha)=\dot\R(L^\alpha)$, and we
conclude by the uncurved case.
\end{proof}

\subsection{Mapping spaces}

Recall that $\sSet$ is a cartesian closed category where the internal hom is given by the mapping space, defined as
$$\Map(X,Y)_\bullet=\hom_{\sSet}(\Delta^\bullet\times X, Y)$$
for any simplicial sets $X,Y$. The exponential law reads
$$\Map(X\times Y, Z)\cong \Map(X,\Map(Y,Z)).$$

Models of mapping spaces have a long history in rational homotopy theory. Haefliger proved that an algebraic construction proposed by Sullivan gives a Sullivan model of the space of sections of a nilpotent bundle, and in particular of the components of $\Map(X,Y)$ \cite{Hae82}, and Brown and Szczarba constructed a Sullivan model of $\Map(X,Y)$ in terms of models of $X$ and $Y$ \cite{BroSzc97}; in both cases $Y$ is nilpotent and $X$ satisfies finiteness assumptions. Buijs and Murillo computed the rational homotopy groups of each component of $\Map(X,Y)$, together with their Whitehead products, as the homology of complexes of derivations \cite[Theorems 1 and 3]{BuiMur08}, for $X$ a finite nilpotent complex and $Y$ a nilpotent complex of finite type. Buijs, F\'elix and Murillo obtained Lie and $\ope{L}_\infty$ models of the components of the based mapping space $\Map_*(X,Y)$, in terms of derivations between Quillen models of $X$ and $Y$, for $X$ a finite nilpotent complex \cite[Theorem 1]{BFM11}. Convolution $\ope{L}_\infty$-algebras $\Hom(C,L)$, where $C$ is a $C_\infty$-coalgebra model of $X$ and $L$ is an $\ope{L}_\infty$-model of $Y$, model the based mapping space $\Map_*(X,Y_\Q)$ when $X$ and $Y$ are simply connected and of finite type \cite[Theorem 1.3]{Wierstra}. Berglund proved that $\MC_\bullet(A\widehat\tensor L)\simeq\Map(X,Y_\Q)$, where $A$ is a commutative model of a connected space $X$ and $L$ is an $\ope{L}_\infty$-model of a nilpotent space $Y$ of finite $\Q$-type, and computed the homotopy groups of its components \cite[Theorems 1.4 and 1.5]{Ber15}. Finally, Roca i Lucio gave models of mapping spaces in terms of absolute $L_\infty$-algebras for every simplicial set $X$ with no further assumptions \cite[Theorem 3.28]{Roc24}.

The main goal of this subsection is to prove the following theorem, which is an adaptation to our setting of \cite[Theorem 3.28]{Roc24}; we follow a similar strategy for the proof.

\begin{theorem}\label{the:mapping_space}
For $X\in \sset$ and $L\in \Lie^c$, there is a natural weak equivalence of the form
$$\dot\R^c (\Hom^\pi(C_*(X), L))\simeq \Map(X, \R^c(L)).$$
\end{theorem}

\begin{proof}\renewcommand{\qedsymbol}{}
We compare both sides:
\begin{align*}
&\dot\R^c(\Hom^\pi(C_*(X), L))= \MC(\Hom^\zeta(C_*(\Delta^\bullet), \Hom^\pi(C_*(X),L)))\\
&\cong
\MC(\Hom^\pi(C_*(\Delta^\bullet)\tensor C_*(X),L))\\
&\cong
\hom_{\Lie^c}(\hat\Omega^c(C_*(\Delta^\bullet) \tensor C_*(X)),L)
\end{align*}
where we have used the definition (\ref{eq:LRc_inf}) of $\dot\R^c$, the curved exponential law of Corollary \ref{cor:curved_exponential_law} and Proposition \ref{pro:MC_cobar}.

On the other hand, we have
$$\Map(X,\R^c(L))=\hom_{\sSet}(\Delta^\bullet\times X, \R^c(L))
\cong
\hom_{\cat{Lie}^c}(\L^c(\Delta^\bullet\times X), L)
$$
where we have used the definition of the mapping space, the adjunction between $\L^c$ and $\R^c$ and the identification $\L^c(Y)=\hat\Omega^c(C_*(Y))$.

In order to compare both spaces, we fix $X\in\sSet$ and we consider both constructions as functors $G,G'\colon \cat{Lie}^c\to \sSet$, with
$$G'(L)=\hom_{\Lie^c}(\hat\Omega^c(C_*(\Delta^\bullet) \tensor C_*(X)),L),\;\;\; 
G(L)=\hom_{\cat{Lie}^c}(\hat\Omega^c(C_*(\Delta^\bullet\times X)), L).
$$

The proof will be complete once we find a natural transformation $\upeta\colon G\to G'$ such that the conditions of Lemma \ref{lem:comparing} are satisfied.

\end{proof}

\begin{proposition}\label{pro:EZ}
Given $X$ and $Y$ simplicial sets, there is an $\infty$-quasi-isomorphism of counital $\ope{coC}_\infty$-coalgebras of the form
$$C_*(X)\tensor C_*(Y)\rightsquigarrow C_*(X\times Y).$$
By definition, this means that there is a morphism in $\cat{Lie}^c$ between the curved complete cobar constructions
$$\uppsi=\uppsi_{X,Y}\colon \hat\Omega^c (C_*(X)\tensor C_*(Y))\to \hat\Omega^c(C_*(X\times Y)).$$
Moreover, it is natural in both variables, $\uppsi_{X,\ast}=\id=\uppsi_{\ast,Y}$ (recall that $C_*(\ast)=\one$ is the unit of the tensor product), and its linear part
$$\uppsi_1\colon C_*(X)\tensor C_*(Y)\to C_*(X\times Y)$$
induces the K\"unneth isomorphism on homology. In particular, $\uppsi$ is a filtered quasi-isomorphism
(Corollary \ref{cor:filtered quasi-isomorphism}).
\end{proposition}
\begin{proof}
The argument is similar to the method used by Eilenberg and Zilber to construct natural chain maps between $C_*(X)\tensor C_*(Y)$ and $C_*(X\times Y)$ \cite{EilZil53}. Since all the functors involved commute with colimits (see Remark \ref{rem:Kan_extension} and Lemma \ref{lem:Omega_colimits}), it is enough to construct $\uppsi$ when $X=\Delta^p$ and $Y=\Delta^q$ are simplices, in a compatible way with the cofaces and codegeneracies in both variables. If $p=0$ or $q=0$ we take the identity. Otherwise we proceed by induction on $p+q$.

By Proposition \ref{pro:MC_cobar}, the morphism $\uppsi$ is determined by the image of the generators of $C_*(\Delta^p)\tensor C_*(\Delta^q)$, which is already fixed on the faces by the induction hypothesis, so it only remains to choose the image $x$ of the top generator $u=a_{0,\dots,p}\tensor a_{0,\dots,q}$. This is an element of degree $p+q$ of $\L^c(\Delta^p\times\Delta^q)=\hL(\widetilde N_*(\Delta^p\times\Delta^q))$ satisfying $\delta x=\uppsi(\delta u)$-

We construct $x=\sum_{k\geq1}x_k$, with $x_k$ of word length $k$, by induction on $k$. Denote by $(-)_k$ the component of word length $k$, and write $\delta=\sum_{m\geq1}\delta_m$ for the predifferential of $\L^c(\Delta^p\times\Delta^q)$.
 $\delta u$ is the sum of a linear combination of face generators and of brackets of at least two generators. The image under $\uppsi$ of a bracket of $m\geq2$ generators has word length at least $m$, and its component of word length $k$ only involves the components of word length at most $k-m+1\leq k-1$ of the images of these generators. Therefore, the component of word length $k$ of the equation $\delta x=\uppsi(\delta u)$ reads $\delta_1x_k=R_k$, where
$$R_k=\uppsi(\delta u)_k-\sum_{m\geq2}\delta_m(x_{k-m+1})$$
only depends on $x_1,\dots,x_{k-1}$ and on the images of the face generators, which are already fixed.

Moreover, $R_k$ is a $\delta_1$-cycle, as we see by applying $\delta$ to $\delta(x_1+\dots+x_{k-1})-\uppsi(\delta u)$, with $\uppsi(u)=x_1+\dots+x_{k-1}$, and using that $\delta^2=-\ad_\theta$ in both curved Lie algebras. Since $\Delta^p\times\Delta^q$ is contractible, $\widetilde N_*(\Delta^p\times\Delta^q)$ is acyclic, and so is the complex of words of length $k$ on it, by Lemma \ref{lem:tech1}. Hence $x_k$ exists.

 To deal with the codegeneracies, denote by $d^j\colon\Delta^{p-1}\to\Delta^p$ and $s^j\colon\Delta^p\to\Delta^{p-1}$ the cofaces and codegeneracies, and similarly for $q$. Since the codegeneracies send $u$ to $0$, the compatibility with them means that $x$ lies in the intersection $J$ of the kernels of the morphisms $\L^c(s^j\times\id)$ and $\L^c(\id\times s^j)$. These morphisms are induced by linear maps on the generators, so they preserve the word length and commute with $\delta_1$, and $R_k\in J$ by induction. The composite of the maps $\id-\L^c(d^{j+1}s^j\times\id)$, for $j=0,\dots,p-1$ (applied in this order), followed by the analogous maps $\id-\L^c(\id\times d^{j+1}s^j)$, $j=0,\dots,q-1$, is a projection onto $J$ which preserves the word length and commutes with $\delta_1$, as in the proof of Lemma \ref{lem:unital contraction}. Applying it to any solution of $\delta_1x_k=R_k$, we can choose $x_k\in J$. Note that this argument works over any field of characteristic 0.

Finally, the linear part $\uppsi_1$ is a natural chain map which is the identity on the vertices, so by the acyclic models theorem it is chain homotopic to the Eilenberg--Zilber map, and it induces the K\"unneth isomorphism.
\end{proof}

\begin{proof}[Proof of Theorem \ref{the:mapping_space} (continued)]
By the naturality of the map $\uppsi$, this defines a map of cosimplicial objects in $\cat{Lie}^c$ of the form
$$\uppsi\colon \hat\Omega^c( C_*(\Delta^\bullet)\tensor C_*(X))\to \hat\Omega^c(C_*( \Delta^\bullet\times X))$$
which in turn defines a map of simplicial sets of the form
$$\upeta_L=\uppsi^*\colon G(L)\to G'(L)$$
for each $L\in \cat{Lie}^c$.

We now check the conditions of Lemma \ref{lem:comparing}. In dimension 0, we have that $\Delta^0=\ast$ and $C_*(\Delta^0)=\one$ as we saw in Example \ref{exa:C*}. This is the unit for the tensor product of counital $\ope{coC}_\infty$-coalgebras,  by Corollary \ref{cor:counital_tensor_product}. We conclude that $\upeta_L$ induces a bijection
$G(L)_0\cong G'(L)_0$ which is exactly condition \emph{(i)}. Here we use that $\uppsi_{\ast,X}=\id$ (Proposition \ref{pro:EZ}).

For $K\in \cat{Lie}^c$ abelian (in particular the predifferential squares to zero), we have that
$$
G'(K)=\hom_{\cat{dgVect}}(C_*(\Delta^\bullet)\tensor C_*(X),K),
\;\;\; \text{ and }
G(K)=\hom_{\cat{dgVect}}(C_*(\Delta^\bullet\times X),K)$$
since there is no compatibility condition with the brackets to check. In particular both spaces are simplicial vector spaces. By the Dold--Kan correspondence we can compute their homotopy groups by means of the homology of their normalized chain complexes.

The simplicial map $\upeta_K$ then reduces to the precomposition with $\uppsi_1$. By the Dold--Kan correspondence, $G(K)=\Map(X,\mathfrak{R}(K))$ and $G'(K)=\mathfrak{R}(\Hom(N_*(X),K))$, where $\mathfrak{R}$ denotes the functor given by the Dold--Kan correspondence, and the homotopy groups of both simplicial sets are the homology groups of $\Hom(N_*(X),K)$ in non-negative degrees. Since $\uppsi_1$ is a quasi-isomorphism, $\upeta_K$ induces isomorphisms between them, which gives condition \emph{(ii)}.

Finally, to prove \emph{(iii)}, note that both $G$ and $G'$ preserve limits, since they are levelwise representable functors of $L$, and that they send surjections to Kan fibrations, as $\R^c$ does (Proposition \ref{pro:fibrations}). For $G'$, the horn inclusions correspond to the morphisms $\hat\Omega^c(C_*(\Lambda^n_i)\tensor C_*(X))\to\hat\Omega^c(C_*(\Delta^n)\tensor C_*(X))$, and the argument of Proposition \ref{pro:fibrations} still applies: as in the proof of Lemma \ref{lem:decomposition}, the target is obtained from the source by freely adding the generators $a_{0,\dots,n}\tensor y$, for $y$ in a basis of $C_*(X)$, which have positive degree, together with their predifferentials.

Lemma \ref{lem:comparing} gives the desired weak equivalence, which finishes the proof of the Theorem. Since all the constructions are natural in both variables, so is the weak equivalence.
\end{proof}

\subsection{The symmetric monoidal structure of $\cat{L}_\infty^c$ with $\infty$-morphisms}\label{sec:inf_morphisms}

Here we mainly adapt the construction of \cite{DHR15} and \cite{DolRog17} to our setting. Recall that a curved $\ope{L}_\infty$-algebra is the data of a graded vector space $L$ and a codifferential $q$ on the (coaugmented) cofree conilpotent cocommutative coalgebra
$$(\wedge L, q).$$

\begin{definition}
A \emph{(flat)} $\infty$-\emph{morphism} between two curved $L_\infty$-algebras is a coalgebra map $\Phi\colon \wedge L\to \wedge L'$ commuting with the codifferentials $q$ and $q'$. The compatibility with the coalgebra structure implies that such a map is completely determined by its Taylor coefficients
$$\Phi^1_n\colon \wedge^n L\xrightarrow{\Phi} \wedge L'\xrightarrow{\text{proj}} L'$$
for $n\geq 1$.
Here we assume that the 0th Taylor coefficient is zero, in other words, $\Phi(1)=1$. 

\end{definition}

We write $\Phi^1\colon\wedge L\to L'$ for the composite of $\Phi$ with the projection $\wedge L'\to L'$. It collects the Taylor coefficients, determines completely the coalgebra map $\Phi$, and vanishes on $1$. In particular it is a degree $0$ element of the convolution algebra
$$\Hom^{\iota}(\wedge L, L')$$
with respect to the twisting morphism $\iota\colon\ope{coCom}\to\Omega\ope{coCom}=\ope{L}_\infty$, whose curvature is $\theta'\varepsilon$. By \cite[Proposition 6.1]{KraSch22}, $\Phi^1$ defines a flat $\infty$-morphism if and only if it is a Maurer--Cartan element in this convolution algebra, i.e. if and only if
\begin{equation}\label{eq:inf_morphism}
\sum_{n\geq 0}\frac{1}{n!}\,(q')^1_n\circ(\Phi^1\wedge\dots\wedge\Phi^1)\circ\Delta^{(n)}=\Phi^1\circ q,
\end{equation}
where $\Delta^{(n)}\colon\wedge L\to(\wedge L)^{\tensor n}$ is the iterated coproduct, with $\Delta^{(0)}=\varepsilon$ the counit and $\Delta^{(1)}=\id$, the map $\Phi^1\wedge\dots\wedge\Phi^1\colon(\wedge L)^{\tensor n}\to\wedge^nL'$ is the product of $n$ copies of $\Phi^1$, and $(q')^1_0(1)=\theta'$ is the curvature of $L'$. Evaluated on $1$, the equation says that $\Phi^1(\theta)=\theta'$, and on $\wedge^+L$ the term $n=0$ vanishes.

It is clear that we can compose such coalgebra maps, giving rise to a category.

Since we work with filtered algebras, we extend the filtration to $\wedge L$ by declaring that an expression of the form
$$F^{k_1}L\wedge F^{k_2}L\wedge\dots \wedge F^{k_n}L\subset F^k\wedge L$$
lives in the filtration stage $k=k_1+\dots+k_n$. 

As in \cite[\S2]{DolRog17} and \cite{DHR15}, we assume that the $\infty$-morphisms are continuous with respect to the topologies defined by these filtrations, that is, for each $k\geq1$ there is $k'\geq1$ such that $\Phi^1(F^{k'}\wedge L)\subset F^kL'$. The composition of two continuous $\infty$-morphisms is again continuous. Therefore, if we restrict to those objects which are complete curved $\ope{L}_\infty$-algebras and to the continuous $\infty$-morphisms, we obtain a category that we denote by
$\infty\text{-}\cat{L}_\infty^c$.

We can generalize the flat $\infty$-morphism by allowing the zeroth Taylor coefficient to take a value $\Phi^1_0=\alpha\in L'_0$. The problem with this approach is that the usual formulas reconstructing the whole $\Phi$ produce a map $\Phi\colon \wedge L\to \wedge L'$ which is not a coalgebra morphism. However, there is an alternative, developed in \cite[Remark 6.23]{KraSch22}: from a sequence of Taylor coefficients $\Phi^1_n\colon\wedge^nL\to L'$ for $n\geq 0$, we define $\tilde\Phi\colon \wedge L\to \wedge L'$ as the coalgebra morphism obtained from the positive Taylor coefficients, i.e., ignoring the zeroth Taylor coefficient. Then $\Phi$ is the following map
$$
\Phi\colon \wedge L\to \hat\wedge L',\;\;\; \omega\mapsto e^\alpha\wedge \tilde\Phi(\omega)
$$
where $\hat\wedge$ denotes the completion of the symmetric coalgebra and $e^\alpha$ is the element $\sum_{n\geq 0} \frac{1}{n!} \alpha\wedge\dots\wedge \alpha$. Furthermore it extends to a map $\Phi\colon\hat\wedge L\to \hat\wedge L'$. In particular, we can compose two of these morphisms. See \cite[Remark 3.2]{DolRog17} for some subtleties of this construction.
Note that this construction is compatible with the filtrations if $L$ and $L'$ are filtered. In particular the map $q'\colon\hat\wedge L'\to L'$ is well-defined.

\begin{definition} A map $\Phi\colon\wedge L\to \hat\wedge L'$ constructed from a sequence of Taylor coefficients as above which commutes with the codifferentials is called an \emph{enhanced} $\infty$-morphism between $L$ and $L'$.
\end{definition}
Following the notation of \cite{DolRog17}  and \cite{DHR15} we denote such an enhanced $\infty$-morphism by $(\alpha,\tilde\Phi)$, where $\alpha\in L'_0$ is the 0th Taylor coefficient and $\tilde\Phi$ is the coalgebra morphism determined by the positive Taylor coefficients.
We use the notation $\Phi\colon L\rightsquigarrow L'$ to denote (flat and enhanced) $\infty$-morphisms.

Enhanced $\infty$-morphisms can be composed associatively, and the (flat) $\infty$-morphism $\id$ is the identity. The category of complete curved $\ope{L}_\infty$-algebras with continuous enhanced $\infty$-morphisms is denoted by $\cat{c}\infty\text{-}\cat{L}^c_\infty$. In particular, we consider $\infty\text{-}\cat{L}^c_\infty$ as a wide subcategory of $\cat{c}\infty\text{-}\cat{L}^c_\infty$.

In \cite[\S3]{DolRog17} it is proved\footnote{Strictly speaking, this is proved for the category with the same morphisms but with uncurved $\ope{L}_\infty$-algebras as objects; the proofs extend directly to our case.} that the two categories that we have described are symmetric monoidal. We briefly describe this monoidal structure.

At the level of objects, the tensor product is just the direct sum, $L\oplus L'$, which in turn is the categorical product in $\cat{L}^c_\infty$. The cocommutative coalgebra associated with $L\oplus L'$ is $\wedge(L\oplus L')=\wedge L\tensor \wedge L'$, so the tensor product of two flat $\infty$-morphisms $\Phi\colon L\infto M$ and $\Phi'\colon L'\infto M'$ is given by
$$\wedge(L\oplus L')=\wedge L \tensor \wedge L' \xrightarrow{\Phi\tensor\Phi'} \wedge M\tensor \wedge M'=\wedge(M\oplus M')$$

For enhanced $\infty$-morphisms, the tensor product is given by the formula $(\alpha,\tilde\Phi)\tensor(\alpha',\tilde\Phi')=((\alpha,\alpha'),\tilde\Phi\tensor\tilde\Phi')$.
The unit of the symmetric monoidal categories is given by the trivial $\ope{L}_\infty$-algebra $0$.

\subsection{ $\cat{coC}_\infty^u$ is enriched over $\cat{c}\infty\text{-}\cat{L}^c_\infty$}\label{sec:enriched}

Recall that a category $\CC$ is enriched over a symmetric monoidal category $\V$ if to each pair of objects $A,B$ in $\CC$ we can assign a \emph{hom-object}, that is, an object $[A,B]$ in $\V$ (intuitively, the object of maps from $A$ to $B$), satisfying axioms similar to those of a category. In particular, there is a morphism in $\V$ playing the role of the composition $[B,C]\tensor [A,B]\to [A,C]$ and morphisms of the form $0\to [A,A]$ playing the role of the identity, and some compatibility relations have to be satisfied.
For example, $\sSet$ is enriched over itself ($\sSet$ is monoidal with the cartesian product), with the hom-object $\Hom_{\sSet}(-,-)=\Map(-,-)$.

In our case, the base category is $\CC=\cat{coC}_\infty^u$ and the symmetric monoidal category is $\cat{c}\infty\text{-}\cat{L}^c_\infty$. We define the hom-object as
$$[C,C']=\Hom^\pi(C,\hat\Omega^c(C')),$$
for $C,C'\in\cat{coC}^u_\infty$. Recall that $\hat\Omega^c(C')$ is the object in $\Lie^c$ given by the curved complete cobar construction and that $\Hom^\pi(-,-)$ is the curved complete $\ope{L}_\infty$-algebra given by the convolution algebra.
In particular, by Proposition \ref{pro:MC_cobar} there is a bijection of the form
$$\MC[C,C']\cong \hom_{\Lie^c}(\hat\Omega^c(C),\hat\Omega^c(C')).$$
Hence the morphisms $C\to C'$ of the underlying category of this enriched category are the Maurer--Cartan elements of $[C,C']$, that is, the morphisms $\hat\Omega^c(C)\to\hat\Omega^c(C')$ in $\Lie^c$, and not only the morphisms of $\cat{coC}^u_\infty$; a morphism $\psi\colon C\to C'$ in $\cat{coC}^u_\infty$ gives such a Maurer--Cartan element by composing with the inclusion $C'\subset\hat\Omega^c(C')$.
This construction can be thought of as a kind of dual of the one of \cite[\S3.2]{DHR15}.

The composition $\infty$-morphism is constructed as follows: recall that given $C\in \cat{coC}_\infty^u$, its complete cobar construction is given by
$$
\hat\Omega^c(C)=\widehat{\ope{Lie}}(C\oplus\langle \theta\rangle)=\prod_{m\geq 1} \ope{Lie}(m)\tensor_{\SS_m} (C\oplus \langle \theta\rangle)^{\tensor m}.
$$

Then we define $\kappa_n$ as the projection onto the words with exactly $n$ letters in $C$ and an arbitrary number of letters $\theta$, namely
$$\kappa_n\colon \hat\Omega^c(C)\xrightarrow{\mathcal{N}}\prod_{m\geq 1} \ope{Lie}(m)\tensor (C\oplus \langle \theta\rangle)^{\tensor m}\xrightarrow{\prod \cat{p}_{n,m}} 
\prod_{m\geq n} \ope{Lie}(m)\tensor C^{\tensor n}\tensor \langle\theta\rangle^{\tensor (m-n)},
$$
where $\cat{p}_{n,m}\colon(C\oplus\langle\theta\rangle)^{\tensor m}\to C^{\tensor n}\tensor \langle \theta\rangle^{\tensor (m-n)}$ projects onto the space with $n$ letters of $C$ and $m-n$ letters $\theta$ and multiplies by a correcting factor $1/(m-n)!$.

As a consequence, given $n$ maps $\varphi_1,\dots,\varphi_n\colon C\to L$, where $L\in \Lie^c$ has curvature $\theta'$, we can construct a map $\kappa(\varphi_1,\dots,\varphi_n)\colon \hat\Omega^c(C)\to L$ where each $\varphi_i$ acts on one copy of $C$ and the curvature element is sent to the curvature. More concretely, it is the map
$$\hat\Omega^c(C)\xrightarrow{\kappa_n}
\prod_{m\geq n} \ope{Lie}(m)\tensor C^{\tensor n}\tensor \langle\theta\rangle^{\tensor (m-n)}\xrightarrow{\id\tensor \varphi_1\tensor\dots\tensor\varphi_n \tensor (\theta\mapsto \theta')\tensor\dots}
\prod_{m\geq n} \ope{Lie}(m)\tensor L^{\tensor m}\xrightarrow{\gamma_L} L.
$$
Note that the map is well defined since $L$ is complete, and that we include the normalization in the map $\kappa_n$ in order to deal with the lack of symmetry of the middle map; the factor $1/(m-n)!$ in the summand with $m-n$ letters $\theta$ ensures that $\sum_{n\geq 0}\frac{1}{n!}\kappa(\varphi,\dots,\varphi)=\tilde\varphi$, the morphism of Proposition \ref{pro:MC_cobar}.
For $n=0$, the formula also applies, and $\kappa()\colon\hat\Omega^c(C)\to L$ is the map sending the curvature element to the curvature element and everything else to zero.

We now study some properties of the construction $\kappa$.

\begin{lemma}\label{lem:kappa}
Let $C\in\cat{coC}^u_\infty$, let $L'\in\Lie^c$ with curvature $\theta'$, and denote by $\theta$ the curvature of $L=\hat\Omega^c(C)$. For $\varphi_1,\dots,\varphi_n\in\mathfrak{g}=\Hom^\pi(C,L')$ we have:
\begin{enumerate}
\item For $\lambda\in \ope{Lie}(m)$ and $x_1,\dots,x_m\in L$,
$$\kappa(\varphi_1,\dots,\varphi_n)\big(\gamma_{L}(\lambda;x_1,\dots,x_m)\big)=\sum\pm\gamma_{L'}(\lambda;\kappa(\varphi_{S_1})(x_1),\dots,\kappa(\varphi_{S_m})(x_m)),$$
where the sum runs over the decompositions of $\{1,\dots,n\}$ into ordered blocks $S_1,\dots,S_m$ (possibly empty), and $\varphi_S$ denotes the family $(\varphi_i)_{i\in S}$.
\item There is the following compatibility condition with the differentials:
\begin{align*}
&d_{L'}\circ \kappa(\varphi_1,\dots,\varphi_n)\mp\kappa(\varphi_1,\dots,\varphi_n)\circ d_{L}\\
&=\sum_i\pm\kappa(\varphi_1,\dots,\ell_1(\varphi_i),\dots,\varphi_n)
+\sum_{\abs S\geq2}\pm\kappa(\ell_{\abs S}(\varphi_S),\varphi_{S^c})
+\kappa(\Theta,\varphi_1,\dots,\varphi_n),
\end{align*}
where $\ell_k$ and $\Theta=\theta'\cdot\varepsilon$ are the brackets and the curvature of the curved $L_\infty$-algebra $\mathfrak{g}$, and $S^c$ is the complement of $S$ in $\{1,\dots,n\}$.
\item For $\varphi\in \mathfrak{g}_0$, $\sum_{n\geq 0}\frac{1}{n!}\kappa(\varphi,\dots,\varphi)=\tilde\varphi$, the map of Proposition \ref{pro:MC_cobar}.
\end{enumerate}
The signs follow the Koszul rule.
\end{lemma}
\begin{proof}
(1) Both sides are computed letter by letter: $\kappa(\varphi_1,\dots,\varphi_n)$ applies the maps $\varphi_i$ to $n$ of the letters of $C$ of a word, and sends the other letters $\theta$ to $\theta'$. On a word of the form $\gamma_{L}(\lambda;x_1,\dots,x_m)$, distributing the maps $\varphi_i$ among the words $x_1,\dots,x_m$ gives the right-hand side, and the correcting factors of $\kappa_n$ are exactly the ones needed to identify both sides.

(2) By (1), and since $d_L$ and $d_{L'}$ are derivations, both sides of (2), applied to $\gamma_L(\lambda;x_1,\dots,x_m)$, are equal to the sum over the decompositions $S_1\sqcup\dots\sqcup S_m$ and over $j$ of the terms $\pm\gamma_{L'}(\lambda;\kappa(\varphi_{S_1})(x_1),\dots,E_{S_j}(x_j),\dots,\kappa(\varphi_{S_m})(x_m))$, where $E_{S}$ denotes the corresponding side of (2) for the family $\varphi_S$. Hence, by induction on the word length, it is enough to check the equality on the generators.
On $\theta$ both sides vanish.
 
  Let $c\in C$ and recall that $d_L(c)=d_{C}(c)-d_\Omega (c)-\theta\varepsilon(c)$ by the formula of the curved complete cobar construction. Note that $\kappa(\varphi_1,\dots,\varphi_n)$ vanishes on the words whose number of letters of $C$ is not $n$. Hence, if $n=0$ both sides are equal to $\pm\varepsilon(c)\theta'$, which comes from the curvature term $\kappa(\Theta)$. If $n=1$ both sides are equal to $(\ell_1\varphi_1)(c)$. If $n\geq 2$, the left-hand side is the component of word length $n$ of $\kappa(\varphi_1,\dots,\varphi_n)(d_\Omega c)$, which is $\pm\ell_n(\varphi_1,\dots,\varphi_n)(c)$, and this is the only term of the right-hand side which does not vanish on $c$.

(3) On a word with $k$ letters of $C$ only the term $n=k$ contributes, and by the choice of the correcting factors in $\kappa_n$ it agrees with $\tilde\varphi$.
\end{proof}

 With this construction we can now define the composition map: given three coalgebras $C,C',C''\in \cat{coC}_\infty^u$, we define the flat $\infty$-morphism
$$\mathcal{U}\colon[C',C'']\oplus[C,C'] \rightsquigarrow [C,C'']$$
whose Taylor coefficients are zero unless exactly one element $\psi\in[C,C']$ appears; in that case for $n\geq 0$ we have
$$\mathcal{U}^1(\varphi_1\wedge \dots\wedge \varphi_n\wedge \psi)= \kappa(\varphi_1,\dots,\varphi_n)\circ\psi\colon C\to \hat\Omega^c(C'').$$
\begin{proposition}\label{pro:U_flat}
The map $\mathcal{U}$ is a flat $\infty$-morphism, that is, the associated coalgebra morphism $\wedge([C',C'']\oplus [C,C'])\to \wedge[C,C'']$ commutes with the differentials.
\end{proposition}
\begin{proof}[Sketch] We adapt the proof of \cite[Proposition 3.1]{DHR15} to our setting.
Write $L=\hat\Omega^c(C), L'=\hat\Omega^c(C')$ and $L''=\hat\Omega^c(C'')$ for the three curved Lie algebras and $\mathfrak{g}=[C,C'], \mathfrak{f}=[C',C'']$ and $\mathfrak{h}=[C,C'']$ for the three convolution curved $L_\infty$-algebras. Recall that $\mathfrak{f}\oplus\mathfrak{g}$ is the product of curved $L_\infty$-algebras, so its brackets vanish on mixed inputs and its curvature is $(\Theta_{\mathfrak f},\Theta_{\mathfrak g})$, where $\Theta_{\mathfrak f}=\theta''\varepsilon'$ and $\Theta_{\mathfrak g}=\theta'\varepsilon$. We check the equation (\ref{eq:inf_morphism}) of flat $\infty$-morphisms on inputs $\varphi_1,\dots,\varphi_n\in\mathfrak f$ and $\psi_1,\dots,\psi_m\in\mathfrak g$. Since the Taylor coefficients of $\mathcal U$ vanish unless exactly one element of $\mathfrak g$ appears, we distinguish three cases.
\begin{itemize}
\item If $m=0$, the only terms are the ones where the curvature $\Theta_{\mathfrak g}$ is inserted in the $\mathfrak g$-slot, together with the curvature $\Theta_{\mathfrak h}$ when $n=0$. We have $\kappa()\circ\theta'\varepsilon=\theta''\varepsilon=\Theta_{\mathfrak h}$, and $\kappa(\varphi_1,\dots,\varphi_n)\circ\theta'\varepsilon=0$ for $n\geq1$, since $\theta'$ has no letter of $C'$.
\item If $m=1$, write $\psi=\psi_1$. On one side of the equation we have $\ell_1^{\mathfrak h}\big(\kappa(\varphi_1,\dots,\varphi_n)\circ\psi\big)$, and on the other side the terms $\kappa(\varphi_1,\dots,\varphi_n)\circ\ell_1^{\mathfrak g}(\psi)$, $\kappa(\dots,\ell_1\varphi_i,\dots)\circ\psi$, $\kappa(\ell_{\abs S}(\varphi_S),\varphi_{S^c})\circ\psi$ and $\kappa(\Theta_{\mathfrak f},\varphi_1,\dots,\varphi_n)\circ\psi$. Since $\ell_1^{\mathfrak h}(f)=d_{L''}\circ f\mp f\circ d_C$ and $\ell_1^{\mathfrak g}(\psi)=d_{L'}\circ\psi\mp\psi\circ d_C$, the terms involving $d_C$ cancel, and the equation is (2) of Lemma \ref{lem:kappa} composed with $\psi$.
\item If $m\geq2$, a Taylor coefficient of $\mathcal U^1$ applied after a bracket only survives if all the $\psi_j$ are inside the same bracket, so one side of the equation is $\kappa(\varphi_1,\dots,\varphi_n)\circ\ell_m^{\mathfrak g}(\psi_1,\dots,\psi_m)$. The other side is $\sum\pm\ell^{\mathfrak h}_m\big(\kappa(\varphi_{S_1})\circ\psi_1,\dots,\kappa(\varphi_{S_m})\circ\psi_m\big)$, summed over the decompositions of $\{1,\dots,n\}$ into blocks. Since $\ell_m^{\mathfrak g}(\psi_1,\dots,\psi_m)$ is computed by applying $\gamma_{L'}$ to the comultiplication $\Delta_m$ of $C$, both sides agree by (1) of Lemma \ref{lem:kappa}.
\end{itemize}
Signs follow the Koszul rule, as in \cite[Proposition 3.1]{DHR15}. Note that
$\mathcal U^1$ has the nonzero linear part $\psi\mapsto\kappa()\circ\psi$.
 Moreover, $\mathcal U$ is continuous. Indeed, since $\kappa(\varphi_1,\dots,\varphi_n)$ vanishes on the words with fewer than $n$ letters of $C'$, the element $\mathcal U^1(\varphi_1\wedge\dots\wedge\varphi_n\wedge\psi)$ lies in $F^n[C,C'']$, and it lies in $F^m[C,C'']$ as soon as one of the inputs lies in $F^m$.
\end{proof}

Next we construct an identity of the enrichment, that is, an $\infty$-morphism $0\infto [C,C]$ for each $C\in\cat{coC}_\infty^u$. This $\infty$-morphism has to be enhanced, otherwise it would be trivial. We take the degree 0 element
$$\iota_C\in[C,C],\;\;\; \iota_C\colon C\xrightarrow{\id} C \subset \hat\Omega^c(C).$$
We define $0\infto [C,C]$ as the enhanced $\infty$-morphism $(\iota_C,0)$. 

Finally we adapt the proofs of \cite[Theorem 3.4 and Proposition 3.5]{DHR15} to our setting.
\begin{theorem}\label{the:enrichment}
The unit and associativity axioms hold. Therefore $\cat{coC}^u_\infty$ is enriched over $\cat{c}\infty\text{-}\cat{L}^c_\infty$.
\end{theorem}

\begin{proof}[Sketch]
\emph{Associativity.} Let $C,C',C'',C'''\in\cat{coC}^u_\infty$. The Taylor coefficients of both composites
$[C'',C''']\oplus[C',C'']\oplus[C,C']\rightsquigarrow[C,C''']$ vanish unless exactly one element $\psi\in[C,C']$ appears. For $\chi_1,\dots,\chi_k\in[C'',C''']$ and $\varphi_1,\dots,\varphi_n\in[C',C'']$, one composite gives
$\kappa(\chi_1,\dots,\chi_k)\circ\kappa(\varphi_1,\dots,\varphi_n)\circ\psi$, and the other one gives
$$\sum\pm\kappa\big(\kappa(\chi_{S_1})\circ\varphi_1,\dots,\kappa(\chi_{S_n})\circ\varphi_n\big)\circ\psi,$$
summed over the decompositions of $\{1,\dots,k\}$ into ordered blocks $S_1,\dots,S_n$ (possibly empty). As maps $\hat\Omega^c(C')\to\hat\Omega^c(C''')$, both $\kappa(\chi_1,\dots,\chi_k)\circ\kappa(\varphi_1,\dots,\varphi_n)$ and the sum above satisfy the multiplicativity property (1) of Lemma \ref{lem:kappa} (for the first one, apply it twice). Hence it is enough to compare them on the generators. On $\theta'$ both give $\theta'''$ if $k=n=0$, and $0$ otherwise. On $c'\in C'$, $\kappa(\varphi_1,\dots,\varphi_n)(c')$ vanishes unless $n=1$, in which case it is $\varphi_1(c')$. So both sides vanish if $n\neq 1$, and for $n=1$ both are equal to $\kappa(\chi_1,\dots,\chi_k)(\varphi_1(c'))$.

\emph{Units.} Recall that the composite of two enhanced $\infty$-morphisms $(\alpha_2,F)$ and $(\alpha_3,G)$ is given by $(\alpha_3+G_*\alpha_2,\ G^{\alpha_2}\circ F)$, where $G_*\alpha_2=\sum_{k\geq1}\frac1{k!}G^1_k(\alpha_2,\dots,\alpha_2)$ and $G^{\alpha_2}$ denotes the $\infty$-morphism $G$ twisted by $\alpha_2$.
\begin{itemize}
\item Twisting $\mathcal U$ by $(\iota_{C'},0)$ gives
  $\psi\mapsto\sum_j\frac1{j!}\kappa(\iota_{C'},\dots,\iota_{C'})\circ\psi=\tilde\iota_{C'}\circ\psi=\psi$, by (3) of Lemma \ref{lem:kappa}, since $\tilde\iota_{C'}$ is the identity of $\hat\Omega^c(C')$. The higher Taylor coefficients vanish, since $\mathcal U^1$ vanishes unless exactly one element of $[C,C']$ appears, and for the same reason the constant term is $0$.
\item Twisting $\mathcal U$ by $(0,\iota_C)$ gives
  $(\varphi_1,\dots,\varphi_n)\mapsto\kappa(\varphi_1,\dots,\varphi_n)\circ\iota_C$. Since $\iota_C(c)=c$ is a word with one letter of $C$, this is $\varphi_1$ if $n=1$ and $0$ otherwise. So the twisted $\infty$-morphism is the identity.
\end{itemize}
\end{proof}

\subsection{Enrichments of the category $\cat{coC}^u_\infty$}

By the previous subsection, the category $\cat{coC}^u_\infty$ is enriched over the symmetric monoidal category $\cat{c}\infty\text{-}\cat{L}^c_\infty$, with hom-objects
$$[C,C']=\Hom^\pi(C,\hat\Omega^c(C'))$$
 for any $C,C'\in\cat{coC}_\infty^u$.

Moreover, in \cite[\S4]{DolRog17} it is proven\footnote{Again, this is done for enhanced $\infty$-morphisms between uncurved $\ope{L}_\infty$-algebras; the generalization to the curved setting is straightforward.} that the functor $\MC_\bullet=\MC(-\widehat\tensor A_\text{PL}(\Delta^\bullet))$ is a strong monoidal functor
$$\MC_\bullet \colon \cat{c}\infty\text{-}\cat{L}^c_\infty\to \sSet.$$

Consequently, we directly obtain that $\cat{coC}_\infty^u$ is a \emph{simplicial category}, that is, a category enriched over $\sSet$ with hom-object
$$\MC_\bullet[C,C']=\MC_\bullet \Hom^\pi(C,\hat\Omega^c (C')).$$

\begin{theorem}\label{the:enriched}
For $X\in\sSet$ and $C\in\cat{coC}^u_\infty$ there is a natural weak equivalence
$$\MC_\bullet[C_*(X),C]\simeq\Map\big(X,\R^c\hat\Omega^c(C)\big).$$
\end{theorem}
\begin{proof}
By Theorem \ref{the:mapping_space} with $L=\hat\Omega^c(C)$, we have $\dot\R^c[C_*(X),C]\simeq\Map(X,\R^c\hat\Omega^c(C))$, and by Corollary \ref{cor:realizations}, $\MC_\bullet[C_*(X),C]\simeq\dot\R^c[C_*(X),C]$.
\end{proof}

We can compute the homotopy groups of these mapping spaces using the analogue of (\ref{eq:pi}) for $\ope{L}_\infty$-algebras \cite[Theorem 5.5]{Ber15}.

\begin{corollary}\label{cor:homotopy_groups} For $X\in\sSet$ and $C\in\cat{coC}^u_\infty$, let $f\colon X\to \R^c\hat\Omega^c(C)$ be a simplicial map which corresponds to a Maurer--Cartan element $\varphi$ in $[C_*(X),C]$. Then, for $n\geq1$, there are group isomorphisms
$$\pi_n(\Map(X,\R^c\hat\Omega^c(C)),f)\cong H_n([C_*(X),C]^\varphi).$$
\end{corollary}

In the case $\kk=\Q$ and $C=C_*(Y)$, $\Map(X,\R^c\hat\Omega^c(C))$ is homotopy equivalent to $\Map(X,\Q_\infty Y)$ by Theorem \ref{the:Bousfield-Kan}, so the corollary computes the homotopy groups of all the components of $\Map(X,\Q_\infty Y)$, for arbitrary simplicial sets $X$ and $Y$.

Finally, we study the image of the composition map $\mathcal{U}$ under the functor $\MC_\bullet$. Let $C,C',C''\in\cat{coC}^u_\infty$, with complete curved cobar constructions $L=\hat\Omega^c(C)$, $L'=\hat\Omega^c(C')$ and $L''=\hat\Omega^c(C'')$. For each $n\geq 0$ there is a strict morphism of complete curved $\ope{L}_\infty$-algebras
$$\upomega\colon[C,C']\;\widehat\tensor\; A_\text{PL}(\Delta^n)\to\Hom^\pi\big(C,L'\;\widehat\tensor\; A_\text{PL}(\Delta^n)\big)$$
which sends $\varphi\tensor a$ to the map
$$\upomega(\varphi\tensor a)\colon C\to L'\;\widehat\tensor\; A_\text{PL}(\Delta^n),\qquad x\mapsto(-1)^{\abs{a}\abs{x}}\varphi(x)\tensor a.$$
It is injective, and it is an isomorphism if $C$ is finite dimensional. Moreover, it is compatible with the simplicial structure of $A_\text{PL}(\Delta^\bullet)$. Hence, by Proposition \ref{pro:MC_cobar}, it induces an injective morphism of simplicial sets, still denoted by $\upomega$,
$$
\upomega\colon\MC_\bullet[C,C']\to\MC\big(\Hom^\pi(C,L'\;\widehat\tensor\; A_\text{PL}(\Delta^\bullet))\big)
\cong\hom_{\Lie^c}\big(L,L'\;\widehat\tensor\; A_\text{PL}(\Delta^\bullet)\big).
$$

\begin{theorem}\label{the:model_composition}
With the same notation, 
there is a commutative diagram of simplicial sets of the form
$$
\begin{tikzcd}
\MC_\bullet [C',C'']\times \MC_\bullet[C,C']
\arrow{r}{\MC_\bullet(\mathcal{U})}
\arrow{d}{\upomega\times\upomega}
&
\MC_\bullet [C,C'']
\arrow{d}{\upomega}
\\
\hom_{\Lie^c}(L',L''\widehat\tensor A_\text{PL}(\Delta^\bullet))
\times
\hom_{\Lie^c}(L, L'\widehat\tensor A_\text{PL}(\Delta^\bullet))
\arrow{r}
&
\hom_{\Lie^c}(L, L''\widehat\tensor A_\text{PL}(\Delta^\bullet))
\end{tikzcd}
$$
where the lower map sends a pair $(\xi,\chi)$ of $n$-simplices to $\hat\xi\circ\chi\colon L\to L''\;\widehat\tensor\; A_\text{PL}(\Delta^n)$, where $\hat\xi\colon L'\;\widehat\tensor\; A_\text{PL}(\Delta^n)\to L''\widehat\tensor A_\text{PL}(\Delta^n)$, $\hat\xi(y\tensor a)=\xi(y)\,a$, is the $A_\text{PL}(\Delta^n)$-linear extension of $\xi$. In particular, for $n=0$ the composition of vertices is the composition in $\Lie^c$.
\end{theorem}
\begin{proof}
Write $A=A_\text{PL}(\Delta^n)$, and let $\xi\in\MC_n[C',C'']$ and $\chi\in\MC_n[C,C']$. Recall that $\MC_n(\mathcal U)$ is induced by the $\infty$-morphism $\mathcal U\widehat\tensor A$, whose Taylor coefficients are those of $\mathcal U$ followed by the multiplication of $A$ (see the proof of \cite[Lemma 7.43]{DotsenkoShadrinVallette2018}). Since the Taylor coefficients of $\mathcal U$ vanish unless exactly one element of $[C,C']$ appears, we get
$$\upomega\big(\MC_n(\mathcal U)(\xi,\chi)\big)=\sum_{k\geq0}\frac1{k!}\kappa\big(\upomega(\xi),\dots,\upomega(\xi)\big)\circ\upomega(\chi),$$
where $\kappa$ is extended $A$-linearly. By (3) of Lemma \ref{lem:kappa}, applied to $L''\widehat\tensor A$, the sum $\sum_{k}\frac1{k!}\kappa(\upomega(\xi),\dots,\upomega(\xi))$ is the morphism $\varphi\colon L'\to L''\widehat\tensor A$ associated to $\upomega(\xi)$, so the right-hand side is $\hat\varphi\circ\upomega(\chi)$. Finally, if $\psi\colon L\to L'\widehat\tensor A$ is the morphism associated to $\upomega(\chi)$, then the morphism of $\Lie^c$ associated to $\hat\varphi\circ\upomega(\chi)$ is $\hat\varphi\circ\psi$, since both agree on the generators.
\end{proof}

If we pick a vertex of the simplicial set $\MC_\bullet[C',C'']$, we get a useful corollary. Fix $\varphi\in\MC[C',C'']$, which corresponds to a $\Lie^c$ morphism $\tilde\varphi\colon L'\to L''$. Applying successively degeneracy maps we obtain a degenerate $n$-simplex
$\varphi\tensor 1\in\MC_n[C',C'']$. Then
$$\upomega(\varphi\tensor 1)\colon L'\xrightarrow{\tilde{\varphi}} L''\xrightarrow{\id\tensor 1} L'' \;\widehat\tensor\; A_\text{PL}(\Delta^n).$$

In this case, the composition with $\varphi$ is modeled by a strict morphism.

\begin{corollary}\label{pro:fixed_vertex}
The simplicial map
$$\MC_\bullet(\mathcal{U})(\varphi\tensor 1, -)\colon \MC_\bullet[C,C']\to \MC_\bullet[C,C'']$$
is given by $\MC_\bullet(\tilde\varphi_*)$, where $\tilde\varphi_*\colon [C,C']\to [C,C'']$ is the (strict) morphism given by postcomposing with $\tilde\varphi$.

\end{corollary}
\begin{proof}
Take an $n$-simplex $\beta\in\MC_n[C,C']$.
Its image under $\upomega$ is a morphism $\chi=\upomega(\beta)\colon L\to L'\;\widehat{\tensor}\;A_\text{PL}(\Delta^n)$. Then, the bottom map of Theorem \ref{the:model_composition} sends the pair $(\upomega(\varphi\tensor 1), \chi)$ to $(\tilde\varphi\tensor \id)\circ \chi$, since $\upomega(\varphi\tensor 1)$ involves no nontrivial element of $A_{\text{PL}}(\Delta^n)$. This morphism can be checked to be equal to $\upomega( \MC_\bullet(\tilde\varphi_*)(\beta))$. By the injectivity of $\upomega$ we conclude the result.
\end{proof}

Dually, we have the following result:

\begin{corollary}\label{pro:fixed_vertex2}

Let $\psi\colon C\to C'$ be a morphism in $\cat{coC}_\infty^u$. Composed with the inclusion $C'\subset\hat\Omega^c(C')$, it gives an element of $\MC[C,C']$, which we can again degenerate to $\psi\tensor 1\in \MC_n[C,C']$ for each $n\geq 0$. Then, the simplicial map
$$\MC_\bullet(\mathcal{U})( -,\psi\tensor 1)\colon \MC_\bullet [C',C'']\to \MC_\bullet[C,C'']$$
is given by $\MC_\bullet(\psi^*)$, where $\psi^*\colon [C',C'']\to [C,C'']$ is the (strict) morphism given by precomposing with $\psi$.
\end{corollary}

\begin{proof}
This follows, as in the proof of Corollary \ref{pro:fixed_vertex}, from the diagram of Theorem \ref{the:model_composition}.
\end{proof}

Using the natural weak equivalence of Theorem \ref{the:enriched} we can extend these two corollaries to results about mapping spaces.

\begin{proposition}\label{pro:postcomposition}
Let $X$ be a simplicial set, let $C',C''\in \cat{coC}_\infty^u$, write $L'=\hat\Omega^c(C')$ and $L''=\hat\Omega^c(C'')$, and let $\varphi\in\MC[C',C'']$, with associated morphism $\tilde\varphi\colon L'\to L''$. Then, under the natural weak equivalences of Theorem \ref{the:enriched}, the map
$$\MC_\bullet(\mathcal{U})(\varphi\tensor 1,-)\colon\MC_\bullet[C_*(X),C']\to\MC_\bullet[C_*(X),C'']$$
corresponds to
$$\Map(X,\R^c(L')) \xrightarrow{ \R^c(\tilde\varphi)_*} \Map(X,\R^c(L'')),$$
i.e., postcomposition with $\R^c(\tilde\varphi)$.
\end{proposition}
\begin{proof}
By Corollary \ref{pro:fixed_vertex}, the map of the statement is $\MC_\bullet(\tilde\varphi_*)$, where 
$$\tilde\varphi_*\colon \Hom^\pi(C_*(X),L')\to\Hom^\pi(C_*(X),L'')$$
 is a strict morphism. The weak equivalences of Theorem \ref{the:enriched} are those of Corollary \ref{cor:realizations}, which are natural with respect to strict morphisms, and of Theorem \ref{the:mapping_space}, which are natural in $L\in\Lie^c$. The latter identifies $\dot\R^c(\tilde\varphi_*)$ with $\R^c(\tilde\varphi)_*$.
\end{proof}

\begin{proposition}\label{pro:precomposition}
Let $f\colon X\to X'$ be a map of simplicial sets, let $C''\in \cat{coC}_\infty^u$, and write $L''=\hat\Omega^c(C'')$. Then, under the natural weak equivalences of Theorem \ref{the:enriched}, the map
$$\MC_\bullet(\mathcal{U})(-,C_*(f)\tensor 1)\colon\MC_\bullet[C_*(X'),C'']\to\MC_\bullet[C_*(X),C'']$$
corresponds to
$$\Map(X',\R^c(L'')) \xrightarrow{ f^*} \Map(X,\R^c(L'')).$$
\end{proposition}
\begin{proof}
By Corollary \ref{pro:fixed_vertex2}, applied to the morphism $C_*(f)\colon C_*(X)\to C_*(X')$, the map of the statement is $\MC_\bullet(C_*(f)^*)$. We conclude as in the proof of Proposition \ref{pro:postcomposition}, now using the naturality of Theorem \ref{the:mapping_space} in $X$.
\end{proof}

\section{Examples and applications}\label{sec:examples}

In this last section we illustrate the role of the curvature with three examples; throughout the section, $\kk=\Q$. In \S\ref{exapp:permutations} we exhibit a curved Lie algebra whose realization consists of two points, together with a strict automorphism exchanging them. Such a symmetry cannot be modeled with uncurved Lie algebras, which always have $0$ as a Maurer--Cartan element. In \S\ref{exapp:extensions} we model the space of extensions to $S^2\times S^2$ of a map $S^2\vee S^2\to S^2_\Q$ by a curved Lie algebra whose curvature detects whether such extensions exist (Theorem \ref{thm:extension-calculation}). As a consequence, we recover the fact that $S^2_\Q$ is not an H-space (Theorem \ref{exapp:no-homotopy-unit}). Finally, we show that no operad in uncurved Lie algebras with flat $\infty$-morphisms models the endomorphism operad of $S^2_\Q$ (Proposition \ref{exapp:end-no-uncurved-model}), while enhanced $\infty$-morphisms give models of the endomorphism operads of a large class of rational spaces (Theorem \ref{the:end_model}).

\subsection{Permutations of points}
\label{exapp:permutations}

Let us illustrate how curvature allows us to retain symmetries which are lost after choosing a distinguished point. Consider the complete curved Lie algebra
\[
V=\Q a\oplus\Q h,\qquad
|a|=0,\quad |h|=-1,\quad d=0,\quad
\theta=-h,\quad [a,a]=2h,
\]
where all other brackets vanish. Its filtration is
\[
F^1V=V,\qquad F^2V=\Q h,\qquad F^3V=0.
\]
An element $t a\in V_0$ satisfies the Maurer--Cartan equation when
\[
\theta+d(t a)+\frac12[t a,t a]=(t^2-1)h=0.
\]
Thus $\MC(V)=\{a,-a\}$. It follows that $\R^c(V)$ is the discrete simplicial set with two points, corresponding to the Maurer--Cartan elements \(a\) and \(-a\). Indeed, $V$ has no elements in positive degrees, so there are no gauge transformations joining the two vertices and all positive homotopy groups vanish.

There is a $\mathbb Z/2\mathbb Z$ action given by the strict automorphism
\[
f\colon V\rt V,\qquad f(a)=-a,\quad f(h)=h.
\]
Notice that it preserves the curvature, differential, bracket and filtration, and exchanges the two Maurer--Cartan elements. In particular, it realizes the transposition
of the two points.

The same action cannot be modeled using uncurved Lie algebras. Indeed, choose $a$ as a distinguished point and twist. The Lie algebra $V^a$
is uncurved, with
\[
d_a(a)=2h,\qquad d_a(h)=0,\qquad \theta_a=0.
\]
But the same symmetry now induces a strict Lie morphism
\[
f^a\colon V^a\rt V^{f(a)}=V^{-a},
\]
which is a map between the two different twists, rather than an endomorphism of the chosen uncurved model. Under the identification $\MC(V^a)=\{0,-2a\}$, exchanging the points would require a map sending $0$ to $-2a$, which is impossible.

More generally we observe the following fact.

\begin{observation}\label{obs:ass operad}
Every strict morphism and every flat $\infty$-morphism of uncurved Lie algebras  preserves the Maurer--Cartan element
$0$. Consequently, a transitive action on a finite set with at least two elements admits no equivariant uncurved model with these morphisms.

If $G$ is a group acting transitively on a finite set $S$ with at least two elements, then there is no uncurved Lie algebra $L$ with a $G$-action by such morphisms and a $G$-equivariant weak equivalence between $\R(L)$ (or $\MC_\bullet(L)$) and $S$. The class of $0$ in $\pi_0$ would be a fixed point.

 For example, for $n\geq2$ the regular action
of $\SS_n$ on $\ope{Ass}(n)=\SS_n$ has no fixed point. Hence there is no
uncurved Lie model of the symmetric sequence underlying the associative
operad in spaces, let alone of the operad itself.
\end{observation}

\subsection{A curved model for a space of extensions}
\label{exapp:extensions}

We give an example in which curvature naturally enters the Lie model of a space of extensions. As a corollary we recover the classical fact, due to Hopf, that $S^2_\Q$ is not an H-space, see \cite[\S3.C]{Hat02}.

\begin{theorem}\label{exapp:no-homotopy-unit}
	There is no map
	$$m\colon S^2_{\Q}\times S^2_{\Q}\rt S^2_{\Q}$$
	admitting a homotopy unit. No associativity assumption is needed.
\end{theorem}

Let $S^2=\Delta^2/\partial \Delta^2$ and let
$$j\colon S^2\vee S^2\to S^2\times S^2$$
be the inclusion of the two coordinate spheres. Let 
$$L=\mathbb{L}(a)=\langle a, b\rangle, \;\;\; b=[a,a], \;\;\; \abs{a}=2,\;\;\; \abs{b}=3, \;\;\; d=0,\;\;\; \theta=0$$
be the usual shifted Lie model of the 2-sphere, with filtration $F^1L=L, F^2L=\langle b\rangle, F^3L=0$. Then $S^2_\Q=\R^c(L)=\R(L)$ is a Kan complex with a single vertex, and $\pi_2(S^2_\Q)\cong H_2(L)=\langle a\rangle$ by (\ref{eq:pi}). For $\lambda, \mu\in \Q$, let
$$g_{\lambda,\mu}\colon S^2\vee S^2\to S^2_\Q$$
be a map representing $\lambda a$ and $\mu a$ on the two spheres. 
The \emph{space of extensions} is the homotopy fiber of unpointed mapping spaces:
\begin{equation}\label{eq:extension}
	\operatorname{Ext}(\lambda,\mu)
	=\operatorname{hofib}_{g_{\lambda,\mu}}
	\left(\Map(S^2\times S^2,S^2_\Q)\xrightarrow{j^*}\Map(S^2\vee S^2,S^2_\Q)\right).
\end{equation}
A point of this space is a map on $S^2\times S^2$ together with a homotopy from its restriction to $g_{\lambda,\mu}$.

By Example \ref{exa:C*}, $C_*(S^2)=\langle 1,x\rangle$, with $|x|=2$, $\Delta(x)=1\tensor x+x\tensor 1$ and $\Delta(1)=1\tensor1$. Since $C_*$ preserves colimits and the tensor product of Corollary \ref{cor:counital_tensor_product} is the usual one for cocommutative coalgebras (by Proposition \ref{pro:strongly_unital}), 
we have the inclusion of coalgebras
$$i\colon C_*(S^2\vee S^2)=\langle1,c_1,c_2\rangle\hookrightarrow C_*(S^2)\tensor C_*(S^2)=\langle1,c_1,c_2,c_{12}\rangle,$$
where $c_1=x\tensor1$, $c_2=1\tensor x$ and $c_{12}=x\tensor x$. Restriction along it gives a surjective morphism of complete Lie algebras (since the coalgebras are cocommutative, the higher brackets vanish)
\begin{equation}\label{eq:restiction}
	\varphi=i^*\colon \mf g=\Hom^\pi(C_*(S^2)\tensor C_*(S^2),L)
	\rt
	\Hom^\pi(C_*(S^2\vee S^2),L)=\mf h.
\end{equation}

Write $\mf m=\Hom^\pi(C_*(S^2),L)$, and for $Y\in\sSet$ and $M\in\Lie^c$ denote by
$$\upeta_{Y,M}\colon\Map(Y,\R^c(M))\to\dot\R^c(\Hom^\pi(C_*(Y),M))$$
the natural weak equivalence of Theorem \ref{the:mapping_space}. When $C_*(Y)$ is cocommutative and $M$ is uncurved, its target is $\R(\Hom^\pi(C_*(Y),M))$. We have a commutative diagram
$$
\begin{tikzcd}
\Map( S^2\times S^2,S^2_\Q)
\arrow{r}{j^*}
\arrow{d}{\Xi}
&
\Map(S^2\vee S^2, S^2_\Q)
\arrow{d}{\upeta_{S^2\vee S^2, L}}
\\
\R (\mf g)
\arrow{r}{\R(\varphi)}
&
\R (\mf h),
\end{tikzcd}
$$
where $\Xi$ is the composite
\begin{align*}
&\Map(S^2\times S^2,S^2_\Q)\cong\Map(S^2,\Map(S^2,S^2_\Q))\xrightarrow{(\upeta_{S^2,L})_*}\Map(S^2,\R(\mf m))\\
&\xrightarrow{\upeta_{S^2,\mf m}}\R(\Hom^\pi(C_*(S^2),\mf m))\cong\R(\mf g),
\end{align*}
and the last isomorphism is the exponential law of Corollary \ref{cor:curved_exponential_law}. The map $\Xi$ is a weak equivalence, since $\upeta_{S^2,\mf m}$ is a weak equivalence and $\upeta_{S^2,L}$ is a weak equivalence between Kan complexes. To check the commutativity, recall that $\R(\mf h)$ is the pullback of $\R(\mf m)\to\R(L)\leftarrow\R(\mf m)$ (see the proof of Proposition \ref{pro:beta_g} below), so it is enough to compare both composites on each wedge summand. Under the exponential laws, the restriction to $S^2\times\ast$ is the evaluation at the vertex in the inner variable, and the restriction to $\ast\times S^2$ is the precomposition with the vertex in the outer variable, so both comparisons follow from the naturality of $\upeta$ in both variables.

At the level of 0-simplices, the right vertical arrow is a bijection.

\begin{proposition}\label{pro:beta_g}
 The degree zero map $\beta_{\lambda,\mu}\colon 1\mapsto 0, c_1\mapsto \lambda a, c_2\mapsto \mu a$ is a Maurer--Cartan element of $\mf h$ which corresponds to $g_{\lambda,\mu}$ in $\Map(S^2\vee S^2,S^2_\Q)_0$ under the bijection described above.
\end{proposition}
\begin{proof}

 Write $\mf m=\Hom^\pi(C_*(S^2),L)$.
The wedge $S^2\vee S^2$ is constructed as the pushout $S^2\leftarrow \ast \rightarrow S^2$, and $C_*(-)$ commuting with colimits implies that $C_*(S^2\vee S^2)$ is the pushout of $C_*(S^2)\leftarrow \one \rightarrow C_*(S^2)$. Since $\Hom^\pi(-,L)$ transforms colimits into limits, $\mf h$ is the pullback of $\mf m \rightarrow L \leftarrow \mf m$, where the maps are given by evaluating at 1. Finally, since $\R$ commutes with limits, $\R(\mf h)$ is the pullback of $\R(\mf m) \rightarrow \R( L) \leftarrow \R( \mf m)$.

Similarly, $\Map(S^2\vee S^2, S^2_\Q)$ is the pullback of $\Map(S^2,S^2_\Q)\rightarrow S^2_\Q \leftarrow \Map(S^2,S^2_\Q)$. Therefore, it is enough to check the identification on each summand. For each of the spheres, use the adjunction
$$\hom_{\sSet}(S^2, \R^c(L))\cong \hom_{\Lie^c}( \L^c(S^2), L)\cong \MC( \Hom^\pi(C_*(S^2),L)).$$
On the right-hand side, take the maps $1\mapsto 0, x\mapsto \lambda a$ and $1\mapsto 0, x\mapsto \mu a$ respectively. They correspond to two maps which agree on the basepoint and hence, on the pullback, give $g_{\lambda,\mu}$. Similarly, gluing algebraic maps we get $\beta_{\lambda,\mu}$.

\end{proof}

\begin{theorem}\label{thm:extension-calculation}
	The space $\operatorname{Ext}(\lambda,\mu)$ is modeled by the curved Lie algebra
	$$\mf f_{\lambda,\mu}=\langle w,z\rangle,\ d=0,\ [-,-]=0,\ \theta=\lambda\mu z,\qquad |w|=-2,\quad |z|=-1,$$
	with $F^2\mf f_{\lambda,\mu}=\langle z\rangle $ and $F^3\mf f_{\lambda,\mu}=0$. Therefore $\operatorname{Ext}(\lambda,\mu)\simeq*$ if $\lambda\mu=0$, and $\operatorname{Ext}(\lambda,\mu)=\varnothing$ if $\lambda\mu\neq0$.
\end{theorem}
\begin{proof}
Define $\alpha\in \mf g_0$ as
$$\alpha(1)=0, \;\;\; \alpha(c_1)=\lambda a,\;\;\; \alpha(c_2)=\mu a,\;\;\; \alpha(c_{12})=0,$$
then $\varphi(\alpha)=\beta_{\lambda,\mu}$.
By the diagram above, Proposition \ref{pro:beta_g} and Lemma \ref{lem:curved-kernel}, $\operatorname{Ext}(\lambda,\mu)\simeq\R^c(\F_\alpha)$, where $\F_\alpha$ is the kernel of $\varphi\colon \mf g^\alpha\to \mf h^{\beta_{\lambda,\mu}}$.

As a graded vector space, $\ker(\varphi)=\Hom\big((C_*(S^2)\tensor C_*(S^2))/C_*(S^2\vee S^2),L\big)=\langle w,z\rangle$, with $w(c_{12})=a$ and $z(c_{12})=b$.
Every term of
$$\Delta(c_{12})=c_{12}\tensor1+c_1\tensor c_2+c_2\tensor c_1+1\tensor c_{12}$$
has a factor in $C_*(S^2\vee S^2)$, and $\alpha(1)=\alpha(c_{12})=0$, so the bracket and the twisted differential vanish on $\ker \varphi$. Since $\mf g$ has zero curvature and differential, the curvature of $\F_\alpha$ is $\frac12[\alpha,\alpha]$, which vanishes on $C_*(S^2\vee S^2)$ and satisfies
$$\tfrac12[\alpha,\alpha](c_{12})=\tfrac12\big([\lambda a,\mu a]+[\mu a,\lambda a]\big)=\lambda\mu b.$$

Hence $\F_\alpha=\mf f_{\lambda,\mu}$. If $\lambda\mu\neq0$, $\mf f_{\lambda,\mu}$ has no Maurer--Cartan element, since its degree zero part vanishes, so its realization is empty. If $\lambda\mu=0$, $0$ is its only Maurer--Cartan element and there are no elements of positive degree, so its realization is contractible by (\ref{eq:pi}).
\end{proof}

In particular the single curvature term $\lambda\mu z$ detects exactly when the prescribed maps extend.

\begin{proof}[Proof of Theorem \ref{exapp:no-homotopy-unit}]
 Suppose that $m\colon S^2_\Q\times S^2_\Q\rt S^2_\Q$ admits a homotopy unit $e$, that is, $m(e,-)\simeq\id\simeq m(-,e)$. If $g_1\colon S^2\to S^2_\Q$ represents $a$, the restriction of $m\circ(g_1\times g_1)\colon S^2\times S^2\to S^2_\Q$ to $S^2\vee S^2$ is homotopic to $g_{1,1}$, since $S^2_\Q$ is simply connected. This gives a point of $\operatorname{Ext}(1,1)$, which is empty by Theorem \ref{thm:extension-calculation}.
\end{proof}

\subsection{Endomorphism operads}

In this last example we examine models for endomorphism operads in spaces. We first show that it is not possible to model the endomorphism operad of the rational $2$-sphere with uncurved Lie algebras, even if we allow flat $\infty$-morphisms. We then show that, allowing enhanced $\infty$-morphisms, we can model the endomorphism operads of a large class of rational spaces satisfying mild finiteness assumptions.

\subsubsection{There is no uncurved Lie model for $\ope{End}_{S^2_{\Q}}$}
Let $X=S^2_{\Q}$, and consider its endomorphism operad given by
\[
\ope{End}_X(r)=\Map_{\sSet}(X^{\times r},X),\qquad r\geq0.
\]
Denote by $\infty\text{-}\cat{Lie}\subset \infty\text{-}\cat{L}^c_\infty$ the full subcategory of complete dg Lie algebras, where morphisms are flat $\infty$-morphisms.
It is a symmetric monoidal category with the direct sum as the tensor product.

\begin{proposition}\label{exapp:end-no-uncurved-model}
	There is no operad $\mathcal O$ in $\infty\text{-}\cat{Lie}$ whose Maurer--Cartan realization $\MC_\bullet(\mathcal O)$ is weakly equivalent to
	$\ope{End}_X$ as a simplicial operad.
\end{proposition}

\begin{proof}
	Since $0\in\MC(\mathcal O(r))$ for every $r$ and all the structure maps
	preserve zero, these elements give a morphism of simplicial operads
	\[
	\ope{uCom}\rt\MC_\bullet(\mathcal O),
	\]
	where $\ope{uCom}$ has one point in every arity, including arity zero.
	A weak equivalence, or a zigzag of weak equivalences, of simplicial
	operads would induce an isomorphism
	\[
	\pi_0\bigl(\MC_\bullet(\mathcal O)\bigr)\cong\pi_0(\ope{End}_X).
	\]
	We would therefore obtain an operad morphism
	$\ope{uCom}\rt\pi_0(\ope{End}_X)$, which, in particular, preserves operadic units. The images of the nullary and binary
	operations can be represented by a point $c\in X$ and a map
	$m\colon X\times X\rt X$ satisfying
	\[
	m(-,c)\simeq\id_X,
	\qquad m(c,-)\simeq\id_X.
	\]
	This contradicts Theorem \ref{exapp:no-homotopy-unit}.
\end{proof}

\subsubsection{Curved models for endomorphism operads}
In this subsection we show that the endomorphism operads of a large class of spaces can be modeled using enhanced $\infty$-morphisms.

Let $L$ be an uncurved differential graded Lie algebra, concentrated in homological degrees $\geq2$ and of finite total dimension, with the filtration by degree
\[
(F^pL)_i=
\begin{cases}
	0,&i<p+1,\\
	\ker(d\colon L_{p+1}\rt L_p),&i=p+1,\\
	L_i,&i>p+1.
\end{cases}
\]

 Write $X=\MC_\bullet(L)$ and $C=(\wedge L,d)$ for the counital Chevalley--Eilenberg coalgebra of $L$, with the induced filtration. It is counital and coaugmented, with $1$ in weight 0. For each $r\geq0$, $C^{\tensor r}=\wedge(L^{\oplus r})$ with the induced filtration is an object in $\cat{coCom}^u$. We define
 $$\widetilde{\mathcal O}(r)=\Hom^{\pi}( C^{\tensor r}, L)$$
 which is a complete uncurved dg Lie algebra, and by Proposition \ref{pro:MC_cobar} its Maurer--Cartan elements are the morphisms $\hat\Omega^c(C^{\tensor r})\to L$ in $\Lie^c$.

 Let $\OO(r)\subset\widetilde{\mathcal O}(r)$ be the Lie subalgebra of filtration-preserving maps, with $F^p\mathcal O(r)=\OO(r)\cap\Hom(C^{\tensor r},F^pL)$. It is finite dimensional, since if $F^NL=0$ every filtered map factors through $C^{\tensor r}/F^N(C^{\tensor r})$. Write $\Omega_m=A_\text{PL}(\Delta^m)$.

\begin{lemma}\label{lem:filtered_MC}
The inclusion $\OO(r)\subset\widetilde\OO(r)$ induces an isomorphism of simplicial sets $\MC_\bullet(\mathcal O(r))\cong\MC_\bullet(\widetilde{\mathcal O}(r))$.
\end{lemma}

\begin{proof}
Since $C^{\tensor r}$ is of finite type and bounded below and $\Omega_m$ is bounded, $\widetilde{\mathcal O}(r) \tensor \Omega_m=\Hom(C^{\tensor r},L\tensor \Omega_m)$, and $\mathcal O(r) \tensor \Omega_m$ consists of the maps preserving the filtrations, where $L\tensor \Omega_m$ is filtered by $F^pL\tensor \Omega_m$. 

Let $\varphi\colon C^{\tensor r}\to L\tensor \Omega_m$ be a Maurer--Cartan element in $\Hom^\pi(C^{\tensor r}, L\tensor \Omega_m)$ and let us show that it automatically preserves filtrations. Let $x\in F^p(C^{\tensor r})$ be of weight $s\geq 1$, i.e., $x\in \wedge^s (L^{\oplus r})$.  Then $\abs{x}\geq p+s$. We can decompose
$$\varphi(x)=\alpha_0\omega_0+\dots+\alpha_m\omega_m,\;\;\; \text{ with } \alpha_j\in L_{\abs{x}+j}, \;\;\; \omega_j\in \Omega^j_m.$$

In particular, if $j\geq 1$ we have that $\abs{x}+j>\abs{x}\geq p+s\geq p+1$, so that part of $\varphi(x)$ belongs to $F^pL$. For $j=0$, equality can only be attained if $\abs{x}=p+1$ and $s=1$.

In that case, $x\in F^p(L^{\oplus r})$ thus in particular $dx=0$. Compatibility with the filtrations is the statement that the differential of $\alpha_0\omega_0$ vanishes in the computation of $d\varphi(x)$. For this, we use that $\varphi$ is a Maurer--Cartan element, which in particular means
$$\frac{1}{2}[\varphi,\varphi](x)+d\varphi(x)=0.$$

But the computation of $[\varphi,\varphi](x)$ involves applying $\varphi$ to both terms of the coproduct $\Delta(x)=1\tensor x+x\tensor 1$. However, modulo differential forms of positive degree $\varphi(1)$ vanishes since $L_0=0$. Hence $[\varphi,\varphi](x)$ has no component in $L\tensor\Omega^0_m$, so the component $\alpha_0\omega_0$ of $\varphi(x)$ satisfies $(d\tensor\id)(\alpha_0\omega_0)=0$, that is, it lies in $F^pL\tensor\Omega_m$. Thus $\varphi$ preserves the filtrations.
\end{proof}

We work in the category $\cat{c}\infty\text{-}\cat{Lie}$ of complete uncurved Lie algebras with continuous enhanced $\infty$-morphisms (see \S\ref{sec:inf_morphisms}). It is symmetric monoidal, with the direct sum as monoidal product and $0$ as unit, and $\MC_\bullet$ is a strong monoidal functor from it to $\sSet$ \cite[\S3 and \S4]{DolRog17}.

\begin{theorem}\label{the:end_model}
The collection $\OO=\{\OO(r)\}_{r\geq 0}$ is a unital symmetric operad in $\cat{c}\infty\text{-}\cat{Lie}$. Its action on $\OO(0)=L$ induces an aritywise weak equivalence of operads in simplicial sets
$$\rho\colon\MC_\bullet(\OO)\to \ope{End}_X.$$
\end{theorem}

\begin{proof}

Throughout the proof, $L',L'',L'''$ denote uncurved Lie algebras satisfying the same hypotheses as $L$. We write
$$[L,L']=\Hom_F(\wedge L,L')\subset \Hom^\pi(\wedge L,L')$$
for the Lie subalgebra of filtration-preserving maps. Since $\wedge(L^{\oplus r})=C^{\tensor r}$ as filtered coalgebras,
$$\OO(r)=[L^{\oplus r},L].$$
Moreover $[L,L'\oplus L'']=[L,L']\oplus[L,L'']$ as Lie algebras. We can combine $m$ maps $\psi_1,\dots,\psi_m\colon \wedge L\to L'$ to obtain 
$$\psi_1\cdots\psi_m\colon (\wedge L)^{\tensor m}\xrightarrow{\psi_1\tensor\dots\tensor\psi_m} (L')^{\tensor m}\to \wedge^mL'$$
where the second map is just the multiplication. In the opposite direction, we denote by $\Delta^{(m)}\colon \wedge L\to (\wedge L)^{\tensor m}$ the counital iterated coproduct, with $\Delta^{(0)}=\varepsilon$ and $\Delta^{(1)}=\id$.

\emph{Step 1: the composition. } (Sketch) We define a flat $\infty$-morphism
$$\mu=\mu_{L,L',L''}\colon [L',L'']\oplus [L,L']\infto [L,L'']$$
whose Taylor coefficients vanish unless exactly one input lies in $[L',L'']$. In that case for $\varphi\in[L',L'']$ and $\psi_1,\dots,\psi_m\in[L,L']$, $m\geq 0$, $\mu^1(\varphi;\psi_1,\dots,\psi_m)$ is the map
$$ \wedge L\xrightarrow{\Delta^{(m)}} (\wedge L)^{\tensor m} \xrightarrow{\psi_1\cdots\psi_m} \wedge L' \xrightarrow{\varphi} L''.$$
For $m=0$, this is $\varphi(1)\varepsilon$. The formula is graded symmetric in the $\psi_i$, since $\Delta$ is cocommutative and $\wedge L'$ is graded commutative, and it is the counital version of the substitution formula of \cite[Equations (3.5)--(3.7)]{DHR15}. If $\psi$ is a Maurer--Cartan element of $[L,L']$, then $\sum_m\frac1{m!}(\psi\cdots \psi)\Delta^{(m)}$ is the coalgebra map $\wedge L\to\hat\wedge L'$ of the enhanced $\infty$-morphism with Taylor coefficient $\psi$, and $\sum_m\frac1{m!}\mu^1(\varphi; \psi,\dots,\psi)$ is $\varphi$ composed with it. So $\mu$ encodes the composition of $\infty$-morphisms. We briefly list its properties, which can be deduced as in \cite[Proposition 3.1, Theorem 3.4 and Proposition 3.5]{DHR15}.

\begin{itemize}
\item $\mu$ is continuous.

\item It is a flat $\infty$-morphism, i.e., it satisfies equation (\ref{eq:inf_morphism}).

\item It is associative: the two composites
$$\mu\circ(\mu\oplus \id)= \mu\circ(\id\oplus\mu)\colon [L'',L''']\oplus[L',L'']\oplus[L,L']\infto [L,L''']$$
agree.
\end{itemize}

The unit is the enhanced $\infty$-morphism $0\infto [L,L]$ whose zeroth Taylor coefficient is $\operatorname{pr}\colon \wedge L\to L$, the projection onto the weight 1 terms. It satisfies the unit axioms with respect to the composition $\mu$.

\emph{Step 2: Operadic structure}. Let $n\geq 1$, $k_1,\dots, k_n\geq 0$ and $k=k_1+\dots+k_n$. 
For $i=1,\dots,n$, let $\pi_i\colon C^{\tensor k}\to C^{\tensor k_i}$ be the morphism of counital coalgebras which is the identity on the $i$-th block of factors and the counit on the other ones; equivalently, $\pi_i=\wedge(p_i)$, where $p_i\colon L^{\oplus k}\to L^{\oplus k_i}$ is the projection onto the $i$-th block. Precomposition with $\pi_i$ is a strict morphism of Lie algebras $\OO(k_i)\to [L^{\oplus k},L]$, and we define the strict morphism
\begin{align*}
&P\colon\OO(k_1)\oplus\dots\oplus\OO(k_n)\to [L^{\oplus k},L]^{\oplus n}=[L^{\oplus k},L^{\oplus n}],\\
&P(\varphi_1,\dots,\varphi_n)=(\varphi_1\circ\pi_1,\dots,\varphi_n\circ\pi_n).
\end{align*}

The operadic composition is the composite
$$\gamma=\mu_{L^{\oplus k},L^{\oplus n},L}\circ(\id\oplus P)\colon\OO(n)\oplus\OO(k_1)\oplus\dots\oplus\OO(k_n)\to \OO(n)\oplus [L^{\oplus k},L^{\oplus n}]\infto\OO(k),$$
which is a continuous flat $\infty$-morphism, as a composite of continuous flat $\infty$-morphisms.

Explicitly, its Taylor coefficients vanish unless exactly one input lies in $\OO(n)$. For $\varphi\in\OO(n)$, elements $\psi_{i,1},\dots,\psi_{i,s_i}\in\OO(k_i)$ for $i=1,\dots,n$, and $x=x_1\tensor\dots\tensor x_n$ with $x_i\in C^{\tensor k_i}$,
$$\gamma^1\big(\varphi \wedge\psi_{1,1}\wedge\dots\wedge\psi_{1,s_1}\wedge\dots\wedge\psi_{n,1}\wedge\dots\wedge\psi_{n,s_n}\big)(x)=\pm \varphi\big(\Psi_1(x_1)\tensor\dots\tensor \Psi_n(x_n)\big),$$
where $\Psi_i(x_i)=(\psi_{i,1}\cdots\psi_{i,s_i})\Delta^{(s_i)}x_i\in\wedge^{s_i}L$, and $\Psi_i=\varepsilon$ if $s_i=0$. Morally, $\gamma$ encodes the composition of $\infty$-morphisms.

The unit is given by the enhanced $\infty$-morphism $\eta_L\colon 0\infto [L,L]=\OO(1)$ which is the unit with respect to $\gamma$, i.e., the one with $0$th Taylor coefficient $\operatorname{pr}\colon \wedge L\to L$.

The action of $\SS_r$ on $\OO(r)$ is given by permutation of factors, and the associativity and unit axioms follow from the properties of $\mu$. We therefore have a unital operad in $\cat{c}\infty\text{-}\cat{Lie}$.

\emph{Step 3: the algebra in arity $0$.} In general, given an operad $\P$, the compositions $\P(n)\tensor \P(0)^{\tensor n}\to \P(0)$ define a structure of algebra over $\P$ on $\P(0)$. In our particular case, this implies that 
$$\OO(0)=\Hom(\one, L)=L$$
is an algebra over $\OO$, that is, the compositions $\OO(n)\oplus\OO(0)^{\oplus n}\infto\OO(0)$ satisfy the associativity, unit and equivariance axioms of an algebra over $\OO$.
 
We describe this structure explicitly.
We identify a point in $L$ with the map sending 1 to that element. Then, for $\varphi\in \OO(n)= [L^{\oplus n},L]$ and $x_1,\dots,x_n\in L$, the formula above, for $k_1=\dots=k_n=0$, gives
\begin{equation}\label{eq:gamma1}
\gamma^1(\varphi;x_1,\dots,x_n)=\varphi(x_1\dots x_n).
\end{equation}

\emph{Step 4: Realization.}
The functor $\MC_\bullet\colon \cat{c}\infty\text{-}\cat{Lie}\to\sSet$ is strong monoidal, so $\MC_\bullet(\OO)$ is an operad in simplicial sets, and $\MC_\bullet(\OO(0))=X$ is an algebra over it. Therefore we have an operad morphism
$$\rho\colon \MC_\bullet(\OO)\to \ope{End}_X.$$
We need to prove that it is an aritywise weak equivalence.

Explicitly, it is given as follows: fix an arity $r$. Given an $m$-simplex $f\in\MC(\OO(r)\tensor \Omega_m)$, where $\Omega_m=A_\text{PL}(\Delta^m)$, $\rho(f)\colon \Delta^m\times X^{\times r}\to X$ is a simplicial map. The second factor can be described as 
$$X^{\times r}=\MC_\bullet(L)^{\times r}\cong \MC_\bullet(L^{\oplus r})=\MC(L^{\oplus r}\tensor \Omega_\bullet).$$

A $p$-simplex in $\Delta^m\times X^{\times r}$ is of the form $(\sigma, y)$, with $\sigma\colon \Delta^p\to \Delta^m$ and $y\in \MC(L^{\oplus r} \tensor \Omega_p)$. Under the simplicial map it is sent to
$$\rho(f)(\sigma,y)=\sum_{n\geq 0} \frac{1}{n!} (\sigma^* f)(y\dots y)\in \MC(L\tensor\Omega_p)$$
where $\sigma^*\colon \Omega_m\to \Omega_p$ and the product of the coefficients is taken in $\Omega_p$. This formula is obtained from (\ref{eq:gamma1}) along with the action of $\MC_\bullet$
on $\infty$-morphisms, which produces the series above.

Let $A_r=(C^{\tensor r})^\vee$ be the degreewise dual, that is, the Chevalley--Eilenberg algebra of $L^{\oplus r}$, which is a simply connected Sullivan algebra of finite type. Since $L^{\oplus r}$ is finite dimensional, a $p$-simplex $y$ of $X^{\times r}=\MC_\bullet(L^{\oplus r})$ is the same as a morphism of commutative differential graded algebras $A_r\to\Omega_p$, namely $a\mapsto\langle a,e^y\rangle$, where $e^y=\sum_s\frac1{s!}y\cdots y$. In other words, $X^{\times r}$ is the spatial realization of $A_r$. By Lemma \ref{lem:filtered_MC} and $\widetilde\OO(r)\tensor\Omega_m\cong A_r\tensor L\tensor\Omega_m$, we have $\MC_\bullet(\OO(r))\cong\MC_\bullet(A_r\tensor L)$, and the formula above says that $\rho(f)(\sigma,y)$ is obtained from $f\in\MC(A_r\tensor L\tensor\Omega_m)$ by evaluating $A_r$ at $y$ and $\Omega_m$ at $\sigma$, and multiplying in $\Omega_p$. Therefore, in arity $r$, $\rho$ is the composite
$$\MC_\bullet(\OO(r))\cong\MC_\bullet(A_r\tensor L)\longrightarrow\MC_\bullet(A_\text{PL}(X^{\times r})\tensor L)\longrightarrow\Map(X^{\times r},X)$$
of the map induced by the canonical morphism $A_r\to A_\text{PL}(X^{\times r})$, which is a quasi-isomorphism since $A_r$ is a simply connected Sullivan algebra of finite type, and of the natural map of \cite[\S6]{Ber15}, which sends $\tau$ to the map $(\sigma,y)\mapsto(y^*\tensor\id_L\tensor\sigma^*)(\tau)$. Both arrows are weak equivalences by \cite[Theorem 6.6]{Ber15}.
\end{proof}

\begin{remark}\label{rem:DHR extension}
	The restriction to filtration-preserving maps avoids an obstruction to the naive counital extension of the composition formula of \cite[Equations (3.5)--(3.7)]{DHR15}.
	Indeed, let $L=\langle a \rangle$ be abelian, with $|a|=2$, and put $V=\Hom^\pi(\wedge L,L)$.
	Define $c,g_m\in V$, for $m\geq2$, by
	\[
	c(1)=a,\qquad g_m(a^m)=a,
	\]
	and let them vanish on all other weights. The composition $\mu\colon V\oplus V\infto V$ of the proof of Theorem \ref{the:end_model} gives
	\[
	\mu^1(g_m\wedge\underbrace{c\wedge\dots\wedge c}_{m})=c.
	\]
	For any  decreasing filtration with $F^1V=V$ and $\bigcap_i F^i V =0$, the input word $(g_m,{c,\ldots,c})$ belongs to $F^{m+1}\wedge(V\oplus V)$. Continuity would
	therefore force $c\in\bigcap_pF^pV=0$, a contradiction.
Therefore no such filtration makes the full counital composition continuous.
	
	In our restricted convolution, the maps $g_m$ above are excluded: $a^m\in F^m\wedge L$, whereas
	$g_m(a^m)=a\notin F^mL=0$.
\end{remark}

\subsection{Coendomorphism operads}\label{sec:coend}

In this subsection we dualize the previous construction, and we model the coendomorphism operads of the Bousfield--Kan $\Q$-completions of a large class of simplicial sets. We work in the category $\cat{coC}_\infty^u$, and this approach has the advantage that most of the theory was developed in \S\ref{sec:enriched}. Moreover, we do not need the finiteness and degree assumptions of Theorem \ref{the:end_model}.

Recall that the \emph{coendomorphism operad} of a simplicial set $X$ is given by $\ope{coEnd}_X(r)=\Map(X,X^{\times r})$, where $X^{\times r}$ is the product of $r$ copies of $X$, with the action of $\SS_r$ permuting the factors, the unit $\id_X\in\ope{coEnd}_X(1)$ and the compositions
\begin{align*}
&\ope{coEnd}_X(k_1)\times\dots\times\ope{coEnd}_X(k_n)\times\ope{coEnd}_X(n)\to\ope{coEnd}_X(k),\\
&(g_1,\dots,g_n,f)\mapsto(g_1\times\dots\times g_n)\circ f,
\end{align*}
for $k=k_1+\dots+k_n$. A structure of coalgebra on $X$ over an operad $\P$ in simplicial sets, that is, a family of maps $\P(r)\times X\to X^{\times r}$ satisfying the associativity, unit and equivariance axioms, is the same as a morphism of operads $\P\to\ope{coEnd}_X$.

Since $\Map(X,X^{\times r})=\Map(X,X)^{\times r}$, the operad $\ope{coEnd}_X$ only depends on the simplicial monoid $\Map(X,X)$. More generally,
a monoid $M$ in a cartesian monoidal category produces an operad $\{M^{\times r}\}_{r \geq 0}$, with the symmetric group acting by permutation of the factors, and the unit and composition following those of the monoid structure.

For instance, $\Map(X,X)$ is a monoid in $\sSet$, with the usual composition and unit, and it generates the operad $\ope{coEnd}_X=\{ \Map(X,X)^{\times r}\}_{r\geq 0}$.

Throughout this subsection, $C\in\cat{coC}^u_\infty$ and $L=\hat\Omega^c(C)\in\Lie^c$, so that
$$[C,C]=\Hom^\pi(C,L),$$
which is an object in $\cat{L}^c_\infty$, by Corollary \ref{cor:Hom_curved}.
Recall that there are $\infty$-morphisms
$$\mathcal{U}\colon [C,C]\oplus[C,C]\infto [C,C],\;\;\; (\iota_C,0)\colon 0\infto [C,C]$$
satisfying the associativity and unit axioms (see Theorem \ref{the:enrichment}). This implies that $[C,C]$ is a monoid in the monoidal category $(\cat{c}\infty\text{-}\cat{L}_\infty^c,\oplus)$, which is cartesian: since $\wedge(L'\oplus L'')=\wedge L'\tensor\wedge L''$ is the product of cocommutative coalgebras, an $\infty$-morphism $L'''\infto L'\oplus L''$ is the same as a pair of $\infty$-morphisms $L'''\infto L'$ and $L'''\infto L''$. Recall that the unit is given by an enhanced $\infty$-morphism, with zeroth Taylor coefficient $\iota_C\colon C\xrightarrow{\id}C\subset \hat\Omega^c(C)$ and trivial flat part.

From a monoid in a cartesian category, we can construct an operad. Namely, for $r\geq 0$, we define
$$\OO(r)=[C,C]^{\oplus r}\cong \Hom^\pi(C,L^{\oplus r})$$
where the isomorphism holds since $\Hom^\pi(C,-)$ preserves products. In particular, $\OO(0)=0$ and $\OO(1)=[C,C]$. The group $\SS_r$ acts on $\OO(r)$ by permuting the summands of $L^{\oplus r}$. The associativity and unit axioms follows from the ones of the monoid.

Now we construct explicitly the composition $\gamma\colon\OO(k_1)\oplus\dots\oplus\OO(k_n)\oplus \OO(n)\infto\OO(k)$ with $k=k_1+\dots +k_n$. 

Note that $\OO(k)=\OO(k_1)\oplus\dots\oplus\OO(k_n)$, since $L^{\oplus k}=L^{\oplus k_1}\oplus\dots\oplus L^{\oplus k_n}$. The Taylor coefficients of $\gamma$ vanish unless exactly one input lies in $\OO(n)$. In that case, take $\psi=(\psi_1,\dots,\psi_n)\in \OO(n)$, with $\psi_i\in[C,C]$, and $\varphi_{i,1},\dots,\varphi_{i,s_i}\in \OO(k_i)$ for $i=1,\dots,n$. Then the component in $\OO(k_i)$ of
$$\gamma^1\big(\varphi_{1,1}\wedge\dots\wedge\varphi_{1,s_1}\wedge\dots\wedge\varphi_{n,1}\wedge\dots\wedge\varphi_{n,s_n}\wedge\psi\big)$$
is the map
$$C\xrightarrow{\psi_i} L \xrightarrow{\kappa(\varphi_{i,\ast})} L^{\oplus k_i}$$
if $s_j=0$ for all $j\neq i$, and it is $0$ otherwise. Here
$\kappa(\varphi_{i,\ast})=\kappa(\varphi_{i,1},\dots,\varphi_{i,s_i})\colon L\to L^{\oplus k_i}$, using the map $\kappa$ of \S\ref{sec:enriched} with $L^{\oplus k_i}$ as target. By (3) of Lemma \ref{lem:kappa}, on Maurer--Cartan elements $\varphi_i\in\MC(\OO(k_i))$ and $\psi\in\MC(\OO(n))$, the map induced by $\gamma$ is the composite
$$C\xrightarrow{\psi} L^{\oplus n}=L\oplus\dots\oplus L \xrightarrow{\tilde\varphi_1\oplus\dots\oplus\tilde\varphi_n} L^{\oplus k_1}\oplus\dots\oplus L^{\oplus k_n}=L^{\oplus k},$$
where $\tilde\varphi_i\colon L\to L^{\oplus k_i}$ is the morphism associated with $\varphi_i$ by Proposition \ref{pro:MC_cobar}.

 The unit is given by the enhanced $\infty$-morphism $\OO(0)=0\infto [C,C]=\OO(1)$ described above.

The strong monoidal functor $\MC_\bullet\colon \cat{c}\infty\text{-}\cat{L}_\infty^c\to \sSet$ \cite[\S3 and \S4]{DolRog17} preserves products, so it produces a monoid $\MC_\bullet[C,C]$ in $\sSet$ and, consequently, an operad $\MC_\bullet(\OO)=\{\MC_\bullet[C,C]^{\times r}\}_{r\geq0}$ in $\sSet$.

Write $\Omega_\bullet=A_\text{PL}(\Delta^\bullet)$.
For describing the monoid structure of $\MC_\bullet[C,C]$ the simplicial map $\upomega$ of Theorem
\ref{the:model_composition} will be useful. Recall that
$$\upomega\colon \MC_\bullet[C,C]\to \hom_{\Lie^c}(L,L \;\widehat\tensor\;\Omega_\bullet)$$
 is injective. That theorem shows that $\upomega$ is compatible with the products, where the product of the simplicial monoid on the right is given by
 $$(\xi,\chi)\mapsto \hat\xi\circ\chi\colon L\to L\;\widehat\tensor\; \Omega_n$$
 for any pair of $n$-simplices in $\hom_{\Lie^c}(L,L\;\widehat\tensor\; \Omega_n)$, where $\hat\xi$ is the $\Omega_n$-linear extension of $\xi$.

The unit $\MC_\bullet(0)=\ast\to \MC_\bullet[C,C]$ is given by the Maurer--Cartan element $\iota_C\in[C,C]$, which under the map $\upomega$ becomes the 0-simplex
$$\upomega(\iota_C)=\id\colon L\to L= L \;\widehat\tensor\; \Omega_0.$$

Write $Y=\MC_\bullet(L)$. We can construct a map of simplicial sets
$$\upnu\colon\hom_{\Lie^c}(L,L\;\widehat\tensor\; \Omega_\bullet)\to \Map(Y,Y)=\hom_{\sSet}(Y\times \Delta^\bullet,Y)$$
as follows. Given an $n$-simplex $\xi\colon L\to L\;\widehat\tensor\; \Omega_n$, and a $p$-simplex $(y,\sigma)\in Y\times \Delta^n$, with $y\in \MC(L \;\widehat\tensor\; \Omega_p)$ and $\sigma\colon \Delta^p\to \Delta^n$,
$\upnu(\xi)(y,\sigma)\in Y_p$ is the image of $y$ under
$$L \;\widehat\tensor\; \Omega_p \xrightarrow{\xi\tensor\id}
L\;\widehat\tensor\;\Omega_n\;\widehat\tensor\;\Omega_p \xrightarrow{\id\tensor\sigma^*\tensor\id}
 L\;\widehat\tensor\;\Omega_p\;\widehat\tensor\;\Omega_p\to L \;\widehat\tensor\;\Omega_p
$$
where the last map is just the multiplication.
This composite is the $\Omega_p$-linear extension of $(\id\tensor\sigma^*)\circ\xi$, which is a morphism in $\Lie^c$, so $\upnu$ is well defined. It is compatible with the simplicial structures, and also with the monoid structures, since the $\Omega_p$-linear extension of $\hat\xi\circ\chi$ is the composite of those of $\xi$ and $\chi$.

Therefore we obtain a morphism of simplicial monoids
$$\rho\colon\MC_\bullet[C,C]\xrightarrow{\upomega}\hom_{\Lie^c}(L,L\;\widehat\tensor\;\Omega_\bullet)\xrightarrow{\upnu}\Map(Y,Y).$$

Suppose now that $C=C_*(X)$ for a Kan complex $X$, so that $L=\L^c(X)$.
Then there is a map $\eta_X\colon X\to Y=\MC(L\;\widehat\tensor\; \Omega_\bullet)$, the composite of the unit $X\to\R^c\L^c(X)$ of the adjunction (\ref{eq:LRc}) and the natural weak equivalence $\R^c(L)\to\MC_\bullet(L)$ induced, via Corollary \ref{cor:RMC}, by the $\infty$-morphism $L\tensor C^*(\Delta^\bullet)\infto L\;\widehat\tensor\;\Omega_\bullet$ extending the inclusion of the Dupont contraction \cite[Theorem 3.3]{Rob19} (in the curved case, after twisting by a Maurer--Cartan element). By Theorem \ref{the:Bousfield-Kan} and \cite[Theorem 0.1]{FFM24x}, $\eta_X$ agrees (up to homotopy) with the Bousfield--Kan $\Q$-completion; in particular, $Y\simeq\Q_\infty X$.

Then the composition
$$\MC_\bullet[C,C]\xrightarrow{\rho}\Map(Y,Y)\xrightarrow{\eta_X^*}\Map(X,Y)$$
can be proved to be a weak equivalence. 
by a similar argument that the one used in Theorem \ref{the:mapping_space}.
In particular, if $\eta_X$ is a weak equivalence, so is $\eta_X^*$, since $Y$ is a Kan complex, and we obtain that $\rho$ is a weak equivalence by the 2-out-of-3 rule. Since $\eta_X$ agrees with the Bousfield--Kan map, this happens if and only if $X$ is $\Q$-complete. Recall that rational nilpotent spaces, for instance rational simply connected spaces, are examples of $\Q$-complete spaces. We finally obtain the next theorem.

\begin{theorem}\label{the:coend_model} Let $X$ be a simplicial set, let $C=C_*(X)$ and $Y=\MC_\bullet(\L^c(X))$. The map
$$\rho\colon \MC_\bullet[C,C]\to\Map(Y,Y)$$
is a morphism of simplicial monoids, which induces an operad morphism
$$\rho\colon \MC_\bullet(\OO)\to \ope{coEnd}_Y.$$

Moreover, if $X$ is $\Q$-complete, then $\rho$ is a weak equivalence, and the operad morphism $\rho$ is an aritywise weak equivalence.
\end{theorem}

%\vspace{2cm}

%{\hypersetup{linktoc=page}\listoftodos}

\bibliographystyle{alpha}
{\small\bibliography{biblio}}

\end{document}